\documentclass[preprint,10.5pt]{elsarticle}
\usepackage{amsfonts}
\usepackage{float}
\usepackage{lineno,hyperref}
\usepackage{graphics}
\usepackage{geometry}
\usepackage{xcolor}
 \usepackage{epstopdf}
\usepackage{epsfig}
\usepackage{amsmath}
\usepackage{mathrsfs}
\usepackage{dsfont}
\usepackage{amsmath,amssymb,amsthm}
\usepackage{exscale,cmmib57}
\usepackage{bm}
\usepackage{float}
\usepackage{xcolor}
 \biboptions{sort&compress}
 
 \usepackage{longtable}  
\usepackage{booktabs}         
\usepackage{graphicx} 
\usepackage{physics}
\usepackage{float}           
\usepackage{algorithm}       
\usepackage{algpseudocode}   
\usepackage{comment}

 \usepackage{subfig}
\usepackage{multirow}

\renewcommand{\ldots}{\dotsc}
\newcommand{\p}{\partial}

\allowdisplaybreaks

\def\XXint#1#2#3{{\setbox0=\hbox{$#1{#2#3}{\int}$}
\vcenter{\hbox{$#2#3$}}\kern-.5\wd0}}

\newtheorem{lemma}{Lemma}[section]

\usepackage{fancyhdr}
\newtheorem{corollary}{Corollary}

\newtheorem{theorem}{Theorem}
\newtheorem{remark}{Remark}[section]

\begin{document}

\begin{frontmatter}




\title{An Efficient, Unconditionally Stable, and Optimally Convergent Partitioned Scheme for Blood Solute Dynamics}


\author[focal,rvt]{Md. Nurul Amin Sarker}
\ead{nurul.scnhum@baiust.ac.bd}

\author[rvt]{Shahidul Islam}
\ead{shahid.math.cou@gmail.com}

\author[els]{Muhammad Mohebujjaman\corref{cor1}}
\ead{mmohebuj@uab.edu}


\author[rvt]{Md. Abdullah Al Mahbub\corref{cor1}}
\ead{dipmahbub13@cou.ac.bd}


\address[focal]{Department of Science $ \& $ Humanities, Bangladesh Army International University of Science and Technology, Cumilla 3501, Bangladesh.}

 \address[rvt]{Department of Mathematics, Comilla University, Cumilla 3506, Bangladesh.}

\address[els]{Department of Mathematics, The University of Alabama at Birmingham, Birmingham 35294, USA.}

       \cortext[cor1]{Corresponding author}

\begin{abstract}
	This paper investigates a blood solute dynamics model
	to understand solute absorption by the arterial wall,
	blood flow behavior in diseased regions, and the effect
	of blood flow on solute exchange between the arterial
	lumen and wall. The model employs the Navier--Stokes
	equations (NSEs) to describe blood velocity and pressure in
	the lumen, an advection--diffusion equation for luminal
	solute transport, and a pure diffusion equation for
	solute dynamics in the arterial wall, where the
	velocity field is neglected. We first propose a coupled
	backward Euler algorithm that solves the entire problem
	globally. Based on this algorithm, we develop two
	partitioned approaches, namely, the Semi-Decoupled
	Implicit--Explicit Scheme (SDIMEXS) and the Fully
	Decoupled Implicit--Explicit Scheme (FDIMEXS).
	We rigorously establish the unconditional stability
	and optimal convergence of the proposed FDIMEXS.
	
	The mathematical models and numerical schemes are
	investigated and compared using idealized computational
	geometries to demonstrate the accuracy, efficiency,
	and validity of the proposed methods. The models are
	then applied to realistic arterial geometries to
	investigate velocity and pressure contours, streamlines,
	solute concentrations in the lumen and arterial wall,
	wall permeability, and wall shear stress.
\end{abstract}


\end{frontmatter}

\thispagestyle{plain}


%


\section{Introduction}

Hemodynamics, the study of blood flow in blood vessels,
	plays a significant role in characterizing arterial
	blood flow \cite{LBack,YWMAAM,SCani,GKarner,SWada,NYang,DMC}.
	An artery consists of a central lumen, through which
	blood flows under high pressure, and an arterial wall
	comprising three layers: the tunica intima, tunica
	media, and tunica adventitia. Over the past few decades,
	atherosclerosis and aneurysms, two prevalent cardiovascular
	conditions, have been extensively studied to understand
	their causes, underlying mechanisms, and risk factors.
	These research efforts have contributed to the
	development of new preventive, diagnostic, and therapeutic
	techniques that have improved human health
	\cite{LBNielson,DPGiddens,JWBaish,XXLei,TKGolds,MProsi,GKarnel,JTar}.

Atherosclerosis is characterized by the narrowing of
	large arteries, particularly the coronary and cerebral
	arteries and the aorta, due to the accumulation of
	fatty plaques. Risk factors include poor diet,
	physical inactivity, excessive sleep, smoking, high
	blood pressure, elevated low-density lipoprotein (LDL)
	cholesterol levels, excessive dietary cholesterol
	intake, and other lifestyle factors. Atherosclerosis
	is a leading cause of death worldwide
	\cite{DNKu,JLiF,JLiH}. In contrast, abdominal aortic
	aneurysms (AAAs) are characterized by a balloon-like
	dilation of the abdominal aorta, resulting in an
	increase in its diameter by up to 50\% relative
	to its normal diameter
	\cite{UOlgac,CGCaroJM,CMScotti,AElhana}.
	
	Arterial stenosis, or narrowing, gradually reduces
	oxygen delivery and can lead to serious pathological
	complications, including stroke, endothelial damage,
	hemolysis, thrombosis, and other arterial diseases
	\cite{ARHaghi}. Therefore, biomedical engineers,
	computational biologists, and mathematicians have
	developed mathematical models and efficient numerical
	algorithms to investigate blood flow and solute
	transport processes in blood vessels and to solve
	the resulting coupled systems.

 The structure of arteries and the close relationship
 	between lesion development and arterial transport
 	processes have motivated researchers to develop
 	partial differential equation (PDE) models and
 	numerical tools for analyzing blood flow. The
 	wall-free model was introduced in \cite{AQAMATH}
 	to describe the transport of solutes, such as oxygen,
 	albumin, and LDL, from the
 	lumen to the arterial wall across the endothelial
 	layer, which serves as the common interface
 	\cite{GRapKPUL,GRappKNum,HJO}. The wall-free model
 	employs the NSEs to describe blood
 	flow in the vascular lumen and an advection--diffusion
 	equation to model the luminal solute concentration,
 	while assuming a constant solute concentration within
 	the arterial wall.
 	
 	 On the other hand, a more complex and accurate blood solute dynamics model has been developed by accounting
 	for fluid--wall interactions \cite{GKarner,CJOxy,AQAMATH}.
 	Due to the low fluid velocity within the arterial wall,
 	the fluid--wall model neglects convective transport
 	and employs a pure diffusion equation to simulate
 	solute dynamics in the vascular wall. Additionally,
 	two coupling conditions govern solute exchange between
 	the lumen and the arterial wall through the permeable
 	membrane and ensure the conservation of solute flux
 	across the interface \cite{AQADom}.

 Typically, the arterial wall can expand by up to 10\%
 	of the blood vessel's diameter. To account for the
 	significant displacement of the vascular wall,
 	researchers have employed transient coupled
 	fluid--structure interaction equations to simulate
 	arterial blood flow \cite{MKhaCri,YWangAHigh,MBSNonli}.
 	However, arterial wall movement is reduced in diseased
 	regions due to the thickening and hardening of the
 	arterial wall. Consequently, most researchers assume
 	that the arterial wall is rigid
 	\citep{MAenisModel,JSInflu,CTFinite,FFNumer}.

 In \cite{AQAMATH}, Quarteroni et al. examined the
 	fluid--wall and wall-free models, considering an
 	iterative procedure for the effective resolution of the
 	heterogeneous model. On the other hand, an iterative
 	substructuring strategy based on domain decomposition
 	techniques was employed in \cite{AQADom} to solve
 	problems in different subdomains. In this approach,
 	the problem is reformulated using Steklov--Poincar\'e
 	interface equations. A partially enhanced fully mixed
 	formulation and a mixed finite element method were
 	employed in \cite{IYoutov} to solve the coupled system
 	modeling the interaction between a free-flowing fluid
 	and a poroelastic material.
 	
 	Coupled fluid models are commonly solved using two
 	approaches. The first involves coupled methods that
 	require solving the entire problem globally
 	\cite{WJSciCoupl,MDAMath,YCaoFinite}. The second
 	involves various decoupling approaches developed to
 	improve computational efficiency \cite{SAMAAM}.
 	Several numerical methods have been developed to
 	decouple the original problem for the accurate and
 	efficient solution of multiphysics and multidomain
 	problems \cite{MAAMXHE,MAAMFSHI}.
 	
 	Mu and Zhu proposed partitioned time-stepping techniques
 	for the Stokes--Darcy fluid flow model in
 	\cite{MMuXDecouple}. Shan et al. investigated partitioned
 	time-stepping techniques for the Stokes--Darcy model
 	in \cite{LYError,LHParti,LHDecoupling}. These techniques
 	can be implemented by solving the uncoupled Stokes
 	and Darcy subproblems at each time step. Furthermore,
 	Connors et al. proposed coupled, implicit--explicit,
 	and partitioned data-passing methods for parabolic
 	two-domain problems and fluid--fluid interaction
 	problems \cite{JJDecoupled,JJPartitioned}.
 
This research proposes and analyzes several efficient
	finite element algorithms for a realistic and complex
	blood solute dynamics model. The time-dependent
	incompressible NSEs and the
	convection-dominated advection--diffusion equation
	govern fluid flow and solute concentration in the
	arterial lumen, respectively. Conversely, the pure
	diffusion equation describes solute absorption in
	the arterial wall, where the fluid velocity is
	neglected. The transfer of solutes and nutrients
	between the lumen and the arterial wall occurs through
	a semipermeable membrane known as the endothelial
	layer. The two subdomains are physically separated
	by the endothelial layer, whose permeability depends
	on the shear stress exerted by the blood.
	
	Herein, we consider the endothelial layer as the
	interface between the lumen and the arterial wall,
	modeled by two coupling conditions. It is important
	to note that the solute concentrations generally
	differ across the interface due to the presence of
	this membrane. The first interface condition ensures
	the conservation of solute flux across the interface.
	The second coupling condition confirms that the difference in concentration between the lumen and the wall multiplied by the permeability influences the flux solute exchange through the permeable membrane.

First, we construct a coupled scheme using a traditional
	formulation in which the entire problem is solved
	globally. The stability and convergence of the coupled
	scheme are straightforward to establish, whereas its
	implementation is challenging. On the other hand,
	decoupled schemes are easy to implement and substantially
	reduce computational costs. To this end, we introduce
	semi-decoupled and fully decoupled implicit--explicit
	schemes by partitioning the global problem into two
	and three subproblems, respectively. The fully
	decoupled time-stepping algorithm, FDIMEXS, allows us
	to solve the three independent linear subproblems in
	parallel, significantly reducing the computational cost.
	We rigorously establish the unconditional stability
	and optimal convergence of the proposed FDIMEXS.
	Four numerical experiments on two-dimensional
	computational domains are presented to support the
	theoretical findings, demonstrate the effectiveness
	of the proposed implicit--explicit methods, and
	illustrate the features of the blood solute dynamics
	model.

The first numerical experiment verifies the optimal
	convergence rates of the proposed fully coupled,
	semi-decoupled, and fully decoupled schemes using
	manufactured solutions to the model problem. The second
	set of numerical experiments illustrates the effects
	of different stenosis and aneurysm sizes on flow speed,
	streamlines, pressure distribution, and solute
	concentration in a bifurcated artery. Moreover, we
	present velocity and pressure contours, streamlines,
	and solute concentrations to examine flow patterns
	in normal and diseased arteries. In the third numerical experiment, we investigate
	solute concentration, permeability, and shear stress
	for different sizes of stenoses and aneurysms.
	Furthermore, we individually compare the concentration,
	permeability, shear stress, and pressure on the wall
	of an artery with double stenoses and double aneurysms
	at different times. Finally, in the fourth numerical
	experiment, we consider a more realistic arterial
	geometry with two stenoses and one aneurysm on each
	of the upper and lower walls to investigate solute
	concentration, shear stress, and permeability for
	various stenosis and aneurysm sizes. To the best of our knowledge, the efficient FDIMEXS proposed in this work is novel.

The remainder of the paper is organized as follows.
	Section~\ref{Model} introduces the mathematical model
	for blood solute dynamics, the relevant function
	spaces, the weak formulation, and the finite element
	discretization. In Section~\ref{numerical-alg}, we
	propose three numerical algorithms to evaluate the
	performance and computational efficiency of the
	decoupled schemes. In Section~\ref{stability}, we
	establish the unconditional stability of the proposed
	fully decoupled algorithm. Furthermore, we present
	the error analysis of the fully decoupled
	implicit--explicit scheme in Section~\ref{error-est}.
	Section~\ref{numerical-test} presents the numerical
	simulations of the blood solute dynamics model.
	Finally, Section~\ref{con} provides concluding remarks
	and discusses directions for future research.

\section{Blood solute dynamics model}\label{Model}
\begin{figure}[h!]
\centering
\includegraphics[width=70mm,height=30mm]{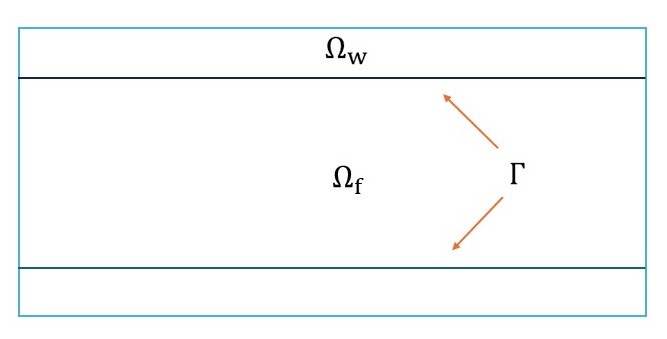}\vspace{-2ex}
\caption{The global domain $\Omega$ is composed of two distinct regions: the lumen $\Omega_f$ and the arterial wall $\Omega_w$, which are separated by the interface $\Gamma$.} \label{fig_5.1}
\end{figure}

\numberwithin{equation}{section} For clarity, we assume a conceptual domain $\Omega$ for blood solute dynamics and divided it into two non-overlapping subdomains,  $\Omega_{f}\in \mathbb{R}^{d}$ for the lumen of an artery, and $\Omega_{w}\in \mathbb{R}^{d}$ for the arterial wall, where $d$ = 2, 3. The endothelial layer is the common interface between the lumen and the wall, denoted by $ \Gamma $ (see Figure \ref{fig_5.1}).
Within the lumen region, blood flow is described by the incompressible NSEs. Our goal is to determine the  velocity field  $ \vec{u}(x,t): \Omega_{f} \times \mathbb{R}^{+}\rightarrow \mathbb{R}^{d} $ and the kinematic pressure $ p(x,t): \Omega_{f} \times \mathbb{R}^{+}\rightarrow \mathbb{R} $, based on this system of equations:
\begin{align}
\dfrac{\partial\vec{u}}{\partial t}+(\vec{u}\cdot\nabla)\vec{u}-\nu\Delta\vec{u}+\nabla p
&=\vec{f} \hspace{8mm}\mbox{in}\hspace{1mm}\Omega_{f},\hspace{1mm}\mathit{t}>0,\label{eq(5.01)}\\
 \nabla\cdot\vec{u} &=0 \hspace{8mm}\mbox{in}\hspace{1mm}\Omega_{f}\hspace{1mm},\hspace{1mm}\mathit{t}>0,\label{eq(5.2)}\\
 \vec{u} &=\vec{b} \hspace{8mm}\mbox{on}\hspace{1mm}\partial\Omega_{f}\setminus \Gamma,\vec{u}=0\hspace{2mm} \mbox{on} \hspace{2mm} \Gamma,\hspace{1mm} t>0\label{eq(5.3)},\\
  \vec{u} &=\vec{u}_{0} \hspace{6mm}\mbox{with}\hspace{1mm}
  \nabla\cdot \vec{u}_{0}=0 \hspace{6mm}\mbox{in}\hspace{1mm}\Omega_{f}, \hspace{1mm}\mathit{t}=0.\label{eq(5.4)}
\end{align}
  Here, $ \nu $ represents the kinematic viscosity, and $\vec{f}$ denotes an external body force.
The transport of solutes within the arterial lumen is described by an advection-diffusion equation.  The solute concentration $ \theta_{f}: \Omega_{f} \times \mathbb{R}^{+} \rightarrow \mathbb{R} $ in the lumen domain $\Omega_f$ can be obtained from the following equations:
 \begin{align}
 \frac{\partial \theta_{f}}{\partial t}-\nabla \cdot\left( \vec{\mu}_{f}\nabla \theta_{f} \right)+\vec{u}\cdot\nabla \theta_{f}&=f_{f} \hspace{8mm}\mbox{in}\hspace{1mm}\Omega_{f},\hspace{1mm}\mathit{t}>0,\label{eq(5.5)}\\
 \theta_{f}&=0\hspace{10mm}\mbox{on}\hspace{2mm}\partial\Omega_{f}\setminus \Gamma,\hspace{1mm}\mathit{t}>0,\label{eq(5.6)}
\end{align}where $ \vec{\mu}_{f} $ represents the diffusivity tensor, which is a function called strain rate tensor $\vec{d}$, and its components are
 $ \vec{d} = \dfrac{1}{2}\left(\dfrac{\partial u_{i}}{\partial x_{j}}+\dfrac{\partial u_{j}}{\partial x_{i}}\right), i, j = 1, 2, \cdot\cdot\cdot , d, \mbox{and}\hspace{1mm}f_{f}$ is the source term. The overall impact of the chemical interaction between the solute and other compounds dissolved in blood is known as the diffusivity. We consider that  $\vec{\mu}_{f}$ is positive definite and bounded \cite{DJH,NKSOLU,NKAUG}. 

Since the fluid velocity within the artery wall is very small, the pure-diffusion equation is used to simulate the solute dynamics in the wall \cite{AQAMATH,AQADom}.  The following equations are taken into consideration in order to determine the solute concentration in the wall $ \theta_{w}: \Omega_{w} \times \mathbb{R}^{+}\rightarrow \mathbb{R} $ in the subdomain $ \Omega_{w} $:
 \begin{align}
  \frac{\partial \theta_{w}}{\partial t}-\nabla \cdot\left( \mu_{w}\nabla \theta_{w} \right)&=f_{w} \hspace{8mm}\mbox{in}\hspace{1mm}\Omega_{w},\hspace{1mm}\mathit{t}>0,\\
 \theta_{w}&=0\hspace{10mm}\mbox{on}\hspace{2mm}\partial\Omega_{w}\setminus \Gamma,\hspace{1mm}\mathit{t}>0,
 \end{align}
 where $f_{w} $ represent source term and $\mu_{w} $ is the diffusivity tensor.
 We apply the following two coupling requirements on the lumen-artery wall interface $ \Gamma $:
\begin{align}
\mu_{w}\frac{\partial \theta_{w}}{\partial \hat{n}_{w}}=-\hat{n}_{f}\cdot\left( \vec{\mu}_{f}\nabla \theta_{f} \right)  \hspace{4mm}\mbox{on}\hspace{1mm}\Gamma \label{5.9}, \\
\hat{n}_{f}\cdot\left(\vec{\mu}_{f} \nabla \theta_{f}\right)+\zeta\left( \theta_{f} -\theta_{w}\right)=0 \hspace{8mm}\mbox{on}\hspace{1mm}\Gamma\label{5.10}.
\end{align}
 The outward unit normal vectors on the interface for the lumen and arterial wall are $\hat{n}_{f} $ and $\hat{n}_{w} $, respectively, where $\hat{n}_{f}=-\hat{n}_{w} $.  The wall shear stress, $\sigma(\vec{u})$, determines the wall permeability $\zeta$ so that $ \zeta=\lvert \sigma (\vec{u})\rvert$, $\sigma (\vec{u})=\tau\cdot T(\vec{u}).\hat{n}_{f}$ and $ T(\vec{u})=2\nu \vec{d} $, where the tangential vector on the wall is $ \tau $.  By implementing the requirements (\ref{5.9}) and (\ref{5.10}), respectively, the solute conservation in the entire domain $\Omega $ and the flow solute exchange over the interface $\Gamma $ are ensured.
 
\subsection{Useful functional spaces}

In essence, we represent the norm in $ L^{\infty}({\Omega}) $ by ${\lVert\cdot\rVert}_{\infty}$ and the inner product and its associated norm on the Sobolev space $ L^{2}({\Omega}) $ by $(\cdot ,\cdot)$ and $\lVert\cdot\rVert_{0}$, respectively. More generally, for $1\leq p<\infty$, the norm in $L^p(\Omega)$ is denoted by $\lVert\cdot\rVert_{L^p}$.  The Sobolev space $ W^{s}_{2}({\Omega}) $ with norm ${\lVert\cdot\rVert}_{s}$ is represented by the space $H^{s}({\Omega})$ \cite{Adams}.  Additionally, $H^{1}({\Omega})$ is represented as ${\lVert\cdot\rVert}_{1}$. Before presenting the variational formulation of the problem, we define the following functional spaces:
\begin{align*}
\mathbf{V}:&=H_0^1(\Omega_{f})^d=\{\vec{v}\in H^{1}(\Omega_{f})^d :\vec{v}=0 \hspace{3mm}  \mbox{on}   \hspace{3mm}\partial\Omega_{f}\},\\
Q:&=L_0^2(\Omega_{f})=\{q\in L^2(\Omega_{f}) :\int_{\Omega_{f}} q dx=0\},\\
X_{f}:&=H^{1}_{\partial\Omega_{f}\setminus\Gamma}\left( \Omega_{f} \right)=\{\theta_{f}\in H^1(\Omega_{f}):\theta_{f}=0\hspace{3mm}  \mbox{on}\hspace{3mm}
\partial{\Omega_{f}}\setminus\Gamma\},\\
X_{w}:&=H^{1}_{\partial\Omega_{w}\setminus\Gamma}\left( \Omega_{w} \right)=\{\theta_{w}\in H^1(\Omega_{w}):\theta_{w}=0\hspace{3mm}  \mbox{on}\hspace{3mm}
\partial{\Omega_{w}}\setminus\Gamma\},\\
X:&=X_{f}\times X_{w}=\left\{\left( \Phi_{f},\Phi_{w} \right): \hspace{2mm}\forall \hspace{2mm} \Phi_{f}\in X_{f}, \Phi_{w}\in X_{w}\right\}.
\end{align*}

\subsection{Weak formulation}

The blood solute dynamics model's variational formulation (\ref{eq(5.01)})–(\ref{5.10}) may be expressed as follows: find $ \vec{u} \in L^{2}(0, T; V)\cap L^{\infty}(0, T;(L^{2}(\Omega_{f}))^{d})$, $p\in L^{2}(0, T; Q)$, $\theta_{f}\in L^{2}(0, T; X_{f})$ and $\theta_{w}\in L^{2}(0, T; X_{w})$ such that $\forall \hspace{1mm} t \in (0, T]$ and $\forall \hspace{1mm}(\vec{v},q,\Phi_{f},\Phi_{w}) \in (V, Q, X_{f}, X_{w})$, we have
 \begin{align}
\left( \frac{\partial \vec{u}}{\partial t},\vec {v} \right)+a_{l}\left( \vec {u},\vec {v} \right)+C^*(\vec{u},\vec{u},\vec{v})+b(\vec{v},p)&=\left( \vec {f},\vec {v} \right)\label{5.11},\\
\left( \nabla \cdot \vec {u},q \right)&=0,\\
\left( \frac{\partial \theta_{f}}{\partial t},\Phi_{f} \right)+a_{f}\left( \theta_{f},\Phi_{f} \right)+b^*(\vec{u},\theta_{f},\Phi_{f})+\left( \theta_{f}-\theta_{w}, \Phi_{f} \right)_{\Gamma}&=\left( f_{f},\Phi_{f} \right),\\
\left( \frac{\partial \theta_{w}}{\partial t},\Phi_{w} \right)+a_{w}\left(\theta_{w},\Phi_{w} \right)+\left( \theta_{w}-\theta_{f}, \Phi_{w} \right)_{\Gamma}&=\left( f_{w},\Phi_{w} \right)\label{5.14}.
\end{align}
\begin{align}
\mathrm{where},\hspace{8mm}
a_{l}(\vec{u},\vec{v})&=\nu\left( \nabla \vec{u},\nabla \vec {v} \right),\\
a_{f}(\theta_{f},\Phi_{f})&=\left( \mu_{f}\nabla \theta_{f},\nabla \Phi_{f} \right),\\
a_{w}(\theta_{w},\Phi_{w})&=\left( \mu_{w}\nabla \theta_{w},\nabla \Phi_{w} \right),\\
b(\vec{v},p)&=-(\nabla \cdot \vec{v},p),\\
\left( \theta_{f} -\theta_{w},\Phi_{f}\right)_{\Gamma}&= \int_{\Gamma}\left( \theta_{f} -\theta_{w}\right)\Phi_{f}\zeta d\Gamma,\\
\left( \theta_{w} -\theta_{f},\Phi_{w}\right)_{\Gamma}&= \int_{\Gamma}\left( \theta_{w} -\theta_{f}\right)\Phi_{w}\zeta d\Gamma.
\end{align}

The trilinear forms  can be expressed  as \cite{Akbas}
 \begin{align}
C^*(\vec{u},\vec{v},\vec{w}) &=\dfrac{1}{2}((\vec{u}\cdot\nabla)\vec{v},\vec{w})
-\dfrac{1}{2}((\vec{u}\cdot\nabla)\vec{w},\vec{v}),\ \forall \vec{u},\vec{v},\vec{w}\in
V,\nonumber\\
b^*(\vec{u},\theta_{f},\Phi_{f}) &=\dfrac{1}{2}((\vec{u}\cdot\nabla)\theta_{f},\Phi_{f})-\dfrac{1}{2}((\vec{u}\cdot\nabla)\Phi_{f},\theta_{f}) \hspace{4mm}
\forall \vec{u}\in V;   \hspace{1mm}\theta_{f},\Phi_{f}\in X_{f},
\end{align}
which satisfies \cite{Gao}
\begin{align}
\lvert  c^*(\vec{u},\vec{v},\vec{w})\rvert &\leq \overline{c}\lVert \vec{u}\rVert_{0}\lVert \vec{v}\rVert_{2} \lVert\nabla \vec{w}\rVert_{0},\label{non-linear-bd1}\\
\lvert  b^*(\vec{u},\theta_{f},\Phi_{f})\rvert &\leq \overline{c}\lVert \vec{u}\rVert_{0}\lVert \theta_{f}\rVert_{2} \lVert\nabla \Phi_{f}\rVert_{0}.\label{non-linear-bd2}
\end{align}

Next, we define $\boldsymbol{\theta} := (\theta_{f} , \theta_{w})$, $\boldsymbol{\Phi} := (\Phi_{f} , \Phi_{w})$, $[\boldsymbol{\theta}] := \theta_{f}-\theta_{w}$, $[\boldsymbol{\Phi}] := \Phi_{f}-\Phi_{w}$, ${a}(\boldsymbol{\theta}, \boldsymbol{\Phi})$ := ${a}_{f} (\theta_{f} , \Phi_{f} ) + {a}_{w}(\theta_{w} , \Phi_{w})$, $\widetilde{\mathbf{f}} := (f_{f} , f_{w})$, where ${a}_{f} (\theta_{f} , \Phi_{f} )$ = $\left( \mu_{f} \nabla \theta_{f},\nabla \phi_{f}\right)$ and ${a}_{w} (\theta_{w} , \Phi_{w} )$ = $\left( \mu_{w} \nabla \theta_{w},\nabla \phi_{w}\right)$. Using the above notations, we can now express the weak formulation of the problem as follows:
\begin{align}
\left( \frac{\partial \vec{u}}{\partial t},\vec {v} \right)+a_{l}\left( \vec {u},\vec {v} \right)+C^*(\vec{u},\vec{u},\vec{v})-\left( \nabla \cdot \vec {v},p \right)&=\left( \vec {f},\vec {v} \right), \label{eq547}\\
\left( \nabla \cdot \vec {u},q \right)&=0, \label{eq548}\\
\left( \frac{\partial \boldsymbol{\theta}}{\partial t},\boldsymbol{\Phi}\right)+{a}\left( \boldsymbol{\theta},\boldsymbol{\Phi}\right)+b^{*}\left( \vec{u},\theta_{f}, \Phi_{f} \right)+\left( [\boldsymbol{\theta}],[\boldsymbol{\Phi}] \right)_{\Gamma}&=\left( \widetilde{\mathbf{f}},\boldsymbol{\Phi} \right)\label{eq549},\\
\left( B\boldsymbol{\theta},\boldsymbol{\phi} \right)&=\int_{\Gamma}^{}\zeta\left(\theta_{f}-\theta_{w} \right)\left(\Phi_{f}-\Phi_{w} \right)d\Gamma.\label{gov-last}
\end{align}

\subsection{Finite element discretization}
We provide a family of regular finite element triangulations $\left\{ T_{fh} \right\}_{h>0}$ (respectively $\left\{ T_{wh} \right\}_{h>0}$) of the domain $\Omega_{f}$ (respectively $\Omega_{w}$), where the triangulations' level of  refinement is represented by the subscript $h$. Let $(\mathbf{V}_h,{Q}_h,{X}_{fh},{X}_{wh})\subset(\mathbf{V},{Q},{X}_{f}, {X}_{w})$ the conforming finite element spaces with piecewise continuous polynomials of degree $ (\mathit{k+1})$ and $(\mathit{k})$ such that
\begin{align}
\mathbf{V}_\mathit{h}:\hspace{1mm} &=\hspace{1mm}\{\vec{v}_{h}\in C(\Omega_{f})^{d}, \; \vec{v}_{h}|_{K}\in P_{k+1}(K)^{d},\; \forall K \in T_{{fh}}\}, \notag \\
Q_\mathit{h}: \hspace{1mm}&=\hspace{1mm}\{q_{h}\in C(\Omega_{f}),\; q_{h}|_{K}\in P_\mathit{k}(K),\; \forall K \in T_{\mathit{fh}}\}, \notag \\
X_\mathit{fh}: \hspace{1mm}&=\hspace{1mm}\{\theta_\mathit{fh}\in C(\Omega_{f}),\; \theta_\mathit{fh}|_{K}\in P_\mathit{k+1}(K),\; \forall K \in T_{\mathit{fh}}\}, \notag \\
X_\mathit{wh}: \hspace{1mm}&=\hspace{1mm}\{\theta_\mathit{wh}\in C(\Omega_{w}),\; \theta_\mathit{wh}|_{K}\in P_\mathit{k+1}(K),\; \forall K \in T_{\mathit{wh}}\}. \notag 
\end{align}
We define the discretely divergence-free velocity
space by
\begin{align*}
	\mathbf{V}_\mathit{h}^{div}: \hspace{1mm}&=\hspace{1mm}\{\vec{v}_{h}\in\mathbf{V}_\mathit{h}: (\nabla\cdot\vec{v}_{h},q_{h})=0,\; \forall q_{h}\in Q_{h}\}.
\end{align*}

It is presumed that the velocity and pressure finite element spaces ($\mathbf{V}_{h}, Q_{h}$) meet the discrete $\inf-\sup$ requirement
\begin{align*}
\inf_{q_h\in Q_h}\sup_{\vec{v}_{h}\in \mathbf{V}_{h}}\dfrac{(q_h,\nabla\cdot\vec{v}_{h})}{\lVert
q_h\rVert_{0}\lVert\nabla \vec{v}_{h}\rVert_{0}}\geq\beta>0,
\end{align*} so that the mesh size $h$ has no effect on $\beta$.
 The following approximation characteristics are fulfilled by the finite element spaces mentioned above.
\begin{eqnarray}
\inf\limits_{\vec{v}_{h}\in \mathbf{V}_{h}}\{\lVert\vec{u}-\vec{v}_{h}\rVert_{0}+ h\lVert\nabla (\vec{u}-\vec{v}_{h})\rVert_{0}\}\hspace{1mm}
& \leq &\hspace{1mm} ch^{k+1}\lVert\vec{u}\rVert_{k+1},\hspace{6mm}\forall \vec{u}\in H^{k+1}(\Omega_{f})^{d}\cap \textbf{V},
\nonumber\\ 
\inf\limits_{\mathit{q}_{h}\in Q_\mathit{h}}\lVert\mathit{p}-\mathit{q}_{h}\rVert_{0}\hspace{1mm}
& \leq & \hspace{1mm} ch^{k}\lVert\mathit{p}\rVert_{k},\hspace{13mm}\forall \mathit{p}\in H^{k}(\Omega_{f})\cap Q,\nonumber
\label{eq(3.7)}
\\ \inf\limits_{\Phi_{f}\in X_{fh}}\{\lVert\theta_{f}-\Phi_{fh}\rVert_{0}+h\lVert\nabla ( \theta_{f}-\Phi_{fh})\rVert_{0}\}\hspace{1mm}
& \leq &\hspace{1mm}  ch^{k+1}\lVert \theta_{f}\rVert_{k+1},\hspace{4mm}\forall \theta_{f}\in H^{k+1}
(\Omega_{f})\cap X_{f},
\nonumber
\\ \inf\limits_{\Phi_{w}\in X_{wh}}\{\lVert\theta_{w}-\Phi_{wh}\rVert_{0}+h\parallel\nabla ( \theta_{w}-\Phi_{wh})\rVert_{0}\}\hspace{1mm}
& \leq &\hspace{1mm}  ch^{k+1}\lVert \theta_{w}\rVert_{k+1},\hspace{4mm}\forall \theta_{w}\in H^{k+1}
(\Omega_{w})\cap X_{w}.
\nonumber
\end{eqnarray}

\begin{lemma}\label{lemDISCREAT}
	Discrete Gr\"onwall Lemma \citep{HR90}. Let $\Delta t$, $\mathcal{E}$, $a_n$, $b_n$, $c_n$, $d_n$ be non-negative numbers for $n=1,\cdots, M$ such that
	$$a_M+\Delta t \sum_{n=1}^Mb_n\leq \Delta t\sum_{n=1}^{M-1}{d_na_n}+\Delta 
	t\sum_{n=1}^Mc_n+\mathcal{E}\hspace{3mm}\mbox{for}\hspace{2mm}M\in\mathbb{N},$$
	then for all $\Delta t> 0,$
	$$a_M+\Delta t\sum_{n=1}^Mb_n\leq \mbox{exp}\left(\Delta t\sum_{n=1}^{M-1}d_n\right)\left(\Delta 
	t\sum_{n=1}^Mc_n+\mathcal{E}\right)\hspace{2mm}\mbox{for}\hspace{2mm}M\in\mathbb{N}.$$
	
\end{lemma}

\section{Numerical Algorithms}\label{numerical-alg}

In this section, we present three numerical algorithms
for discretizing the coupled system
\eqref{eq547}--\eqref{gov-last} using the backward Euler
method in time and the finite element method in space.
We first introduce a fully coupled scheme, followed by
two partitioned schemes to improve computational efficiency.

Let $\Delta t>0$ denote the time-step size, $T$ the final
simulation time, and $M=T/\Delta t$ the total number of
time steps, with $t^n=n\Delta t$, $n=0,1,\ldots,M$.
Let $\vec{u}^{n}_h\in\mathbf{V}_h$ and $p_h^n\in Q_h$
denote the discrete fluid velocity and pressure at time
$t^n$, respectively, while $\theta_{fh}^{n}\in X_{fh}$
and $\theta_{wh}^{n}\in X_{wh}$ denote the discrete
solute concentrations in the fluid and arterial wall,
respectively. The corresponding test functions are
$\vec{v}_h\in\mathbf{V}_h$, $q_h\in Q_h$,
$\Phi_{fh}\in X_{fh}$, and $\Phi_{wh}\in X_{wh}$. Assume that $\vec{f}\in C([0,T];L^2(\Omega_f)^d)$,
$f_f\in C([0,T];L^2(\Omega_f))$, and
$f_w\in C([0,T];L^2(\Omega_w))$.

\begin{algorithm}[H]
	\caption{Fully Coupled Scheme (FCS)}
	\label{alg1}
	For $n=0,1,\ldots,M-1$, given
	$(\vec{u}_h^n,\theta_{fh}^n,\theta_{wh}^n)
	\in\mathbf{V}_h\times X_{fh}\times X_{wh}$,
	find
	$(\vec{u}_h^{n+1},p_h^{n+1},\theta_{fh}^{n+1},
	\theta_{wh}^{n+1})
	\in\mathbf{V}_h\times Q_h\times X_{fh}\times X_{wh}$
	such that, for all
	$(\vec{v}_h,q_h,\Phi_{fh},\Phi_{wh})
	\in\mathbf{V}_h\times Q_h\times X_{fh}\times X_{wh}$,
	\begin{align}
		&\Big(\dfrac{\vec{u}_h^{n+1}-\vec{u}_h^n}{\Delta t},
		\vec{v}_h\Big)
		+\nu(\nabla\vec{u}_h^{n+1},\nabla\vec{v}_h)
		+C^{*}(\vec{u}_h^{n+1},\vec{u}_h^{n+1},\vec{v}_h)-(\nabla\cdot\vec{v}_h,p_h^{n+1})
		=\left(\vec{f}(t^{n+1}),\vec{v}_h\right),
		\label{eqAlg11}\\
		&(\nabla\cdot\vec{u}_h^{n+1},q_h)=0,
		\label{eqAlg12}\\
		&\Big(\dfrac{\theta_{fh}^{n+1}-\theta_{fh}^n}{\Delta t},
		\Phi_{fh}\Big)
		+(\mu_f\nabla\theta_{fh}^{n+1},\nabla\Phi_{fh})
		+b^{*}(\vec{u}_h^{n+1},\theta_{fh}^{n+1},\Phi_{fh})
		\notag\\
		&\qquad+(\theta_{fh}^{n+1}-\theta_{wh}^{n+1},
		\Phi_{fh})_\Gamma
		=\left(f_f(t^{n+1}),\Phi_{fh}\right),
		\label{eqAlg133}\\
		&\Big(\dfrac{\theta_{wh}^{n+1}-\theta_{wh}^n}{\Delta t},
		\Phi_{wh}\Big)
		+(\mu_w\nabla\theta_{wh}^{n+1},\nabla\Phi_{wh})+(\theta_{wh}^{n+1}-\theta_{fh}^{n+1},
		\Phi_{wh})_\Gamma
		=\left(f_w(t^{n+1}),\Phi_{wh}\right).
		\label{eqAlg14}
	\end{align}
\end{algorithm}

\begin{remark}
	The fully coupled (monolithic) scheme solves the entire
	system globally. This approach is computationally expensive,
	as it requires an iterative method to solve the nonlinear
	system of equations at each time step. Owing to their
	computational efficiency, decoupled methods have become
	increasingly popular for solving complex multiphysics
	problems \cite{Heister2017decoupled,Mohebujjaman2024efficient}.
\end{remark}

\begin{algorithm}[H]
	\caption{Semi-Decoupled Implicit--Explicit Scheme (SDIMEXS)}
	\label{alg2}
	For $n=0,1,\ldots,M-1$, given
	$(\vec{u}_h^n,\theta_{fh}^n,\theta_{wh}^n)
	\in\mathbf{V}_h\times X_{fh}\times X_{wh}$,
	find
	$(\vec{u}_h^{n+1},p_h^{n+1},\theta_{fh}^{n+1},
	\theta_{wh}^{n+1})
	\in\mathbf{V}_h\times Q_h\times X_{fh}\times X_{wh}$
	such that, for all
	$(\vec{v}_h,q_h,\Phi_{fh},\Phi_{wh})
	\in\mathbf{V}_h\times Q_h\times X_{fh}\times X_{wh}$,
	\begin{align}
		&\Big(\dfrac{\vec{u}_h^{n+1}-\vec{u}_h^n}{\Delta t},
		\vec{v}_h\Big)
		+\nu(\nabla\vec{u}_h^{n+1},\nabla\vec{v}_h)
		+C^{*}(\vec{u}_h^{n+1},\vec{u}_h^{n+1},\vec{v}_h)-(\nabla\cdot\vec{v}_h,p_h^{n+1})
		=\left(\vec{f}(t^{n+1}),\vec{v}_h\right),
		\label{eqAlg21}\\
		&(\nabla\cdot\vec{u}_h^{n+1},q_h)=0,
		\label{eqAlg22}\\
		&\Big(\dfrac{\theta_{fh}^{n+1}-\theta_{fh}^n}{\Delta t},
		\Phi_{fh}\Big)
		+(\mu_f\nabla\theta_{fh}^{n+1},\nabla\Phi_{fh})
		+b^{*}(\vec{u}_h^{n+1},\theta_{fh}^{n+1},\Phi_{fh})
		\notag\\
		&\qquad+(\theta_{fh}^n-\theta_{wh}^n,\Phi_{fh})_\Gamma
		=\left(f_f(t^{n+1}),\Phi_{fh}\right),
		\label{eqAlg23}\\
		&\Big(\dfrac{\theta_{wh}^{n+1}-\theta_{wh}^n}{\Delta t},
		\Phi_{wh}\Big)
		+(\mu_w\nabla\theta_{wh}^{n+1},\nabla\Phi_{wh})+(\theta_{wh}^n-\theta_{fh}^n,\Phi_{wh})_\Gamma
		=\left(f_w(t^{n+1}),\Phi_{wh}\right).
		\label{eqAlg24}
	\end{align}
\end{algorithm}

\begin{remark}
	The SDIMEXS partitions the global problem into two subproblems by
	explicitly treating the interface terms using the solute
	concentrations at the previous time level, thereby
	reducing the computational cost.
\end{remark}

For convenience, we introduce the following notation:
	\begin{align*}
		\boldsymbol{\theta}_h^n
		:=(\theta_{fh}^n,\theta_{wh}^n),\qquad
		\boldsymbol{\Phi}_h&:=(\Phi_{fh},\Phi_{wh}),\qquad[\boldsymbol{\theta}_h^n]
		:=\theta_{fh}^n-\theta_{wh}^n,\qquad
		[\boldsymbol{\Phi}_h]:=\Phi_{fh}-\Phi_{wh},\\
		a(\boldsymbol{\theta}_h^{n+1},\boldsymbol{\Phi}_h)
		&:=a_f(\theta_{fh}^{n+1},\Phi_{fh})
		+a_w(\theta_{wh}^{n+1},\Phi_{wh}).
	\end{align*}
	Using the above notation, we combine
	\eqref{eqAlg23} and \eqref{eqAlg24} to obtain the
	following compact formulation:
	\begin{align}
		\left(\frac{\boldsymbol{\theta}_h^{n+1}
			-\boldsymbol{\theta}_h^n}{\Delta t},
		\boldsymbol{\Phi}_h\right)
		+a(\boldsymbol{\theta}_h^{n+1},\boldsymbol{\Phi}_h)
		+b^{*}(\vec{u}_h^{n+1},\theta_{fh}^{n+1},\Phi_{fh})+
		\left([\boldsymbol{\theta}_h^n],
		[\boldsymbol{\Phi}_h]\right)_\Gamma
		=\left(\widetilde{\boldsymbol{f}}(t^{n+1}),
		\boldsymbol{\Phi}_h\right).
		\label{eq584}
\end{align}

\begin{algorithm}[H]
	\caption{Unconditionally Stable Fully Decoupled Implicit--Explicit Scheme (FDIMEXS)}
	\label{alg3}
	For $n=0,1,\ldots,M-1$, given
	$(\vec{u}_h^n,\theta_{fh}^n,\theta_{wh}^n)
	\in\mathbf{V}_h\times X_{fh}\times X_{wh}$,
	find
	$(\vec{u}_h^{n+1},p_h^{n+1},\theta_{fh}^{n+1},
	\theta_{wh}^{n+1})
	\in\mathbf{V}_h\times Q_h\times X_{fh}\times X_{wh}$
	such that, for all
	$(\vec{v}_h,q_h,\Phi_{fh},\Phi_{wh})
	\in\mathbf{V}_h\times Q_h\times X_{fh}\times X_{wh}$,
	\begin{align}
		&\Big(\dfrac{\vec{u}_h^{n+1}-\vec{u}_h^n}{\Delta t},
		\vec{v}_h\Big)
		+\nu(\nabla\vec{u}_h^{n+1},\nabla\vec{v}_h)
		+C^{*}(\vec{u}_h^n,\vec{u}_h^{n+1},\vec{v}_h)-(\nabla\cdot\vec{v}_h,p_h^{n+1})
		=\left(\vec{f}(t^{n+1}),\vec{v}_h\right),
		\label{eqAlg31}\\
		&(\nabla\cdot\vec{u}_h^{n+1},q_h)=0,
		\label{eqAlg32}\\
		&\Big(\dfrac{\theta_{fh}^{n+1}-\theta_{fh}^n}{\Delta t},
		\Phi_{fh}\Big)
		+(\mu_f\nabla\theta_{fh}^{n+1},\nabla\Phi_{fh})
		+b^{*}(\vec{u}_h^n,\theta_{fh}^{n+1},\Phi_{fh})
		\notag\\
		&\qquad+(\theta_{fh}^{n+1}-\theta_{wh}^n,\Phi_{fh})_\Gamma
		=\left(f_f(t^{n+1}),\Phi_{fh}\right),
		\label{eqAlg33}\\
		&\Big(\dfrac{\theta_{wh}^{n+1}-\theta_{wh}^n}{\Delta t},
		\Phi_{wh}\Big)
		+(\mu_w\nabla\theta_{wh}^{n+1},\nabla\Phi_{wh})+(\theta_{wh}^{n+1}-\theta_{fh}^n,\Phi_{wh})_\Gamma
		=\left(f_w(t^{n+1}),\Phi_{wh}\right).
		\label{eqAlg34}
	\end{align}
\end{algorithm}

\begin{remark}
	The FDIMEXS partitions the global problem into three subproblems by
	decoupling the NSEs from the solute
	transport equations and treating the interfacial coupling
	terms semi-implicitly. Algorithm~\ref{alg3} is
	unconditionally stable and convergent under the stated
	assumptions. Furthermore, the scheme is linearized,
	requiring the solution of three independent linear
	subproblems at each time step. These subproblems can
	be solved in parallel, thereby significantly improving
	computational efficiency.
\end{remark}

\begin{remark}
	Although we propose three algorithms in this manuscript,
	namely, the FCS, SDIMEXS, and FDIMEXS, our primary
	focus is on the performance and computational efficiency
	of the FDIMEXS. To this end, we numerically compare
	the FDIMEXS with the FCS and SDIMEXS. The stability
	and convergence analyses, as well as the extensive
	numerical investigations of blood solute dynamics,
	are conducted exclusively for the FDIMEXS.
\end{remark}

\section{Stability analysis}\label{stability} In this section, we establish the unconditional stability of the proposed FDIMEXS.

\begin{theorem}
The \textbf{FDIMEXS} (\textbf{Algorithm \ref{alg3}})  is unconditionally
stable and satisfies the following stability estimate: For any $\Delta t>0$
\begin{align*}
&\lVert\vec{u}^{M}_{h}\rVert^{2}_{0} + \lVert\theta^{M}_{fh}\rVert^{2}_{0}+\lVert\theta^{M}_{wh}\rVert^{2}_{0}  +\sum_{n=0}^{M-1}\lVert\vec{u}^{n+1}_{h}-\vec{u}^{n}_{h}\rVert^{2}_{0}   +\sum_{n=0}^{M-1}\lVert{\theta}^{n+1}_{fh}-{\theta}^{n}_{fh}\rVert^{2}_{0}  +\sum_{n=0}^{M-1}\lVert{\theta}^{n+1}_{wh}-{\theta}^{n}_{wh}\rVert^{2}_{0} \notag \\&+ \frac{3\nu\Delta t}{2}\sum_{n=1}^{M} \lVert \nabla \vec{u}^{n}_{h} \rVert^{2}_{0} 
 +\frac{3\mu_{f}\Delta t}{2} \sum_{n=1}^{M}\lVert\nabla {\theta}^{n}_{fh} \rVert^{2}_{0} + \frac{3\mu_{w}\Delta t}{2} \sum_{n=1}^{M}\lVert \nabla \theta^{n}_{wh} \rVert^{2}_{0} \nonumber \\
 &+\Delta t
\lVert\theta^{M}_{fh}\rVert^{2}_{\Gamma}+\Delta t
\lVert\theta^{M}_{wh}\rVert^{2}_{\Gamma}+ \Delta t\sum_{n=0}^{M-1}\lVert\theta^{n+1}_{fh}-\theta^{n}_{wh}\rVert^{2}_{\Gamma}+ \Delta t\sum_{n=0}^{M-1}\lVert\theta^{n+1}_{wh}-\theta^{n}_{fh}\rVert^{2}_{\Gamma}\\
&\le {2\tilde{C}_p^2\Delta t}\sum_{n=1}^{M}\left( \frac{ \lVert\vec{f}(t^{n}) \rVert^{2}_{0}}{\nu} 
+\frac{\lVert{f}_{f}(t^{n}) \rVert^{2}_{0}}{\mu_f}+\frac{ \lVert{f}_{w}(t^{n}) \rVert^{2}_{0}}{\mu_{w}}\right)\\&+\lVert\vec{u}^{0}_{h}\rVert^{2}_{0}+ \lVert\theta^{0}_{fh}\rVert^{2}_{0}+ \lVert\theta^{0}_{wh}\rVert^{2}_{0}+\Delta t\lVert\theta^{0}_{fh}\rVert^{2}_{\Gamma}+\Delta t\lVert\theta^{0}_{wh}\rVert^{2}_{\Gamma}.
\end{align*}

\end{theorem}

\begin{proof}
Taking $\vec{v}_h= \vec{u}^{n+1}_{h}$, $q_h= p^{n+1}_{h}$,$\Phi_{fh}= \theta^{n+1}_{fh}$ and $\Phi_{wh}= \theta^{n+1}_{wh}$ in the equations (\ref{eqAlg31})-(\ref{eqAlg34}) respectively, we get
\begin{align}&\Big(\dfrac{\vec{u}_{h}^{n+1}-\vec{u}_{h}^n}{\Delta t},\vec{u}^{n+1}_{h} \Big)+\nu(\nabla\vec{u}_h^{n+1},\nabla\vec{u}^{n+1}_{h})+C^{*}(\vec{u}_h^{n},\vec{u}_h^{n+1},\vec{u}^{n+1}_{h})=\left(\vec{f}(t^{n+1}),\vec{u}^{n+1}_{h}\right)\label{equation_617},\\ & \Big(\dfrac{\theta_{fh}^{n+1}-\theta_{fh}^{n}}{\Delta t}, \theta^{n+1}_{fh} \Big)+(\mu_{f} \nabla \theta^{n+1}_{fh}, \nabla \theta^{n+1}_{fh} )+b^{*}(\vec{u}_h^{n},\theta_{fh}^{n+1},\theta^{n+1}_{fh})+(\theta_{fh}^{n+1}-\theta_{wh}^{n},\theta^{n+1}_{fh})_{\Gamma}\notag \\&=\left(f_{f}(t^{n+1}),\theta^{n+1}_{fh}\right),\label{equation_619}\\ & \Big(\dfrac{\theta_{wh}^{n+1}-\theta_{wh}^{n}}{\Delta t}, \theta^{n+1}_{wh} \Big)+(\mu_{w} \nabla \theta^{n+1}_{wh}, \nabla \theta^{n+1}_{wh} )+(\theta_{wh}^{n+1}-\theta_{fh}^{n},\theta^{n+1}_{wh})_{\Gamma}=\left(f_{w}(t^{n+1}),\theta^{n+1}_{wh}\label{equation_6220}\right).
\end{align}

Now, adding equations from (\ref{equation_617}-\ref{equation_6220}), we get
\begin{align*}
&\left(\dfrac{\vec{u}^{n+1}_{h}-\vec{u}^{n}_{h}}{\Delta t},\vec{u}^{n+1}_{h} \right) + \left(\dfrac{\theta^{n+1}_{fh}-\theta^{n}_{fh}}{\Delta t},\theta^{n+1}_{fh} \right) + \left(\dfrac{\theta^{n+1}_{wh}-\theta^{n}_{wh}}{\Delta t},\theta^{n+1}_{wh} \right)+ \nu(\nabla\vec{u}^{n+1}_{h},\nabla\vec{u}^{n+1}_{h})
\\ &+ \mu_{f}(\nabla \theta^{n+1}_{fh},\nabla\theta^{n+1}_{fh}) + \mu_{w}(\nabla \theta^{n+1}_{wh},\nabla\theta^{n+1}_{wh})+({\theta}^{n+1}_{fh}-{\theta}^{n}_{wh},{\theta}^{n+1}_{fh})_{\Gamma}+({\theta}^{n+1}_{wh}-{\theta}^{n}_{fh},{\theta}^{n+1}_{wh})_{\Gamma}\\
& =\left(\vec{f}(t^{n+1}),\vec{u}^{n+1}_{h}\right)+ \left({f}_{f}(t^{n+1}),\theta^{n+1}_{fh}\right)+ \left({f}_{w}(t^{n+1}),\theta^{n+1}_{wh}\right).
\end{align*}
Apply polarization identity and rearrange the interface terms to get
\begin{align}
&\dfrac{1}{2\Delta t}\left(\lVert\vec{u}^{n+1}_{h}\rVert^{2}_{0} - \lVert\vec{u}^{n}_{h}\rVert^{2}_{0} +\lVert\vec{u}^{n+1}_{h}-\vec{u}^{n}_{h}\rVert^{2}_{0} \right) + \dfrac{1}{2\Delta t}\left(\lVert\theta^{n+1}_{fh}\rVert^{2}_{0} - \lVert\theta^{n}_{fh}\rVert^{2}_{0}+\lVert{\theta}^{n+1}_{fh}-{\theta}^{n}_{fh}\rVert^{2}_{0}  \right)\notag \\&+\dfrac{1}{2\Delta t}\left(\lVert\theta^{n+1}_{wh}\rVert^{2}_{0} - \lVert\theta^{n}_{wh}\rVert^{2}_{0} +\lVert{\theta}^{n+1}_{wh}-{\theta}^{n}_{wh}\rVert^{2}_{0}\right) + \nu\lVert\nabla\vec{u}^{n+1}_{h}\rVert_{0}^{2} 
+ \mu_{f} \lVert\nabla{\theta}^{n+1}_{fh} \rVert^{2}_{0} 
\nonumber\nonumber\\&+ \mu_{w} \lVert \nabla \theta^{n+1}_{wh} \rVert^{2}_{0} \notag+\frac{1}{2}
\left(\lVert\theta^{n+1}_{fh}\rVert^{2}_{\Gamma}-\lVert\theta^{n}_{fh}\rVert^{2}_{\Gamma}\right)+\frac{1}{2}
\left(\lVert\theta^{n+1}_{wh}\rVert^{2}_{\Gamma}-\lVert\theta^{n}_{wh}\rVert^{2}_{\Gamma}\right)+ \frac{1}{2}\lVert\theta^{n+1}_{fh}-\theta^{n}_{wh}\rVert^{2}_{\Gamma}\nonumber\\
&+ \frac{1}{2}\lVert\theta^{n+1}_{wh}-\theta^{n}_{fh}\rVert^{2}_{\Gamma}=\left(\vec{f}(t^{n+1}),\vec{u}^{n+1}_{h}\right)+ \left({f}_{f}(t^{n+1}),\theta^{n+1}_{fh}\right)+ \left({f}_{w}(t^{n+1}),\theta^{n+1}_{wh}\right)\label{eq583}.
\end{align}

By applying Cauchy-Schwarz, Poincar\'{e}, and Young's inequalities, we can estimate the terms on the right-hand-side individually
\begin{align*}
	\left(\vec{f}(t^{n+1}),\vec{u}^{n+1}_{h}\right) \leq  \lVert\vec{f}(t^{n+1}) \rVert_{0}\lVert \vec{u}^{n+1}_{h}\rVert_{0}  &\leq  \dfrac{\widetilde{C}_p^2}{\nu}\lVert\vec{f}(t^{n+1}) \rVert^{2}_{0} + \dfrac{\nu}{4}\lVert\nabla \vec{u}^{n+1}_{h} \rVert^{2}_{0},\\  
	\left({f}_{f}(t^{n+1}),{\theta}^{n+1}_{fh}\right) \leq  \lVert{f}_{f}(t^{n+1}) \rVert_{0}\lVert {\theta}^{n+1}_{fh}\rVert_{0} &  \leq  \dfrac{\widetilde{C}_p^2}{\mu_{f}}\lVert{f}_{f}(t^{n+1}) \rVert^{2}_{0} + \dfrac{\mu_{f}}{4}\lVert\nabla {\theta}^{n+1}_{fh} \rVert^{2}_{0},\\
	\left({f}_{w}(t^{n+1}),{\theta}^{n+1}_{wh}\right) \leq  \lVert{f}_{w}(t^{n+1}) \rVert_{0}\lVert {\theta}^{n+1}_{wh}\rVert_{0}  & \leq  \dfrac{\widetilde{C}_p^2}{\mu_{w}}\lVert{f}_{w}(t^{n+1}) \rVert^{2}_{0} + \dfrac{\mu_{w}}{4}\lVert\nabla {\theta}^{n+1}_{wh} \rVert^{2}_{0}.   
\end{align*}

Inserting the above estimates in the equation (\ref{eq583}) and multiplying by $2\Delta t$, provides
\begin{align*}
&\left(\lVert\vec{u}^{n+1}_{h}\rVert^{2}_{0} - \lVert\vec{u}^{n}_{h}\rVert^{2}_{0} +\lVert\vec{u}^{n+1}_{h}-\vec{u}^{n}_{h}\rVert^{2}_{0} \right) + \left(\lVert\theta^{n+1}_{fh}\rVert^{2}_{0} - \lVert\theta^{n}_{fh}\rVert^{2}_{0}+\lVert{\theta}^{n+1}_{fh}-{\theta}^{n}_{fh}\rVert^{2}_{0}  \right)\notag \\&
+\left(\lVert\theta^{n+1}_{wh}\rVert^{2}_{0} - \lVert\theta^{n}_{wh}\rVert^{2}_{0} +\lVert{\theta}^{n+1}_{wh}-{\theta}^{n}_{wh}\rVert^{2}_{0}\right)  + \frac{3\nu\Delta t}{2} \lVert \nabla \vec{u}^{n+1}_{h} \rVert^{2}_{0} 
\nonumber \\
& +\frac{3\mu_{f}\Delta t}{2} \lVert\nabla {\theta}^{n+1}_{fh} \rVert^{2}_{0} 
\nonumber+ \frac{3\mu_{w}\Delta t}{2} \lVert \nabla \theta^{n+1}_{wh} \rVert^{2}_{0} \notag+\Delta t
\left(\lVert\theta^{n+1}_{fh}\rVert^{2}_{\Gamma}-\lVert\theta^{n}_{fh}\rVert^{2}_{\Gamma}\right)\nonumber\\
&+\Delta t
\left(\lVert\theta^{n+1}_{wh}\rVert^{2}_{\Gamma}-\lVert\theta^{n}_{wh}\rVert^{2}_{\Gamma}\right)+ \Delta t\lVert\theta^{n+1}_{fh}-\theta^{n}_{wh}\rVert^{2}_{\Gamma}+ \Delta t\lVert\theta^{n+1}_{wh}-\theta^{n}_{fh}\rVert^{2}_{\Gamma}\\
&\le {2\widetilde{C}_p^2\Delta t}\left( \frac{ \lVert\vec{f}(t^{n+1}) \rVert^{2}_{0}}{\nu} 
+\frac{\lVert{f}_{f}(t^{n+1}) \rVert^{2}_{0}}{\mu_f}+\frac{ \lVert{f}_{w}(t^{n+1}) \rVert^{2}_{0}}{\mu_{w}}\right).
\end{align*}

Summing over $n=0$ to $M-1$ achieve the stability bound of the FDIMEXS algorithm.
\end{proof}

\section{Error Analysis of the Fully Decoupled Scheme}\label{error-est}
This section presents the error analysis for Algorithm~\ref{alg3}.
Let $\tilde u_h(t)$ be the $L^2$-projection of
$\vec u(t)$ onto the discretely
divergence-free finite element space with
the prescribed Dirichlet trace. Let $\boldsymbol{\Phi}_h(t)=(\Phi_{fh}(t),\Phi_{wh}(t))$ denote
the $L^2$-projections of $\theta_f(t)$ and $\theta_w(t)$ onto
$X_{fh}$ and $X_{wh}$, respectively. 
As before, $\boldsymbol{\eta}_{h,\theta_\lambda}=
(\eta_{h,\theta_f},\eta_{h,\theta_w})$ and
$\boldsymbol{\xi}_{h,\theta_\lambda}=(\xi_{h,\theta_f},\xi_{h,\theta_w})$.

\begin{corollary}[Uniform bounds for the $L^2$-projections]
	\label{cor:projection-bounds}
	Let $\vec{u}\in C([0,T];[H^3(\Omega_f)]^d)$ and
	$\theta_f\in C([0,T];H^3(\Omega_f))$, where $d=2,3$.
	Let $\tilde{u}_h$ and $\Phi_{fh}$ denote their respective
	$L^2$-projections defined above. Assume that the velocity and concentration
	approximations use continuous piecewise quadratic
	polynomials on shape-regular, quasi-uniform
	triangulations and that the projections satisfy
	\begin{align*}
		\|\vec{u}(t)-\tilde{u}_h(t)\|_1
		\leq Ch^2\|\vec{u}(t)\|_3,\text{  and  }
		\|\theta_f(t)-\Phi_{fh}(t)\|_1
		\leq Ch^2\|\theta_f(t)\|_3.
	\end{align*}
	Then, for $n=0,1,\ldots,M-1$, there exist positive
	constants $C_a$ and $C_b$, independent of $h$,
	$\Delta t$, and $n$, such that
	\begin{align}
		\|\tilde{u}_h^{n+1}\|_{L^\infty}
		+\|\nabla\tilde{u}_h^{n+1}\|_{L^3}
		\leq C_a,\text{  and  }
		\|\Phi_{fh}^{n+1}\|_{L^\infty}
		+\|\nabla\Phi_{fh}^{n+1}\|_{L^3}
		\leq C_b.
		\label{projection-bounds}
	\end{align}
\end{corollary}

\begin{proof}
	Let $I_h$ denote the standard quadratic Lagrange
	interpolation operator. Using the triangle inequality,
	the inverse inequality, and the interpolation estimates
	\cite{Ern2021finite}, together with
	the Sobolev embedding
	$H^3(\Omega_f)\hookrightarrow W^{1,\infty}(\Omega_f)$,
	we obtain
	\begin{align*}
		\|\tilde{u}_h^{n+1}\|_{W^{1,\infty}}
		&\leq
		\|\tilde{u}_h^{n+1}-I_h\vec{u}(t^{n+1})\|_{W^{1,\infty}}
		+\|I_h\vec{u}(t^{n+1})\|_{W^{1,\infty}}\\
		&\leq Ch^{-d/2}
		\|\tilde{u}_h^{n+1}-I_h\vec{u}(t^{n+1})\|_1
		+C\|\vec{u}(t^{n+1})\|_{W^{1,\infty}}\\
		&\leq Ch^{-d/2}
		\Big(\|\tilde{u}_h^{n+1}-\vec{u}(t^{n+1})\|_1
		+\|\vec{u}(t^{n+1})-I_h\vec{u}(t^{n+1})\|_1\Big)
		+C\|\vec{u}(t^{n+1})\|_3\\
		&\leq C(h^{2-d/2}+1)\|\vec{u}(t^{n+1})\|_3\\
		&\leq C,
	\end{align*}
	where the last inequality follows from $d=2,3$,
	$0<h\leq 1$, and
	$\vec{u}\in C([0,T];[H^3(\Omega_f)]^d)$.
	Since $\Omega_f$ is bounded, it follows that
	\begin{align*}
		\|\tilde{u}_h^{n+1}\|_{L^\infty}
		+\|\nabla\tilde{u}_h^{n+1}\|_{L^3}
		&\leq C\|\tilde{u}_h^{n+1}\|_{W^{1,\infty}}\leq C_a.
	\end{align*}
	The second inequality in \eqref{projection-bounds}
	follows analogously.
\end{proof}
\begin{remark}
	A similar uniform bound for the discrete velocity
	was established in \cite{Raveendran2026efficient}
	for parameterized stochastic Navier--Stokes flow
	problems. Here, we establish analogous bounds for
	the $L^2$-projections of the velocity and fluid
	concentration without imposing any restriction
	on the time-step size.
\end{remark}

\begin{theorem}
	Let $(\vec u,p,\boldsymbol{\theta})$ satisfy \eqref{eq547}--\eqref{eq549} at the time levels $t^{n+1}$. Assume that
	\begin{align*}
		\vec u&\in C([0,T];[H^3(\Omega_f)]^d),\qquad
		p\in C([0,T];H^2(\Omega_f)),\\
		\boldsymbol{\theta}&\in C([0,T];H^3(\Omega_f)\times H^3(\Omega_w)),\\
		\vec u_t&\in L^2(0,T;[L^2(\Omega_f)]^d),\qquad
		\boldsymbol\theta_t\in L^2(0,T;X),\\
		\vec u_{tt}&\in L^2(0,T;[L^2(\Omega_f)]^d),\qquad
		\boldsymbol{\theta}_{tt}\in L^2(0,T;L^2(\Omega_f)\times L^2(\Omega_w)).
	\end{align*}
	Let $(\mathbf{V}_h,Q_h)$ be the inf--sup stable
	$P_2-P_1$ Taylor--Hood finite element pair, and let
	$X_{fh}$ and $X_{wh}$ consist of continuous
	piecewise quadratic polynomials on shape-regular,
	quasi-uniform triangulations. Assume that the projection error estimates in
	Corollary~\ref{cor:projection-bounds} hold and that
	the wall concentration projection satisfies
	\[
	\|\theta_w(t)-\Phi_{wh}(t)\|_1
	\leq Ch^2\|\theta_w(t)\|_3.
	\]
	Furthermore, assume that the initial approximations
	satisfy
	\[
	\|\vec u(0)-\vec u_h^0\|_0
	+\|\boldsymbol{\theta}(0)-\boldsymbol{\theta}_h^0\|_1
	\leq Ch^2,
	\]
	and that $\zeta\ge 0$ and is uniformly bounded on $\Gamma$
	for all $t\in[0,T]$. Then the solution of
	Algorithm~\ref{alg3} satisfies the following bound with
	$\widetilde C_2$ independent of $h$ and $\Delta t$. 
	Here $\tilde{k}>0$ is the coercivity constant of $a$.
	\begin{align}
		&\left\| \vec{u}(t^{M}) - \vec{u}^{M}_h \right\|_0 
		+ \left( \Delta t \sum_{n=0}^{M-1} \left\| \vec{u}(t^{n+1}) - \vec{u}^{n+1}_h \right\|_1^2 \right)^{1/2} +\left\| \boldsymbol{\theta}(t^{M}) - \boldsymbol{\theta}^{M}_h \right\|_0\nonumber \\
		&+ \left( \tilde{k}\Delta t \sum_{n=0}^{M-1} \left\| \boldsymbol{\theta}(t^{n+1}) - \boldsymbol{\theta}^{n+1}_h \right\|_1^2 \right)^{1/2}
		\leq \widetilde{C}_2 (\Delta t + h^2).
	\end{align}
\end{theorem}

\begin{proof}
	At time level $t=t^{n+1}$, subtract \eqref{eqAlg31} from \eqref{eq547} to form the error equation
	\begin{align}
		&\left(\vec{u}_t\left( t^{n+1} \right)-\dfrac{\vec{u}^{n+1}_{h}-\vec{u}^{n}_{h}}{\Delta t},\vec{v}_{h} \right)  +a_{l} \left( \vec{u}\left( t^{n+1} \right)-\vec{u}^{n+1}_{h},\vec{v}_{h} \right)+C^{*}(\vec{u}\left( t^{n+1} \right),\vec{u}\left( t^{n+1} \right),\vec{v}_{h})\notag\\
		& -C^{*}(\vec{u}^{n}_{h},\vec{u}^{n+1}_{h},\vec{v}_{h})- \left(p\left( t^{n+1} \right)-p_{h}^{n+1} , \nabla \cdot \vec{v}_{h}\right)=0 \hspace{2mm}\forall\hspace{2mm}\vec{v}_{h}\in \mathbf{V}_{h}\label{eq_6833}.
	\end{align}
	Adding and subtracting the backward difference of the exact velocity, we obtain
	\begin{align}
		&\left(\vec{u}_t\left( t^{n+1} \right)-\dfrac{\vec{u}\left( t^{n+1} \right)-\vec{u}\left( t^{n} \right)}{\Delta t}+\dfrac{\vec{u}\left( t^{n+1} \right)-\vec{u}^{n+1}_{h}}{\Delta t}-\dfrac{\vec{u}\left( t^{n} \right)-\vec{u}^{n}_{h}}{\Delta t},\vec{v}_{h}\right)+a_{l}\left( \left( \vec{u}\left( t^{n+1} \right)-\vec{u}^{n+1}_{h} \right),\vec{v}_{h} \right)\notag\\
		&+C^{*}(\vec{u}\left( t^{n+1} \right),\vec{u}\left( t^{n+1} \right),\vec{v}_{h})-C^{*}(\vec{u}^{n}_{h},\vec{u}^{n+1}_{h},\vec{v}_{h})- \left( \nabla \cdot \vec{v}_{h}, p\left( t^{n+1} \right)-p_{h}^{n+1}\right)=0.\label{after-err-eq}
	\end{align}
	We split the velocity error as
	\begin{align*}
		\left( \vec{u}\left( t^{n+1}\right) - \vec{u}^{n+1}_{h} \right)=\left( \vec{u}\left( t^{n+1}\right)-\tilde{u}^{n+1}_{h} \right)+ \left( \tilde{u}^{n+1}_{h}-\vec{u}^{n+1}_{h} \right)=\eta^{n+1}_{h,u}+\xi^{n+1}_{h,u},
	\end{align*} and define \begin{align}
		r^{n+1}_{u}=\vec{u}_t\left( t^{n+1} \right)-\dfrac{\vec{u}\left( t^{n+1} \right)-\vec{u}\left( t^{n} \right)}{\Delta t}.
	\end{align}
	Substituting into \eqref{after-err-eq}, we obtain
	\begin{align}
		&\left(r^{n+1}_{u}+\dfrac{\eta^{n+1}_{h,u}-\eta^{n}_{h,u}}{\Delta t}+\dfrac{\xi^{n+1}_{h,u}-\xi^{n}_{h,u}}{\Delta t},\vec{v}_{h}\right)+ a_{l}\left( \eta^{n+1}_{h,u}+\xi^{n+1}_{h,u}, \vec{v}_{h} \right)\notag\\
		&+C^{*}(\vec{u}\left( t^{n+1} \right),\vec{u}\left( t^{n+1} \right),\vec{v}_{h})-C^{*}(\vec{u}^{n}_{h},\vec{u}^{n+1}_{h},\vec{v}_{h}) - \left( \nabla \cdot \vec{v}_{h}, p\left( t^{n+1} \right)-p_{h}^{n+1}\right)=0. 
	\end{align}
	Since $\tilde u_h^{n+1}$ and $\vec u_h^{n+1}$
		are discretely divergence-free and satisfy the
		same prescribed Dirichlet boundary conditions,
		$\xi_{h,u}^{n+1}\in\mathbf{V}_\mathit{h}^{div}$.
		Thus, by $L^2$-orthogonality,
		\[
		(\eta_{h,u}^{n+1},\xi_{h,u}^{n+1})
		=(\eta_{h,u}^{n},\xi_{h,u}^{n+1})=0.
		\]
		Taking $\vec v_h=\xi_{h,u}^{n+1}$, we obtain
	\begin{align}
		&\left(\dfrac{\xi^{n+1}_{h,u}-\xi^{n}_{h,u}}{\Delta t},\xi^{n+1}_{h,u}\right)+a_{l}\left(\xi^{n+1}_{h,u} ,\xi^{n+1}_{h,u}\right)=-\left(r^{n+1}_{u},\xi^{n+1}_{h,u}\right)- a_{l}\left( \eta^{n+1}_{h,u},\xi^{n+1}_{h,u}\right)\notag\\
		&-C^{*}(\vec{u}\left( t^{n+1} \right),\vec{u}\left( t^{n+1} \right),\xi^{n+1}_{h,u})+C^{*}(\vec{u}^{n}_{h},\vec{u}^{n+1}_{h},\xi^{n+1}_{h,u})+ \left( \nabla \cdot \xi^{n+1}_{h,u}, p\left( t^{n+1} \right)-p_{h}^{n+1}\right)\label{eq58484}. 
	\end{align}
	Applying the polarization identity to the first term gives
	\begin{align}
		&\frac{1}{2\Delta t}\left( \lVert {\xi}^{n+1}_{h,u}\rVert^{2}_{0}-\lVert{\xi}^{n}_{h,u}\rVert^{2}_{0}+\lVert {\xi}^{n+1}_{h,u}-{\xi}^{n}_{h,u}\rVert^{2}_{0}\right)+\nu\lVert\nabla \xi^{n+1}_{h,u}\rVert^{2}_{0}= -\left({r}^{n+1}_{u},\xi^{n+1}_{h,u}\right)-a_{l}\left(  {\eta}^{n+1}_{h,u},\xi^{n+1}_{h,u}\right)\notag
		\\&-\left(  C^{*}(\vec{u}\left( t^{n+1} \right),\vec{u}\left( t^{n+1} \right),\xi^{n+1}_{h,u})-C^{*}(\vec{u}^{n}_{h},\vec{u}^{n+1}_{h},\xi^{n+1}_{h,u}) \right)+\left( \nabla \cdot \xi^{n+1}_{h,u}, p\left( t^{n+1} \right)-p_{h}^{n+1}\right)\label{eq5158}.
	\end{align}
	Since $\xi_{h,u}^{n+1}\in\mathbf{V}_\mathit{h}^{div}$,
	for any $q_h\in Q_h$, we have
	\begin{align*}
		(\nabla\cdot\xi_{h,u}^{n+1},
		p(t^{n+1})-p_h^{n+1})
		&=(\nabla\cdot\xi_{h,u}^{n+1},
		p(t^{n+1})-q_h).
	\end{align*}
By the Cauchy--Schwarz, Poincar\'e, and Young's
		inequalities, we have
	\begin{align*}
		-(r_u^{n+1},\xi_{h,u}^{n+1})
		&\leq C\|r_u^{n+1}\|_0^2+\epsilon_1\|\nabla\xi_{h,u}^{n+1}\|_0^2,\\
		-a_{l}\left( {\eta}^{n+1}_{h,u},\xi^{n+1}_{h,u}\right)&\le \nu \lVert \nabla {\eta}^{n+1}_{h,u}\rVert_{0}\lVert\nabla  \xi^{n+1}_{h,u}\rVert_{0}\le C \lVert \nabla {\eta}^{n+1}_{h,u}\rVert^{2}_{0}+\epsilon_{2}\lVert\nabla  \xi^{n+1}_{h,u}\rVert^{2}_{0},\\
		\left( \nabla \cdot \xi^{n+1}_{h,u}, p\left( t^{n+1} \right)-q_h\right)&\le \epsilon_{3} \lVert \nabla \xi^{n+1}_{h,u} \rVert^{2}_{0} + C \lVert p\left( t^{n+1} \right)-q_h \rVert^{2}_{0}.  
	\end{align*}
	
	Using the error decomposition, the trilinearity
	of $C^*$, and the skew-symmetry property
	$C^*(\vec u_h^n,\xi_{h,u}^{n+1},\xi_{h,u}^{n+1})=0$,
	we obtain
	\begin{align}
		&-C^*(\vec u(t^{n+1}),\vec u(t^{n+1}),
		\xi_{h,u}^{n+1})
		+C^*(\vec u_h^n,\vec u_h^{n+1},
		\xi_{h,u}^{n+1})\notag\\
		&=-C^*(\vec u(t^{n+1}),
		\vec u(t^{n+1})-\tilde u_h^{n+1},
		\xi_{h,u}^{n+1})-C^*(\vec u(t^{n+1})-\vec u_h^n,
		\tilde u_h^{n+1},\xi_{h,u}^{n+1})
		-C^*(\vec u_h^n,\tilde u_h^{n+1}-\vec u_h^{n+1},
		\xi_{h,u}^{n+1})\notag\\
		&=-C^*(\vec u(t^{n+1}),\eta_{h,u}^{n+1},
		\xi_{h,u}^{n+1})-C^*(\vec u(t^{n+1})-\vec u(t^n)
		+\eta_{h,u}^n+\xi_{h,u}^n,
		\tilde u_h^{n+1},\xi_{h,u}^{n+1})\notag\\
		&=-C^*(\vec u(t^{n+1}),\eta_{h,u}^{n+1},
		\xi_{h,u}^{n+1})
		-C^*(\vec u(t^{n+1})-\vec u(t^n),
		\tilde u_h^{n+1},\xi_{h,u}^{n+1})\notag\\
		&\quad-C^*(\eta_{h,u}^n,\tilde u_h^{n+1},
		\xi_{h,u}^{n+1})
		-C^*(\xi_{h,u}^n,\tilde u_h^{n+1},
		\xi_{h,u}^{n+1}).
		\label{eq685685}
	\end{align}
	For $B=C^*$ or $b^*$, \eqref{non-linear-bd1}-\eqref{non-linear-bd2}, H\"older's and Poincar\'e's
	inequalities, together with the Sobolev embedding $H^1\hookrightarrow L^6$, give
	\begin{align*}
		|B(u,v,w)|&\leq C\|u\|_1\|v\|_1\|\nabla w\|_0,\\
		|B(u,v,w)|&\leq C\|u\|_0(\|\nabla v\|_{L^3}+\|v\|_{L^\infty})\|\nabla w\|_0.
	\end{align*}
	Using these bounds, \eqref{projection-bounds} and Young's inequality in
	\eqref{eq685685}, we obtain
	\begin{align*}
		|C^*(\vec u(t^{n+1}),\eta_{h,u}^{n+1},\xi_{h,u}^{n+1})|
		&\leq M_1\|\vec u(t^{n+1})\|_1\|\eta_{h,u}^{n+1}\|_1\|\nabla\xi_{h,u}^{n+1}\|_0\\
		&\leq\epsilon_4\|\nabla\xi_{h,u}^{n+1}\|_0^2+C\|\eta_{h,u}^{n+1}\|_1^2,\\
		\lvert C^{*}(\vec{u}(t^{n+1})-\vec{u}(t^{n}),\tilde{u}^{n+1}_{h},\xi^{n+1}_{h,u})\rvert&\le M_{2} C_{a}\lVert \vec{u}(t^{n+1})-\vec{u}(t^{n}) \rVert_{0}\lVert \nabla\xi^{n+1}_{h,u} \rVert_{0}\notag\\
		&
		\le \epsilon_{5} {\lVert \nabla\xi^{n+1}_{h,u} \rVert_{0}^{2}}+C{\lVert \vec{u}(t^{n+1})-\vec{u}(t^{n})}\rVert_{0}^{2},
		\notag\\
		\lvert C^{*}(\eta^{n}_{h,u},\tilde{u}^{n+1}_{h},\xi^{n+1}_{h,u})\rvert &\le M_{3}C_{a}\lVert \eta^{n}_{h,u}\rVert_{0}\lVert\nabla\xi^{n+1}_{h,u}\rVert_{0},\notag\\
		&\le\epsilon_{6}\lVert\nabla\xi^{n+1}_{h,u}\rVert_{0}^{2}+ C\lVert \eta^{n}_{h,u}\rVert_{0}^{2},
		\notag\\
		\lvert C^{*}(\xi_{h,u}^{n},\tilde{u}^{n+1}_{h},\xi^{n+1}_{h,u})\rvert&\le M_{4}C_{a}\lVert \xi^{n}_{h,u} \rVert_{0}\lVert \nabla\xi^{n+1}_{h,u} \rVert_{0}\notag\\
		&
		\le \epsilon_{7}\lVert \nabla\xi^{n+1}_{h,u}\rVert_{0}^{2}+ C \lVert \xi^{n}_{h,u} \rVert_{0}^{2}.\notag
	\end{align*}
	Using the above bounds in \eqref{eq5158}, we obtain
	\begin{align}&\frac{1}{2\Delta t}\left( \lVert {\xi}^{n+1}_{h,u}\rVert^{2}_{0}-\lVert{\xi}^{n}_{h,u}\rVert^{2}_{0}+\lVert {\xi}^{n+1}_{h,u}-{\xi}^{n}_{h,u}\rVert^{2}_{0}\right)+\nu\lVert\nabla \xi^{n+1}_{h,u}\rVert^{2}_{0}\le \lVert\nabla\xi^{n+1}_{h,u}\rVert^{2}_{0}\sum_{i=1}^7\epsilon_i\notag\\
		&+C\Big(\lVert r^{n+1}_{u}\rVert^{2}_{0}+2{\lVert \eta^{n+1}_{h,u} \rVert_{1}^{2}}+{\lVert \left( \vec{u}(t^{n+1})-\vec{u}(t^{n})\right) \rVert_{0}^{2}}+ \lVert\eta^{n}_{h,u} \rVert_{0}^{2}+\lVert\xi^{n}_{h,u} \rVert_{0}^{2}+ \lVert p\left( t^{n+1} \right)-q_h \rVert^{2}_{0}\Big)\label{eq5166}.
	\end{align}
	Letting $\epsilon_i=\nu/14$, $i=1,\ldots,7$, in \eqref{eq5166} gives\begin{align*}
		&\frac{1}{2\Delta t}\left( \lVert {\xi}^{n+1}_{h,u}\rVert^{2}_{0}-\lVert{\xi}^{n}_{h,u}\rVert^{2}_{0}+\lVert {\xi}^{n+1}_{h,u}-{\xi}^{n}_{h,u}\rVert^{2}_{0}\right)+\frac{\nu}{2}\lVert\nabla \xi^{n+1}_{h,u}\rVert^{2}_{0}
		\le C\Big(\lVert r^{n+1}_{u}\rVert^{2}_{0}+2{\lVert \eta^{n+1}_{h,u} \rVert_{1}^{2}}\notag\\
		&+{\lVert \vec{u}(t^{n+1})-\vec{u}(t^{n})\rVert_{0}^{2}}+{\lVert \eta^{n}_{h,u} \rVert_{0}^{2}}+{\lVert \xi^{n}_{h,u} \rVert_{0}^{2}}+ \lVert p\left( t^{n+1} \right)-q_h \rVert^{2}_{0}\Big)\notag.
	\end{align*}
	Multiplying both sides by $2\Delta t$, dropping
	the nonnegative term from the left-hand side,
	summing from $n=0$ to $M-1$, and using
	\[
	\inf_{q_h\in Q_h}\|p(t^{n+1})-q_h\|_0
	\leq Ch^2\|p(t^{n+1})\|_2,
	\]
	we obtain, by applying the discrete Gr\"onwall Lemma~\ref{lemDISCREAT},
	\begin{align}
		&\|\xi_{h,u}^M\|_0^2+\nu\Delta t\sum_{n=0}^{M-1}\|\nabla\xi_{h,u}^{n+1}\|_0^2
		\leq C\Bigg(\|\xi_{h,u}^0\|_0^2+h^4+\Delta t\sum_{n=0}^{M-1}\left[
		\|r_u^{n+1}\|_0^2+
		\|\vec u(t^{n+1})-\vec u(t^n)\|_0^2\right]\Bigg).
		\label{eq5170}
	\end{align}
	Next, subtracting \eqref{eqAlg33} and \eqref{eqAlg34} from \eqref{eq549} at $t=t^{n+1}$ gives
	\begin{align}
		&\left(\boldsymbol{\theta}_t\left( t^{n+1} \right)-\dfrac{\boldsymbol{\theta}^{n+1}_{h}-\boldsymbol{\theta}^{n}_{h}}{\Delta t},\boldsymbol{\Phi}_{h} \right)  +{a} \left( \left( \boldsymbol{\theta}\left( t^{n+1} \right)-\boldsymbol{\theta}^{n+1}_{h} \right),\boldsymbol{\Phi}_{h} \right)+b^{*}(\vec{u}\left( t^{n+1} \right),\theta_{f}\left( t^{n+1} \right),\Phi_{fh})\notag\\
		&-b^{*}(\vec{u}^{n}_{h},\theta^{n+1}_{fh},\Phi_{fh}) + \int_{\Gamma}^{}\left[ \boldsymbol{\theta}\left( t^{n+1} \right) \right]\left[ \boldsymbol{\Phi}_{h}\right]\zeta d\Gamma-\int_{\Gamma}^{} \left( \theta_{fh}^{n+1}-\theta_{wh}^{n} \right) \Phi_{fh} \zeta d\Gamma\notag\\
		&- \int_{\Gamma}^{} \left( \theta_{wh}^{n+1}-\theta_{fh}^{n} \right) \Phi_{wh} \zeta d\Gamma=0.\label{b4-add-sub}
	\end{align}
	Adding and subtracting the backward difference of the exact concentration and setting
	\begin{align*}
		\boldsymbol{r}^{n+1}:=\boldsymbol{\theta}_t\left( t^{n+1} \right)-\dfrac{\boldsymbol{\theta}\left( t^{n+1} \right)-\boldsymbol{\theta}\left( t^{n} \right)}{\Delta t},
	\end{align*}
	we obtain from \eqref{b4-add-sub}
	\begin{align}
		&\left(\boldsymbol{r}^{n+1}+\dfrac{ \boldsymbol{\theta}\left( t^{n+1} \right)-\boldsymbol{\theta}^{n+1}_{h}}{\Delta t}-\dfrac{\boldsymbol{\theta}\left( t^{n} \right)-\boldsymbol{\theta}^{n}_{h}}{\Delta t},\boldsymbol{\Phi}_{h}\right)+{a} \left( \left( \boldsymbol{\theta}\left( t^{n+1} \right)-\boldsymbol{\theta}^{n+1}_{h} \right),\boldsymbol{\Phi}_{h} \right)\notag\\
		&+b^{*}(\vec{u}\left( t^{n+1} \right),\theta_{f}\left( t^{n+1} \right),\Phi_{fh})-b^{*}(\vec{u}^{n}_{h},\theta^{n+1}_{fh},\Phi_{fh})  + \int_{\Gamma}^{}\left[ \boldsymbol{\theta}\left( t^{n+1} \right) \right]\left[\boldsymbol{\Phi}_{h} \right]\zeta d\Gamma\notag\\
		&-\int_{\Gamma}^{} \left( \theta_{fh}^{n+1}-\theta_{wh}^{n} \right) \Phi_{fh} \zeta d\Gamma\notag- \int_{\Gamma}^{} \left( \theta_{wh}^{n+1}-\theta_{fh}^{n} \right) \Phi_{wh} \zeta d\Gamma=0.
	\end{align}
	We split the concentration error as
	\begin{align*}
		\boldsymbol{\theta}\left( t^{n+1}\right)-\boldsymbol{\theta}^{n+1}_{h}=\left( \boldsymbol{\theta}\left( t^{n+1}\right)-\boldsymbol{\Phi}_{h}^{n+1} \right)+ \left(\boldsymbol{\Phi}_{h}^{n+1}-\boldsymbol{\theta}^{n+1}_{h} \right)=\boldsymbol{\eta}^{n+1}_{h,\theta_{\lambda}}+\boldsymbol{\xi}^{n+1}_{h,\theta_{\lambda}},
	\end{align*}
	Substituting this decomposition into the preceding equation gives
	\begin{align}
		&\left(\boldsymbol{r}^{n+1}+\dfrac{\boldsymbol{\eta}^{n+1}_{h,\theta_{\lambda}}+\boldsymbol{\xi}^{n+1}_{h,\theta_{\lambda}}}{\Delta t}-\dfrac{\boldsymbol{\eta}^{n}_{h,\theta_{\lambda}}+\boldsymbol{\xi}^{n}_{h,\theta_{\lambda}}}{\Delta t},\boldsymbol{\Phi}_{h}\right)+ {a}\left( \left( \boldsymbol{\eta}^{n+1}_{h,\theta_{\lambda}}+\boldsymbol{\xi}^{n+1}_{h,\theta_{\lambda}} \right),\boldsymbol{\Phi}_{h} \right) \notag\\
		&+b^{*}(\vec{u}\left( t^{n+1} \right),\theta_{f}\left( t^{n+1} \right),\Phi_{fh})-b^{*}(\vec{u}^{n}_{h},\theta^{n+1}_{fh},\Phi_{fh}) + \int_{\Gamma}^{}\left[ \boldsymbol{\theta}\left( t^{n+1} \right) \right]\left[ \boldsymbol{\Phi}_{h} \right]\zeta d\Gamma\notag\\
		&-\int_{\Gamma}^{} \left( \theta_{fh}^{n+1}-\theta_{wh}^{n} \right) \Phi_{fh} \zeta d\Gamma- \int_{\Gamma}^{} \left( \theta_{wh}^{n+1}-\theta_{fh}^{n} \right) \Phi_{wh} \zeta d\Gamma=0\label{eq56515}.
	\end{align}
	By the $L^2$-orthogonality of both concentration projections, $\left(\boldsymbol\eta_{h,\theta_\lambda}^{n+1},
	\boldsymbol\xi_{h,\theta_\lambda}^{n+1}\right)=\left(	\boldsymbol\eta_{h,\theta_\lambda}^n,\boldsymbol\xi_{h,\theta_\lambda}^{n+1}\right)=0.$
	Taking $\boldsymbol{\Phi}_h=\boldsymbol{\xi}_{h,\theta_\lambda}^{n+1}$ in \eqref{eq56515}, we obtain
	\begin{align}
		&\left(\boldsymbol{r}^{n+1},\boldsymbol{\xi}^{n+1}_{h,\theta_{\lambda}}\right)+\left(\dfrac{\boldsymbol{\xi}^{n+1}_{h,\theta_{\lambda}}-\boldsymbol{\xi}^{n}_{h,\theta_{\lambda}}}{\Delta t},\boldsymbol{\xi}^{n+1}_{h,\theta_{\lambda}}\right)+ {a}\left( \boldsymbol{\eta}^{n+1}_{h,\theta_{\lambda}},\boldsymbol{\xi}^{n+1}_{h,\theta_{\lambda}}\right)+{a}\left(\boldsymbol{\xi}^{n+1}_{h,\theta_{\lambda}},\boldsymbol{\xi}^{n+1}_{h,\theta_{\lambda}}\right)\notag\\
		&+b^{*}(\vec{u}\left( t^{n+1} \right),\theta_{f}\left( t^{n+1} \right),\xi^{n+1}_{h,\theta_{f}})-b^{*}(\vec{u}^{n}_{h},\theta^{n+1}_{fh},\xi^{n+1}_{h,\theta_{f}})  + \int_{\Gamma}^{}\left[ \boldsymbol{\theta}\left( t^{n+1} \right) \right]\left[ \boldsymbol{\xi}^{n+1}_{h,\theta_{\lambda}} \right]\zeta d\Gamma\notag\\
		&-\int_{\Gamma}^{} \left( \theta_{fh}^{n+1}-\theta_{wh}^{n} \right) \xi^{n+1}_{h,\theta_{f}}\zeta d\Gamma\notag- \int_{\Gamma}^{} \left( \theta_{wh}^{n+1}-\theta_{fh}^{n} \right) \xi^{n+1}_{h,\theta_{w}} \zeta d\Gamma=0.
	\end{align}
	Applying the polarization identity and rearranging gives
	\begin{align}
		&\frac{1}{2\Delta t}\left( \lVert \boldsymbol{\xi}^{n+1}_{h,\theta_{\lambda}}\rVert^{2}_{0}-\lVert\boldsymbol{\xi}^{n}_{h,\theta_{\lambda}}\rVert^{2}_{0}+\lVert \boldsymbol{\xi}^{n+1}_{h,\theta_{\lambda}}-\boldsymbol{\xi}^{n}_{h,\theta_{\lambda}}\rVert^{2}_{0}\right)+  {a}\left(\boldsymbol{\xi}^{n+1}_{h,\theta_{\lambda}} ,\boldsymbol{\xi}^{n+1}_{h,\theta_{\lambda}}\right)+ \int_{\Gamma}^{}\left[ \boldsymbol{\theta}\left( t^{n+1} \right) \right]\left[ \boldsymbol{\xi}^{n+1}_{h,\theta_{\lambda}} \right]\zeta d\Gamma\notag\\
		&-\int_{\Gamma}^{} \left( \theta_{fh}^{n+1}-\theta_{wh}^{n} \right) \xi^{n+1}_{h,\theta_{f}}\zeta d\Gamma\notag- \int_{\Gamma}^{} \left( \theta_{wh}^{n+1}-\theta_{fh}^{n} \right) \xi^{n+1}_{h,\theta_{w}} \zeta d\Gamma =\notag\\
		&-\left(\boldsymbol{r}^{n+1},\boldsymbol{\xi}^{n+1}_{h,\theta_{\lambda}}\right)-{a}\left(\boldsymbol{\eta}^{n+1}_{h,\theta_{\lambda}} ,\boldsymbol{\xi}^{n+1}_{h,\theta_{\lambda}}\right)-b^{*}(\vec{u}\left( t^{n+1} \right),\theta_{f}\left( t^{n+1} \right),\xi^{n+1}_{h,\theta_{f}})+b^{*}(\vec{u}^{n}_{h},\theta^{n+1}_{fh},\xi^{n+1}_{h,\theta_{f}})\label{eq5175}.
	\end{align}
	Adding and subtracting $\theta_f(t^n)$ and $\theta_w(t^n)$ in the interface terms of \eqref{eq5175}, we obtain
	\begin{align}
		&\int_{\Gamma}^{}\left[ \boldsymbol{\theta}\left( t^{n+1} \right) \right]\left[ \boldsymbol{\xi}^{n+1}_{h,\theta_{\lambda}} \right]\zeta d\Gamma\notag-\int_{\Gamma}^{} \left( \theta_{fh}^{n+1}-\theta_{wh}^{n} \right) \xi^{n+1}_{h,\theta_{f}}\zeta d\Gamma\notag- \int_{\Gamma}^{} \left( \theta_{wh}^{n+1}-\theta_{fh}^{n} \right) \xi^{n+1}_{h,\theta_{w}}\zeta d\Gamma\notag\\
		&=\int_{\Gamma}^{}\left(  \theta_{f}\left( t^{n+1} \right) -\theta_{w}\left( t^{n+1} \right) \right) \left( \xi^{n+1}_{h,\theta_{f}}-\xi^{n+1}_{h,\theta_{w}} \right) \zeta d\Gamma-\int_{\Gamma}^{} \left( \theta_{fh}^{n+1}-\theta_{wh}^{n} \right) \xi^{n+1}_{h,\theta_{f}}\zeta d\Gamma\notag\\
		&- \int_{\Gamma}^{} \left( \theta_{wh}^{n+1}-\theta_{fh}^{n} \right) \xi^{n+1}_{h,\theta_{w}} \zeta d\Gamma\notag\\
		&=\int_{\Gamma}^{}\left(  \left( \theta_{f}\left( t^{n+1} \right)-\theta_{fh}^{n+1} \right)  \xi^{n+1}_{h,\theta_{f}}\right) \zeta d\Gamma-\int_{\Gamma}^{}\left(  \left( \theta_{f}\left( t^{n+1} \right) -\theta_{f}\left( t^{n} \right)\right)  \xi^{n+1}_{h,\theta_{w}}\right) \zeta d\Gamma\notag\\
		&-\int_{\Gamma}^{}\left(  \left( \theta_{w}\left( t^{n+1} \right)-\theta_{w}\left( t^{n} \right) \right)  \xi^{n+1}_{h,\theta_{f}}\right) \zeta d\Gamma+\int_{\Gamma}^{}\left( \left(  \theta_{w}\left( t^{n+1} \right) -\theta_{wh}^{n+1} \right) \xi^{n+1}_{h,\theta_{w}}\right) \zeta d\Gamma\notag\\
		&-\int_{\Gamma}^{}\left(  \left( \theta_{w}\left( t^{n} \right)-\theta_{wh}^{n} \right)  \xi^{n+1}_{h,\theta_{f}}\right) \zeta d\Gamma-\int_{\Gamma}^{}\left(  \left( \theta_{f}\left( t^{n} \right)-\theta_{fh}^{n} \right)  \xi^{n+1}_{h,\theta_{w}}\right) \zeta d\Gamma\label{eq5176}.
	\end{align}
	Substituting \eqref{eq5176} into \eqref{eq5175}, we obtain
	\begin{align}
		&\frac{1}{2\Delta t}\left( \lVert \boldsymbol{\xi}^{n+1}_{h,\theta_{\lambda}}\rVert^{2}_{0}-\lVert\boldsymbol{\xi}^{n}_{h,\theta_{\lambda}}\rVert^{2}_{0}+\lVert \boldsymbol{\xi}^{n+1}_{h,\theta_{\lambda}}-\boldsymbol{\xi}^{n}_{h,\theta_{\lambda}}\rVert^{2}_{0}\right)+  {a}\left(\boldsymbol{\xi}^{n+1}_{h,\theta_{\lambda}} ,\boldsymbol{\xi}^{n+1}_{h,\theta_{\lambda}}\right)+ \int_{\Gamma}^{}\left(  \left( \theta_{f}\left( t^{n+1} \right)-\theta_{fh}^{n+1} \right)  \xi^{n+1}_{h,\theta_{f}}\right) \zeta d\Gamma\notag\\
		&+\int_{\Gamma}^{}\left( \left(  \theta_{w}\left( t^{n+1} \right) -\theta_{wh}^{n+1} \right) \xi^{n+1}_{h,\theta_{w}}\right) \zeta d\Gamma=-{a}\left(\boldsymbol{\eta}^{n+1}_{h,\theta_{\lambda}} ,\boldsymbol{\xi}^{n+1}_{h,\theta_{\lambda}}\right)-b^{*}(\vec{u}\left( t^{n+1} \right),\theta_{f}\left( t^{n+1} \right),\xi^{n+1}_{h,\theta_{f}})\notag\\
		&-\left(\boldsymbol{r}^{n+1},\boldsymbol{\xi}^{n+1}_{h,\theta_{\lambda}}\right)+\int_{\Gamma}^{}\left(  \left( \theta_{f}\left( t^{n+1} \right) -\theta_{f}\left( t^{n} \right)\right)  \xi^{n+1}_{h,\theta_{w}}\right) \zeta d\Gamma+\int_{\Gamma}^{}\left(  \left( \theta_{w}\left( t^{n+1} \right)-\theta_{w}\left( t^{n} \right) \right)  \xi^{n+1}_{h,\theta_{f}}\right) \zeta d\Gamma\notag\\
		&+\int_{\Gamma}^{}\left(  \left( \theta_{w}\left( t^{n} \right)-\theta_{wh}^{n} \right)  \xi^{n+1}_{h,\theta_{f}}\right) \zeta d\Gamma+\int_{\Gamma}^{}\left(  \left( \theta_{f}\left( t^{n} \right)-\theta_{fh}^{n} \right)  \xi^{n+1}_{h,\theta_{w}}\right) \zeta d\Gamma+b^{*}(\vec{u}^{n}_{h},\theta^{n+1}_{fh},\xi^{n+1}_{h,\theta_{f}}).
	\end{align}
	Decomposing the errors in the interface terms gives
	\begin{align}
		&\frac{1}{2\Delta t}\left( \lVert \boldsymbol{\xi}^{n+1}_{h,\theta_{\lambda}}\rVert^{2}_{0}-\lVert\boldsymbol{\xi}^{n}_{h,\theta_{\lambda}}\rVert^{2}_{0}+\lVert \boldsymbol{\xi}^{n+1}_{h,\theta_{\lambda}}-\boldsymbol{\xi}^{n}_{h,\theta_{\lambda}}\rVert^{2}_{0}\right)+ {a}\left(\boldsymbol{\xi}^{n+1}_{h,\theta_{\lambda}} ,\boldsymbol{\xi}^{n+1}_{h,\theta_{\lambda}}\right)+ \int_{\Gamma}^{}\left(  \eta^{n+1}_{h,\theta_{f}}\xi^{n+1}_{h,\theta_{f}} +\xi^{n+1}_{h,\theta_{f}}\xi^{n+1}_{h,\theta_{f}}\right) \zeta d\Gamma\notag\\
		&+\int_{\Gamma}^{}\left( \eta^{n+1}_{h,\theta_{w}}\xi^{n+1}_{h,\theta_{w}}+\xi^{n+1}_{h,\theta_{w}}\xi^{n+1}_{h,\theta_{w}}\right) \zeta d\Gamma\notag\\
		&=-\left(\boldsymbol{r}^{n+1},\boldsymbol{\xi}^{n+1}_{h,\theta_{\lambda}}\right)-{a}\left(\boldsymbol{\eta}^{n+1}_{h,\theta_{\lambda}} ,\boldsymbol{\xi}^{n+1}_{h,\theta_{\lambda}}\right)-b^{*}(\vec{u}\left( t^{n+1} \right),\theta_{f}\left( t^{n+1} \right),\xi^{n+1}_{h,\theta_{f}})\notag\\
		&+b^{*}(\vec{u}^{n}_{h},\theta^{n+1}_{fh},\xi^{n+1}_{h,\theta_{f}})+\int_{\Gamma}^{}\left(  \left( \theta_{f}\left( t^{n+1} \right) -\theta_{f}\left( t^{n} \right)\right)  \xi^{n+1}_{h,\theta_{w}}\right) \zeta d\Gamma+\int_{\Gamma}^{}\left(  \left( \theta_{w}\left( t^{n+1} \right)-\theta_{w}\left( t^{n} \right) \right)  \xi^{n+1}_{h,\theta_{f}}\right) \zeta d\Gamma\notag\\
		&+\int_{\Gamma}^{}\left(  \eta^{n}_{h,\theta_{f}}\xi^{n+1}_{h,\theta_{w}}+\eta^{n}_{h,\theta_{w}}\xi^{n+1}_{h,\theta_{f}}\right) \zeta d\Gamma+\int_{\Gamma}^{}\left( \xi^{n}_{h,\theta_{f}}\xi^{n+1}_{h,\theta_{w}}+\xi^{n}_{h,\theta_{w}}\xi^{n+1}_{h,\theta_{f}} \right)\zeta d\Gamma\label{eq5179}.
	\end{align}
	We estimate the first two terms on the right of \eqref{eq5179} and use the coercivity of $a$ to obtain
	\begin{align*}
		-\left(\boldsymbol{r}^{n+1},\boldsymbol{\xi}^{n+1}_{h,\theta_{\lambda}}\right)&\le C_{1}\lVert \boldsymbol{r}^{n+1}\rVert^{2}_{0}+c_1\lVert\boldsymbol{\xi}^{n+1}_{h,\theta_{\lambda}}\rVert^{2}_{0},\\
		-{a}\left(\boldsymbol{\eta}^{n+1}_{h,\theta_{\lambda}} ,\boldsymbol{\xi}^{n+1}_{h,\theta_{\lambda}}\right)&\le C_{2}\lVert\nabla\boldsymbol{\eta}^{n+1}_{h,\theta_{\lambda}}\rVert^{2}_{0}+c_2\lVert \nabla\boldsymbol{\xi}^{n+1}_{h,\theta_{\lambda}}\rVert^{2}_{0},\\
		{a}\left(\boldsymbol{\xi}^{n+1}_{h,\theta_{\lambda}} ,\boldsymbol{\xi}^{n+1}_{h,\theta_{\lambda}}\right)&\geq \tilde{k}\lVert \boldsymbol{\xi}^{n+1}_{h,\theta_{\lambda}}\rVert^{2}_{1}.
	\end{align*}
	As in \eqref{eq685685}, we have
	\begin{align}
		&-b^*(\vec u(t^{n+1}),\theta_f(t^{n+1}),\xi_{h,\theta_f}^{n+1})
		+b^*(\vec u_h^n,\theta_{fh}^{n+1},\xi_{h,\theta_f}^{n+1})\notag\\
		&=-b^*(\vec u(t^{n+1}),\eta_{h,\theta_f}^{n+1},\xi_{h,\theta_f}^{n+1})
		-b^*(\vec u(t^{n+1})-\vec u(t^n),\Phi_{fh}^{n+1},\xi_{h,\theta_f}^{n+1})\notag\\
		&\quad-b^*(\eta_{h,u}^n,\Phi_{fh}^{n+1},\xi_{h,\theta_f}^{n+1})
		-b^*(\xi_{h,u}^n,\Phi_{fh}^{n+1},\xi_{h,\theta_f}^{n+1}).
		\label{eq611061}
	\end{align}
	Estimating each term in \eqref{eq611061} as before, we obtain
	\begin{align*}
		|b^*(\vec u(t^{n+1}),\eta_{h,\theta_f}^{n+1},\xi_{h,\theta_f}^{n+1})|
		&\leq N_1\|\vec u(t^{n+1})\|_1\|\eta_{h,\theta_f}^{n+1}\|_1\|\nabla\xi_{h,\theta_f}^{n+1}\|_0\\
		&\leq C_3\|\eta_{h,\theta_f}^{n+1}\|_1^2+c_3\|\nabla\xi_{h,\theta_f}^{n+1}\|_0^2,\\
		\lvert b^{*}(\vec{u}\left( t^{n+1} \right)-\vec{u}\left( t^{n} \right),\Phi_{fh}^{n+1},\xi^{n+1}_{h,\theta_{f}})\rvert &\le N_{2}C_{b}\lVert\left(\vec{u} \left( t^{n+1} \right)-\vec{u}\left( t^{n} \right) \right)\rVert_{0} \lVert \nabla{\xi}_{h,\theta_{f}}^{n+1}\rVert_{0}\notag\\
		&
		\le  C_{4}\lVert \left(\vec{u} \left( t^{n+1} \right)-\vec{u}\left( t^{n} \right) \right)\rVert_{0}^{2}+c_4\lVert \nabla{\xi}_{h,\theta_{f}}^{n+1}\rVert_{0}^{2},\\
		\lvert b^{*}(\eta^{n}_{h,u},\Phi^{n+1}_{fh},\xi^{n+1}_{h,\theta_{f}})\rvert&\le N_{3}C_{b}\lVert \eta^{n}_{h,u}\rVert_{0} \lVert \nabla{\xi}_{h,\theta_{f}}^{n+1}\rVert_{0}\notag\\
		&
		\le  C_{5}\lVert \eta^{n}_{h,u}\rVert_{0}^{2}+c_5\lVert \nabla{\xi}_{h,\theta_{f}}^{n+1}\rVert_{0}^{2},\\
		\lvert b^{*}(\xi^{n}_{h,u},\Phi^{n+1}_{fh},\xi^{n+1}_{h,\theta_{f}})\rvert&\le N_{4}C_{b}\lVert \xi^{n}_{h,u}\rVert_{0}\lVert \nabla{\xi}_{h,\theta_{f}}^{n+1}\rVert_{0}\notag\\
		&
		\le  C_{6}\lVert \xi^{n}_{h,u}\rVert_{0}^{2}+c_6\lVert \nabla{\xi}_{h,\theta_{f}}^{n+1}\rVert_{0}^{2}.
	\end{align*}
	Since $\zeta$ is bounded, applying the
	Cauchy--Schwarz, trace, Poincar\'e, and Young's
	inequalities gives
	\begin{align*}
		&\int_{\Gamma}^{}\left(  \left( \theta_{f}\left( t^{n+1} \right) -\theta_{f}\left( t^{n} \right)\right)  \xi^{n+1}_{h,\theta_{w}} \right) \zeta d\Gamma+\int_{\Gamma}^{}\left(  \left( \theta_{w}\left( t^{n+1} \right)-\theta_{w}\left( t^{n} \right) \right)  \xi^{n+1}_{h,\theta_{f}} \right) \zeta d\Gamma\notag\\
		&
		\le C_{7}\lVert \theta_{f}\left( t^{n+1} \right) -\theta_{f}\left( t^{n} \right)\rVert^{2}_{1}+c_7\lVert\nabla \xi^{n+1}_{h,\theta_{w}} \rVert^{2}_{0}+ C_{8}\lVert \theta_{w}\left( t^{n+1} \right) -\theta_{w}\left( t^{n} \right)\rVert^{2}_{1}+c_8\lVert\nabla \xi^{n+1}_{h,\theta_{f}} \rVert^{2}_{0}.
	\end{align*}
	Similarly,
	\begin{align*}
		\left|\int_{\Gamma}^{}\eta^{n+1}_{h,\theta_{f}} \xi^{n+1}_{h,\theta_{f}}\zeta d\Gamma\right|&\le C\lVert\eta^{n+1}_{h,\theta_{f}}\rVert_{L^{2}\left( \Gamma \right)}\lVert \xi^{n+1}_{h,\theta_{f}}\rVert_{L^{2}\left( \Gamma \right)}
		\le C_{9}\lVert \eta^{n+1}_{h,\theta_{f}}\rVert_{1}^{2}+c_9\lVert \nabla\xi^{n+1}_{h,\theta_{f}}\rVert^{2}_{0},\notag\\
		\left|\int_{\Gamma}^{}\eta^{n+1}_{h,\theta_{w}}\xi^{n+1}_{h,\theta_{w}}\zeta d\Gamma\right|
		&\le C\lVert\eta^{n+1}_{h,\theta_{w}}\rVert_{L^{2}\left( \Gamma \right)}\lVert \xi^{n+1}_{h,\theta_{w}}\rVert_{L^{2}\left( \Gamma \right)}
		\le C_{10}\lVert \eta^{n+1}_{h,\theta_{w}}\rVert_{1}^{2}+c_{10}\lVert \nabla\xi^{n+1}_{h,\theta_{w}}\rVert^{2}_{0},\notag
		\\\left|\int_{\Gamma}^{}\eta^{n}_{h,\theta_{f}}\xi^{n+1}_{h,\theta_{w}}\zeta d\Gamma\right|&\le C\lVert\eta^{n}_{h,\theta_{f}}\rVert_{L^{2}\left( \Gamma \right)}\lVert \xi^{n+1}_{h,\theta_{w}}\rVert_{L^{2}\left( \Gamma \right)}
		\le C_{11}\lVert \eta^{n}_{h,\theta_{f}}\rVert_{1}^{2}+c_{11}\lVert \nabla\xi^{n+1}_{h,\theta_{w}}\rVert^{2}_{0}\notag,\\
		\left|\int_{\Gamma}^{}\eta^{n}_{h,\theta_{w}}\xi^{n+1}_{h,\theta_{f}}\zeta d\Gamma\right|&\le C\lVert\eta^{n}_{h,\theta_{w}}\rVert_{L^{2}\left( \Gamma \right)}\lVert \xi^{n+1}_{h,\theta_{f}}\rVert_{L^{2}\left( \Gamma \right)}
		\le C_{12}\lVert \eta^{n}_{h,\theta_{w}}\rVert_{1}^{2}+c_{12}\lVert \nabla\xi^{n+1}_{h,\theta_{f}}\rVert^{2}_{0}.
	\end{align*}
	For the last integral in \eqref{eq5179}, we use the trace inequality
	$\|v\|_{L^2(\Gamma)}^2\leq\rho\|v\|_1^2+C_\rho\|v\|_0^2$.
	For example, choosing $\rho$ sufficiently small after applying
	Young's inequality gives
	\begin{align*}
		\left|\int_\Gamma\xi_{h,\theta_f}^n\xi_{h,\theta_w}^{n+1}\zeta\,d\Gamma\right|
		&\leq \frac{\tilde{k}}{8}\|\xi_{h,\theta_w}^{n+1}\|_1^2+C\|\xi_{h,\theta_f}^n\|_{L^2(\Gamma)}^2\\
		&\leq \frac{\tilde{k}}{8}\left(\|\xi_{h,\theta_w}^{n+1}\|_1^2+
		\|\xi_{h,\theta_f}^n\|_1^2\right)+C\|\xi_{h,\theta_f}^n\|_0^2.
	\end{align*}
	The other term follows by interchanging $f$ and $w$. Taking $c_i=k/24$, $i=1,2,\ldots,12$, using the
	projection error estimates and the nonnegativity
	of $\zeta$, and dropping the nonnegative terms
	\[
	\frac{1}{2\Delta t}
	\|\boldsymbol{\xi}_{h,\theta_\lambda}^{n+1}
	-\boldsymbol{\xi}_{h,\theta_\lambda}^{n}\|_0^2
	+\int_\Gamma
	\left(
	|\xi_{h,\theta_f}^{n+1}|^2
	+|\xi_{h,\theta_w}^{n+1}|^2
	\right)\zeta\,d\Gamma
	\]
	from the left-hand side of \eqref{eq5179}, we obtain
	\begin{align}
		&\frac{\|\boldsymbol{\xi}_{h,\theta_{\lambda}}^{n+1}\|_0^2-\|\boldsymbol{\xi}_{h,\theta_{\lambda}}^n\|_0^2}{2\Delta t}
		+\frac{3\tilde{k}}{8}\|\boldsymbol{\xi}_{h,\theta_{\lambda}}^{n+1}\|_1^2
		\leq\frac{k}{8}\|\boldsymbol{\xi}_{h,\theta_{\lambda}}^n\|_1^2\notag\\
		&\quad+C\Big(h^4+\|\boldsymbol r^{n+1}\|_0^2+
		\|\xi_{h,u}^n\|_0^2+\|\boldsymbol{\xi}_{h,\theta_{\lambda}}^n\|_0^2+\|\vec u(t^{n+1})-\vec u(t^n)\|_0^2+
		\|\boldsymbol\theta(t^{n+1})-\boldsymbol\theta(t^n)\|_1^2\Big).
		\label{eq5197}
	\end{align}
	Multiplying both sides by $2\Delta t$ and summing from $n=0$ to $M-1$,
	we absorb the common $H^1$ terms on the left. Applying the discrete Gr\"onwall Lemma \ref{lemDISCREAT} gives
	\begin{align}
		&\|\boldsymbol{\xi}_{h,\theta_{\lambda}}^M\|_0^2+\frac{\tilde{k}\Delta t}{2}\sum_{n=0}^{M-1}\|\boldsymbol{\xi}_{h,\theta_{\lambda}}^{n+1}\|_1^2
		\leq C\Big(\|\boldsymbol{\xi}_{h,\theta_{\lambda}}^0\|_0^2+\Delta t\|\boldsymbol{\xi}_{h,\theta_{\lambda}}^0\|_1^2+h^4\notag\\
		&\quad+\Delta t\sum_{n=0}^{M-1}\left[\|\boldsymbol r^{n+1}\|_0^2+
		\|\xi_{h,u}^n\|_0^2+\|\vec u(t^{n+1})-\vec u(t^n)\|_0^2+
		\|\boldsymbol\theta(t^{n+1})-\boldsymbol\theta(t^n)\|_1^2\right]\Big).
		\label{eq5199}
	\end{align}
	To estimate the right-hand sides of \eqref{eq5170} and \eqref{eq5199},
	we use
	\[
	r_u^{n+1}=\frac1{\Delta t}\int_{t^n}^{t^{n+1}}(s-t^n)\vec u_{tt}(s)\,ds
	\]
	and the analogous identity for $\boldsymbol r^{n+1}$.
	By the Cauchy--Schwarz inequality,
	\begin{align}
		&\Delta t\sum_{n=0}^{M-1}\lVert r^{n+1}_{u}\rVert^{2}_{0}\le \Delta t^{2}\lVert \vec u_{tt}\rVert^{2}_{L^{2}(0,T;[L^{2}(\Omega_{f})]^d)},\label{eq66222}\\
		&\Delta t\sum_{n=0}^{M-1} \lVert \boldsymbol{r}^{n+1}\rVert^{2}_{0}\le \Delta t^{2}\lVert \boldsymbol{\theta}_{tt}\rVert^{2}_{L^{2}(0,T;L^{2}(\Omega_{f})\times L^{2}(\Omega_{w}) )},\\
		&\Delta t\sum_{n=0}^{M-1} \lVert \boldsymbol{\theta}\left( t^{n+1} \right)-\boldsymbol{\theta}\left({t}^{n}\right)\rVert^{2}_{1}\le \Delta t^{2}\lVert \boldsymbol{\theta}_{t}\rVert^{2}_{L^{2}(0,T;X )},\\
		&\Delta t\sum_{n=0}^{M-1}\|\vec u(t^{n+1})-\vec u(t^n)\|_0^2
		\leq \Delta t^2\int_0^T\|\vec u_t\|_0^2\,dt.\label{eq66888}
	\end{align}
	By the initial error assumption, the projection
	error estimates, and the triangle inequality,
	\[
	\|\xi_{h,u}^0\|_0
	+\|\boldsymbol{\xi}_{h,\theta_\lambda}^0\|_1
	\leq Ch^2.
	\]
	Thus, using the above estimates in \eqref{eq5170},
	we obtain
	\begin{align}
		&\|\xi_{h,u}^M\|_0^2
		+\nu\Delta t\sum_{n=0}^{M-1}
		\|\nabla\xi_{h,u}^{n+1}\|_0^2
		\leq C(h^4+\Delta t^2).
		\label{eq:velocity-final}
	\end{align}
	By Poincar\'e's inequality and
	\eqref{eq:velocity-final}, we have
	\begin{align*}
		\Delta t\sum_{n=0}^{M-1}\|\xi_{h,u}^n\|_0^2
		&\leq \Delta t\|\xi_{h,u}^0\|_0^2
		+C_p^2\Delta t\sum_{n=0}^{M-1}
		\|\nabla\xi_{h,u}^{n+1}\|_0^2\\
		&\leq C(h^4+\Delta t^2).
	\end{align*}
	Using the above bounds in \eqref{eq5199} yields
	\begin{align}
		&\|\boldsymbol{\xi}_{h,\theta_\lambda}^M\|_0^2
		+\frac{\tilde{k}\Delta t}{2}\sum_{n=0}^{M-1}
		\|\boldsymbol{\xi}_{h,\theta_\lambda}^{n+1}\|_1^2
		\leq C(h^4+\Delta t^2).
		\label{eq:concentration-final}
	\end{align}
	Combining \eqref{eq:velocity-final} and
	\eqref{eq:concentration-final} and applying
	Poincar\'e's inequality, we obtain
	\begin{align}
		\|\xi_{h,u}^M\|_0^2
		+\|\boldsymbol{\xi}_{h,\theta_\lambda}^M\|_0^2+\Delta t\sum_{n=0}^{M-1}
		\left(
		\|\xi_{h,u}^{n+1}\|_1^2
		+\tilde{k}\|\boldsymbol{\xi}_{h,\theta_\lambda}^{n+1}\|_1^2
		\right)
		\leq C(h^4+\Delta t^2).
		\label{eq6611}
	\end{align}
	Taking square roots and applying the triangle
	inequality together with the projection error
	estimates completes the proof.
\end{proof}

\section{Numerical Tests}\label{numerical-test}
This section presents four numerical experiments in
two-dimensional computational domains to validate the
proposed implicit-explicit algorithms for the blood-solute
dynamics model. The first set of experiments verifies
the optimal convergence rates of the proposed fully coupled,
semi-decoupled, and fully decoupled implicit-explicit
algorithms using manufactured solution
to the model problem. The second set investigates the
effects of varying stenosis and aneurysm sizes on the
flow velocity, streamlines, pressure distribution, and
solute concentration in a bifurcated artery. Velocity,
pressure, and concentration contours, together with
streamlines, are presented to examine the flow patterns
in normal and diseased arteries. In the third numerical
experiment, we compute the wall permeability and shear
stress in arteries with double stenoses and double
aneurysms.

Finally, in the fourth numerical test, we utilize a more
realistic artery with two vertically displaced stenoses
and a single aneurysm to examine a physiologically
relevant configuration. We investigate a segment of a
large artery under simple, stationary flow conditions.
Hence, we compute the solute concentration, permeability,
and shear stress for fluid--wall models. The unique
feature of the suggested model and numerical approach
is presented in all numerical tests.

The fluid velocity and pressure are discretized using
the Taylor--Hood element pair $(P_{2}-P_{1})$.
We discretize the solute concentrations in the lumen
and arterial wall using continuous piecewise quadratic
$P_{2}$ elements. We perform all numerical simulations
using FreeFEM \cite{Hetch}. The results are visualized
using MATLAB and Tecplot.

\subsection{Approximation Accuracy Test I}
We consider the computational domain in the lumen
$\Omega = [0, 1] \times [0, 1]$ to perform the exact
solution test. The physical parameters of the model
are chosen to be the kinematic viscosity $\nu = 1.0$
and the diffusivity tensor $\mu = 1$. The following functions can be readily verified to
satisfy all the interface requirements. For the lumen
and arterial wall, we assume that the global domain
$\Omega$ is divided into two subdomains,
$\Omega_{f} = [0, 1] \times [0, 1]$ and
$\Omega_{w} = [0,-1] \times [0, 1]$, respectively.
The common interface $\Gamma$ between the fluid domain
and the wall region is assumed to be the portion of
the $x$-axis from 0 to 1. Hence, the outward unit
normal vectors are taken as $\hat{n}_1 = [0,-1]^{T}$
and $\hat{n}_{2}= [0, 1]^{T}$. The RHS functions
$\vec{f}$ and $\widetilde{f} = [f_{f},f_{w}]$ are
chosen according to the analytical solutions given
below.

\noindent
\textbf{Example 1.}
\begin{align*}
	\begin{pmatrix}
		u_1\\u_2\\p
	\end{pmatrix}=\begin{pmatrix}
		10(x^4-2x^3+x^2)(2y^3-3y^2+y)\cos(t)\\
		-10(2x^3-3x^2+x)(y^4-2y^3+y^2)\cos(t)\\
		10(2x-1)(2y-1)\cos(t)
	\end{pmatrix} \text{ and }
	\begin{pmatrix}
		\theta_{f}\\
		\theta_{w}
	\end{pmatrix}=\begin{pmatrix}
		x(1-x)(1-y)e^{-t}\\
		x(1-x)(2-y-3y^{2})e^{-t}
	\end{pmatrix}.
\end{align*}
Here, we select the source terms, initial conditions,
and Dirichlet boundary conditions of the model problem
so that the functions listed above precisely solve
the model problem. The parameter values are chosen as follows:
$\alpha = 0.025$, $\mu_{f} = 1$, and $\mu_{w} = 1.0$

\begin{figure}[H]
\centering
\includegraphics[width=68mm,height=50mm]{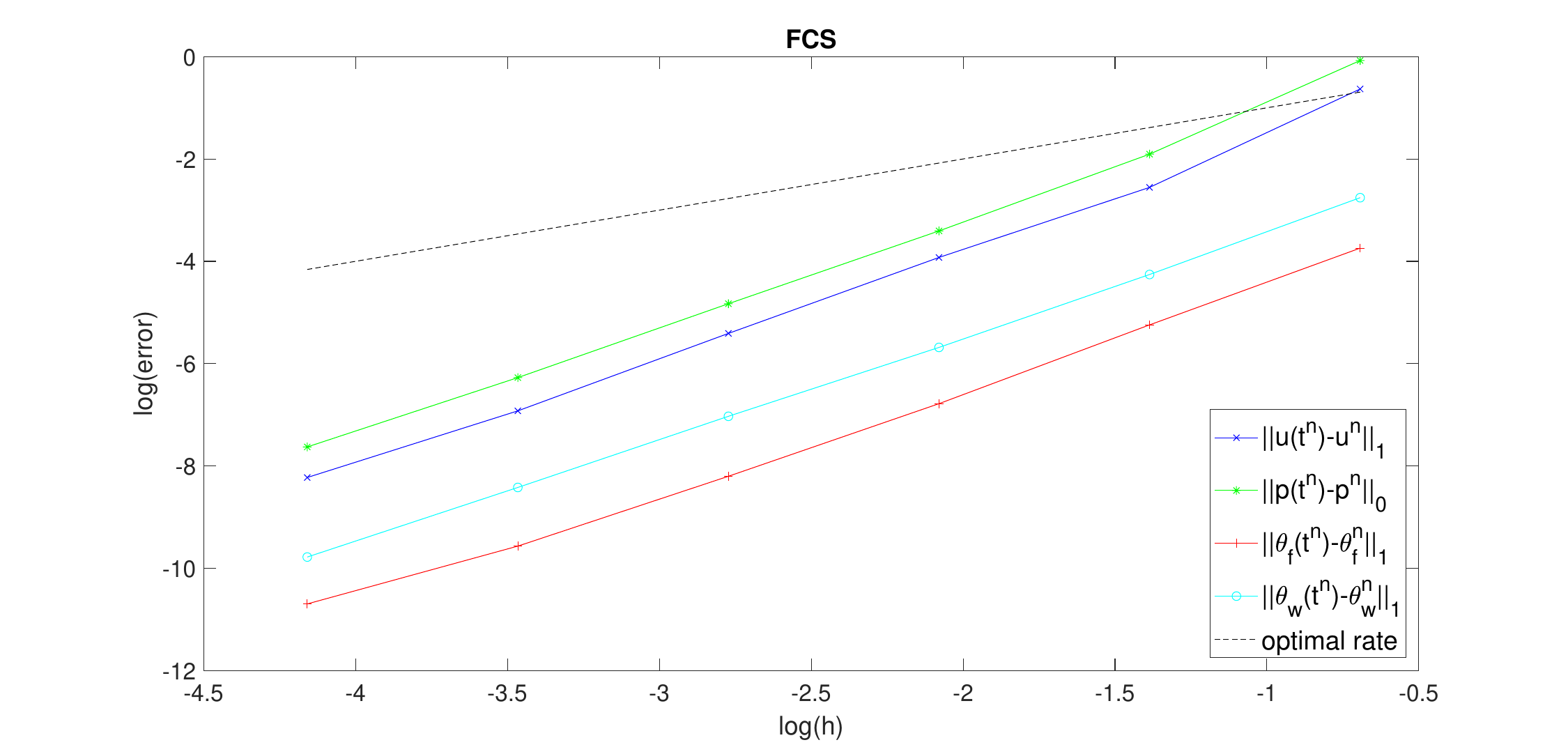}
\includegraphics[width=68mm,height=50mm]{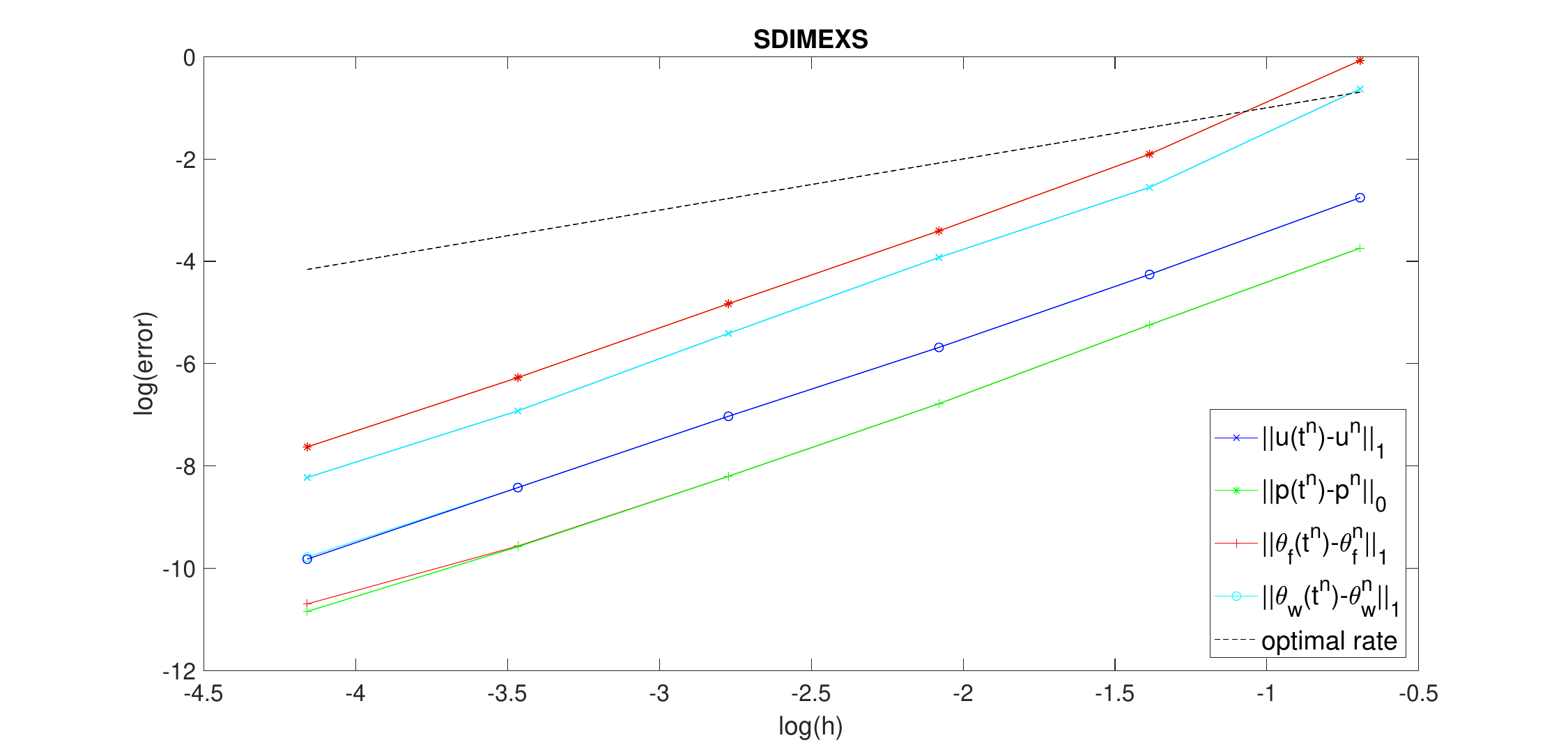}
\includegraphics[width=68mm,height=50mm]{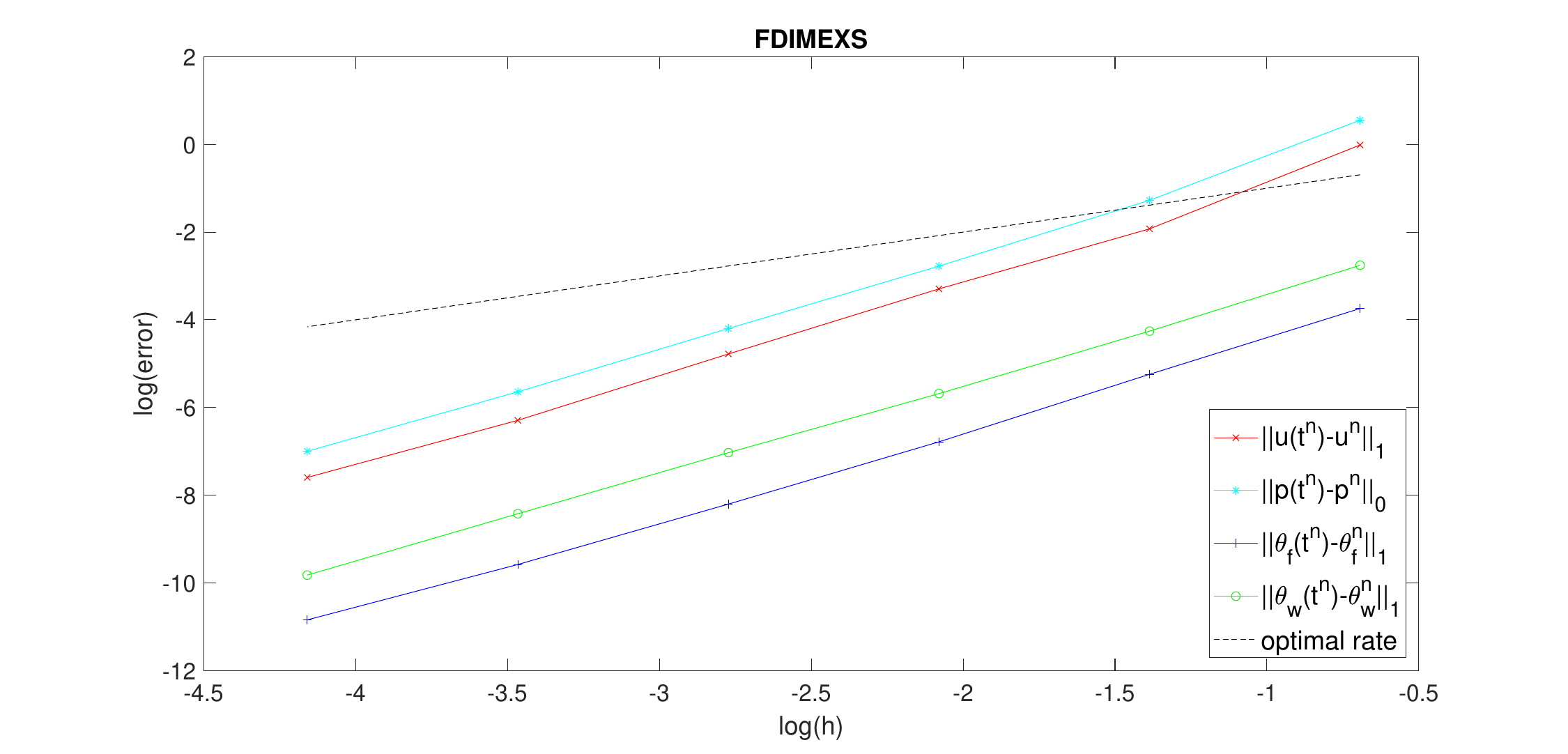}\vspace{-2ex}
\caption{Illustration of the approximation accuracy of the
	coupled and decoupled algorithms at the final time $T=0.5$
	with varying mesh sizes and a fixed time-step size
	$\Delta t=0.0002$. Left: FCS. Right: SDIMEXS.
	Bottom: FDIMEXS.}
\label{fig71}\vspace{-3ex}
\end{figure}

In Figure~\ref{fig71}, we illustrate the approximation
accuracy of the FCS, SDIMEXS, and FDIMEXS at the
final time $T = 0.5$ using varying mesh sizes
$h = 1/2, 1/4, 1/8, 1/16, 1/32$, and $1/64$,
with a fixed time-step size $\Delta t = 0.0002$.
The figures demonstrate that the coupled and decoupled
schemes achieve the optimal second-order convergence
rate, $O(h^{2})$, for the blood flow velocity and
solute concentrations in the $H^{1}$-norm and the
pressure in the $L^{2}$-norm.

In the following, we compute the convergence rate
with respect to the time-step size using what is
assumed to be a more accurate and sophisticated
approach based on the approximation errors
$O(\Delta t^{\gamma})+O(h^{\mu})$
\cite{MMuXDecouple}. To achieve this, we first
suppose that
$\Upsilon_{h}^{\Delta t}\approx
\Upsilon(x,T)+C_{1}(x,T){\Delta t}^{\gamma}
+C_{2}(x,T)h^{\mu}$. Then,
\begin{align}
	\Theta_{\Upsilon,\Delta t}
	= \frac{\lVert \Upsilon_{h}^{\Delta t}\left(x,T\right)
		-\Upsilon_{h}^{\frac{\Delta t}{2}}\left(x,T\right)\rVert_{1}}
	{\lVert\Upsilon_{h}^{\frac{\Delta t}{2}}\left(x,T\right)
		-\Upsilon_{h}^{\frac{\Delta t}{4}}\left(x,T\right)\rVert_{1}}
	=\frac{4^{\gamma}-2^{\gamma}}{2^{\gamma}-1}.
	\label{theta-rate}
\end{align}
Here, $\Upsilon$ can be $\vec{u}$, $p$, $\theta_{f}$,
or $\theta_{w}$. As $\Theta_{\Upsilon,\Delta t}$
approaches 2.0, the convergence rate is expected
to be 1.0.

In Table~\ref{time_comparison_1}, we report the
execution times for the time-step convergence order
test at the final time $T = 0.5$ using varying mesh
sizes $h$ and a fixed time-step size
$\Delta t = 0.0002$ for the FCS, SDIMEXS, and
FDIMEXS. In Table~\ref{time_comparison_2}, we present
the execution times recorded during the time-step
convergence order test at the final time $T=0.5$
using varying time-step sizes and a fixed mesh size
$h=\frac{1}{64}$ for \textbf{Algorithm~\ref{alg1}},
\textbf{Algorithm~\ref{alg2}}, and
\textbf{Algorithm~\ref{alg3}}. One can clearly see
that the coupled scheme requires considerably more
computational time than the decoupled approaches.
The fully decoupled implicit-explicit scheme
demonstrates improved efficiency and convenience
compared with the other two algorithms.

Tables~\ref{tab:VaryingTimeconv1},
\ref{tab:VaryingTimeconv2}, and
\ref{tab:VaryingTimeconv3} demonstrate the temporal
approximation accuracy at the final time $T = 0.5$
using varying time-step sizes while maintaining a
fixed mesh size $h=\frac{1}{64}$ for the FCS,
SDIMEXS, and FDIMEXS. As predicted, the results in
these tables confirm a first-order convergence rate
in time, i.e., $O(\Delta t)$, which suggests that
the error estimates in the $H^{1}$-norm for
$\vec{u}$, $\theta_{f}$, and $\theta_{w}$ and in
the $L^{2}$-norm for $p$ attain the optimal
convergence rate.


\subsubsection{Error Computation For \textbf{Example-1}}

\begin{table}[H]
\centering
\footnotesize 
\begin{tabular}{|c|c|c|c|}
\hline
   $h$ & FCS & SDIMEXS  & FDIMEXS\\
 \hline
1/2 &  175.96    &   25.61  &  17.01   \\
1/4 &   546.22     &  88.72 &  66.40 \\
1/8 & 2340.60   &  426.30    & 280.81 \\
1/16&   8650.77  &  1579.41  &   1021.25 \\
1/32&  36687.00   & 5990.03  &  3617.19 \\
1/64&  202434.00   & 25497.00  & 15238.10   \\
\hline
\end{tabular}\vspace{-2ex}\caption{Execution times (in seconds) for the coupled
and decoupled schemes at the final time $T=0.5$ with
varying mesh sizes and a fixed time-step size
$\Delta t=0.0002$ to determine the spatial convergence
order.}
\label{time_comparison_1}
\end{table}

\begin{table}[H]
\centering
\footnotesize 
\begin{tabular}{|c|c|c|c|}
\hline
   $\Delta t$ & \textbf{Algorithm 1} & \textbf{Algorithm 2} & \textbf{Algorithm 3}\\
 \hline
0.05 &  1487.76    &   132.78  &  72.94   \\
0.025 &   2863.35     &  250.92 &  166.49 \\
0.0125 & 6636.63   &  502.74   & 265.15 \\
0.00625&   12462.20  &  1116.63  &   527.20 \\
0.003125&  22245.70   & 1968.81  &  1056.97 \\
\hline
\end{tabular}\vspace{-2ex}\caption{Execution times (in seconds) for the FCS, SDIMEXS, and FDIMEXS
for computing the errors and convergence rates
$O(\Delta t^\gamma)$ using \eqref{theta-rate} with varying
time-step sizes $\Delta t$ and a fixed spatial mesh size
$h=\frac{1}{64}$ at the final time $T=0.5$.}
\label{time_comparison_2}
\end{table}

\begin{table}[H]
\centering
\resizebox{\textwidth}{!}{%
\begin{tabular}{|c|c|c|c|c|c|c|c|c|c|}
\hline
$\Delta t$ & $\lVert \vec{u}(t)^n - \vec{u}^{\frac{n}{2}} \rVert_1$ & $\Theta_{\vec{u},\Delta t}$ & $\lVert p(t)^n - p^{\frac{n}{2}} \rVert_0$ & $\Theta_{p,\Delta t}$ & $\lVert \theta_f(t)^n - \theta_f^{\frac{n}{2}} \rVert_1$ & $\Theta_{\theta_f,\Delta t}$ & $\lVert \theta_w(t)^n - \theta_w^{\frac{n}{2}} \rVert_1$ & $\Theta_{\theta_w,\Delta t}$ \\
\hline
0.05     & 0.000602633 &       & 0.000153900  &       & 0.010321300 &       & 0.011663900 &       \\
0.025    & 0.000316777 & 1.90  & 8.08765e-05  & 1.90  & 0.004906390 & 2.10  & 0.005550350 & 2.10  \\
0.0125   & 0.000162216 & 1.95  & 4.14075e-05  & 1.95  & 0.002394460 & 2.04  & 0.002709640 & 2.04  \\
0.00625  & 8.20932e-05 & 1.97  & 2.09444e-05  & 1.97  & 0.001183140 & 2.02  & 0.001338860 & 2.02  \\
0.003125 & 4.13304e-05 & 1.98  & 1.05322e-05  & 1.98  & 0.000587776 & 2.01  & 0.000665497 & 2.01  \\
\hline
\end{tabular}}\vspace{-1ex}\caption{Errors and convergence rates $O(\Delta t^\gamma)$
for \textbf{Algorithm~\ref{alg1}} computed using
\eqref{theta-rate} with varying time-step sizes $\Delta t$
and a fixed spatial mesh size $h=\frac{1}{64}$ at the
final time $T=0.5$.}
\label{tab:VaryingTimeconv1}
\end{table}

\begin{table}[H]
\centering

\resizebox{\textwidth}{!}{%
\begin{tabular}{|c|c|c|c|c|c|c|c|c|c|}
\hline
$\Delta t$ & $\lVert \vec{u}(t)^n - \vec{u}^{\frac{n}{2}} \rVert_1$ & $\Theta_{\vec{u},\Delta t}$ & $\lVert p(t)^n - p^{\frac{n}{2}} \rVert_0$ & $\Theta_{p,\Delta t}$ & $\lVert \theta_f(t)^n - \theta_f^{\frac{n}{2}} \rVert_1$ & $\Theta_{\theta_f,\Delta t}$ & $\lVert \theta_w(t)^n - \theta_w^{\frac{n}{2}} \rVert_1$ & $\Theta_{\theta_w,\Delta t}$ \\
\hline
0.05     & 0.000602635 &       & 0.000153900  &       & 0.010321300 &       & 0.011663900 &       \\
0.025    & 0.000316772 & 1.90  & 8.08765e-05  & 1.90  & 0.004906200 & 2.10  & 0.005550350 & 2.10  \\
0.0125   & 0.000162216 & 1.95  & 4.14075e-05  & 1.95  & 0.002394460 & 2.04  & 0.002709640 & 2.04  \\
0.00625  & 8.21101e-05 & 1.97  & 2.09444e-05  & 1.97  & 0.001183140 & 2.02  & 0.001338860 & 2.02  \\
0.003125 & 4.13304e-05 & 1.98  & 1.05322e-05  & 1.98  & 0.000587776 & 2.01  & 0.000665497 & 2.01  \\
\hline
\end{tabular}}\vspace{-1ex}\caption{Errors and convergence rates $O(\Delta t^\gamma)$
for \textbf{Algorithm~\ref{alg2}} computed using
\eqref{theta-rate} with varying time-step sizes $\Delta t$
and a fixed spatial mesh size $h=\frac{1}{64}$ at the
final time $T=0.5$.}
\label{tab:VaryingTimeconv2}
\end{table}

\begin{table}[H]
\centering
\resizebox{\textwidth}{!}{%
\begin{tabular}{|c|c|c|c|c|c|c|c|c|c|}
\hline
$\Delta t$ & $\lVert \vec{u}(t)^n - \vec{u}^{\frac{n}{2}} \rVert_1$ & $\Theta_{\vec{u},\Delta t}$ & $\lVert p(t)^n - p^{\frac{n}{2}} \rVert_0$ & $\Theta_{p,\Delta t}$ & $\lVert \theta_f(t)^n - \theta_f^{\frac{n}{2}} \rVert_1$ & $\Theta_{\theta_f,\Delta t}$ & $\lVert \theta_w(t)^n - \theta_w^{\frac{n}{2}} \rVert_1$ & $\Theta_{\theta_w,\Delta t}$ \\
\hline
0.05     & 0.000602635 &       & 0.000153900  &       & 0.010321300 &       & 0.011663900 &       \\
0.025    & 0.000316772 & 1.90  & 8.08765e-05  & 1.90  & 0.004906200 & 2.10  & 0.005550350 & 2.10  \\
0.0125   & 0.000162216 & 1.95  & 4.14075e-05  & 1.95  & 0.002394460 & 2.04  & 0.002709640 & 2.04  \\
0.00625  & 8.21101e-05 & 1.97  & 2.09444e-05  & 1.97  & 0.001183140 & 2.02  & 0.001338860 & 2.02  \\
0.003125 & 4.13304e-05 & 1.98  & 1.05322e-05  & 1.98  & 0.000587776 & 2.01  & 0.000665497 & 2.01  \\
\hline
\end{tabular}}\vspace{-1ex}\caption{Errors and convergence rates $O(\Delta t^\gamma)$
for \textbf{Algorithm~\ref{alg3}} computed using
\eqref{theta-rate} with varying time-step sizes $\Delta t$
and a fixed spatial mesh size $h=\frac{1}{64}$ at the
final time $T=0.5$.}
\label{tab:VaryingTimeconv3}
\end{table}

Tables~\ref{tab:Coupled_for_ex1_P2},
	\ref{tab:SemiDeCoupled_for_ex1_P2}, and
	\ref{tab:DeCoupled_for_ex1_P2} illustrate the spatial
	approximation accuracy at the final time $T=0.5$ with
	varying mesh sizes $h$ and a fixed time-step size
	$\Delta t=0.0002$ for the coupled scheme and the
	semi-decoupled and fully decoupled implicit-explicit
	algorithms. As expected, Tables~\ref{tab:Coupled_for_ex1_P2},
	\ref{tab:SemiDeCoupled_for_ex1_P2}, and
	\ref{tab:DeCoupled_for_ex1_P2} show that the convergence
	rate in space for all three algorithms is $O(h^2)$,
	which implies that the error estimates in the $H^{1}$-norm
	for $\vec{u}$, $\theta_{f}$, and $\theta_{w}$ and in
	the $L^{2}$-norm for $p$ are optimal. It is worth noting that the spatial convergence rates for the lumen at the finest mesh resolution in all three tables decrease due to the dominance of the temporal discretization error. One can observe
	that the coupled scheme requires considerably more
	computational time than the decoupled algorithms.
	However, the fully decoupled implicit-explicit scheme
	is more efficient and convenient than the other two
	algorithms.

\begin{table}[H]
\centering
\resizebox{\textwidth}{!}{%
\begin{tabular}{|c|c|c|c|c|c|c|c|c|}
\hline
   $h$ & $\lVert \vec{u}(t^{n})-\vec{u}^n \rVert_{1}$ & rate& $\lVert p(t^{n})-p^n \rVert_{0}$ & rate & $\lVert \theta_{f}(t^{n})-\theta_{f}^n \rVert_{1}$  & rate & $\lVert \theta_{w}(t^{n})-\theta_{w}^n \rVert_{1}$ & rate\\
 \hline
1/2 &  0.530992     &     &  0.926303  &     &  0.023706800  &  &   0.063501200&  \\
1/4 &   0.077691     &  2.77286 &  0.148697   &   2.63911   & 0.005288720 &  2.16431&  0.014157800&  2.16518\\
1/8 & 0.019755    &  1.97552     & 0.033172   &  2.16433  & 0.001134420 & 2.22097&  0.003405630&  2.05561\\
1/16&   0.004477  &  2.14157  &   0.007997   &    2.05232  &  0.000274530   & 2.04692&  0.000886440&  1.94183\\
1/32&  0.000985   & 2.18313  &  0.001888  & 2.08259
    &  7.01432e-005 &  1.96859 &  0.000220686&  2.00603\\
1/64&  0.000268   & 1.87897  & 0.000487  &  1.95474
    &   2.26705e-005  &  1.62949&  5.6658e-005&  1.96164\\
\hline
\end{tabular}}\vspace{-1ex}\caption{Computed errors for the FCS using
$P_2-P_1-P_2-P_2$ elements with $\Delta t=0.0002$
at the final time $T=0.5$.}
\label{tab:Coupled_for_ex1_P2}
\end{table}

\begin{table}[H]
\centering
\resizebox{\textwidth}{!}{%
\begin{tabular}{|c|c|c|c|c|c|c|c|c|}
\hline
   $h$ & $\lVert \vec{u}(t^{n})-\vec{u}^n \rVert_{1}$ & rate& $\lVert p(t^{n})-p^n \rVert_{0}$ & rate & $\lVert \theta_{f}(t^{n})-\theta_{f}^n \rVert_{1}$  & rate & $\lVert \theta_{w}(t^{n})-\theta_{w}^n \rVert_{1}$ & rate\\
 \hline
1/2 &   0.530992     &     &  0.926303  &     &  0.023706800  &  &   0.063501500&  \\
1/4 &   0.077691     &  2.77286 &  0.148697   &    2.63911   & 0.005288690   &  2.16432&  0.014157900&  2.16518\\
1/8 & 0.019755    &  1.97552     & 0.033172 &  2.16433  & 0.001134350 & 2.22104&  0.003405610&  2.05562\\
1/16&   0.004477  &  2.14157  &   0.007997   &   2.05232  &  0.000274290   & 2.04810&   0.000886300&  1.94205\\
1/32&  0.000985   & 2.18313
  & 0.001888  & 2.08259
&  6.92048e-005&  1.98676 &  0.000220107&  2.00959\\
1/64&  0.000268   & 1.87897  & 0.000487 &   1.95474
    &   1.95766e-005  &  1.82174 &  5.43552e-005
& 2.01772\\
\hline
\end{tabular}}\vspace{-1ex}\caption{Computed errors for the SDIMEXS using
$P_2-P_1-P_2-P_2$ elements with $\Delta t=0.0002$
at the final time $T=0.5$.}
\label{tab:SemiDeCoupled_for_ex1_P2}
\end{table}


\begin{table}[H]
	\centering
	\resizebox{\textwidth}{!}{%
		\begin{tabular}{|c|c|c|c|c|c|c|c|c|}
			\hline
			$h$ & $\lVert \vec{u}(t^{n})-\vec{u}^n \rVert_{1}$ & rate
			& $\lVert p(t^{n})-p^n \rVert_{0}$ & rate
			& $\lVert \theta_{f}(t^{n})-\theta_{f}^n \rVert_{1}$ & rate
			& $\lVert \theta_{w}(t^{n})-\theta_{w}^n \rVert_{1}$ & rate\\
			\hline
			1/2  & 0.530992
			& 
			& 0.926303
			&
			& 0.023706900
			&
			& 0.063501200
			& \\
			
			1/4  & 0.077691
			& 2.77286
			& 0.148697
			& 2.63911
			& 0.005288810
			& 2.16429
			& 0.014157800
			& 2.16518\\
			
			1/8  & 0.019755
			& 1.97552
			& 0.033172
			& 2.16433
			& 0.001134620
			& 2.22073
			& 0.003405640
			& 2.05560\\
			
			1/16 & 0.004477
			& 2.14157
			& 0.007997
			& 2.05232
			& 0.000275311
			& 2.04307
			& 0.000886492
			& 1.94175\\
1/32 & 0.000985
& 2.18313
& 0.001888
& 2.08259
&  7.31252e-005
& 1.91262
& 0.000220898
& 2.00473\\

1/64 & 0.000268
& 1.87897
& 0.000487
& 1.95474
& 3.06762e-005 
& 1.25325
& 5.74793e-005
& 1.94227\\
\hline
\end{tabular}}
\vspace{-1ex}
\caption{Computed errors for the FDIMEXS using
$P_{2}-P_1-P_2-P_2$ elements with
$\Delta t=0.0002$ at the final time $T=0.5$.}
\label{tab:DeCoupled_for_ex1_P2}
\end{table}

\subsection{Impact of stenosis and aneurysm on the bifurcated artery}

Researchers have suggested that the movement of low-density
lipoprotein (LDL), cholesterol, etc., from the lumen to
the blood vessel causes hardening of the artery due to
fatty plugs stored in the blood vessel. Hence, the
narrowing of the artery leads to irregular blood flow,
often causing a heart attack. As a result, it is very
crucial to understand the blood flow behaviour in smooth
and nonsmooth arteries and its impact on the concentration
flow of macromolecules and the development of pathologies
\cite{DNKu,MLeiC}. In the current numerical experiment,
we design a two-dimensional conceptual domain to study
the behaviour of the flow pattern, pressure contour,
and solute concentration in bifurcated arteries, both
with and without stenosis and aneurysm. In this numerical
example, we test the bifurcated artery only for the
fully decoupled implicit-explicit scheme.

\begin{figure}[H]
\centering
\includegraphics[width=65mm,height=50mm]{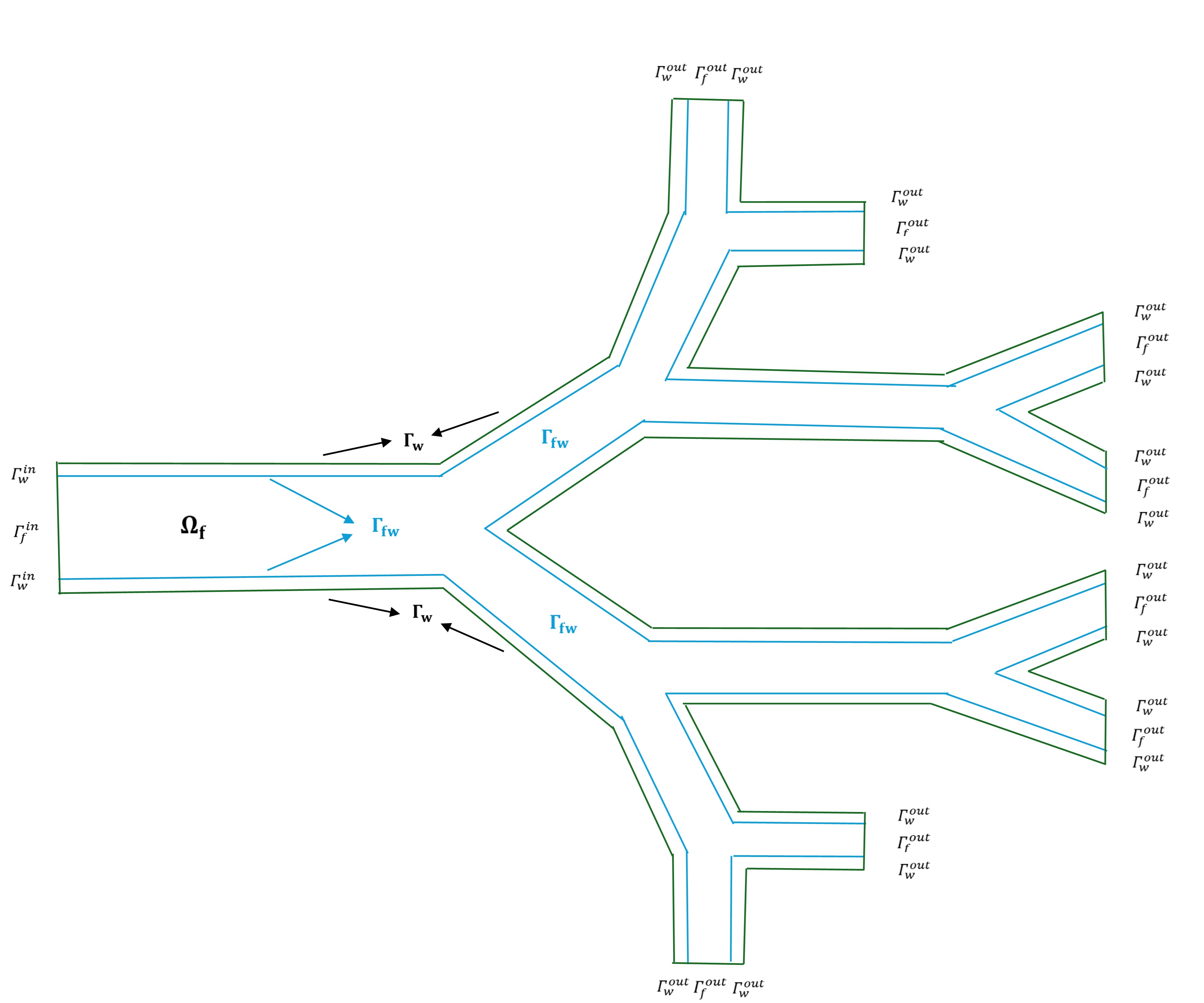}
\includegraphics[width=65mm,height=50mm]{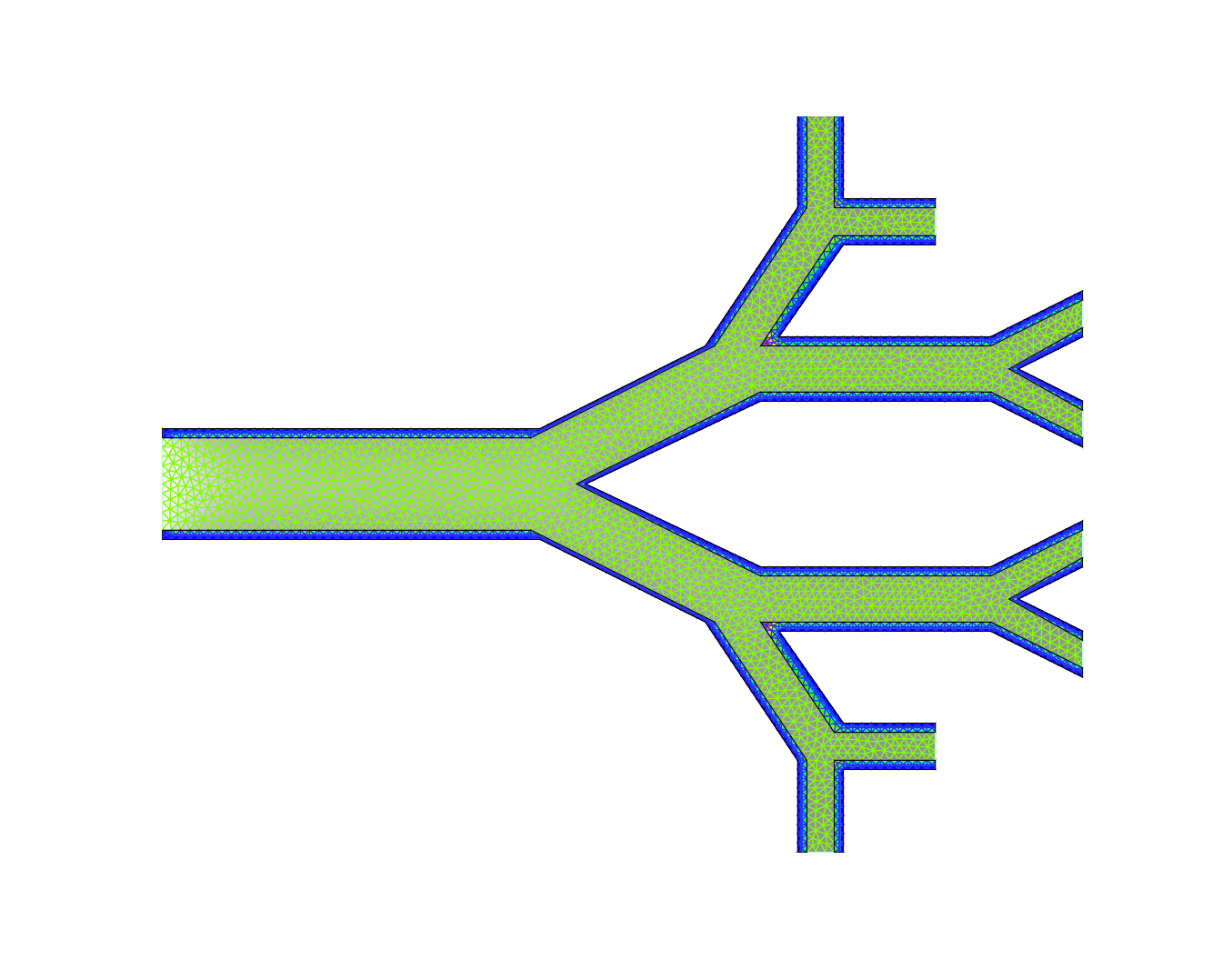}\vspace{-1ex}
\caption{The computational domain and the mesh generation process are depicted visually.}
\label{fig72}
\end{figure}

The conceptual computational geometry is partitioned into
two subdomains, namely, the arterial lumen $\Omega_{f}$
and the arterial wall $\Omega_{w}$, as shown in
Figure~\ref{fig72}. In this research, we test the
efficiency of the proposed methods and consider this
problem as the benchmark investigation.

\textbf{Number of elements:} In this numerical simulation,
we consider 194546 elements and 99925 vertices in the
fluid flow subdomain $\Omega_{f}$ and 98838 elements
and 54389 vertices in the wall region $\Omega_{w}$.

We describe the luminal region of the artery in the
following way:
$\partial\Omega_{f}=\Gamma_{fw}\cup\Gamma_{f}^{in}
\cup\Gamma_{f}^{out}$, where $\Gamma_{fw}$,
$\Gamma_{f}^{in}$, and $\Gamma_{f}^{out}$ are defined
in Appendix~\ref{Appendix-A}. The physical parameter
values are chosen as follows: the permeability
$\zeta=1.0~\mathrm{cm\,s^{-1}}$, the diffusivity in
the arterial lumen and wall region
$\mu_{f}=\mu_{w}=0.5~\mathrm{cm^{2}\,s^{-1}}$, and
the blood viscosity $\nu=0.5~\mathrm{cm^{2}\,s^{-1}}$.
On the other hand, we conduct the simulation by
considering the mesh size $h_{\max}=0.01$ cm, the
time-step size $\Delta t=0.01$ s, and the final time
$t=5.0$ s.

\begin{figure}[H]
\centering
\includegraphics[width=65mm,height=50mm]{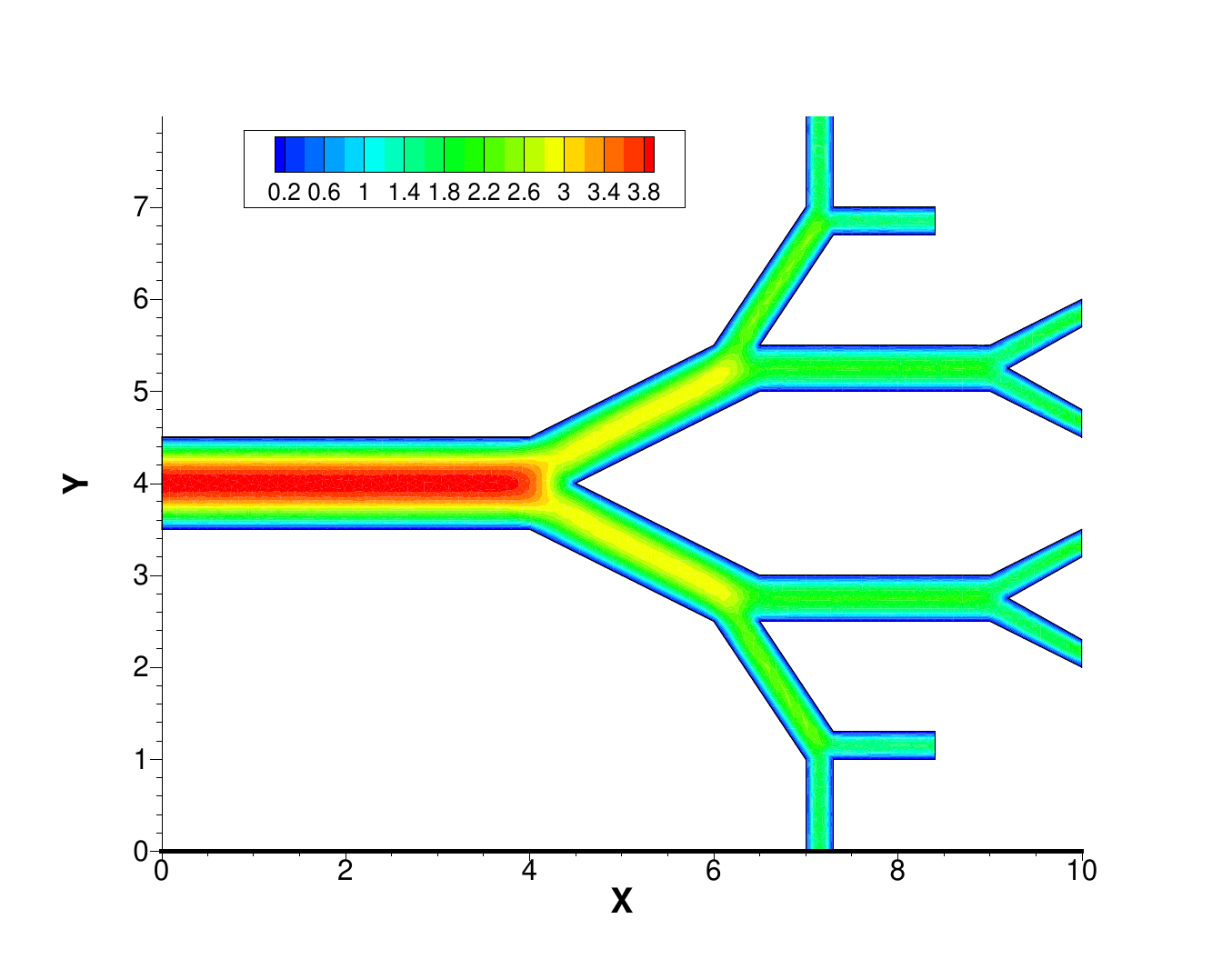}
\includegraphics[width=65mm,height=50mm]{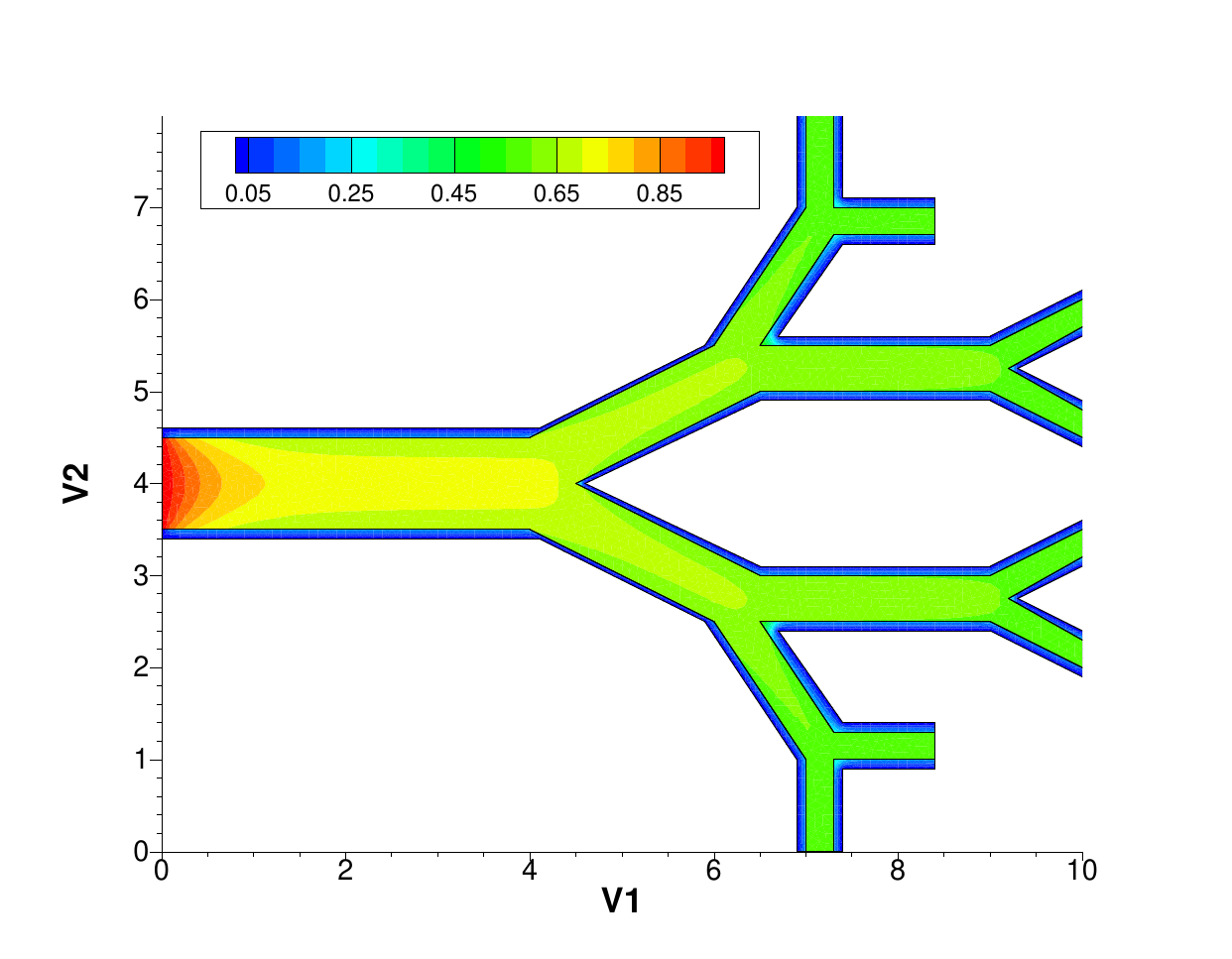}
\includegraphics[width=65mm,height=50mm]{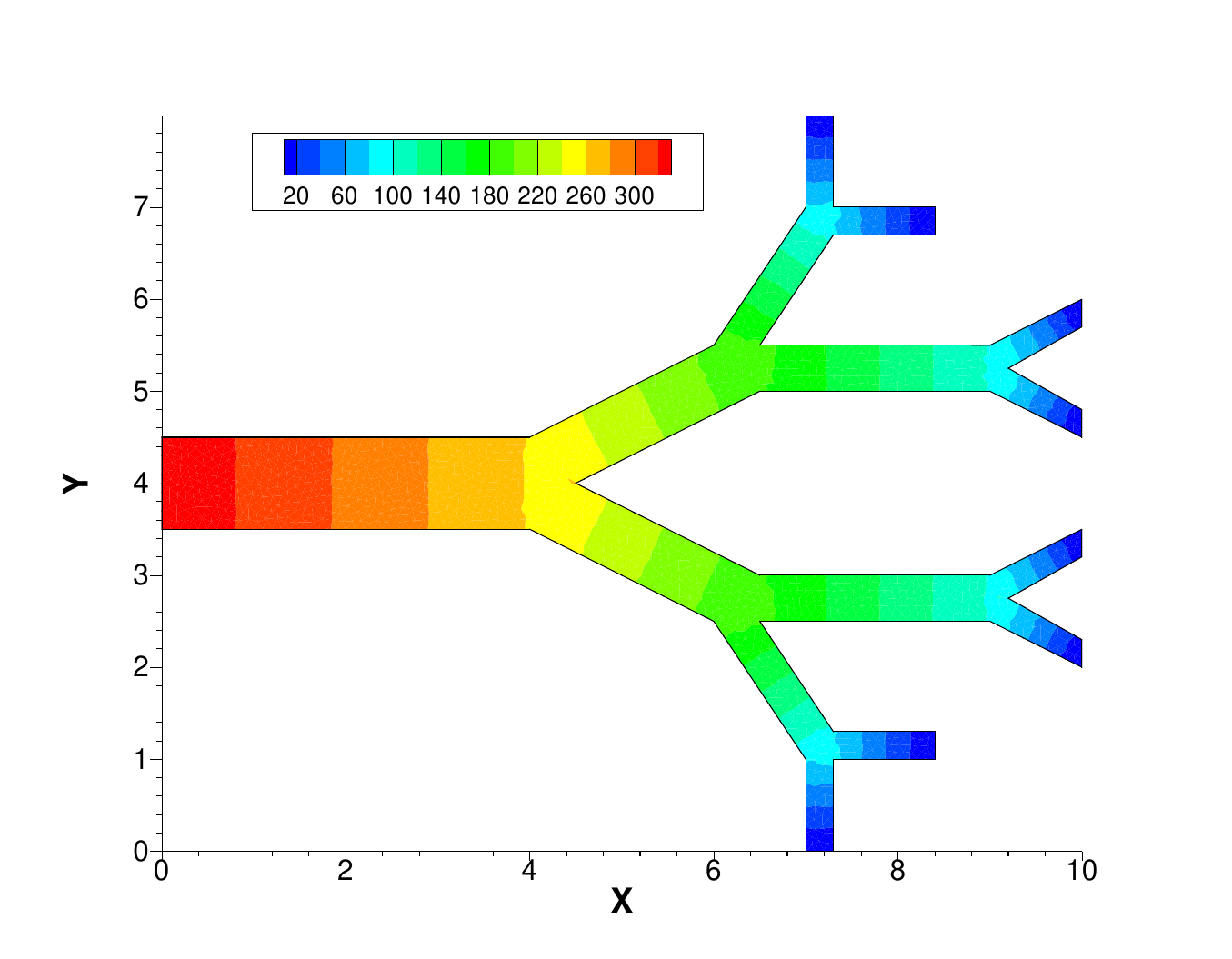}\vspace{-3ex}
\caption{The effects of fluid flow in the bifurcated artery.
	Left: Velocity vector field. Right: Solute concentration.
	Bottom: Pressure contour.}
\label{fig73}
\end{figure}

\begin{figure}[H]
\centering
\includegraphics[width=65mm,height=42mm]{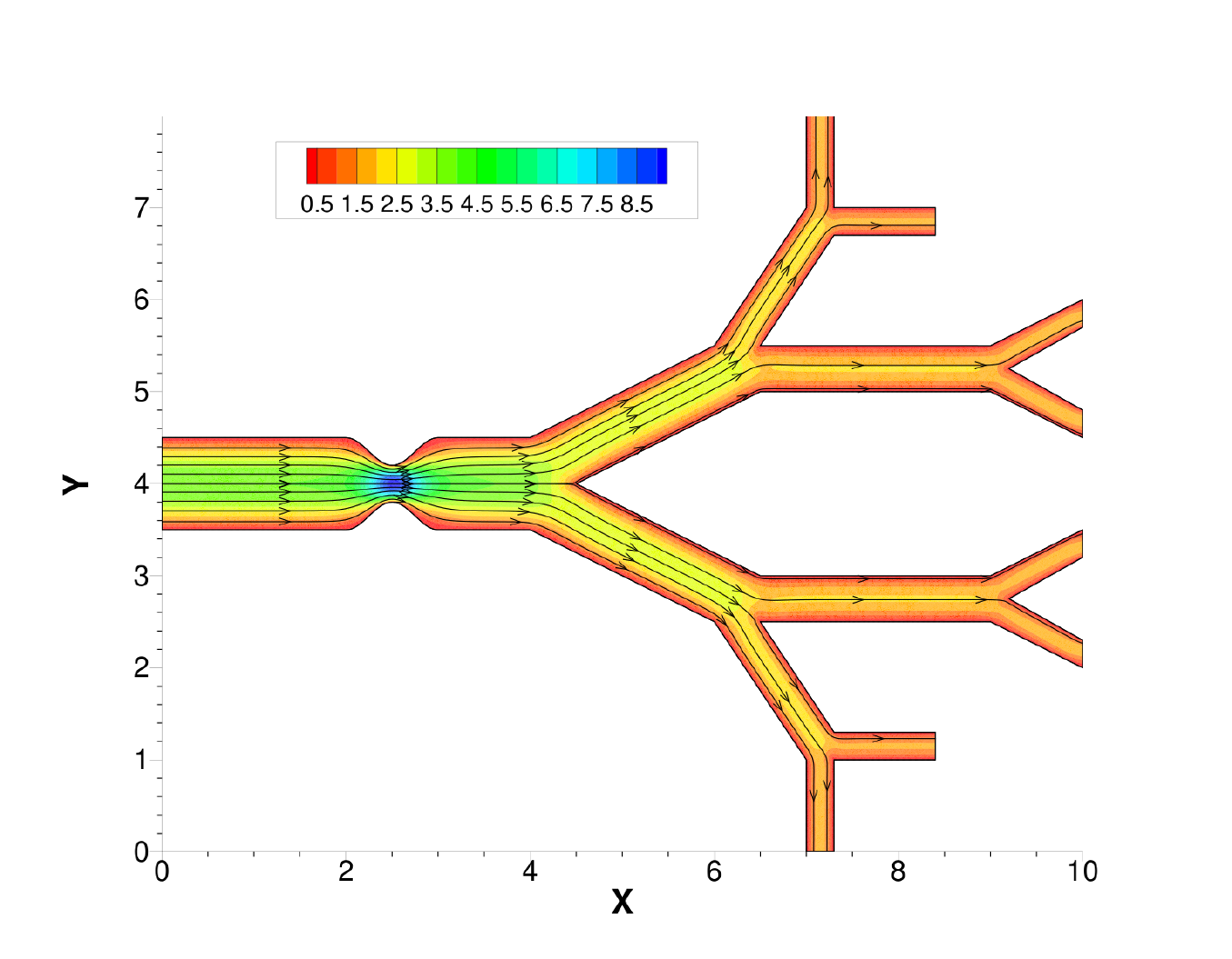}
\includegraphics[width=65mm,height=42mm]{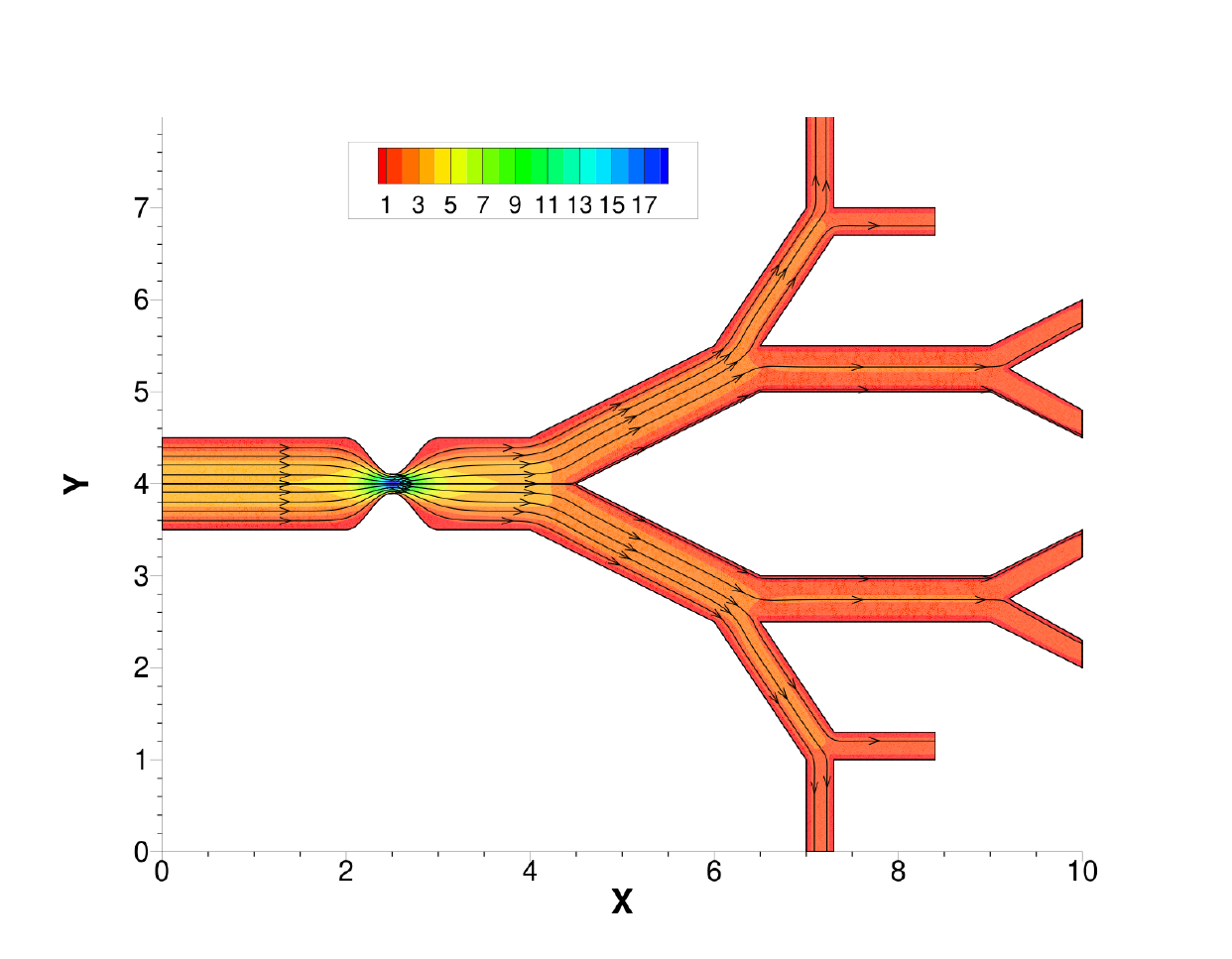}
\includegraphics[width=65mm,height=42mm]{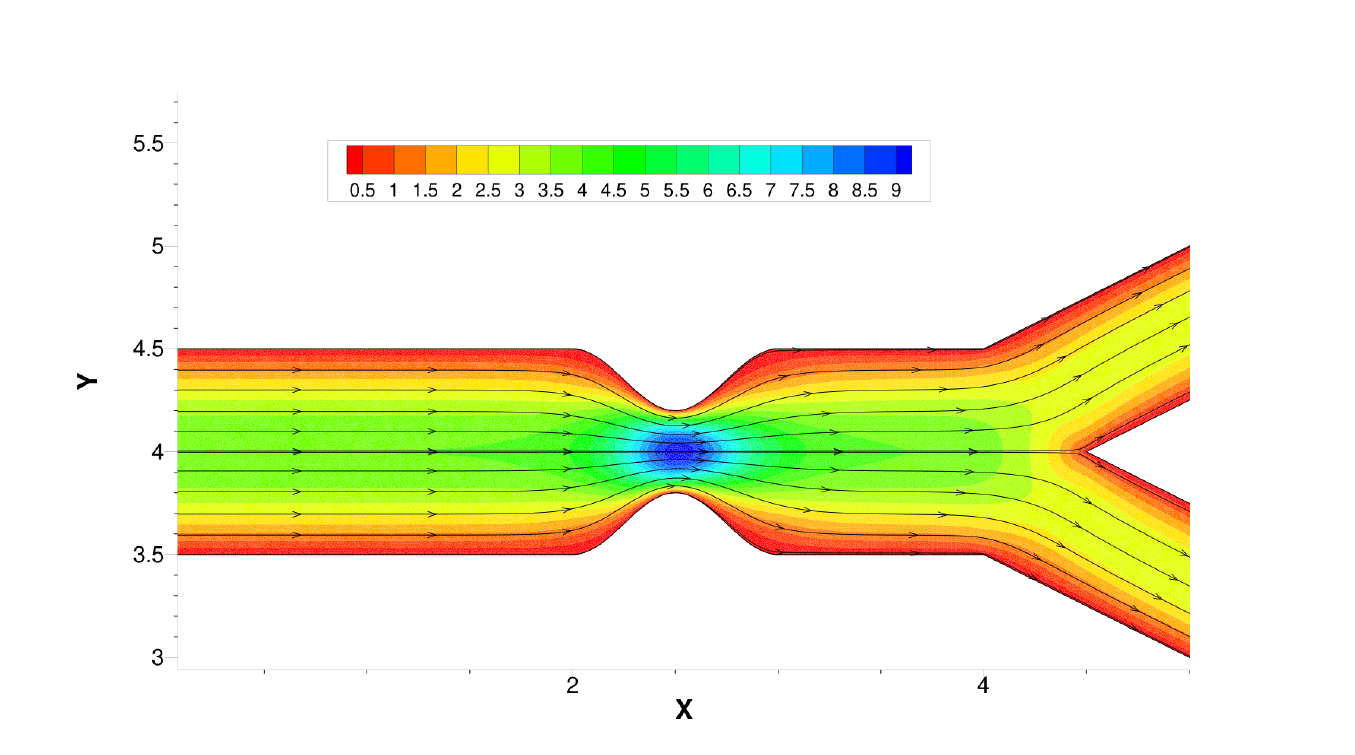}
\includegraphics[width=65mm,height=42mm]{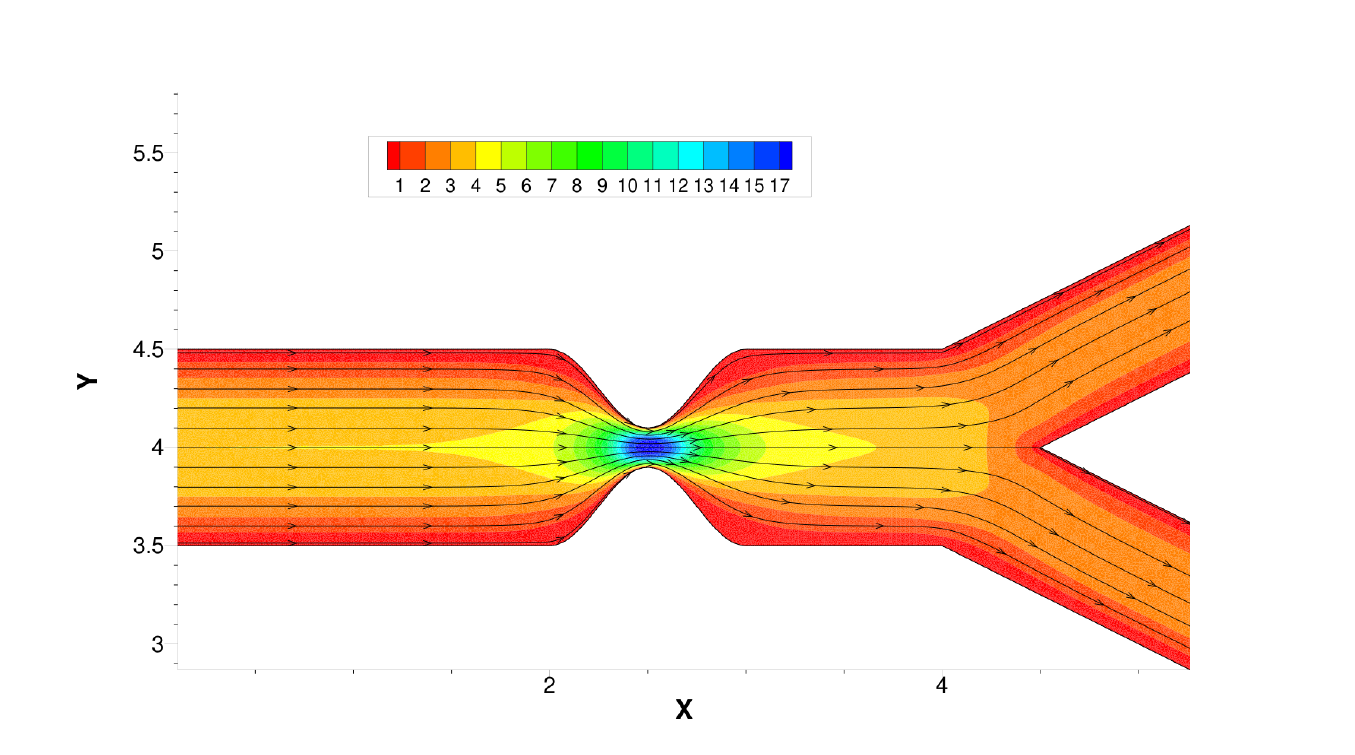}\vspace{-3ex}
\caption{Illustration of the velocity profile, streamlines,
	and flow speed in the up-down stenotic artery.
	Top left: Advanced stenosis. Top right: Severe stenosis.}
\label{fig80}
\end{figure}

\begin{figure}[H]
\centering
\includegraphics[width=65mm,height=42mm]{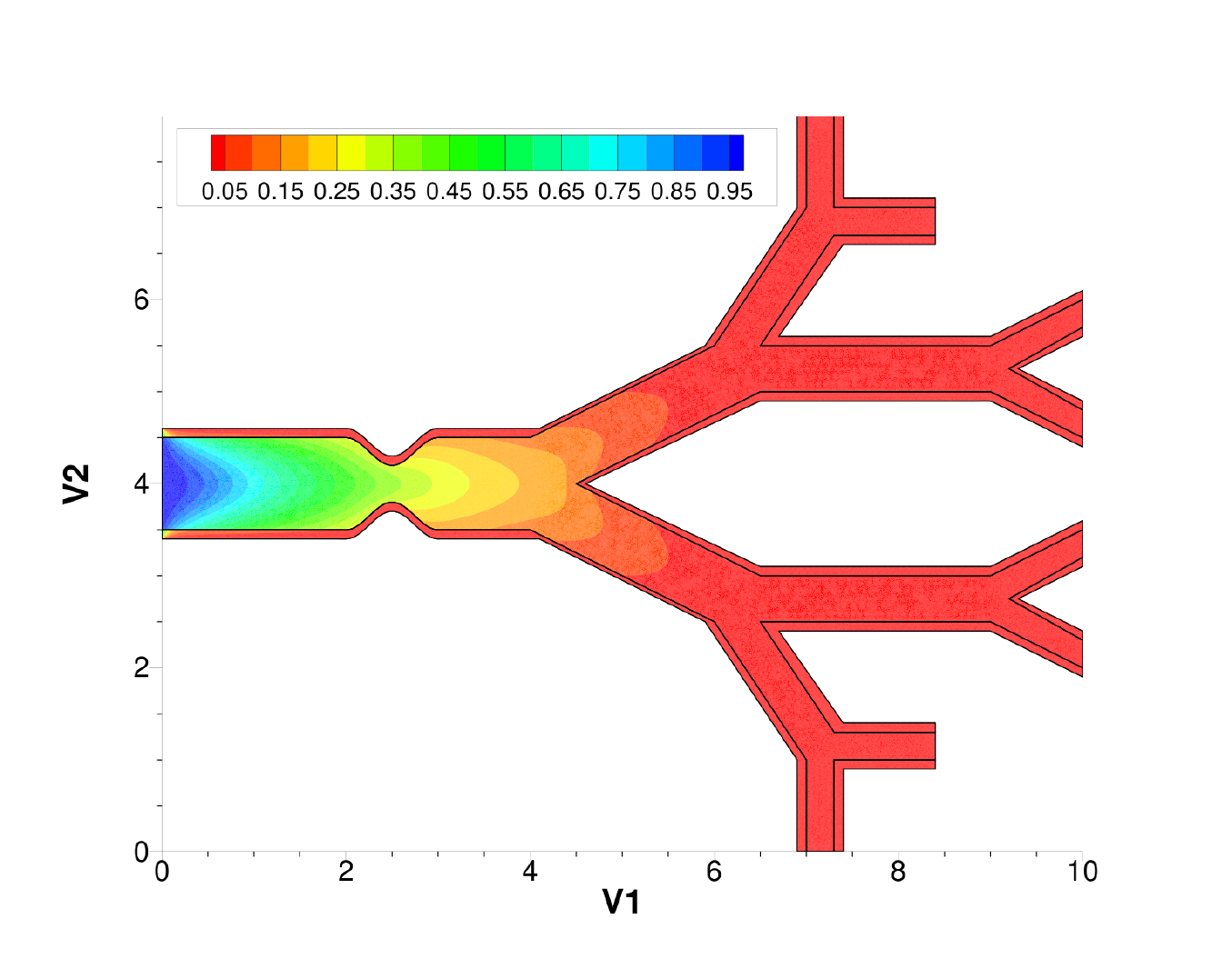}
\includegraphics[width=65mm,height=42mm]{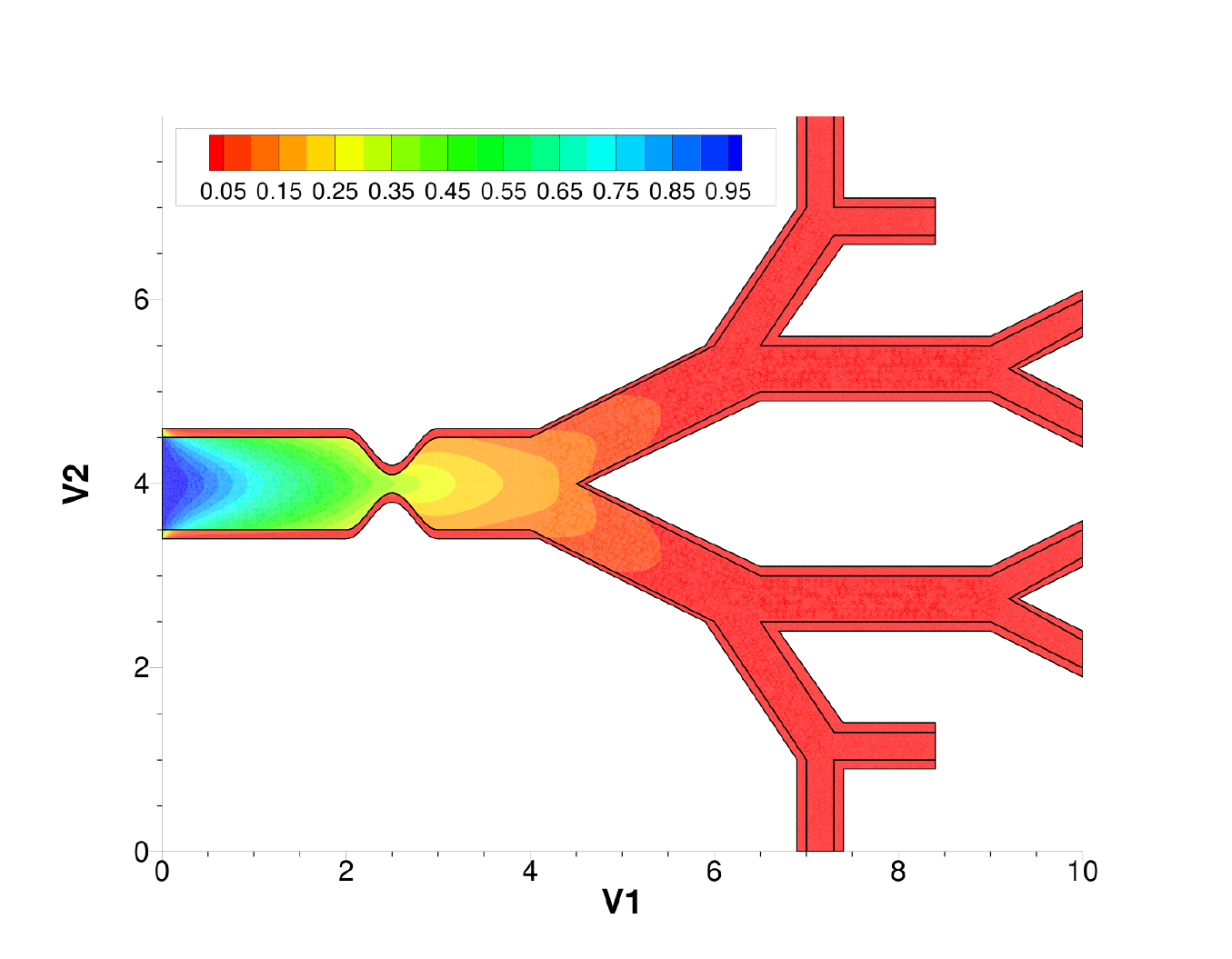}
\includegraphics[width=65mm,height=42mm]{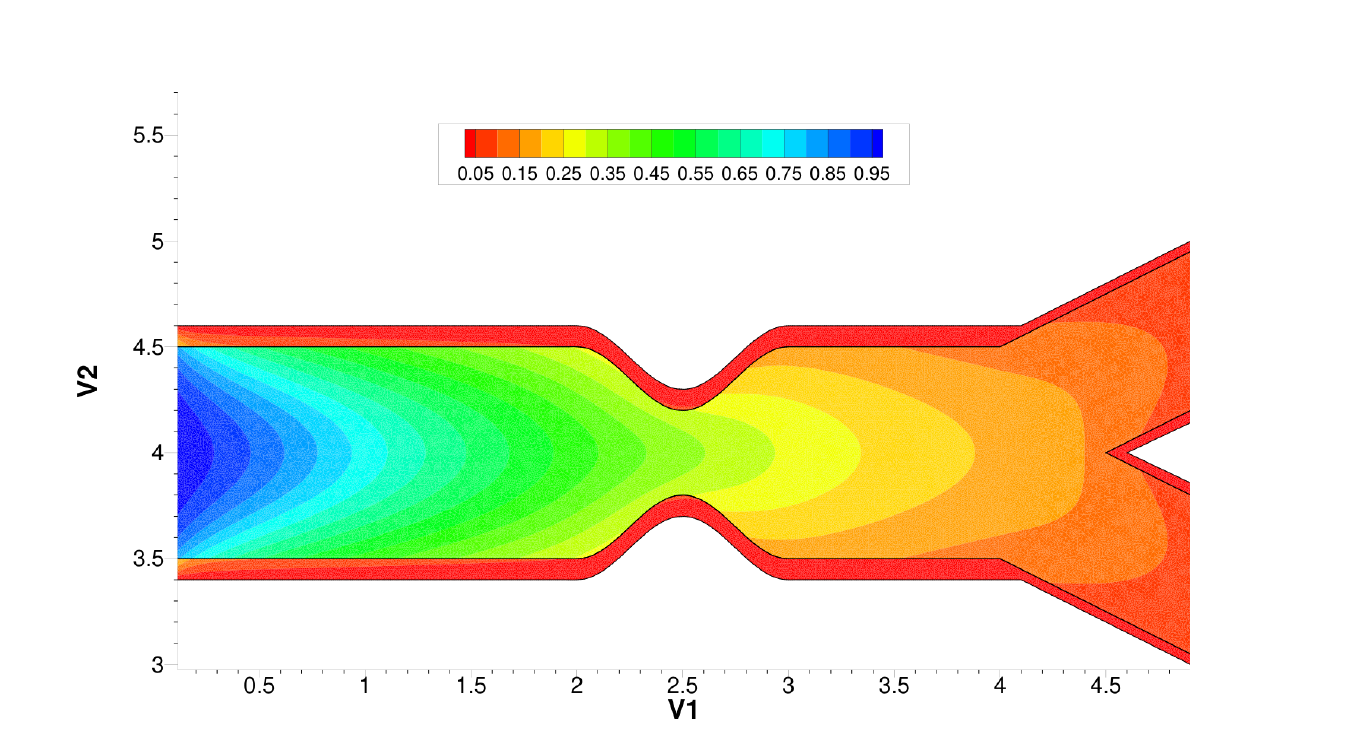}
\includegraphics[width=65mm,height=42mm]{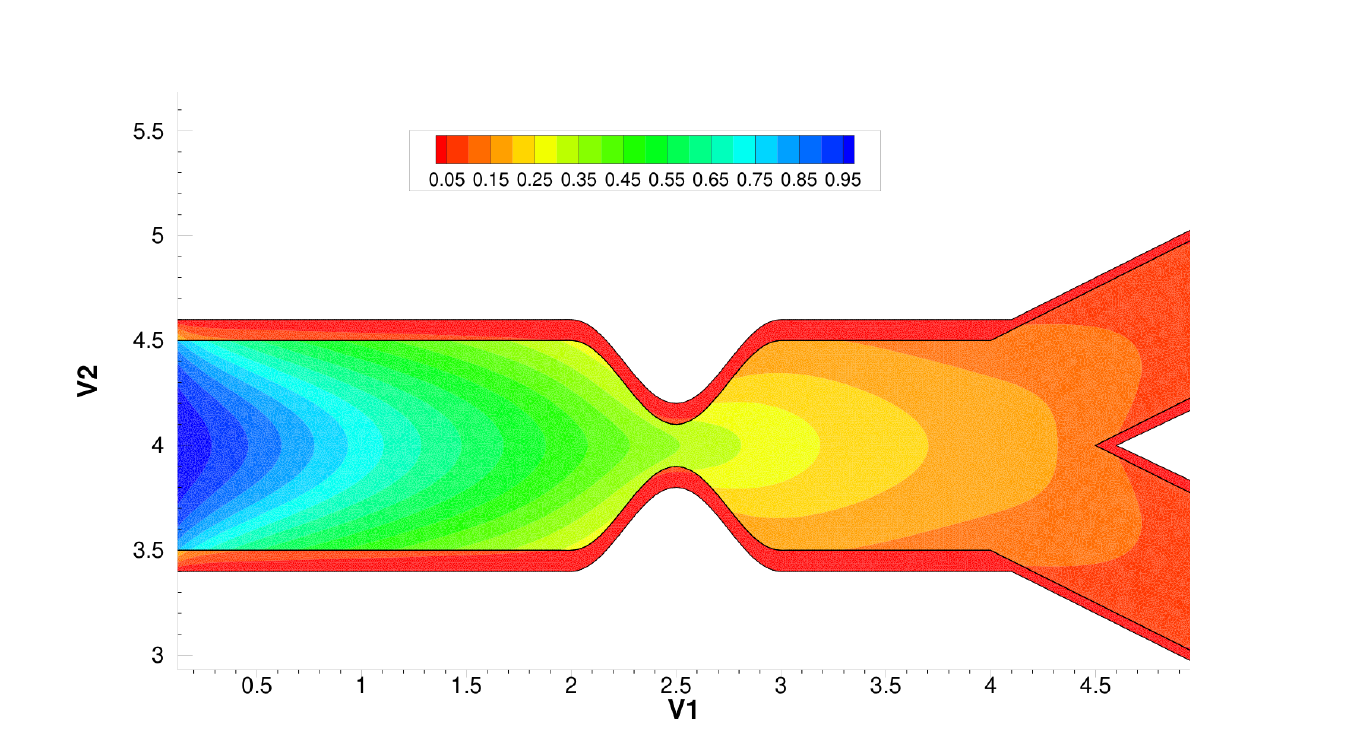}\vspace{-3ex}
\caption{The impact of solute concentration on the stenotic
	artery. Top left: Advanced stenosis. Top right: Severe stenosis.}
\label{fig81}
\end{figure}

\begin{figure}[H]
\centering
\includegraphics[width=65mm,height=42mm]{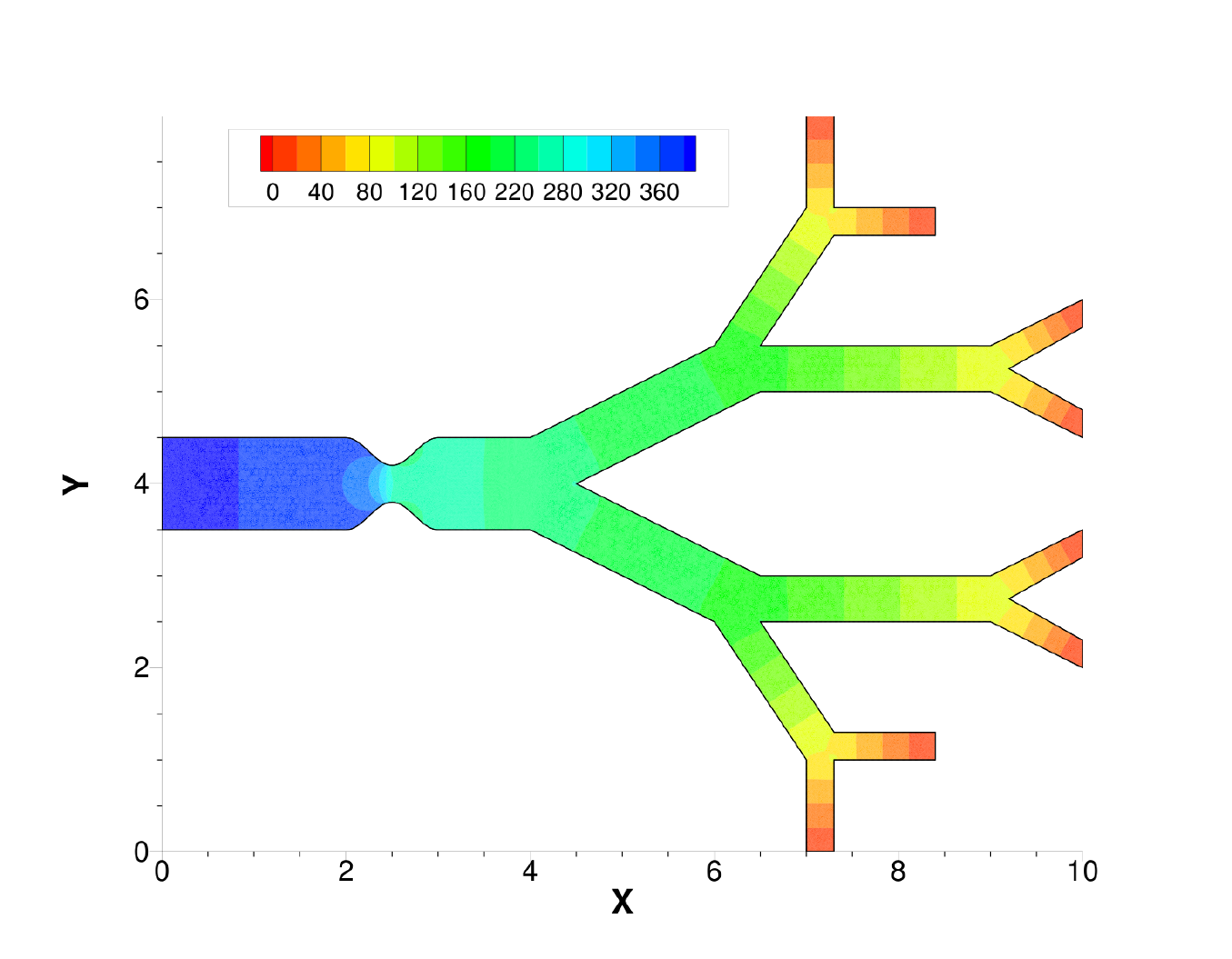}
\includegraphics[width=65mm,height=42mm]{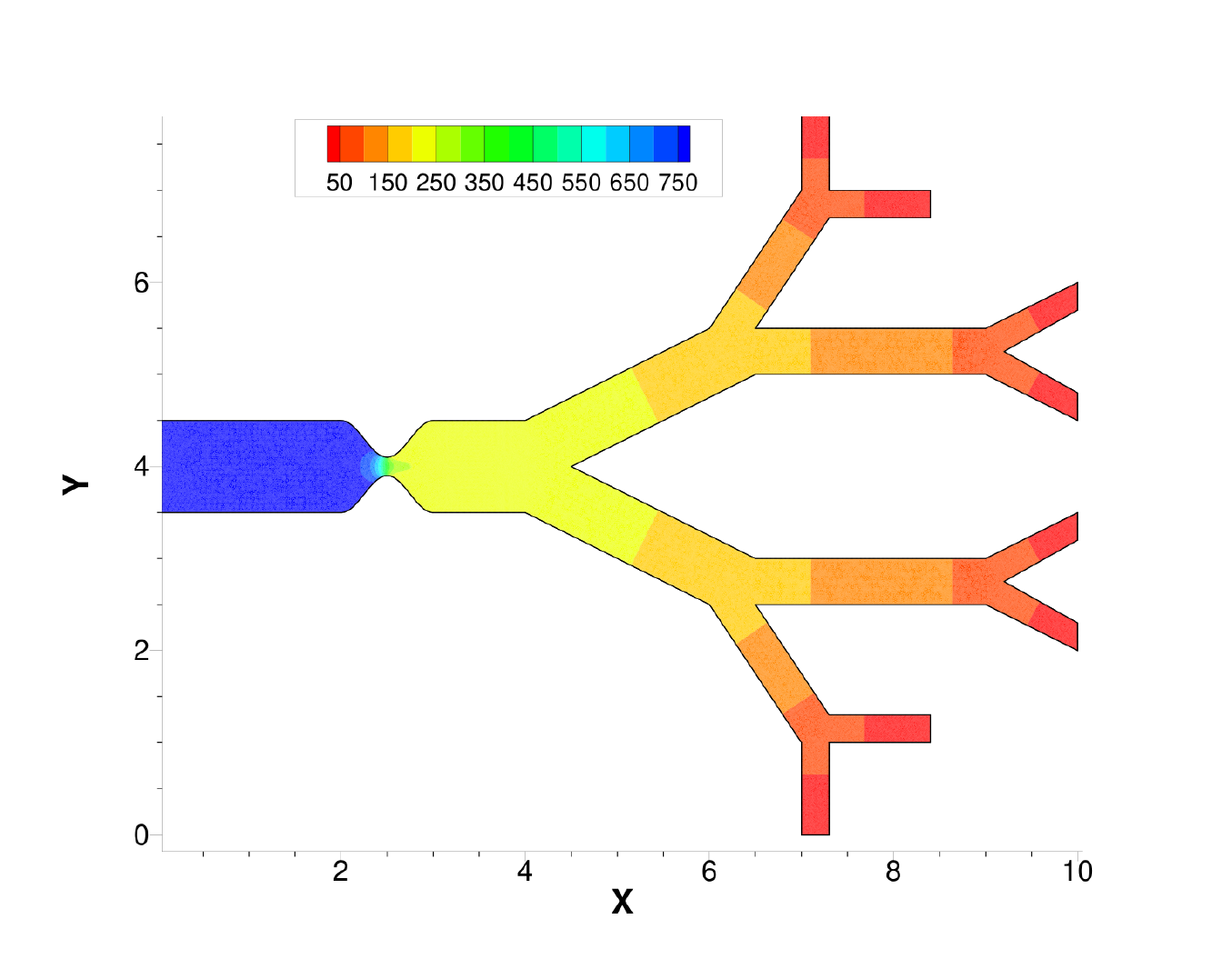}
\includegraphics[width=65mm,height=42mm]{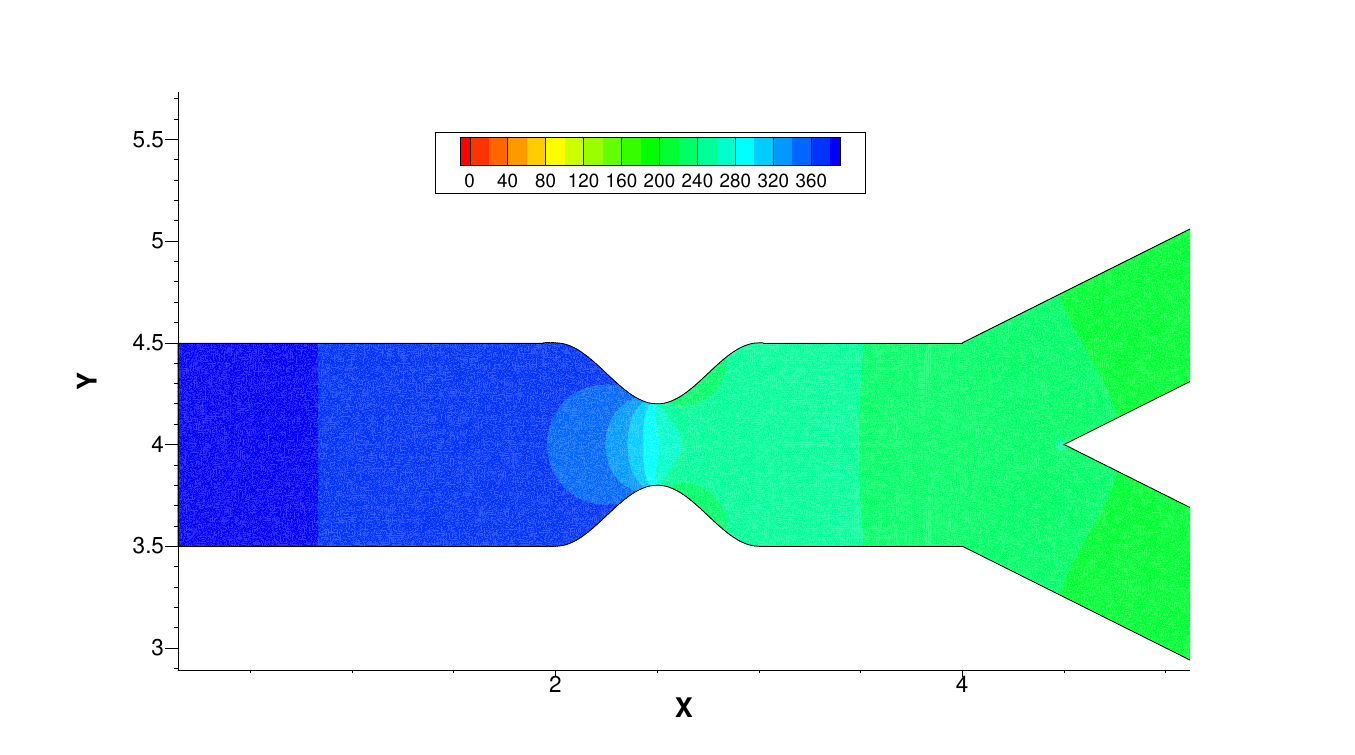}
\includegraphics[width=65mm,height=42mm]{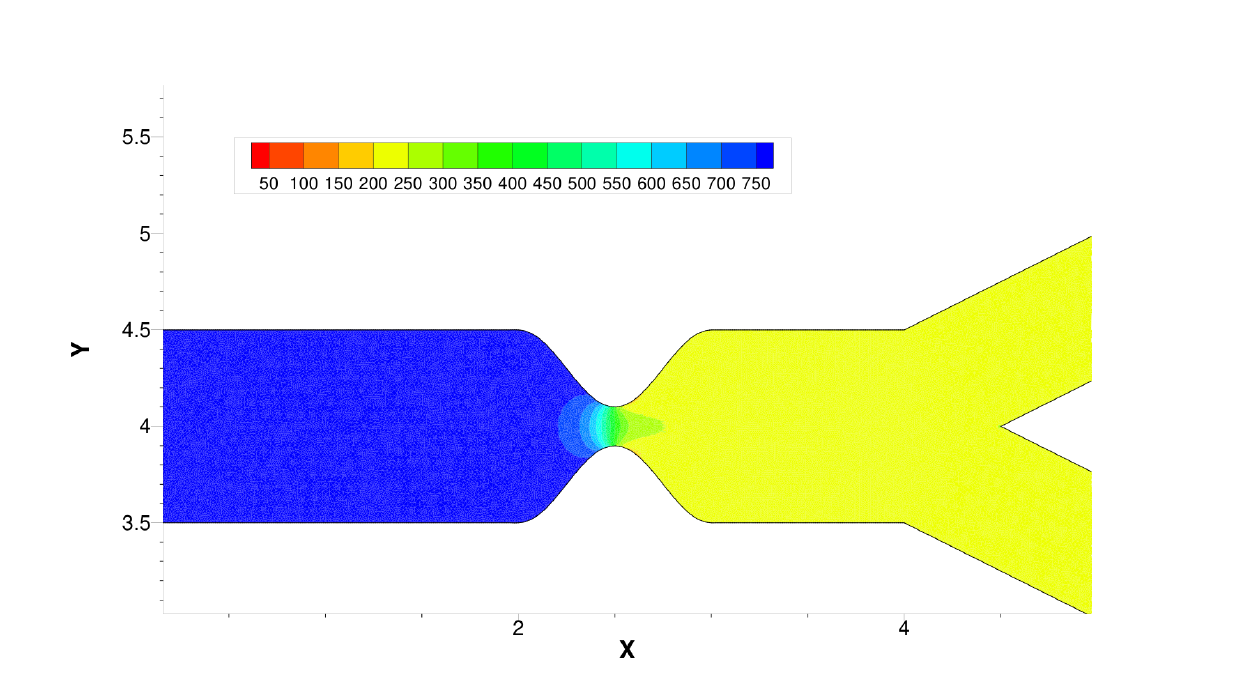}\vspace{-3ex}
\caption{The effect of the pressure contour on the stenotic
	artery. Top left: Advanced stenosis. Top right: Severe stenosis.}
\label{fig82}
\end{figure}

Figures~\ref{fig80}, \ref{fig81}, and \ref{fig82}
illustrate the influence of the gradual increase in
the size of the upper and lower stenoses in the large
artery on the flow speed, solute concentration, and
pressure contour, respectively. Figure~\ref{fig80}
shows that the development of arteriosclerosis has a
significant effect on the streamlines and flow speed.
It is clear that the flow pattern is irregular due to
severe and advanced arteriosclerosis. Hence, the larger
the stenosis, the greater the obstruction to blood flow
in the bifurcated artery. The absorption of solute
concentration also demonstrates an irregular pattern
for a larger fatty plug. On the other hand, the pressure
distribution increases rapidly because of the more
extensive stenosis. As a result, the distributions of
solute absorption and pressure exhibit irregular
contours at a higher inflow rate.


\begin{figure}[H]
\centering
\includegraphics[width=65mm,height=42mm]{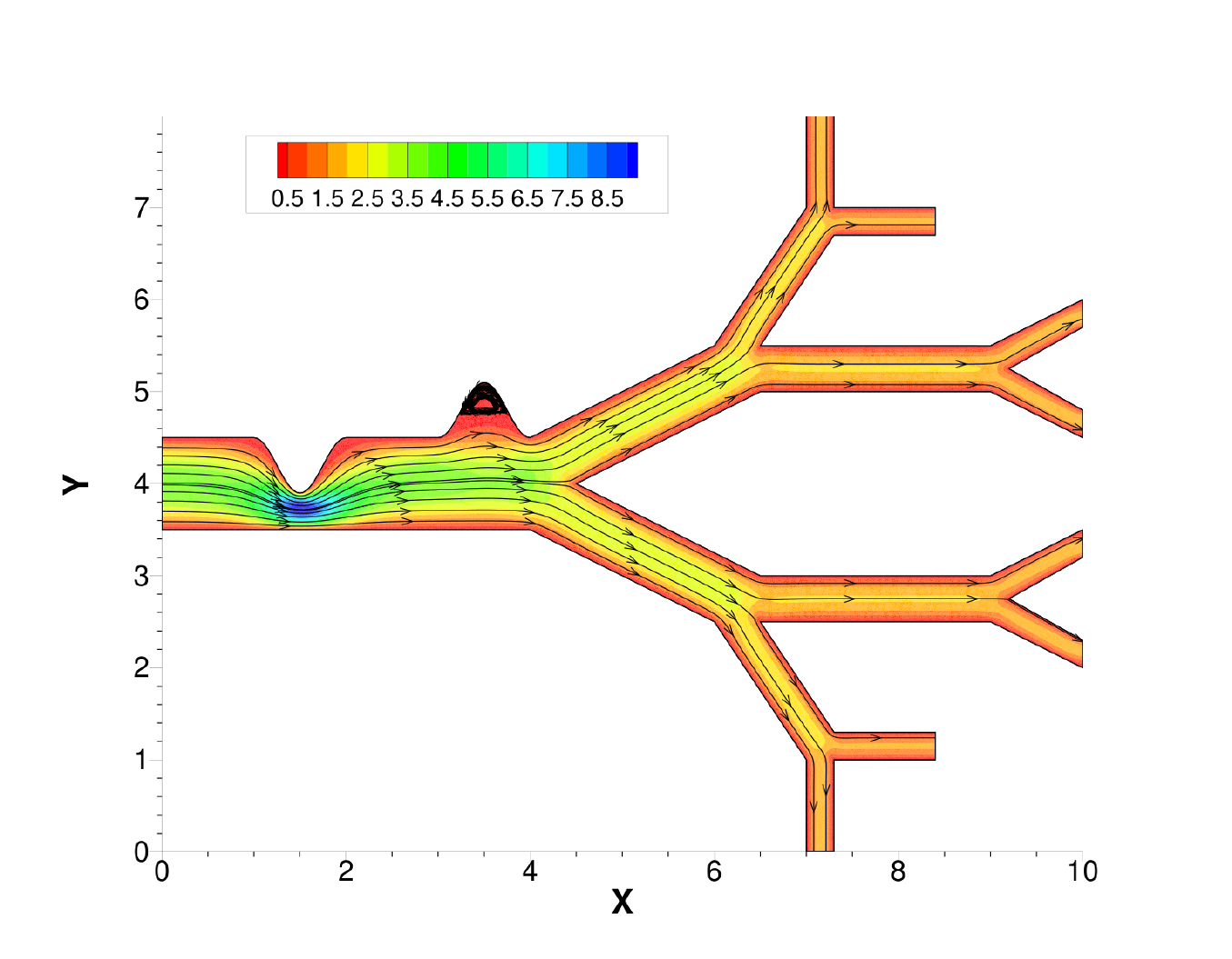}
\includegraphics[width=65mm,height=42mm]{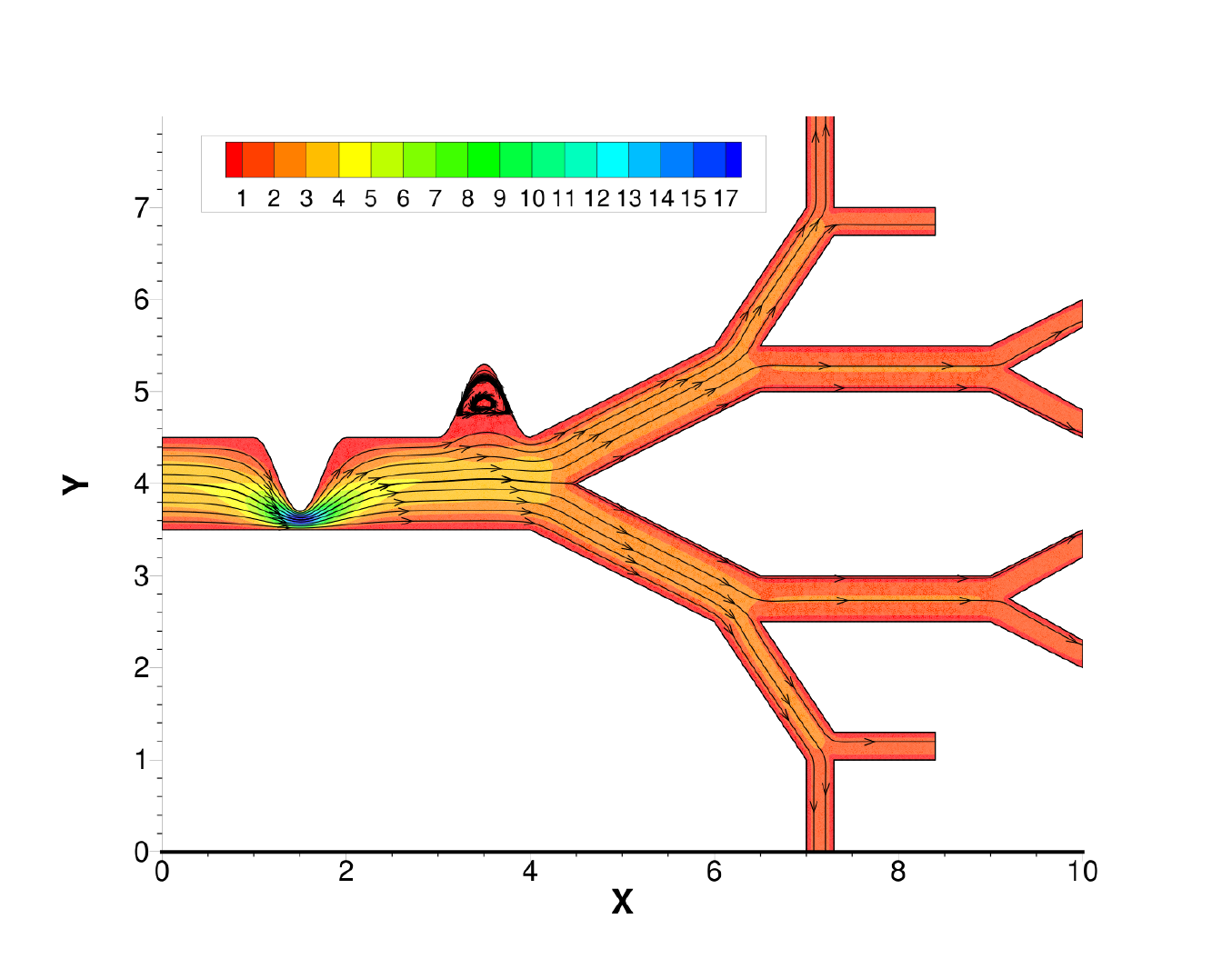}
\includegraphics[width=65mm,height=42mm]{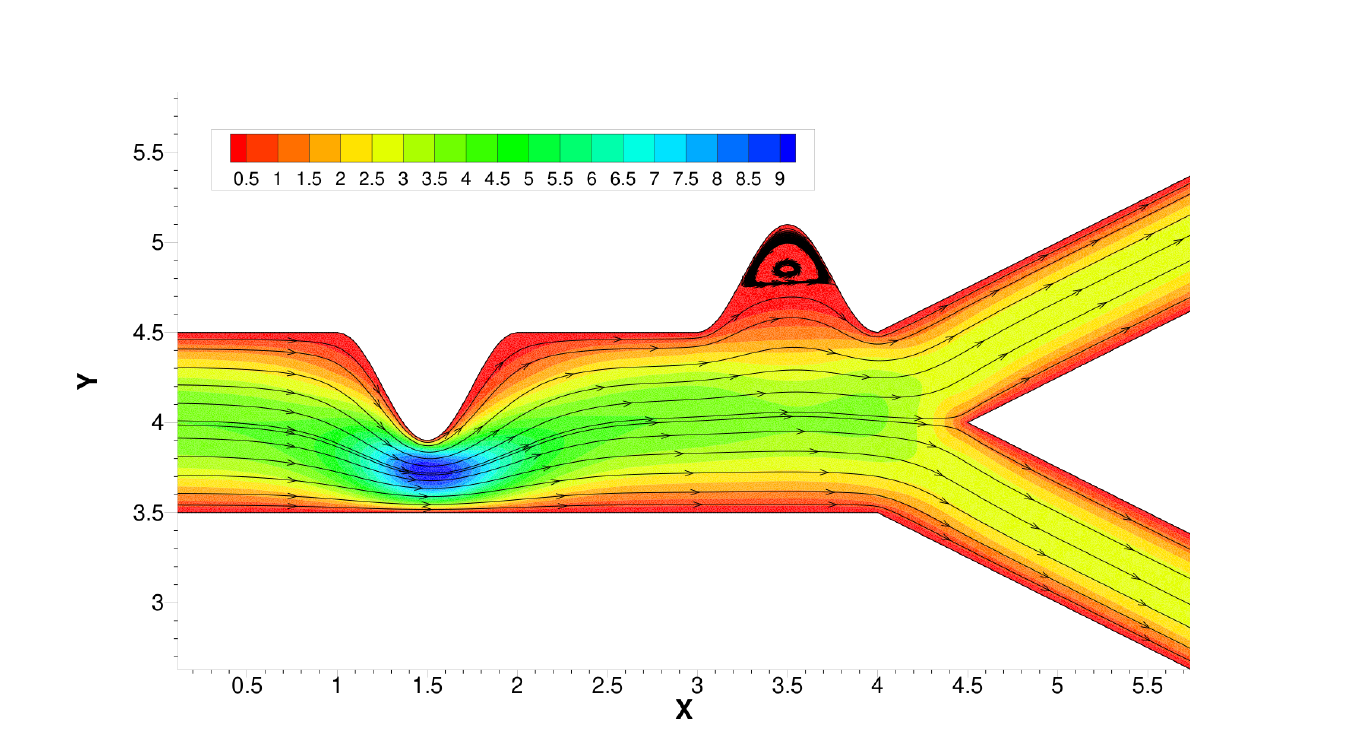}
\includegraphics[width=65mm,height=42mm]{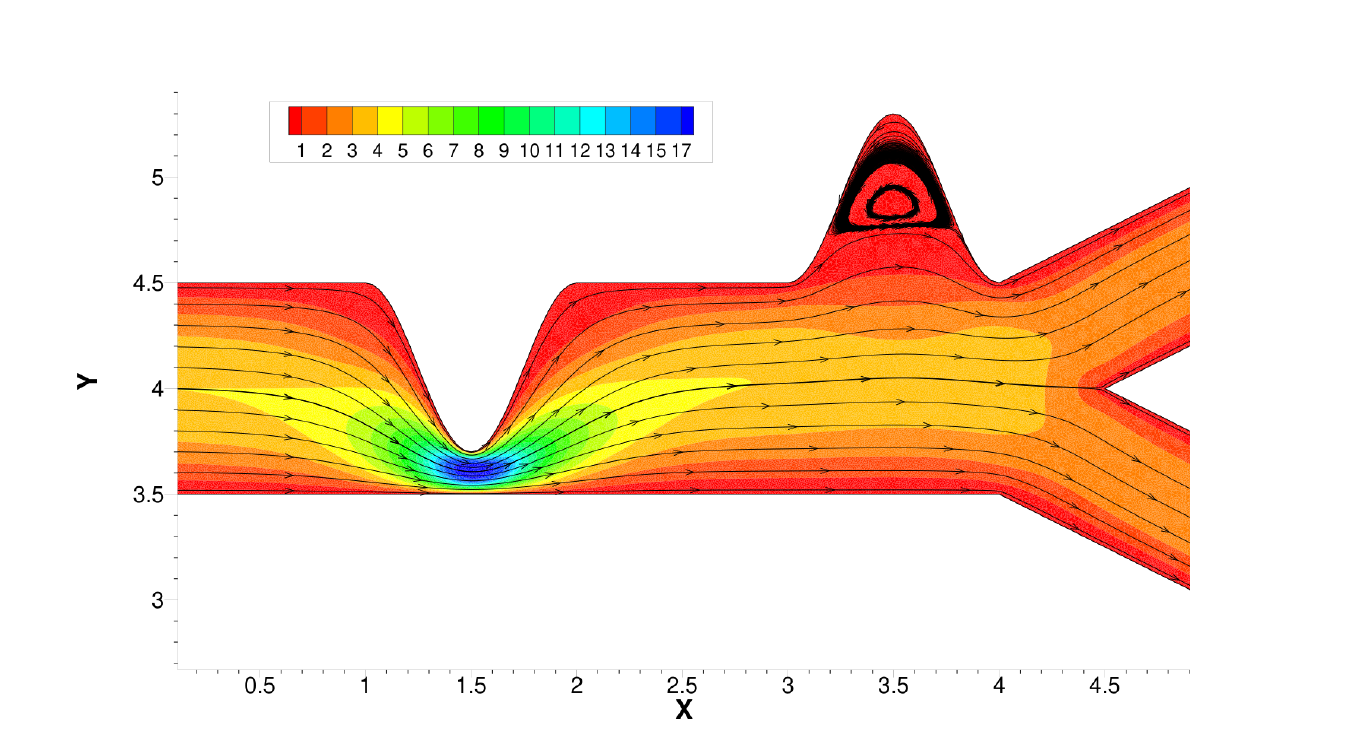}\vspace{-3ex}
\caption{Illustration of the velocity streamlines in the
	artery with upper stenosis and an aneurysm.
	Top left: Advanced stenosis and aneurysm.
	Top right: Severe stenosis and aneurysm.}
\label{fig83}
\end{figure}

\begin{figure}[H]
\centering
\includegraphics[width=65mm,height=42mm]{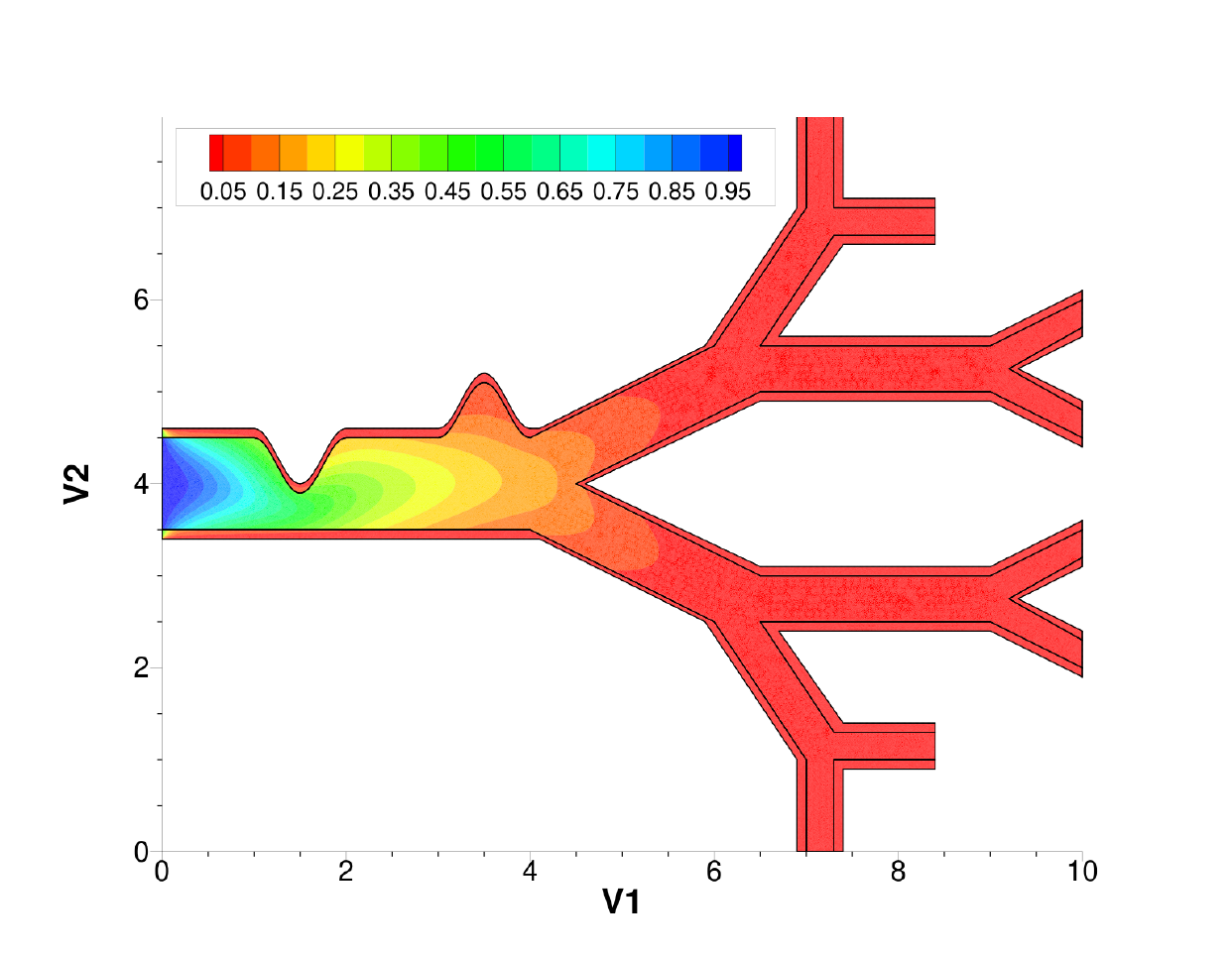}
\includegraphics[width=65mm,height=42mm]{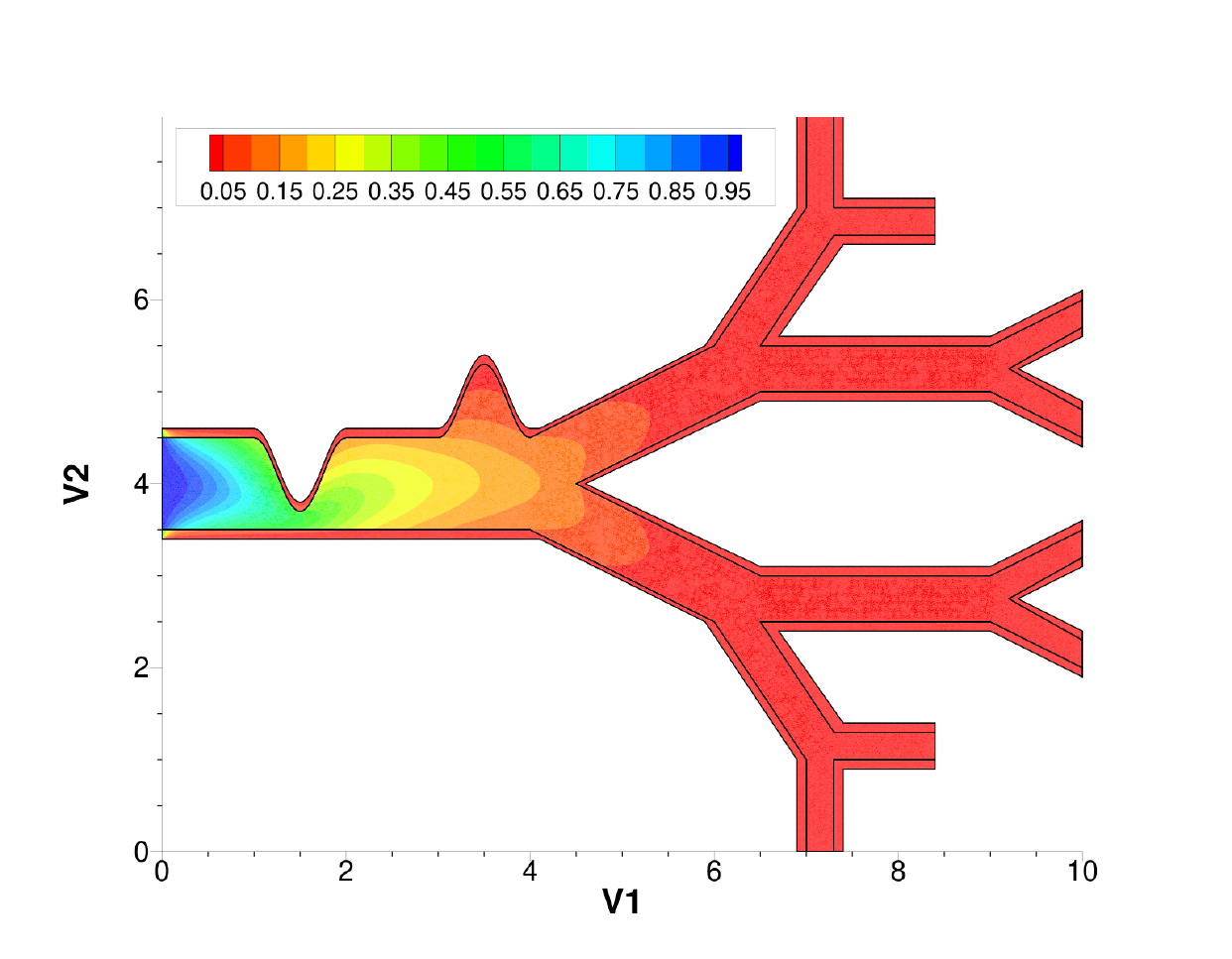}
\includegraphics[width=65mm,height=42mm]{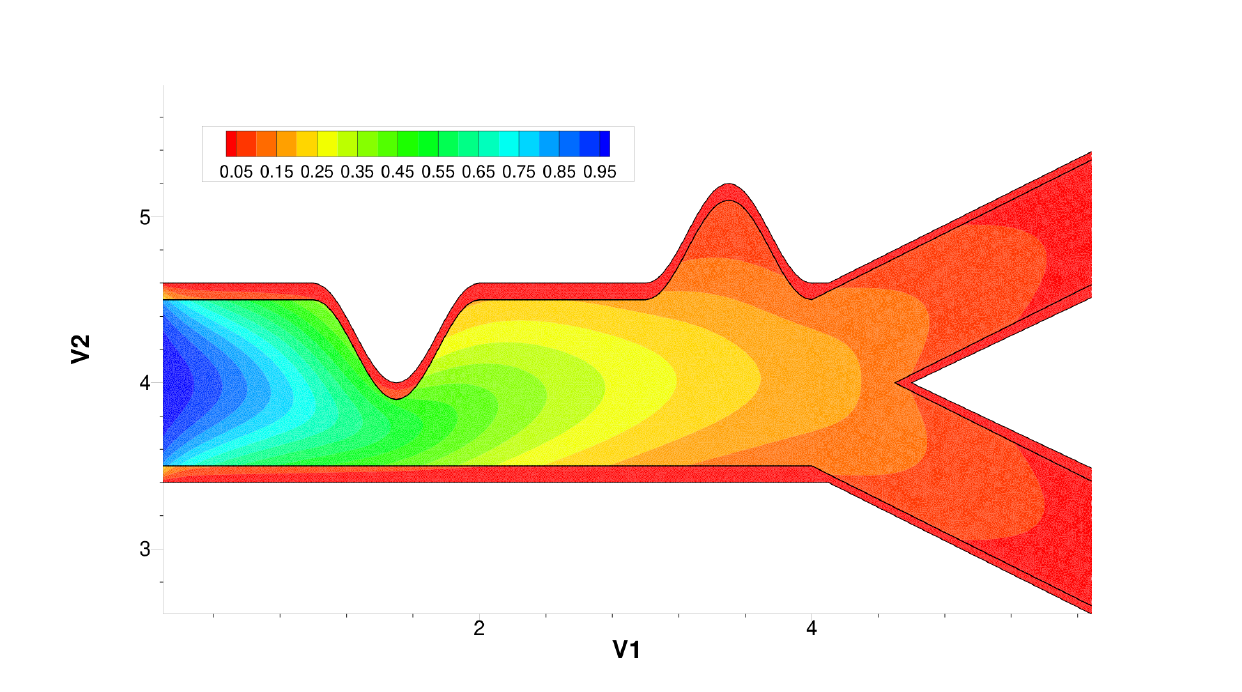}
\includegraphics[width=65mm,height=42mm]{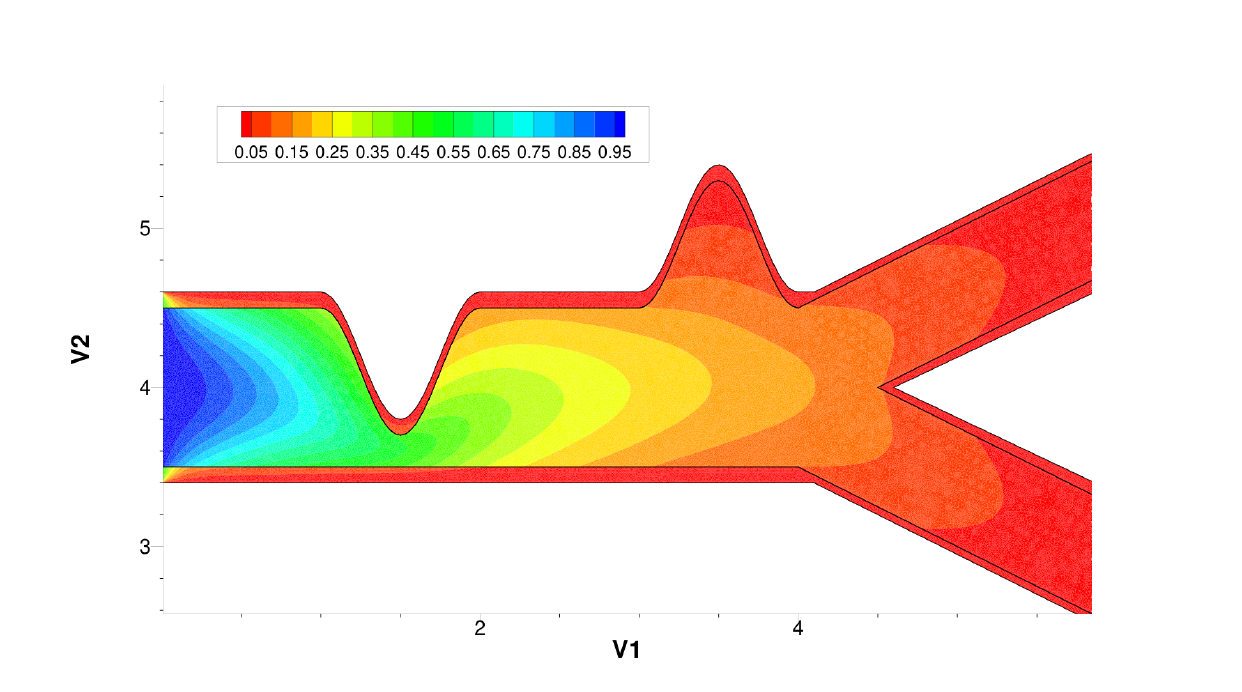}\vspace{-3ex}
\caption{The impact of solute concentration on the artery
	with upper stenosis and an aneurysm.
	Top left: Advanced stenosis and aneurysm.
	Top right: Severe stenosis and aneurysm.}
\label{fig84}
\end{figure}

\begin{figure}[H]
\centering
\includegraphics[width=65mm,height=42mm]{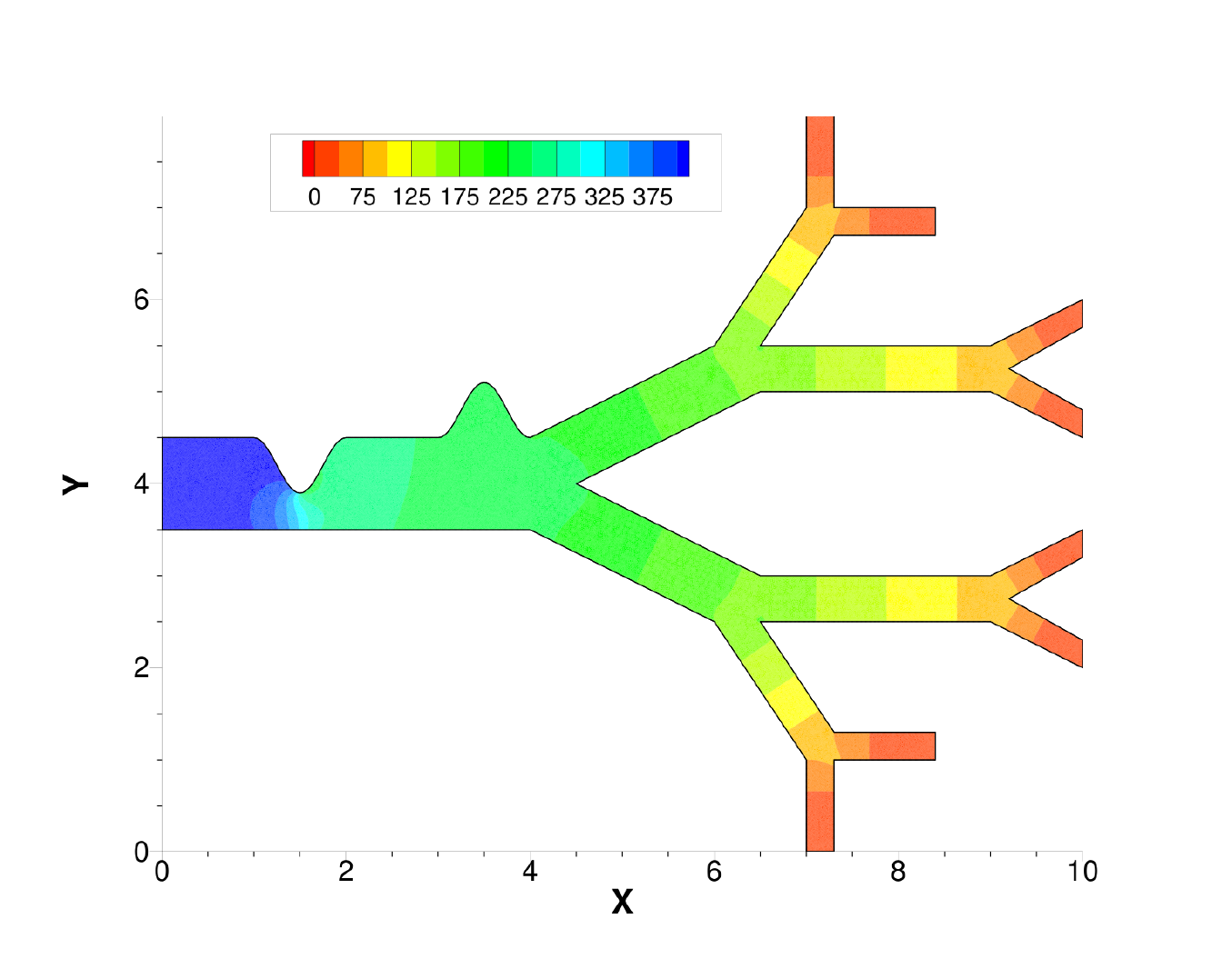}
\includegraphics[width=65mm,height=42mm]{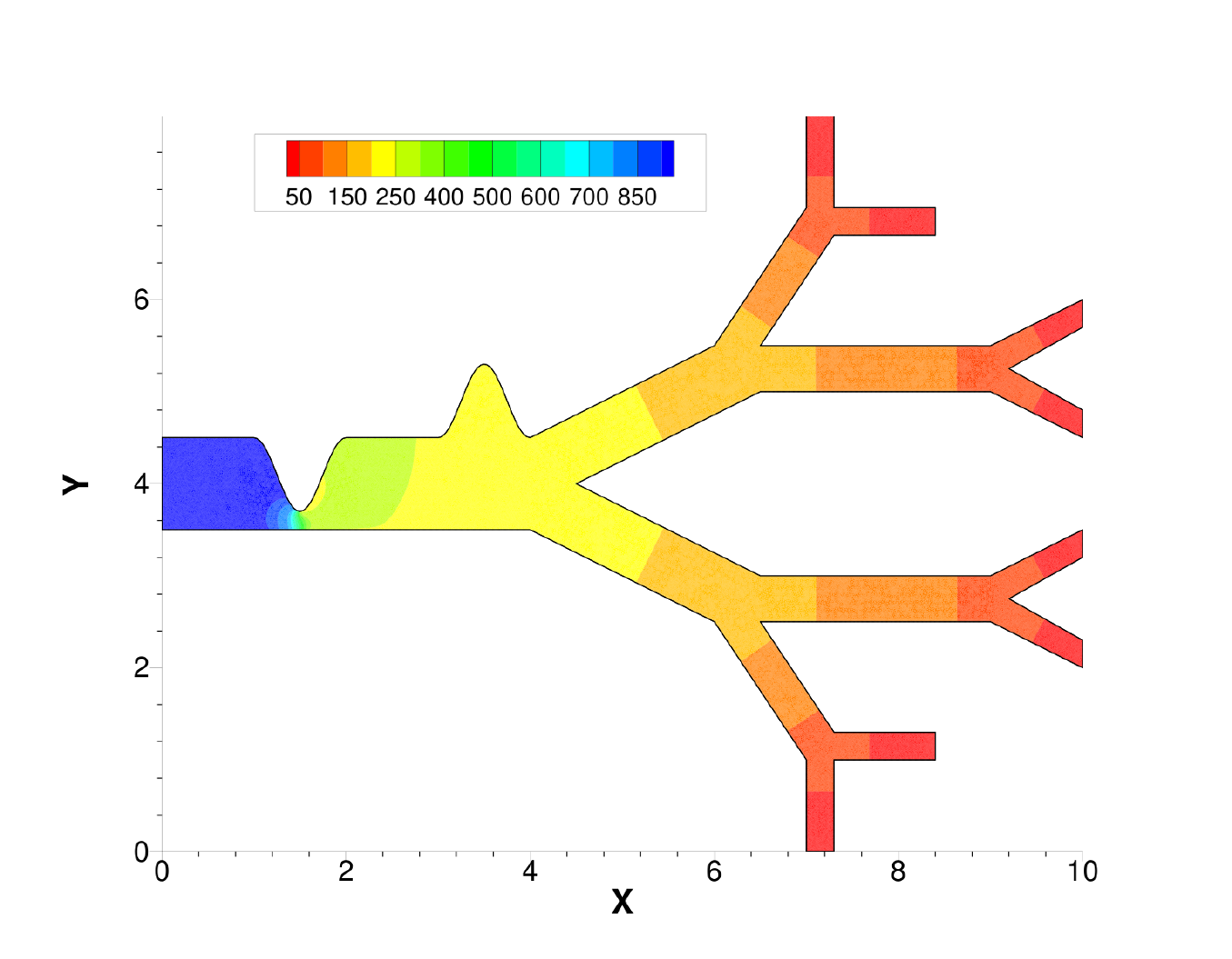}
\includegraphics[width=65mm,height=42mm]{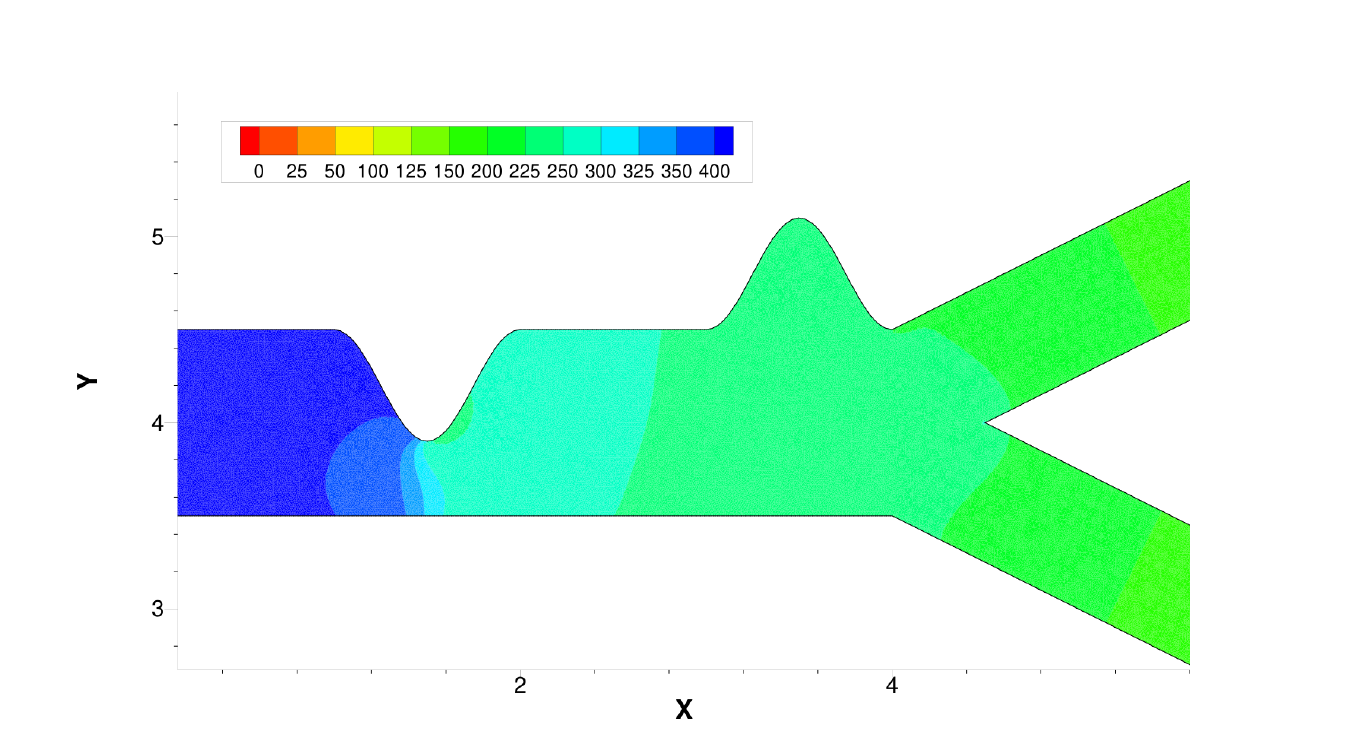}
\includegraphics[width=65mm,height=42mm]{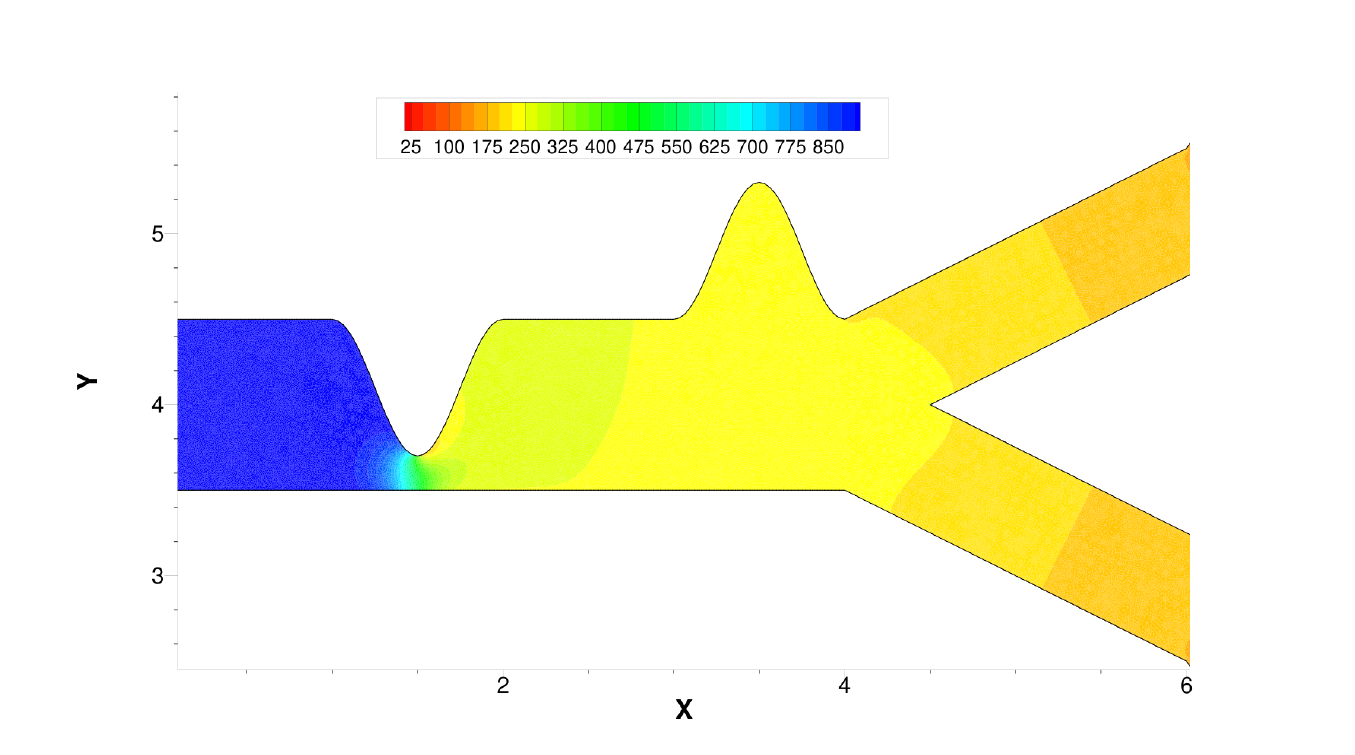}\vspace{-3ex}
\caption{The effect of the pressure contour on the artery
	with upper stenosis and an aneurysm.
	Top left: Advanced stenosis and aneurysm.
	Top right: Severe stenosis and aneurysm.}
\label{fig85}
\end{figure}

Figures~\ref{fig83}, \ref{fig84}, and \ref{fig85}
illustrate the influence of the gradual increase in
the sizes of the upper stenosis and aneurysm in the
large artery on the flow speed, solute concentration,
and pressure contour, respectively. Figure~\ref{fig83}
shows that the development of arteriosclerosis has a
significant effect on the streamlines and flow speed.
It is clear that the flow pattern is irregular and that
the increasing inflow rate produces a giant vortex
in the aneurysm because of severe and advanced
arteriosclerosis. As a result, the larger the stenosis
and aneurysm, the greater the obstruction to blood
flow in the bifurcated artery. The absorption of solute
concentration also demonstrates an irregular pattern
for a larger fatty plug. On the other hand, the pressure
distribution increases dramatically because of the more
extensive stenosis and aneurysm. Consequently, the
distributions of solute absorption and pressure exhibit
irregular contours at a higher inflow rate.



\begin{figure}[H]
\centering
\includegraphics[width=65mm,height=42mm]{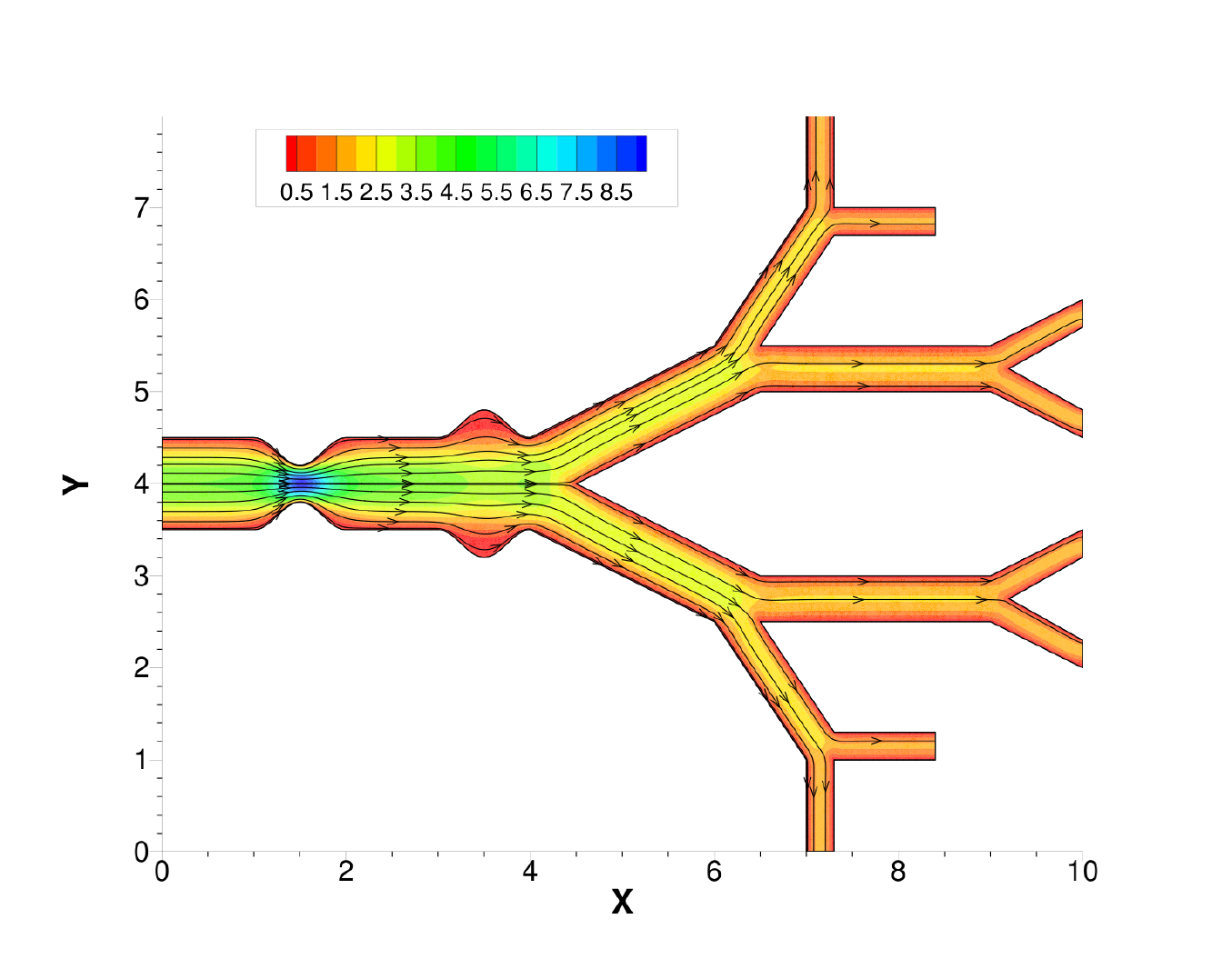}
\includegraphics[width=65mm,height=42mm]{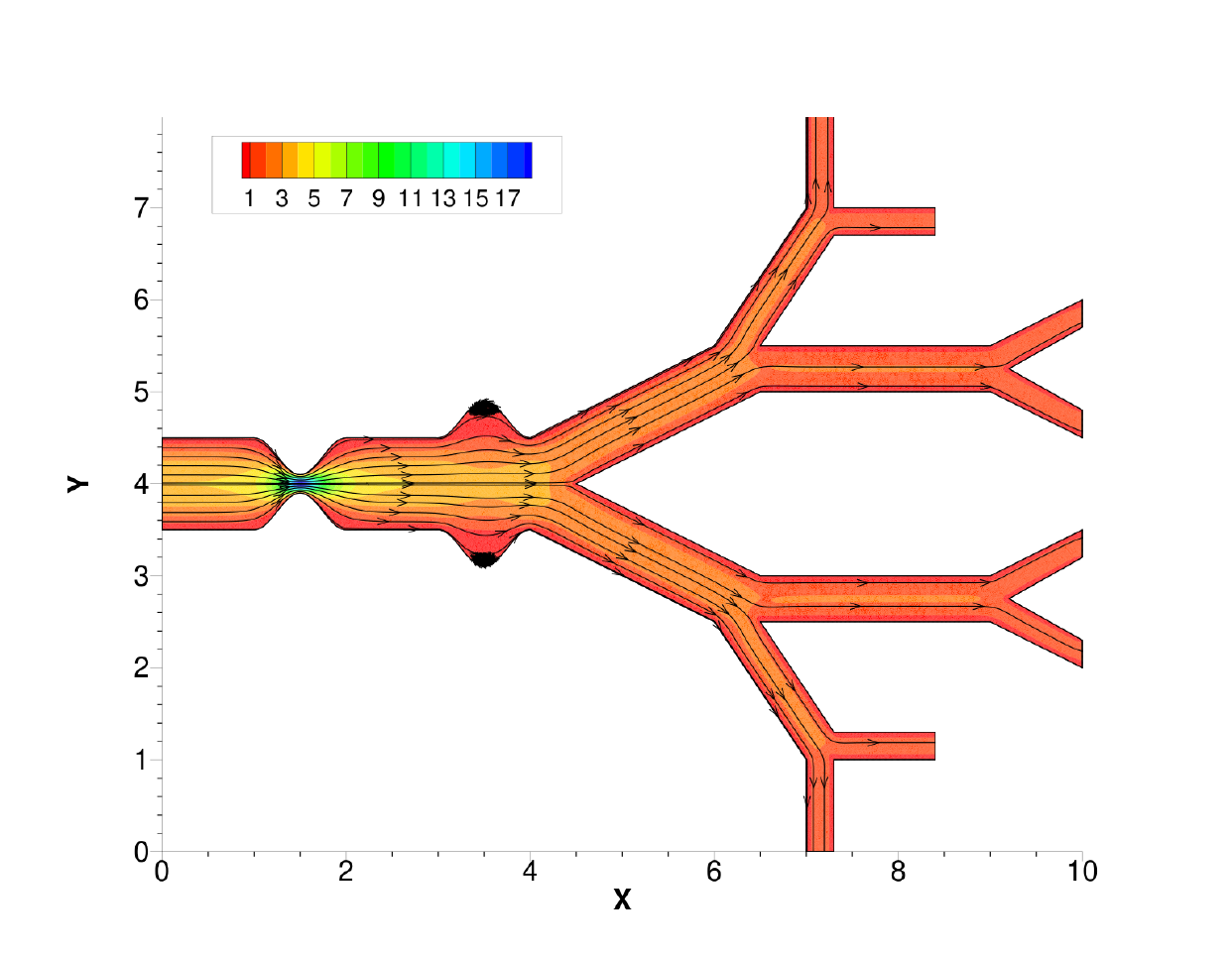}
\includegraphics[width=65mm,height=42mm]{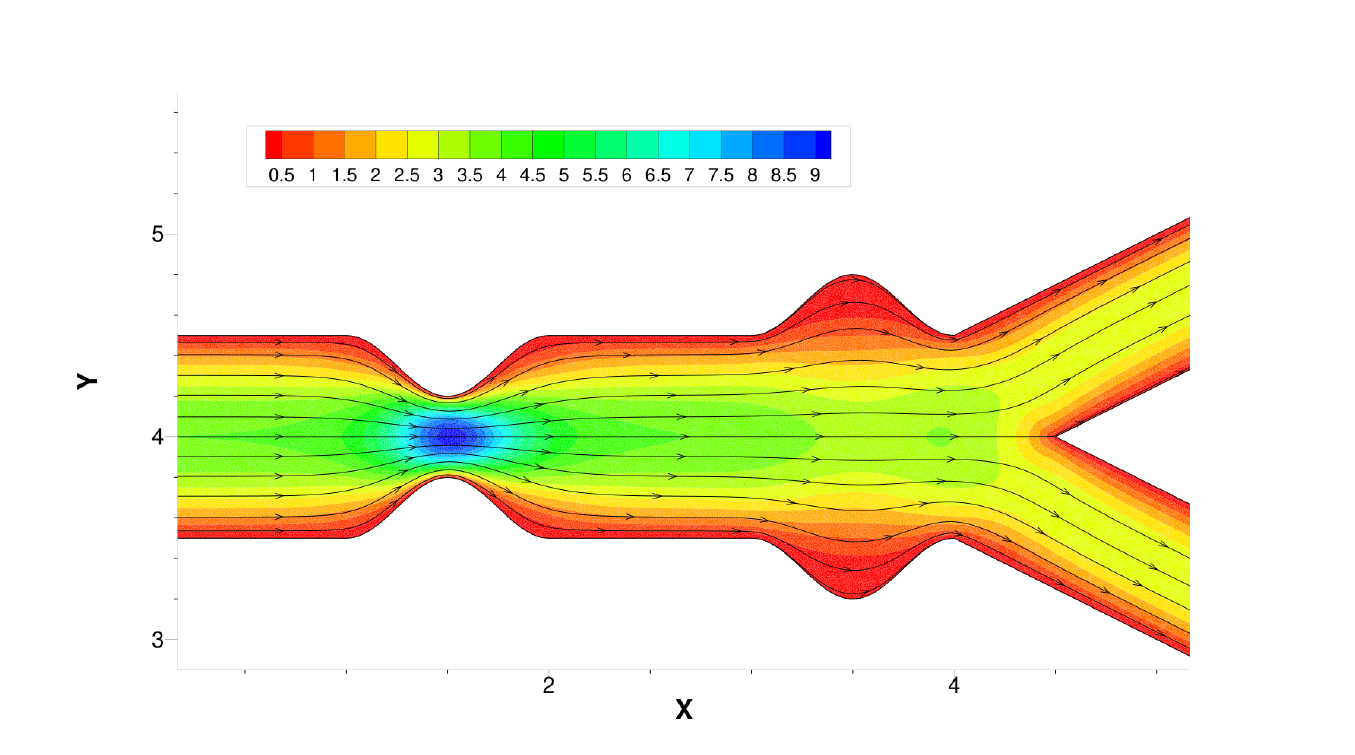}
\includegraphics[width=65mm,height=42mm]{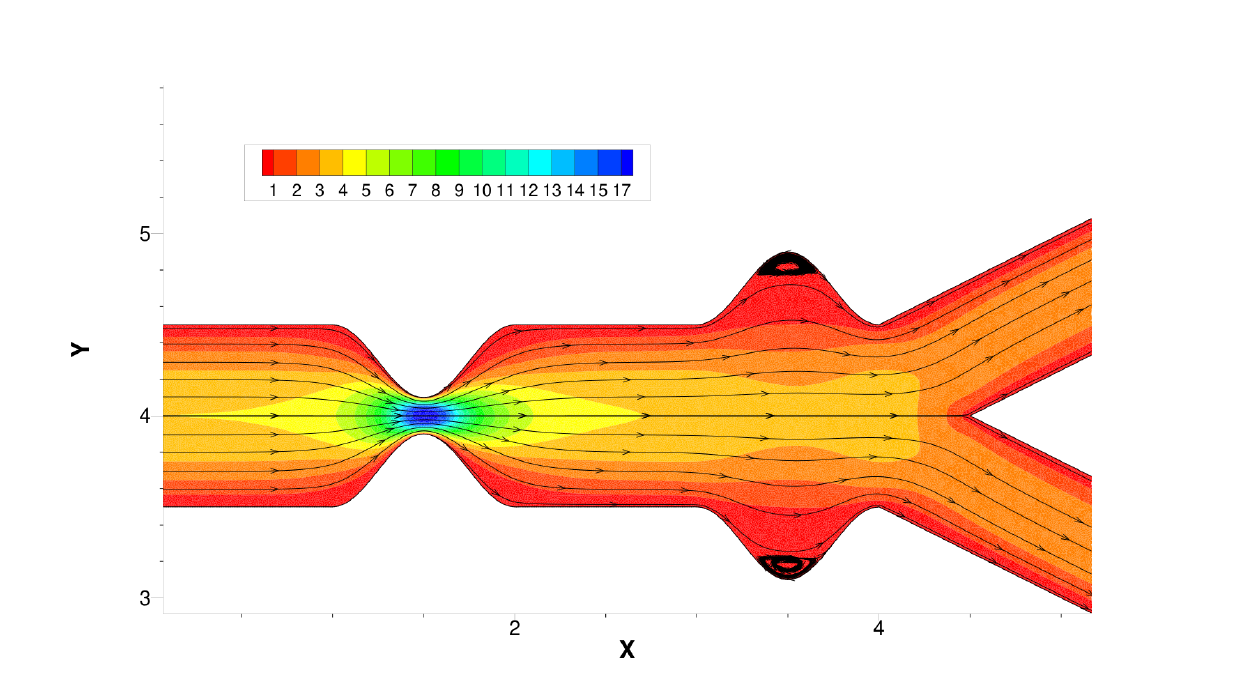}\vspace{-3ex}
\caption{Illustration of the velocity streamlines in the
	artery with upper and lower stenoses and an aneurysm.
	Top left: Advanced stenosis and aneurysm.
	Top right: Severe stenosis and aneurysm.}
\label{fig89}
\end{figure}

\begin{figure}[H]
\centering
\includegraphics[width=65mm,height=42mm]{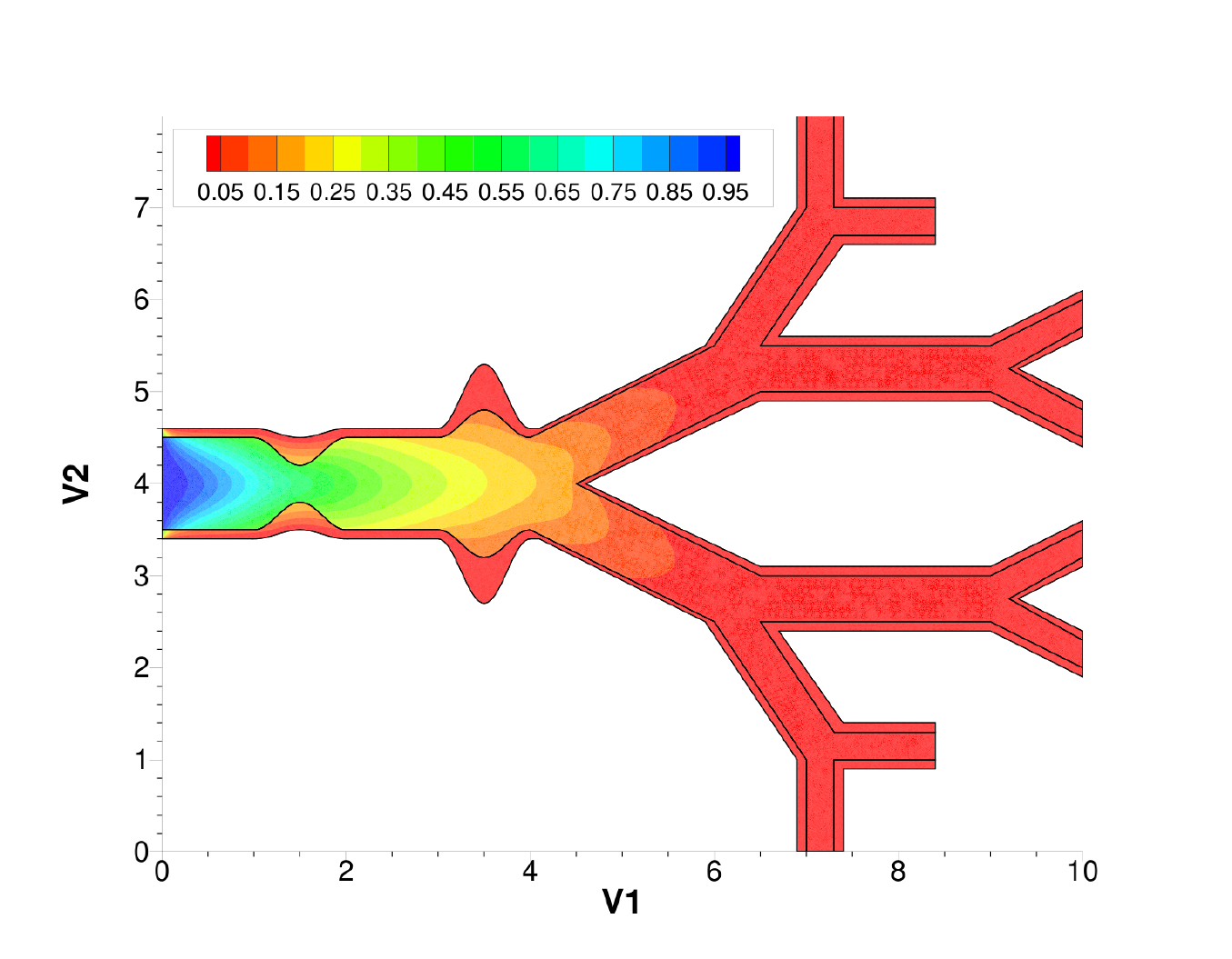}
\includegraphics[width=65mm,height=42mm]{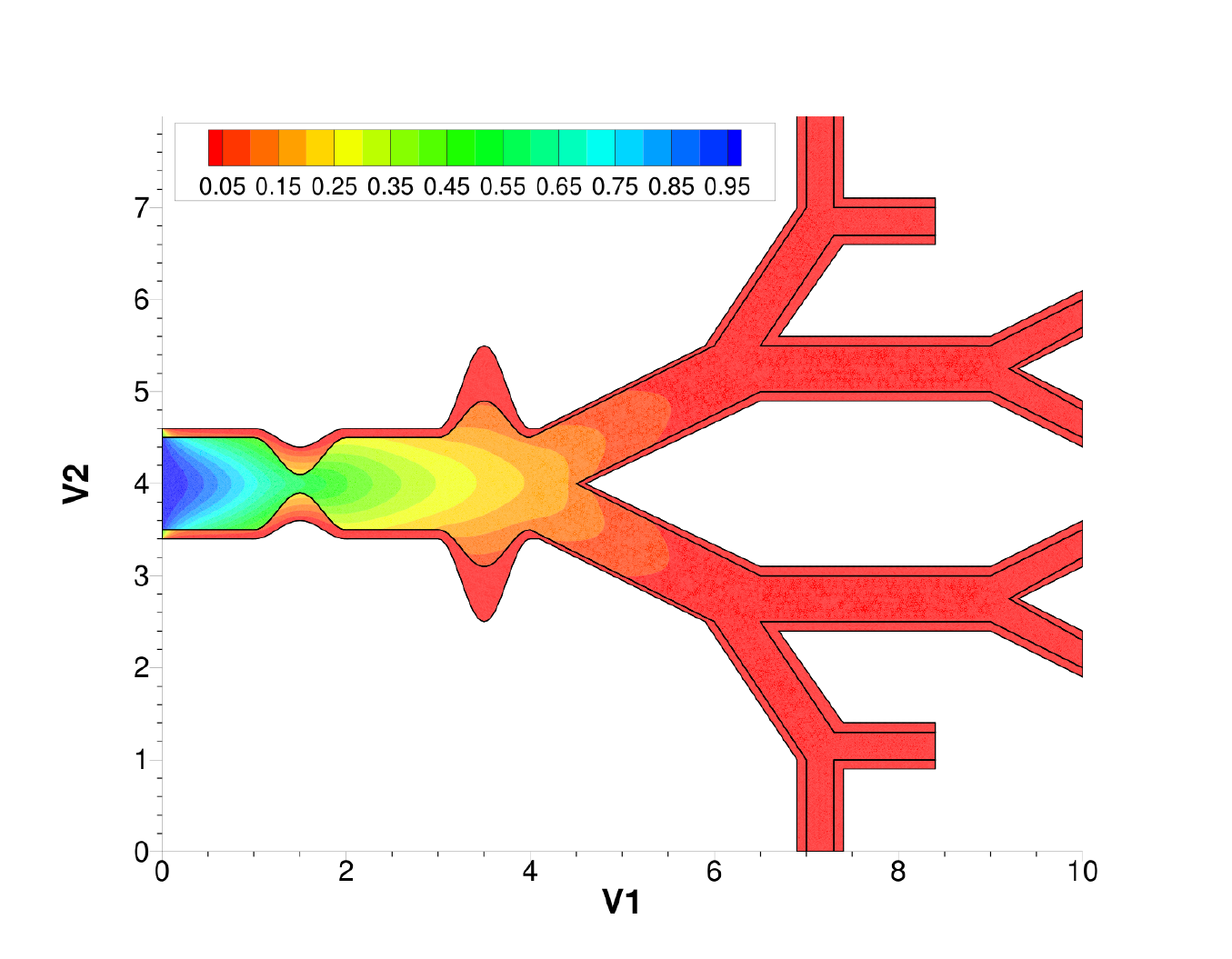}
\includegraphics[width=65mm,height=42mm]{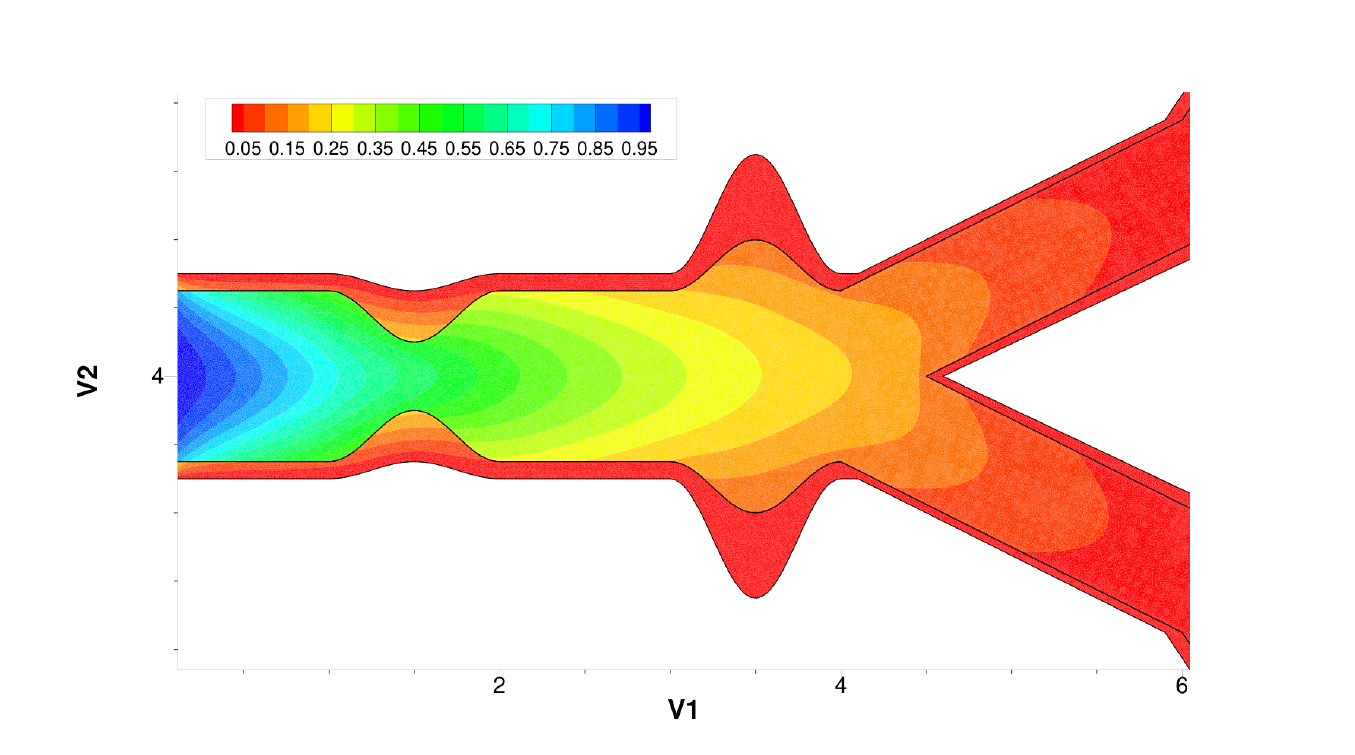}
\includegraphics[width=65mm,height=42mm]{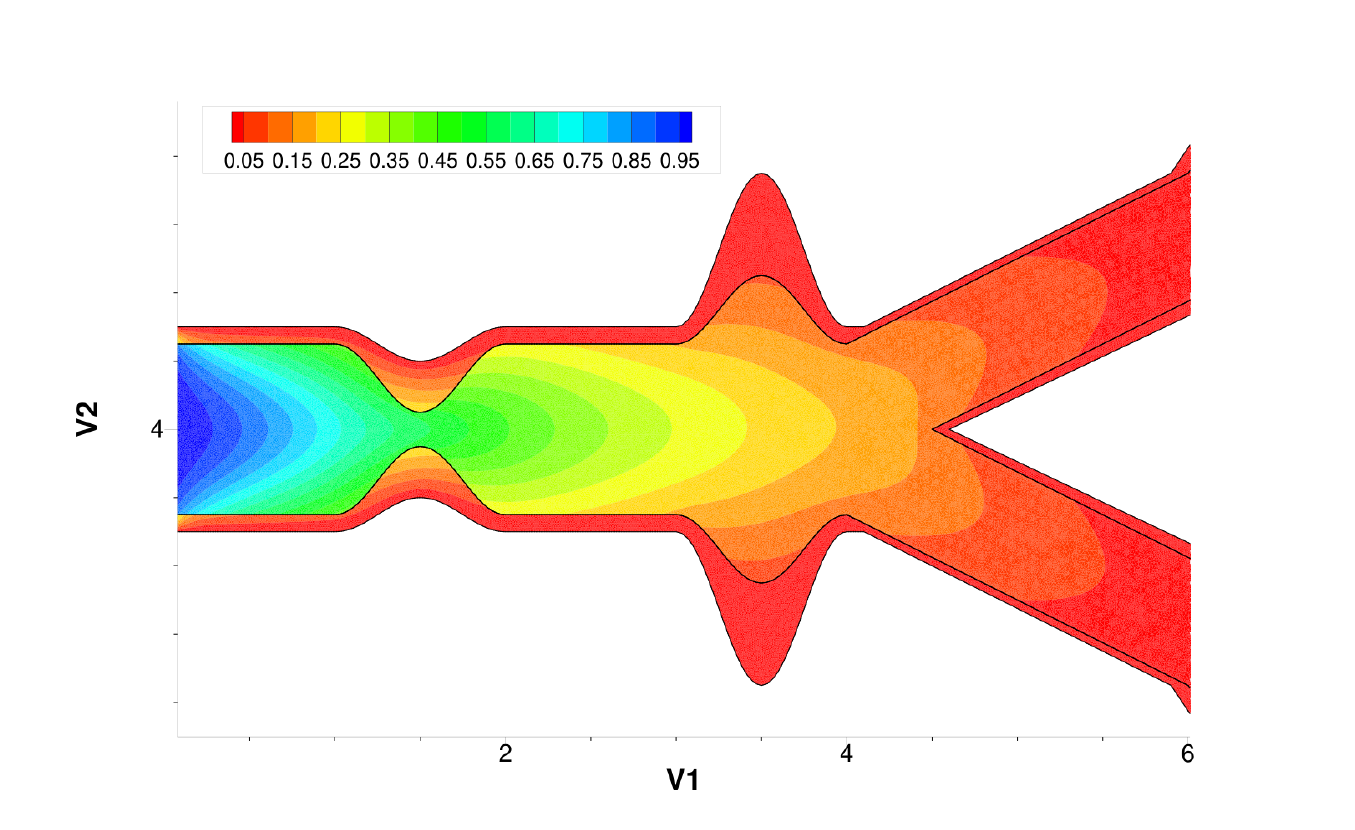}\vspace{-3ex}
\caption{The impact of solute concentration on the artery
	with upper and lower stenoses and an aneurysm.
	Top left: Advanced stenosis and aneurysm.
	Top right: Severe stenosis and aneurysm.}
\label{fig90}
\end{figure}

\begin{figure}[H]
\centering
\includegraphics[width=65mm,height=42mm]{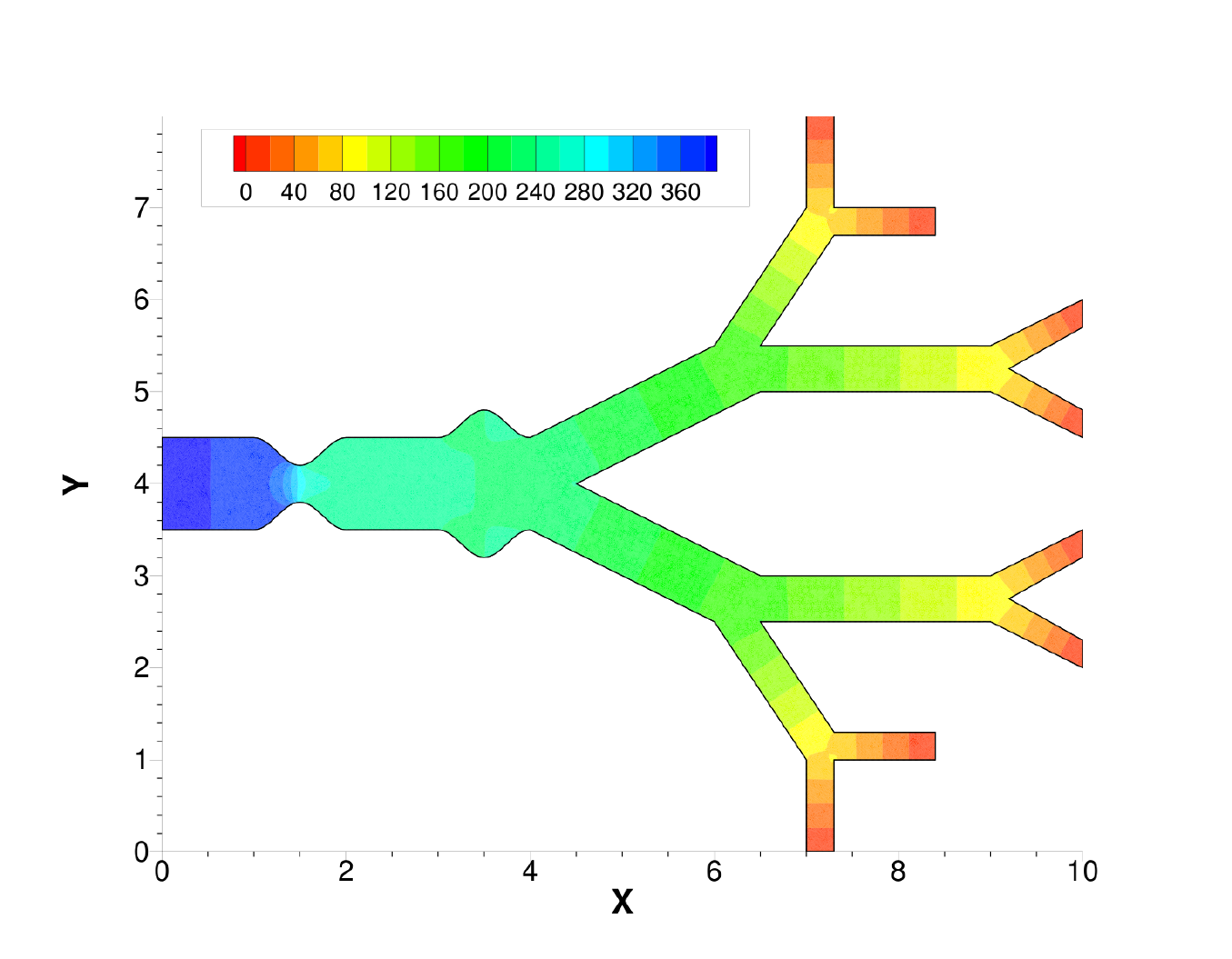}
\includegraphics[width=65mm,height=42mm]{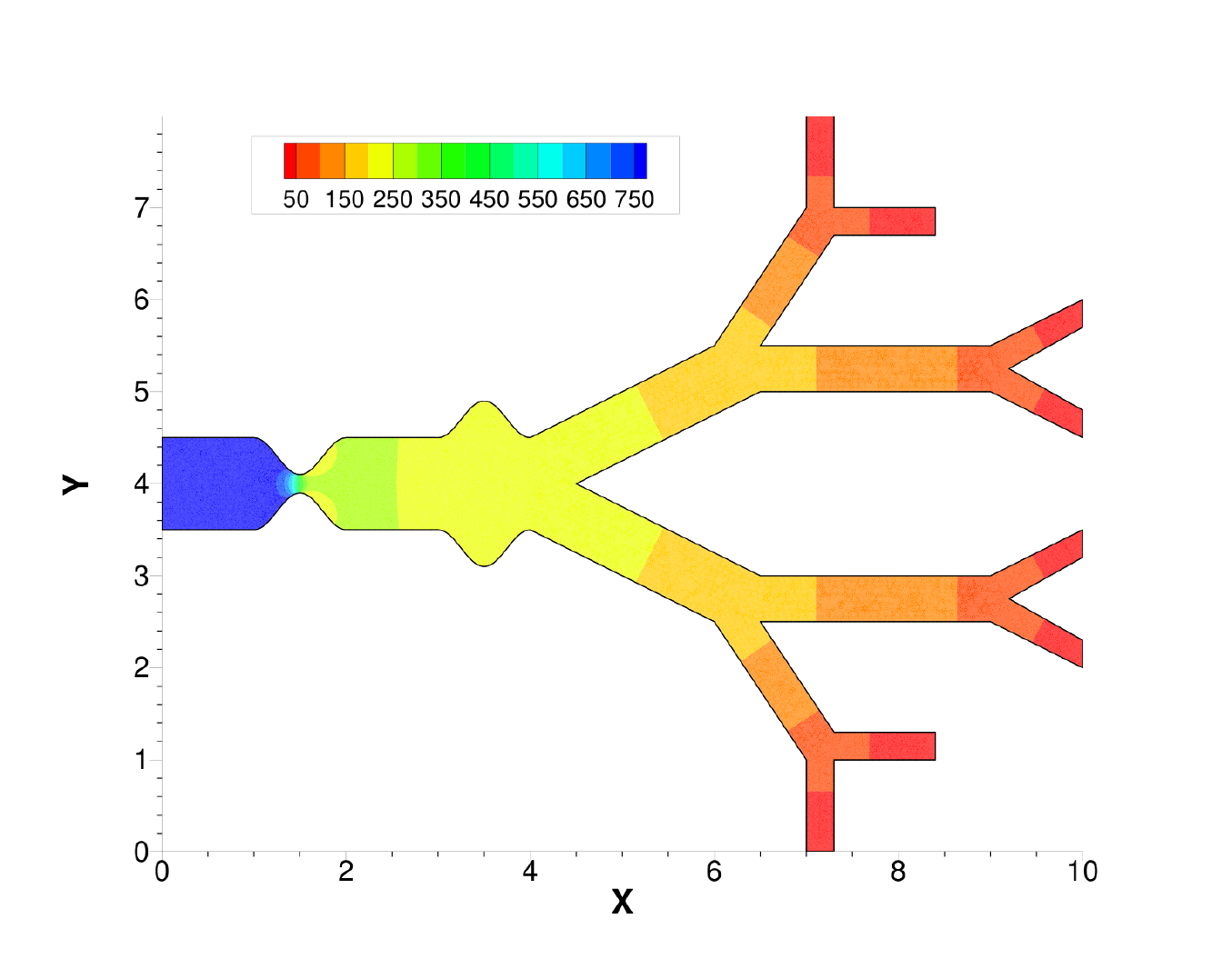}
\includegraphics[width=65mm,height=42mm]{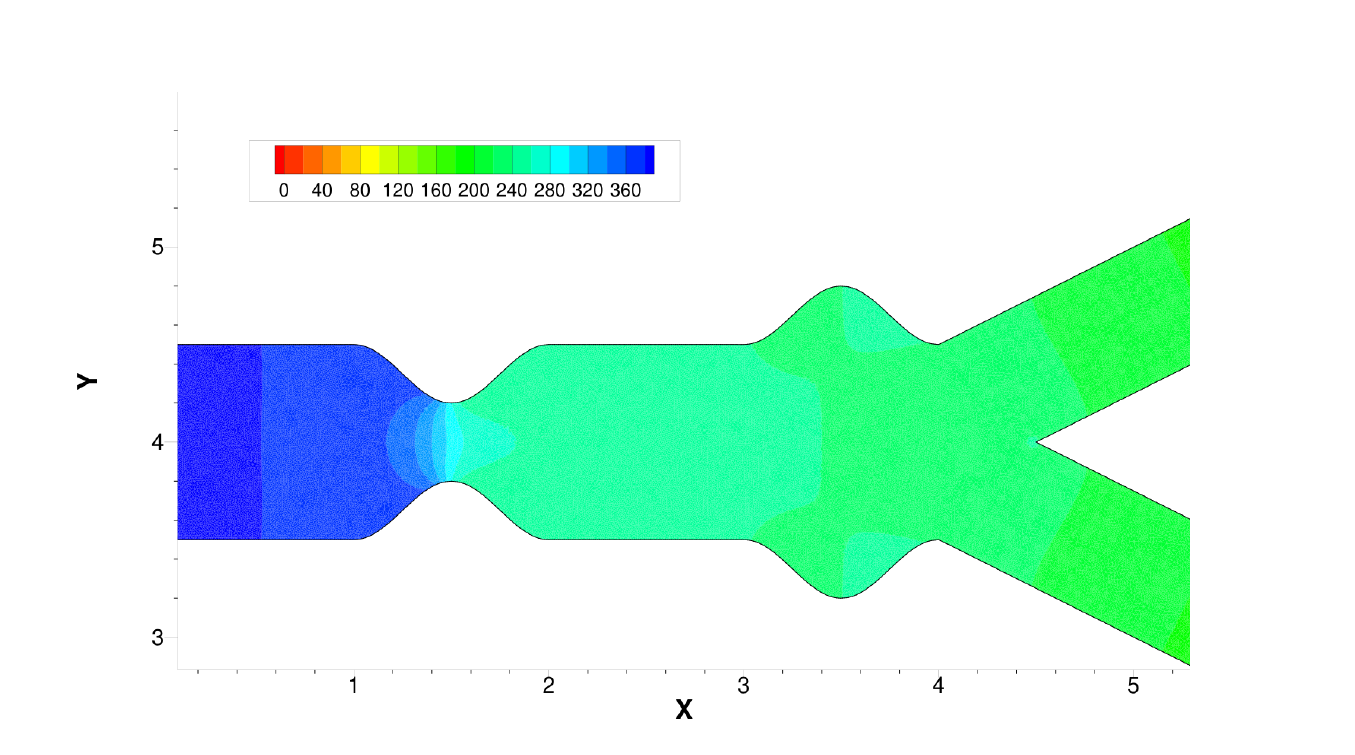}
\includegraphics[width=65mm,height=42mm]{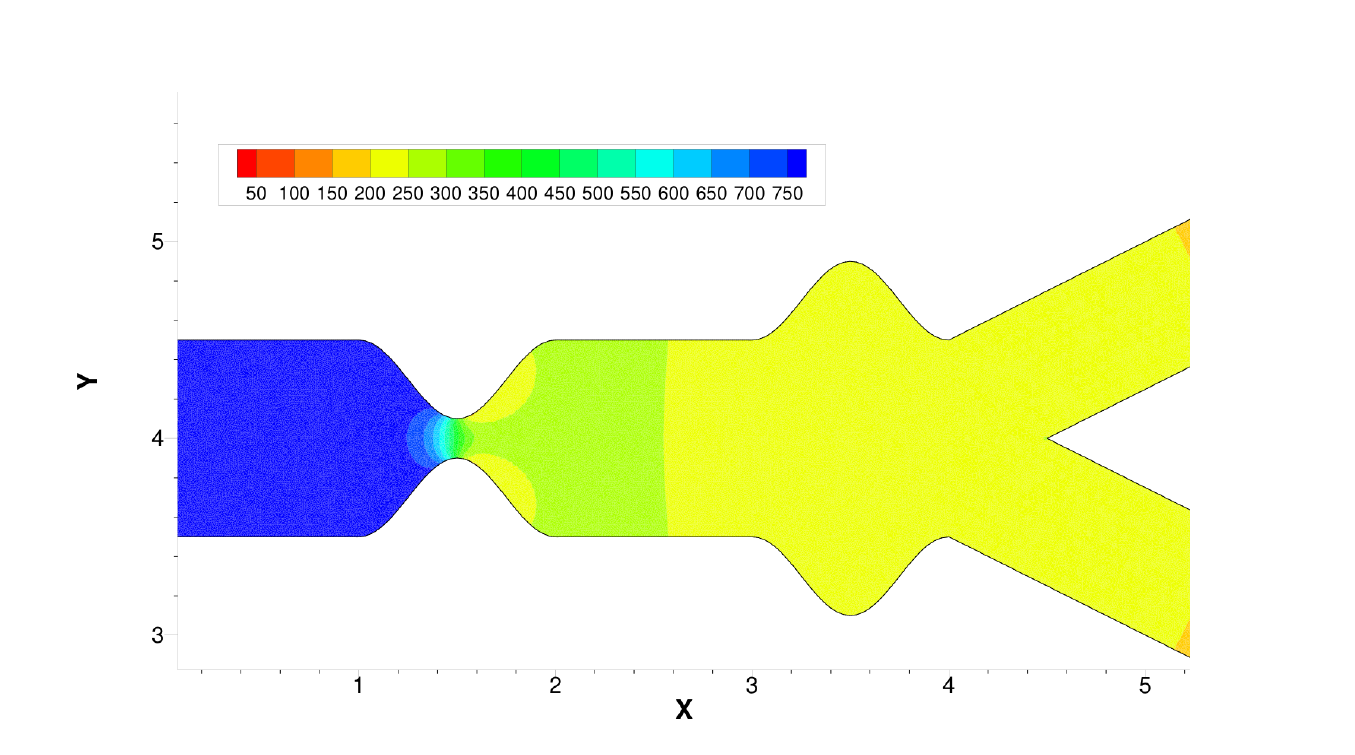}\vspace{-3ex}
\caption{The effect of the pressure contour on the artery
	with upper and lower stenoses and an aneurysm.
	Top left: Advanced stenosis and aneurysm.
	Top right: Severe stenosis and aneurysm.}
\label{fig91}
\end{figure}

Figures~\ref{fig89}, \ref{fig90}, and \ref{fig91}
demonstrate the influence of moderate increases in
the sizes of the upper and lower single stenoses and
aneurysms in the large artery on the flow speed,
solute concentration, and pressure contour,
respectively. Figure~\ref{fig89} shows that the
development of arteriosclerosis has a significant
impact on the streamlines and flow speed. It is
evident that the flow pattern is irregular and that
the increasing inflow rate produces a slight vortex
in the aneurysm because of severe and advanced
arteriosclerosis. Therefore, the larger the upper
and lower single stenoses and aneurysms, the greater
the obstruction to blood flow in the bifurcated
artery. The absorption of solute concentration also
shows an irregular pattern for a larger fatty plug.
On the other hand, the pressure distribution escalates
dramatically because of the more extensive stenosis
and aneurysm. As a result, the distributions of
solute absorption and pressure exhibit irregular
contours at a higher inflow rate.

\begin{figure}[H]
\centering
\includegraphics[width=65mm,height=42mm]{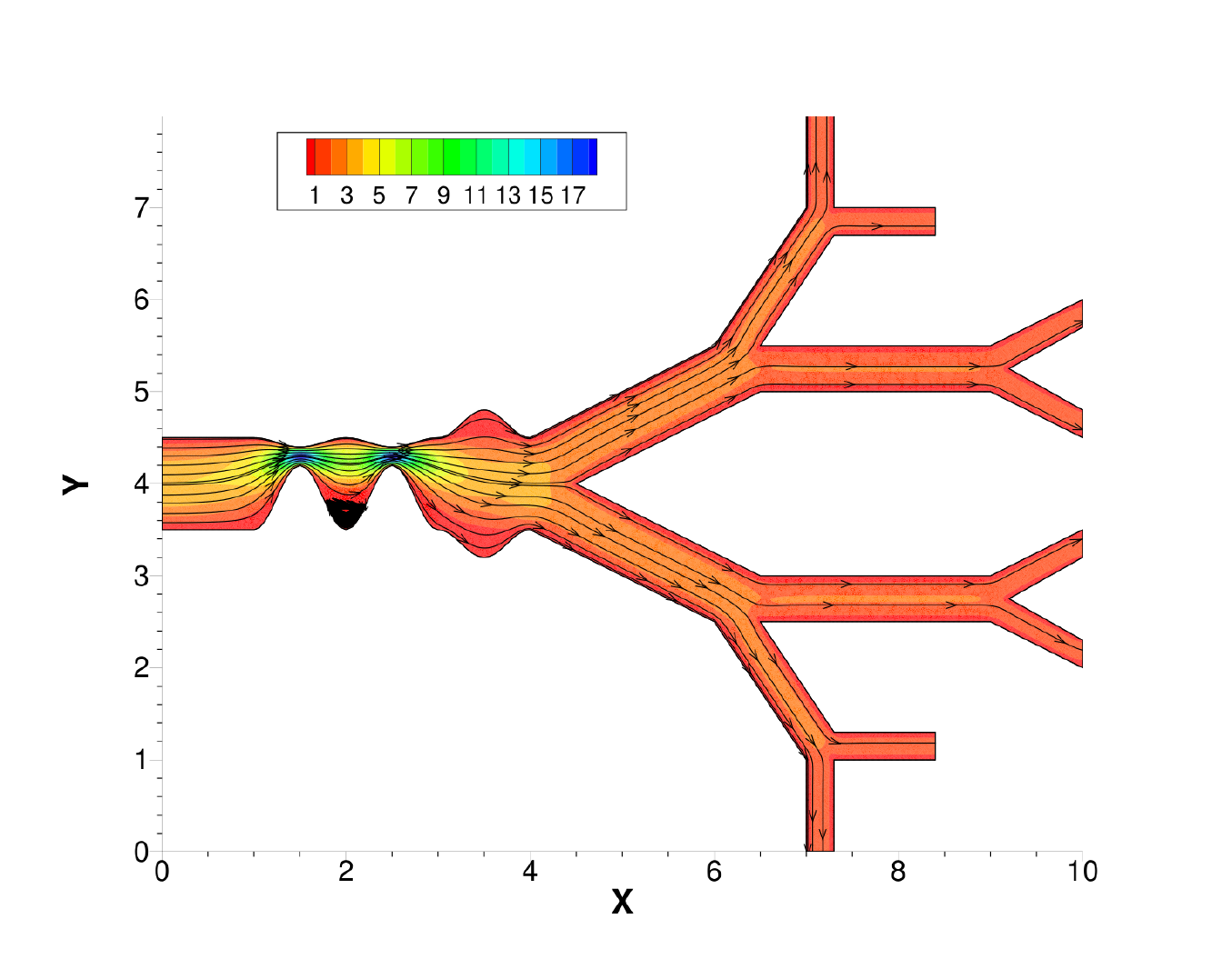}
\includegraphics[width=65mm,height=42mm]{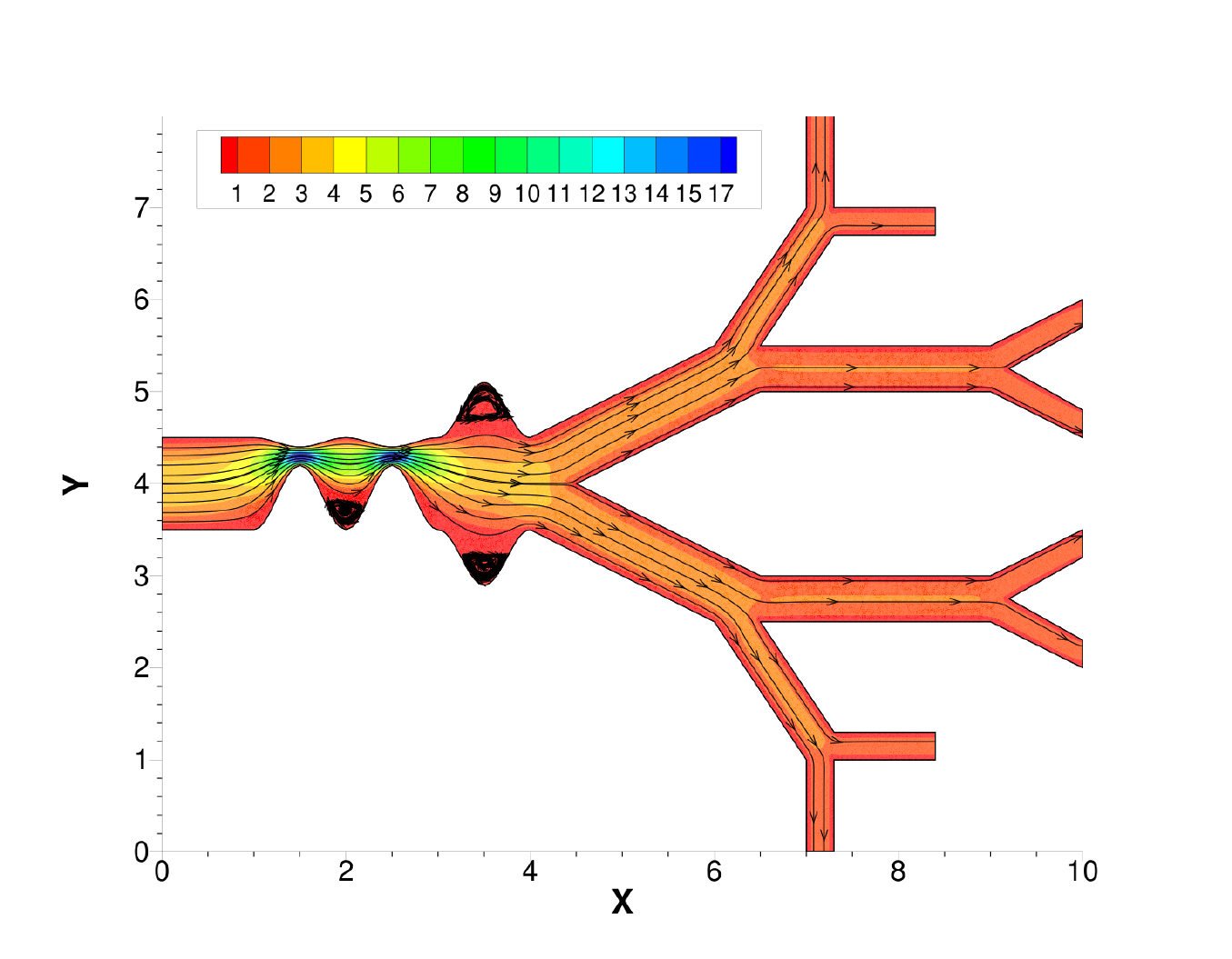}
\includegraphics[width=65mm,height=42mm]{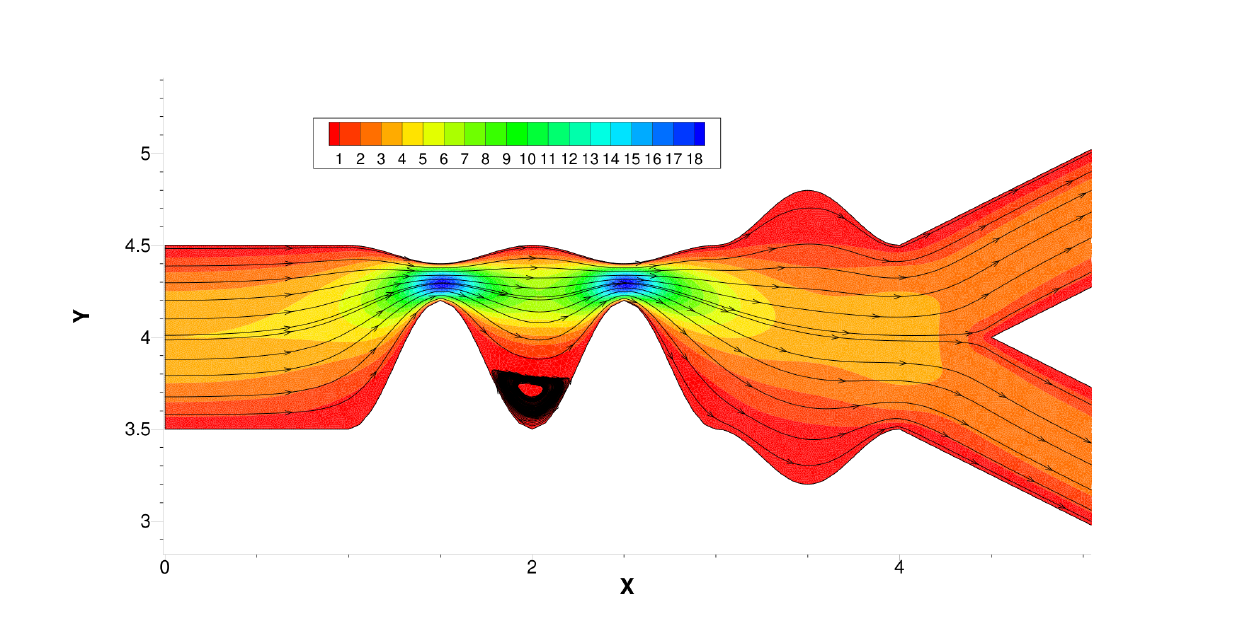}
\includegraphics[width=65mm,height=42mm]{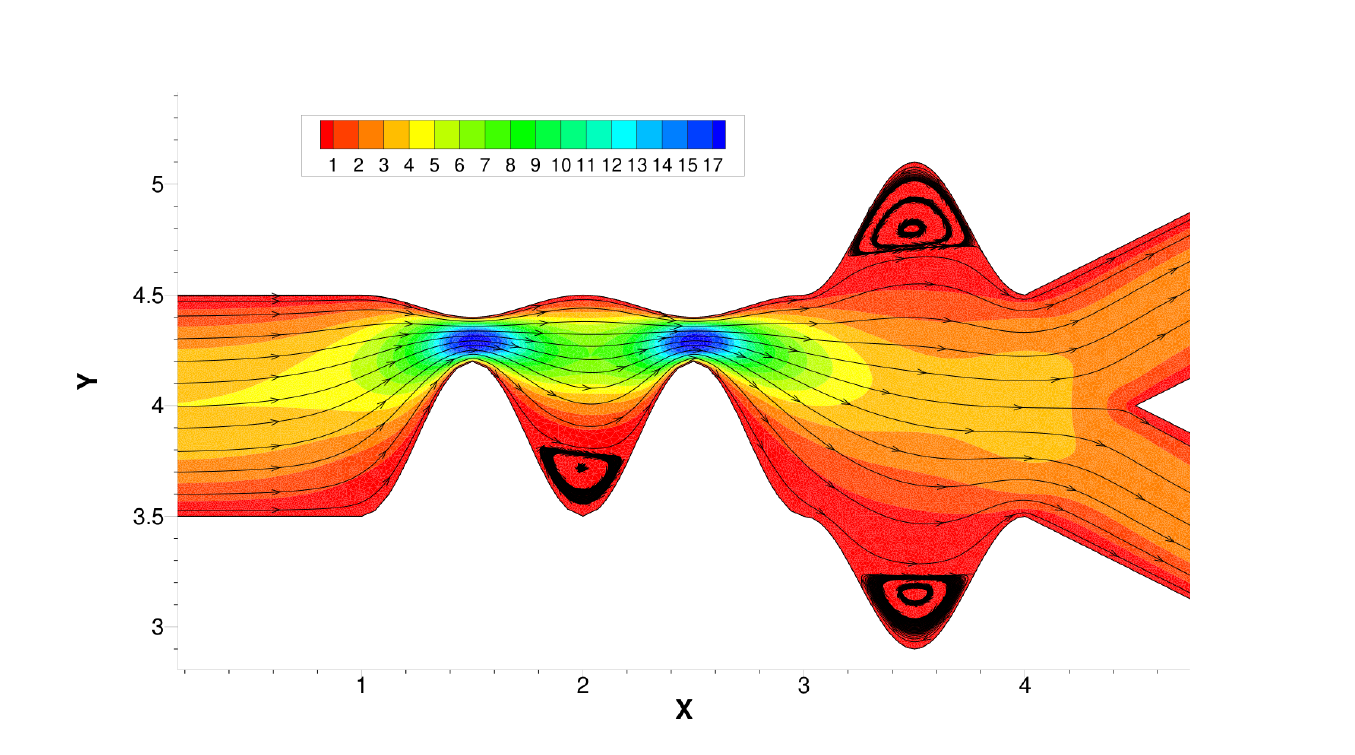}\vspace{-3ex}
\caption{Illustration of the velocity streamlines in the
	artery with two lower stenoses and upper and lower aneurysms.
	Top left: Advanced stenosis and aneurysm.
	Top right: Severe stenosis and aneurysm.}
\label{fig95}
\end{figure}

\begin{figure}[H]
\centering
\includegraphics[width=65mm,height=42mm]{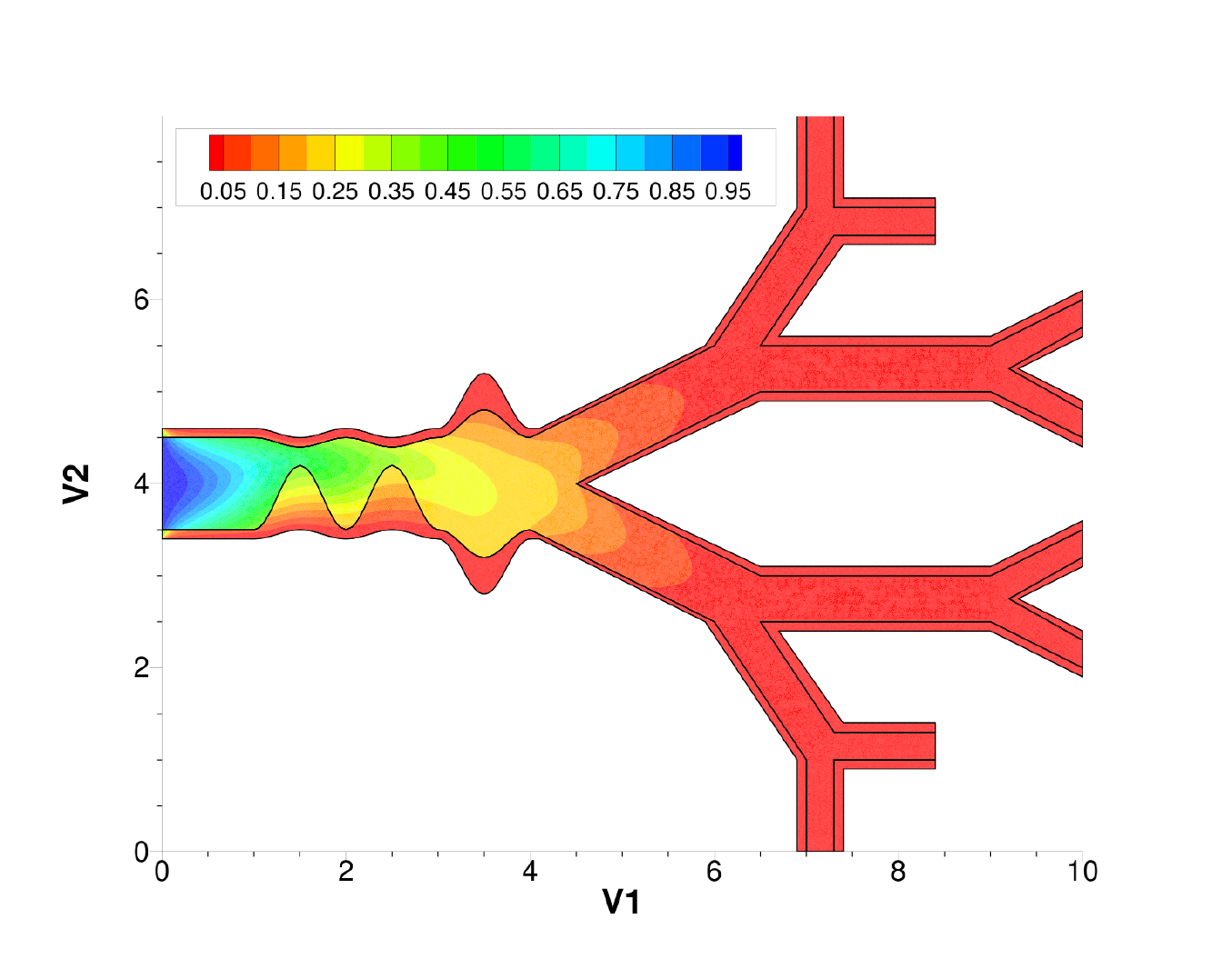}
\includegraphics[width=65mm,height=42mm]{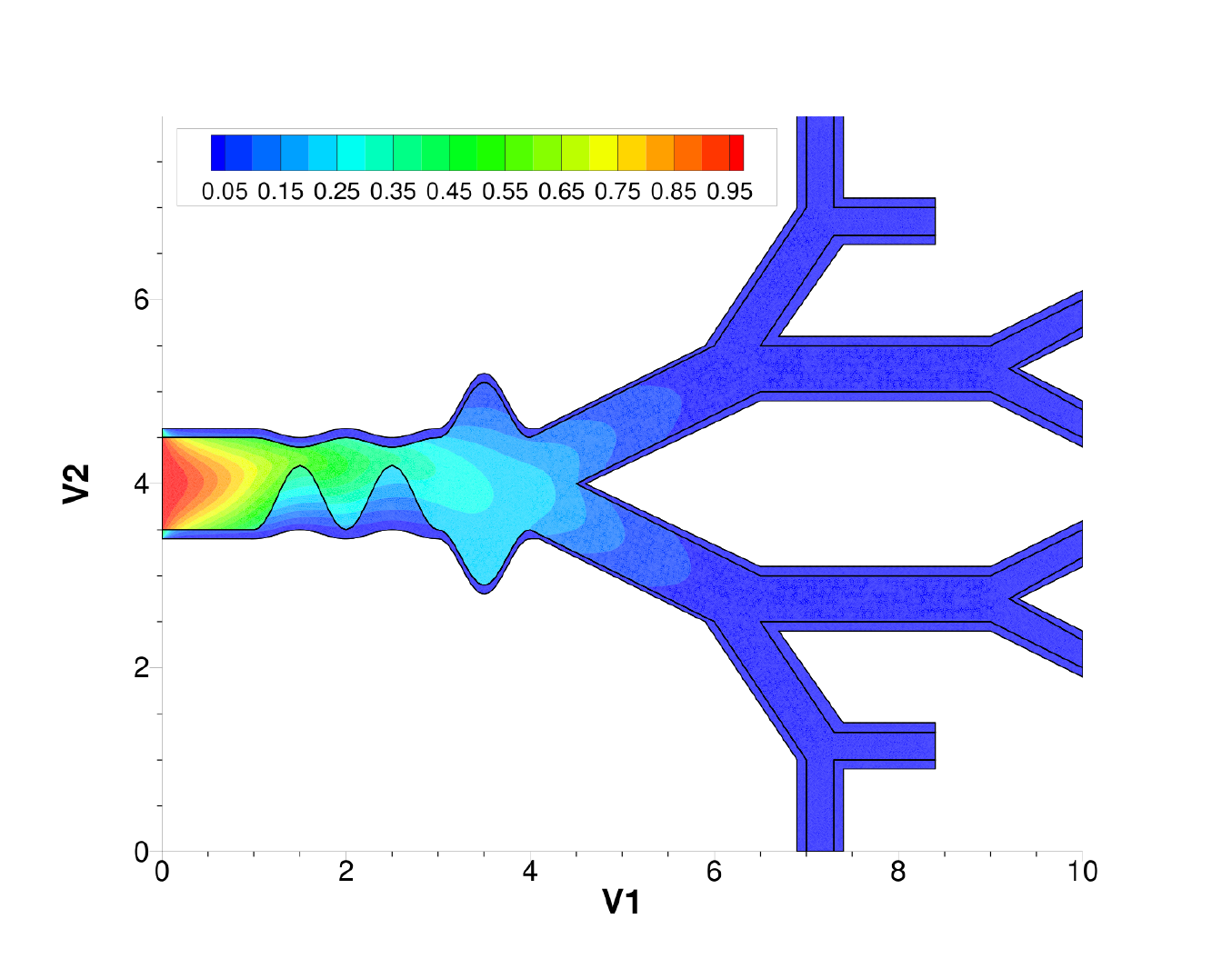}
\includegraphics[width=65mm,height=42mm]{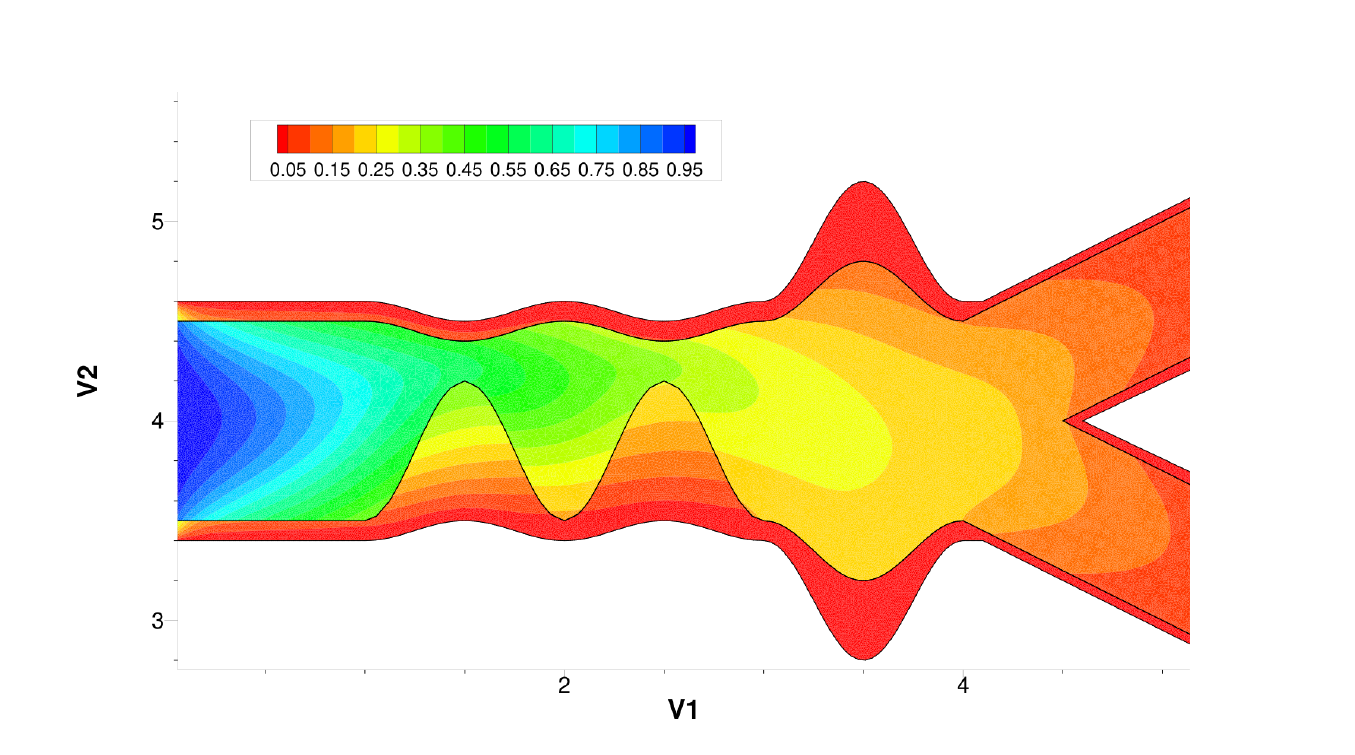}
\includegraphics[width=65mm,height=42mm]{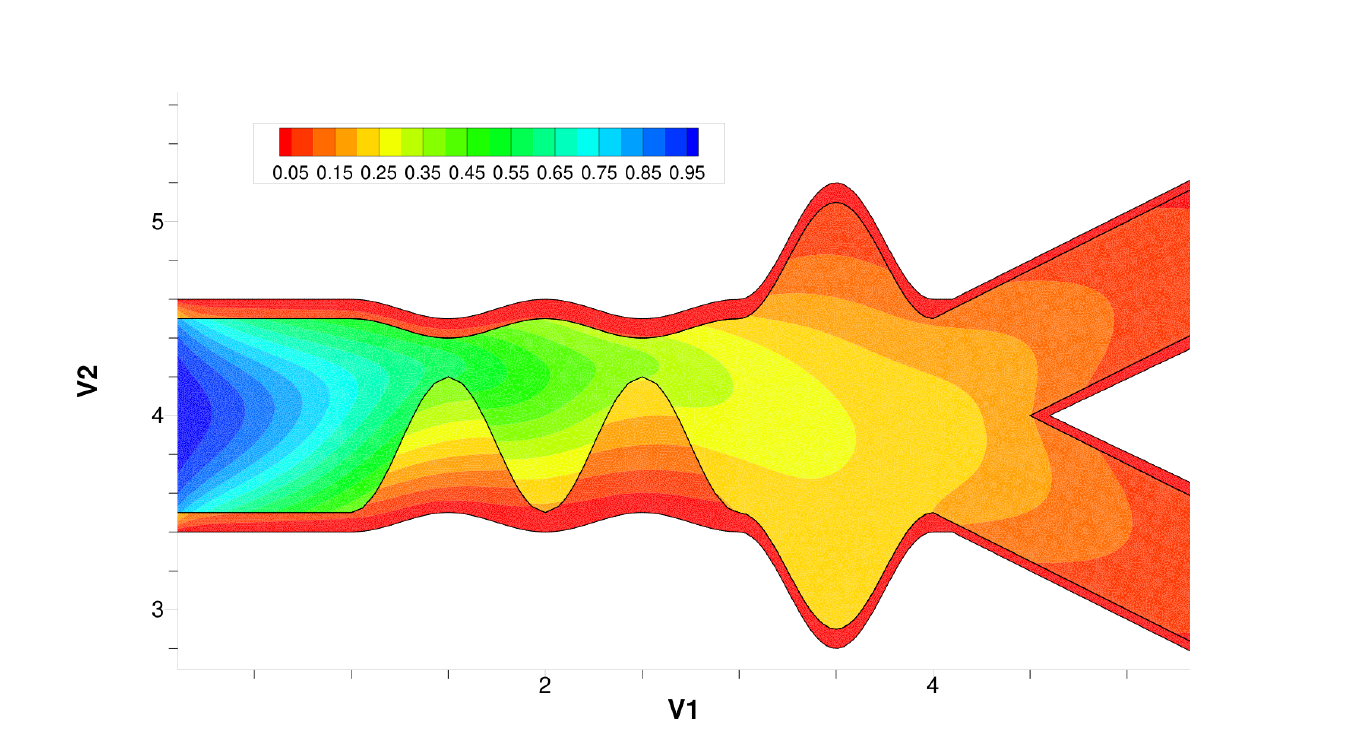}\vspace{-3ex}
\caption{The impact of solute concentration on the artery
	with two lower stenoses and upper and lower aneurysms.
	Top left: Advanced stenosis and aneurysm.
	Top right: Severe stenosis and aneurysm.}
\label{fig96}
\end{figure}

\begin{figure}[H]
\centering
\includegraphics[width=65mm,height=42mm]{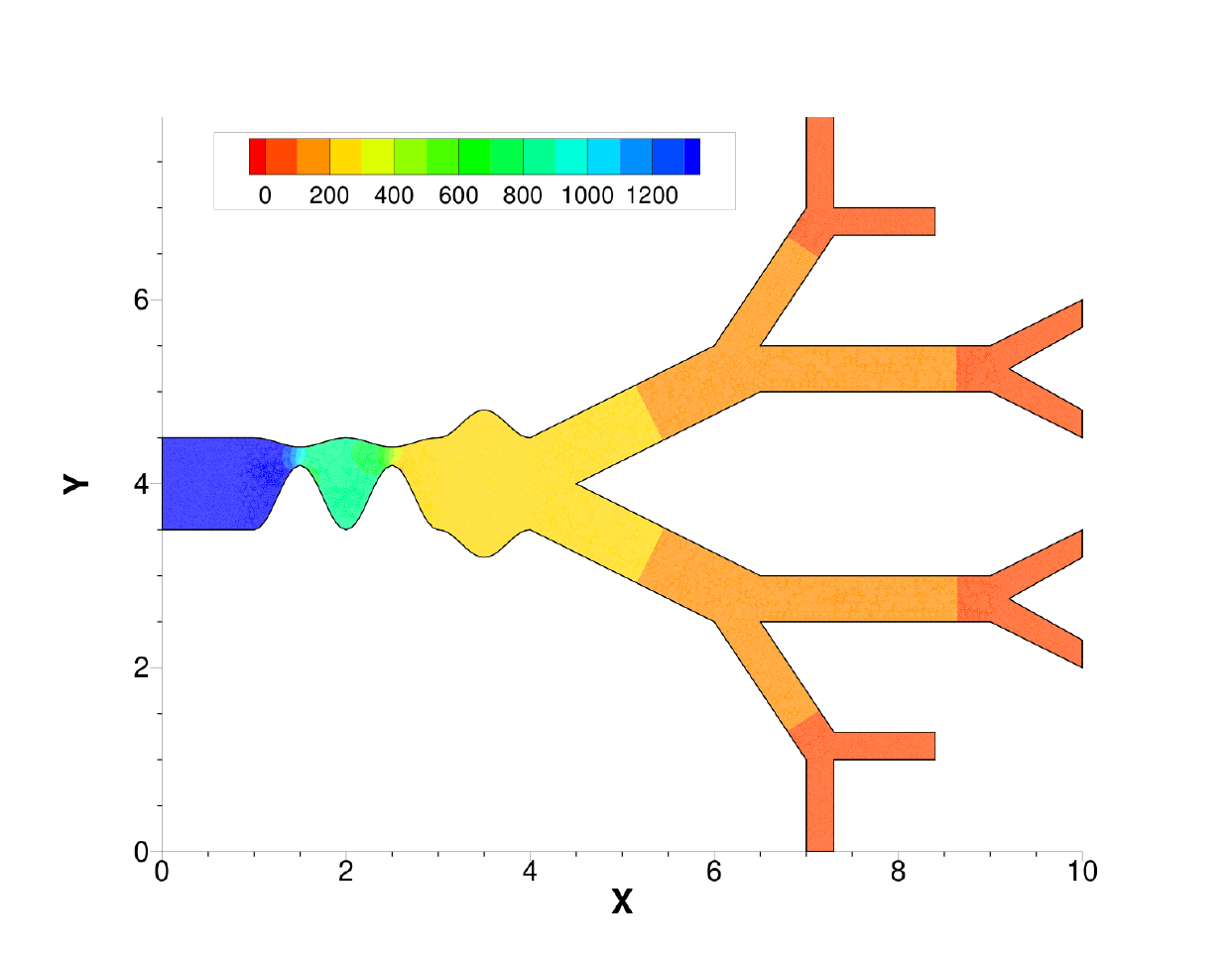}
\includegraphics[width=65mm,height=42mm]{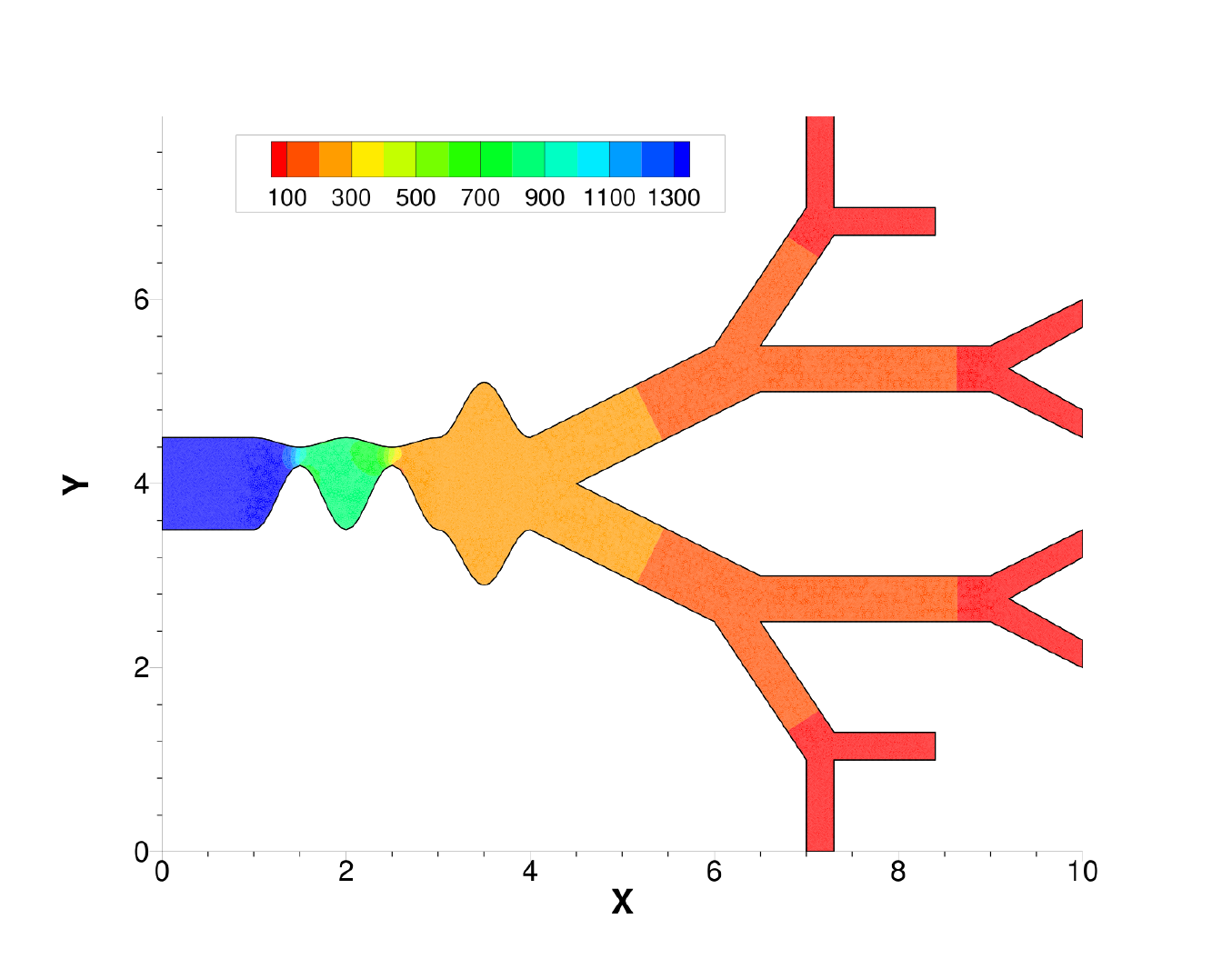}
\includegraphics[width=65mm,height=42mm]{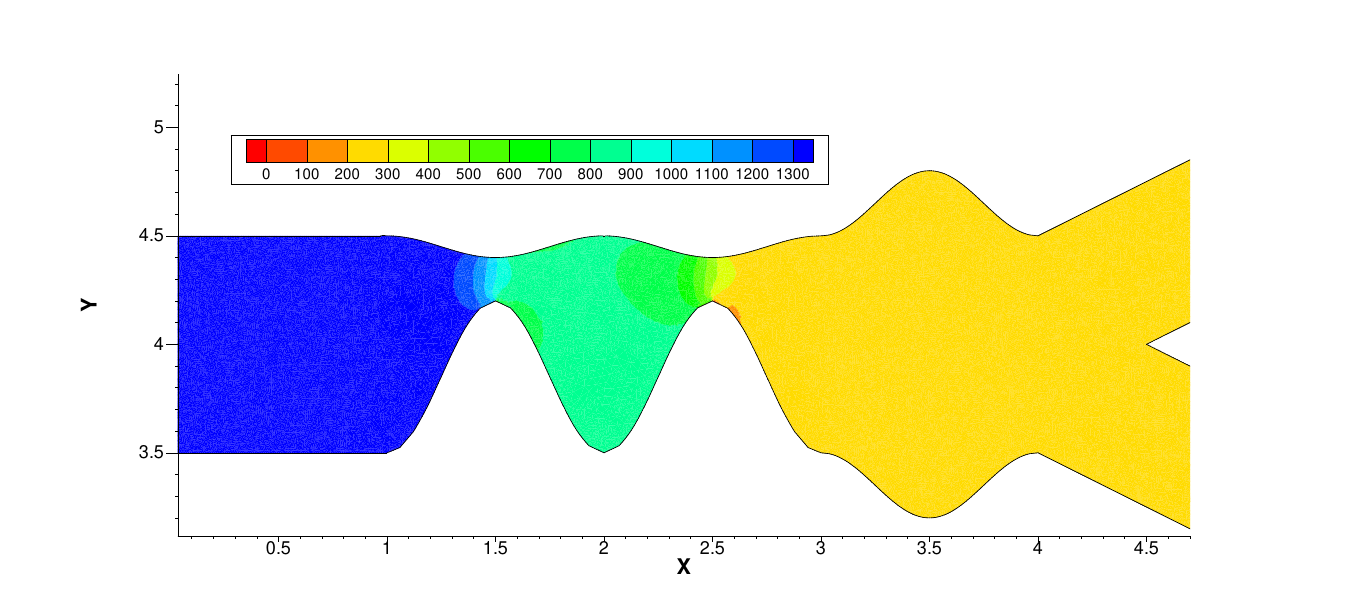}
\includegraphics[width=65mm,height=42mm]{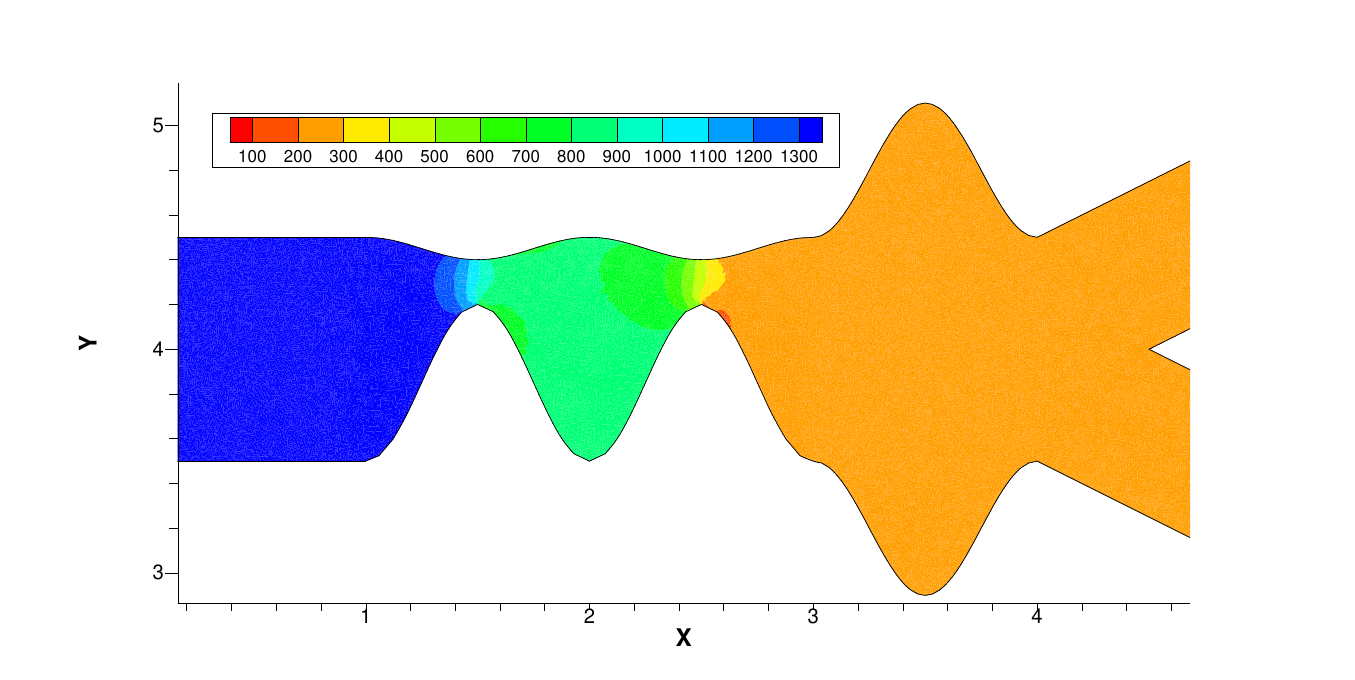}\vspace{-3ex}
\caption{The effect of the pressure contour on the artery
	with two lower stenoses and upper and lower aneurysms.
	Top left: Advanced stenosis and aneurysm.
	Top right: Severe stenosis and aneurysm.}
\label{fig97}
\end{figure}

Figures~\ref{fig95}, \ref{fig96}, and \ref{fig97}
demonstrate the influence of dramatic increases in
the sizes of the two lower stenoses and the upper
and lower aneurysms in the large artery on the flow
speed, solute concentration, and pressure contour,
respectively. Figure~\ref{fig95} shows that the
development of arteriosclerosis significantly impacts
the streamlines and flow speed. It is evident that
the flow pattern is irregular and that the increasing
inflow rate produces several giant vortices in the
aneurysms because of severe and advanced arteriosclerosis.
Consequently, the larger the stenoses and aneurysms,
the greater the obstruction to blood flow in the
bifurcated artery. The absorption of solute concentration
also demonstrates an irregular pattern for a larger
fatty plug. On the other hand, the pressure distribution
increases dramatically because of the more extensive
stenoses and aneurysms. However, the distributions of
solute absorption and pressure exhibit irregular
contours at a higher inflow rate.

\begin{figure}[H]
\centering
\includegraphics[width=65mm,height=42mm]{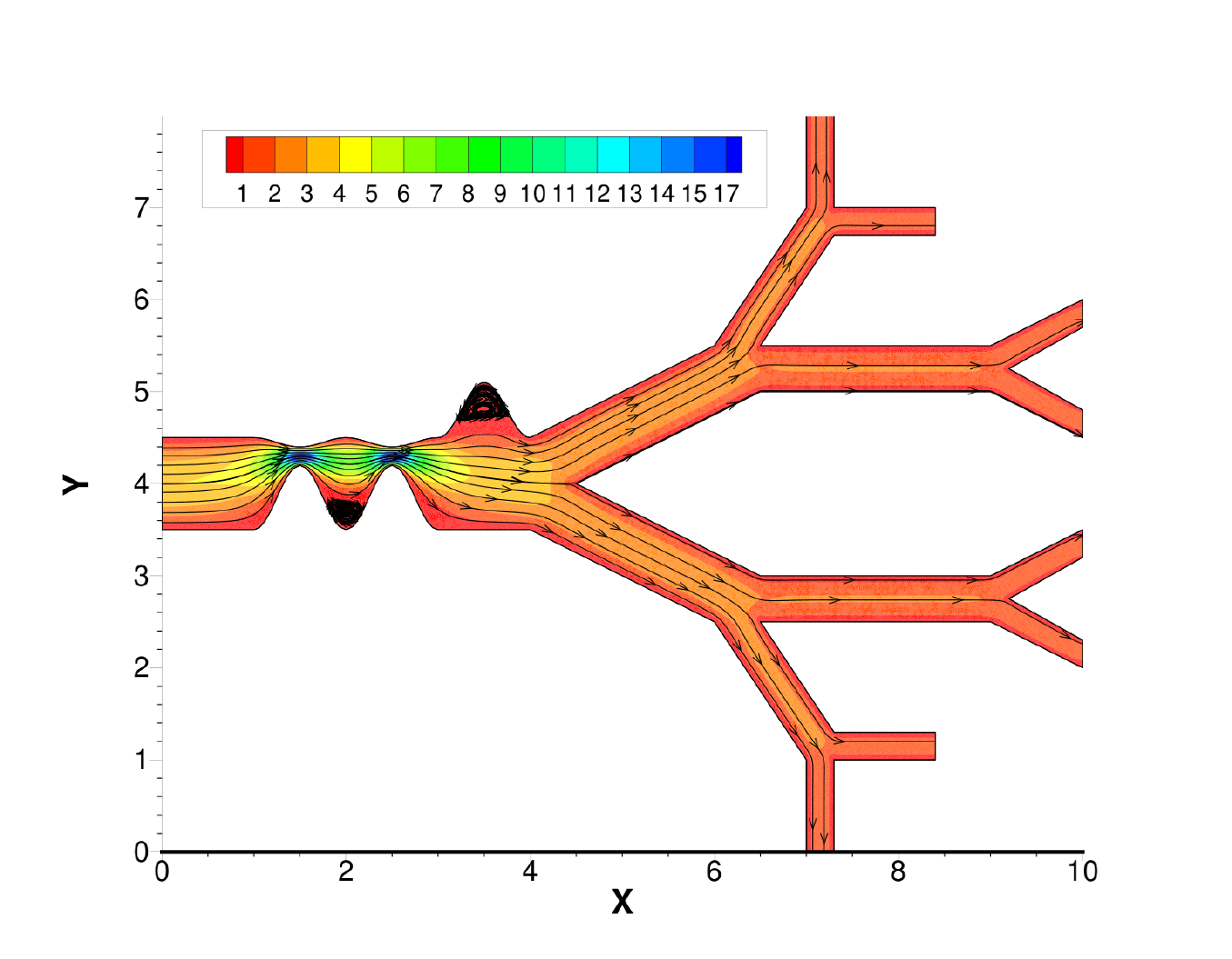}
\includegraphics[width=65mm,height=42mm]{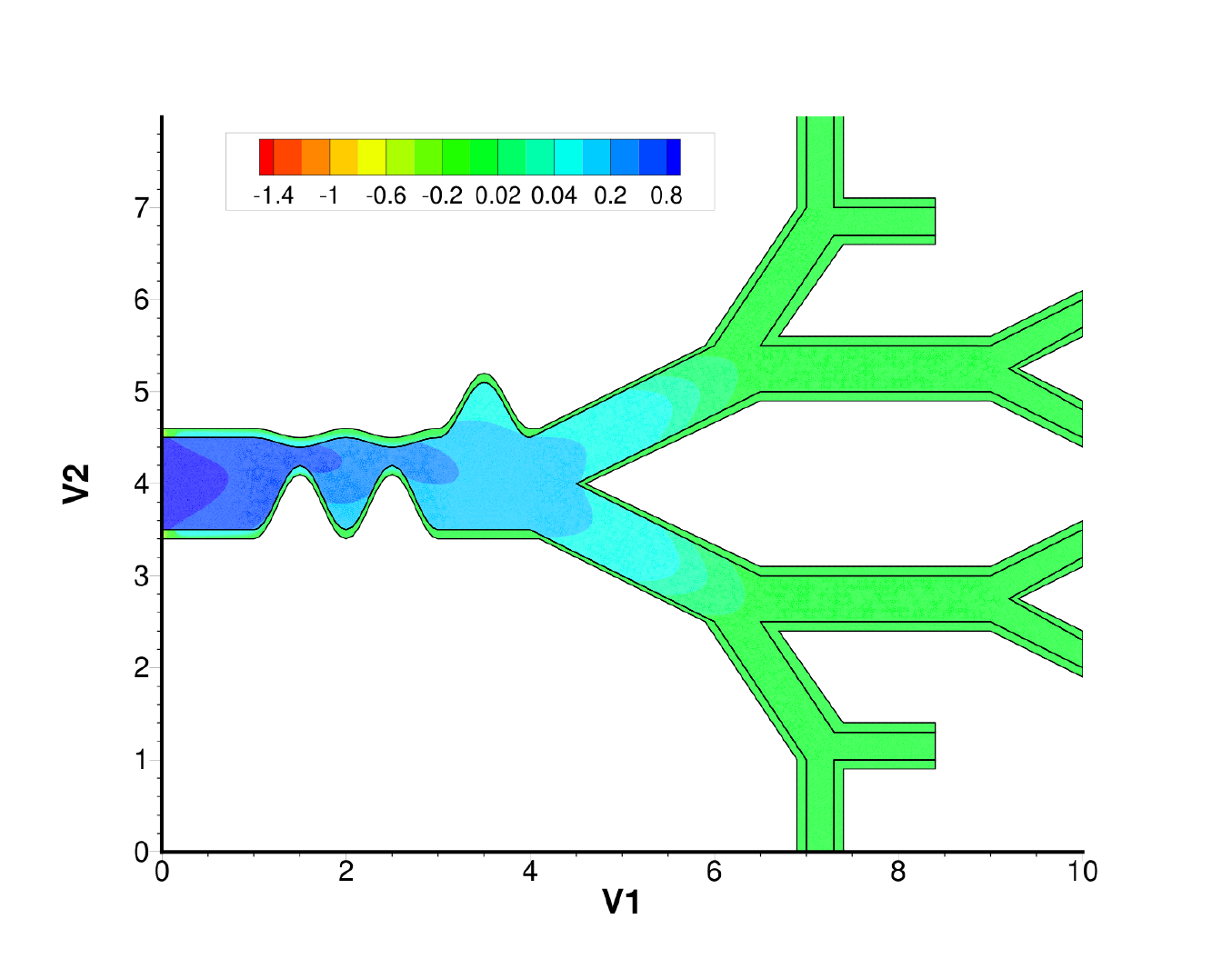}
\includegraphics[width=65mm,height=42mm]{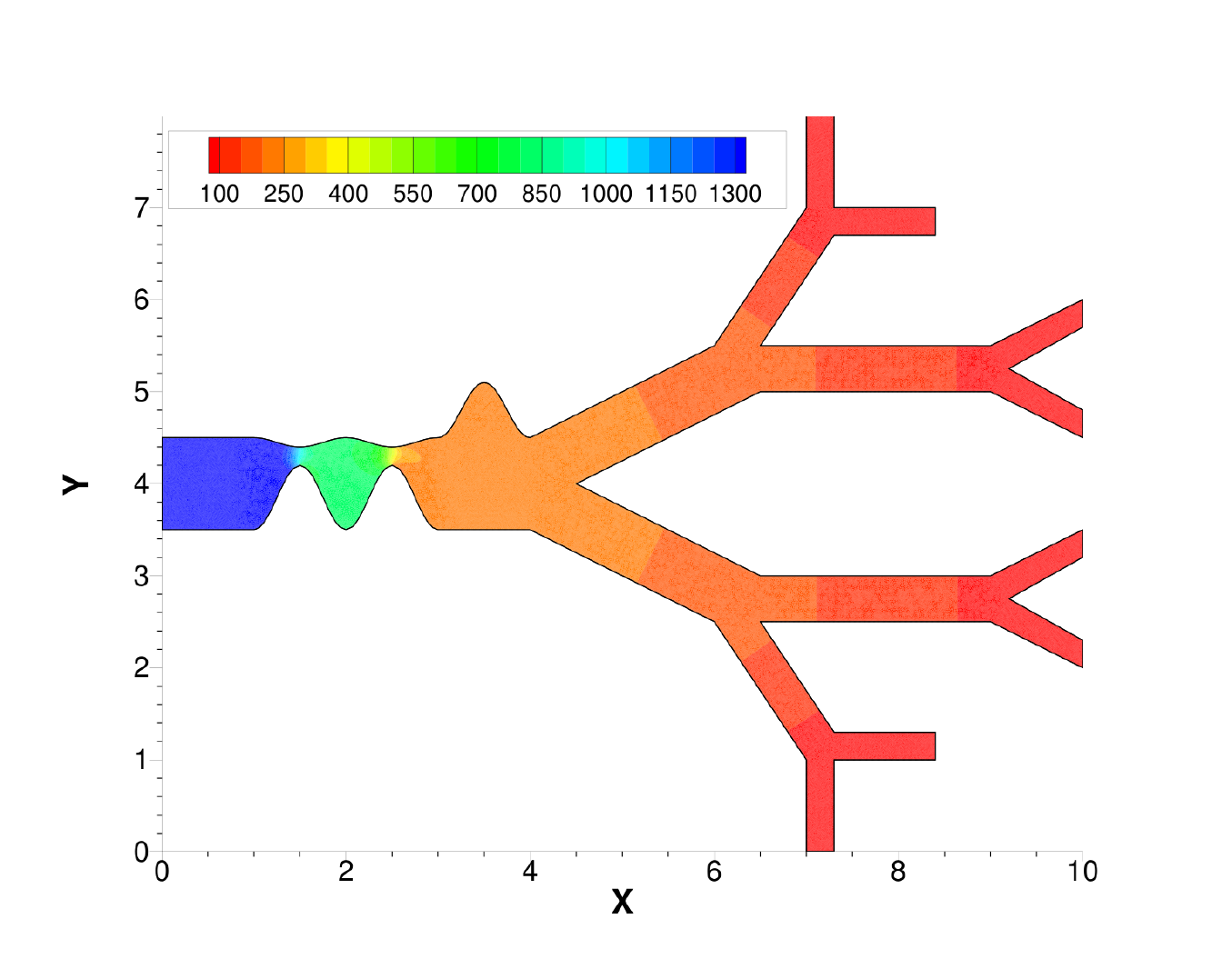}
\includegraphics[width=65mm,height=42mm]{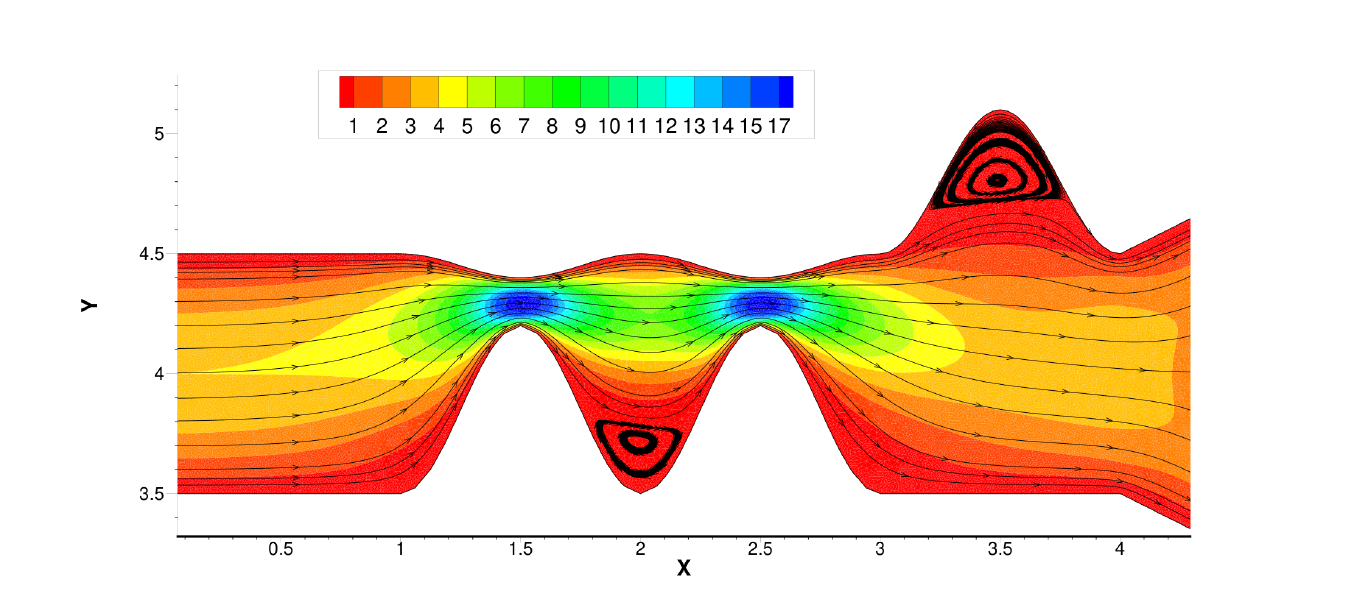}
\includegraphics[width=65mm,height=42mm]{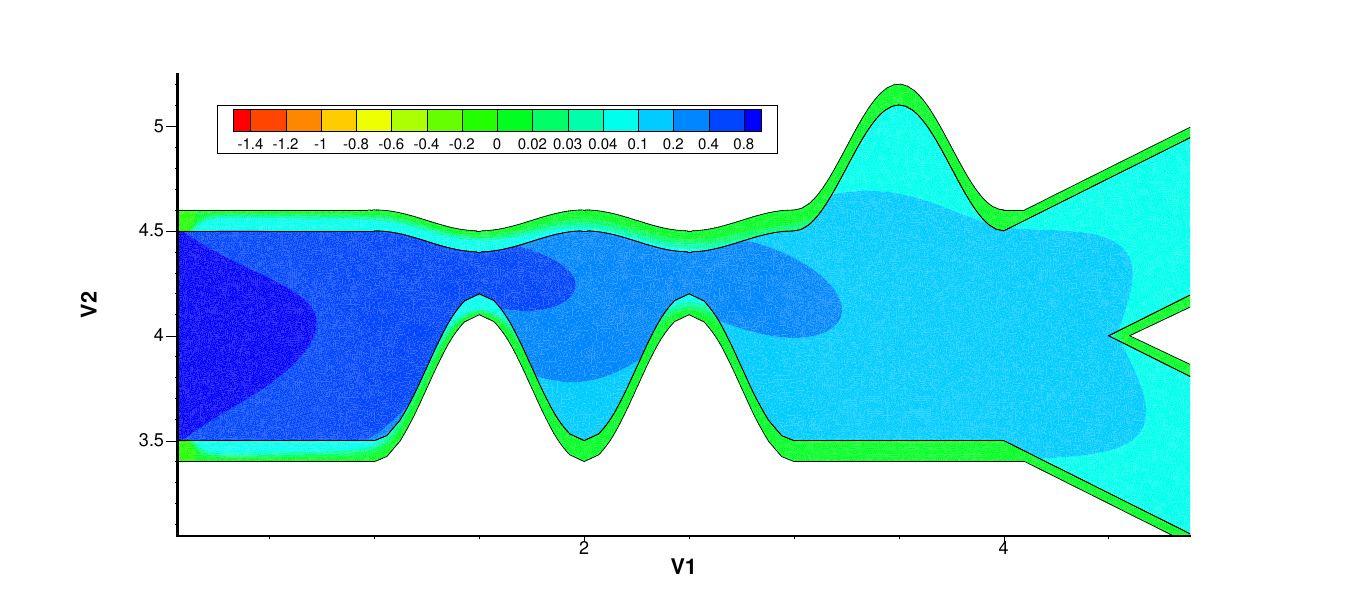}
\includegraphics[width=65mm,height=42mm]{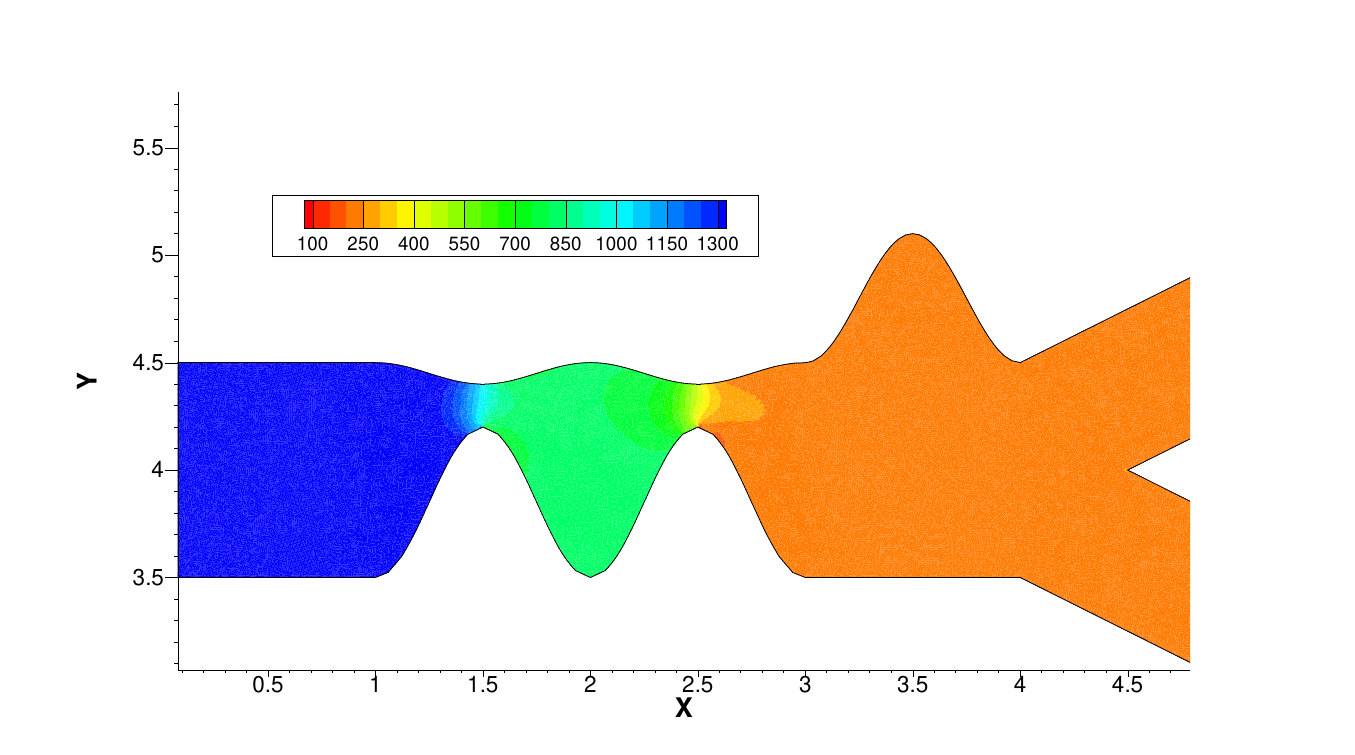}\vspace{-3ex}
\caption{Illustration of the velocity streamlines, solute
	concentration, and pressure contour in the artery with
	two lower stenoses and an upper aneurysm.
	Top left: Velocity profile for severe stenosis and aneurysm.
	Top right: Solute concentration distribution for severe
	stenosis and aneurysm.
	Middle left: Pressure contour for severe stenosis and aneurysm.
	Middle right, bottom left, and bottom right: Magnified views
	of the respective figures for detailed visualization.}
\label{fig98}
\end{figure}

Figure~\ref{fig98} demonstrates the influence of dramatic
increases in the sizes of the two lower stenoses and
the upper aneurysm in the large artery on the flow speed,
solute concentration, and pressure contour. It is clear
that the streamlines and flow speed have been significantly
affected by the growing stenoses and aneurysm. It is
evident that the flow pattern is irregular and that the
increasing inflow rate produces several giant vortices
in the aneurysm because of severe and advanced
arteriosclerosis. Therefore, the larger the stenoses
and aneurysm, the greater the obstruction to blood flow
in the bifurcated artery. The absorption of solute
concentration also demonstrates an irregular pattern
for a larger fatty plug. On the other hand, the pressure
distribution increases dramatically because of the more
extensive stenoses and aneurysm. Hence, the distributions
of solute absorption and pressure exhibit irregular
contours at a higher inflow rate.


\begin{figure}[H]
\centering
\includegraphics[width=65mm,height=42mm]{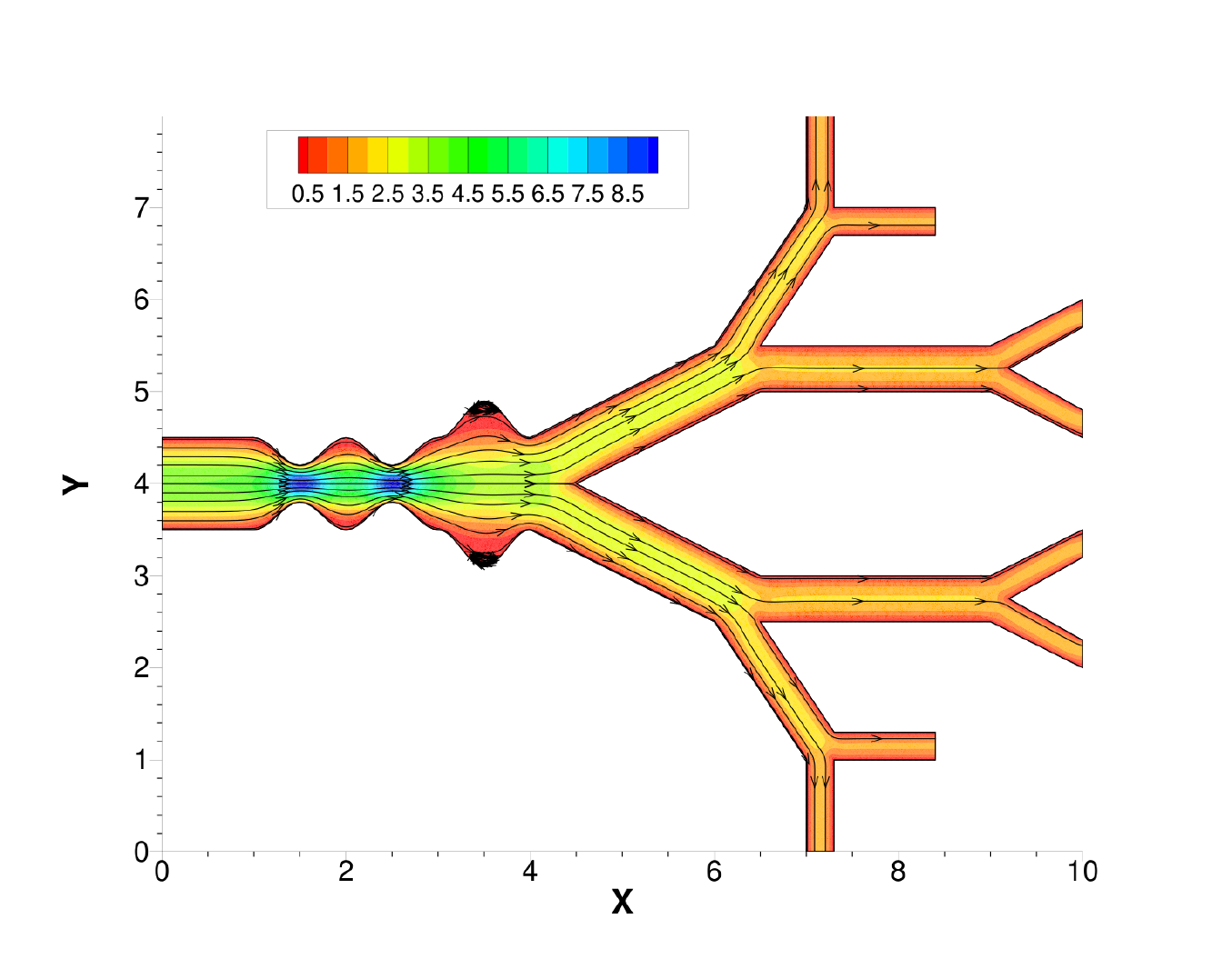}
\includegraphics[width=65mm,height=42mm]{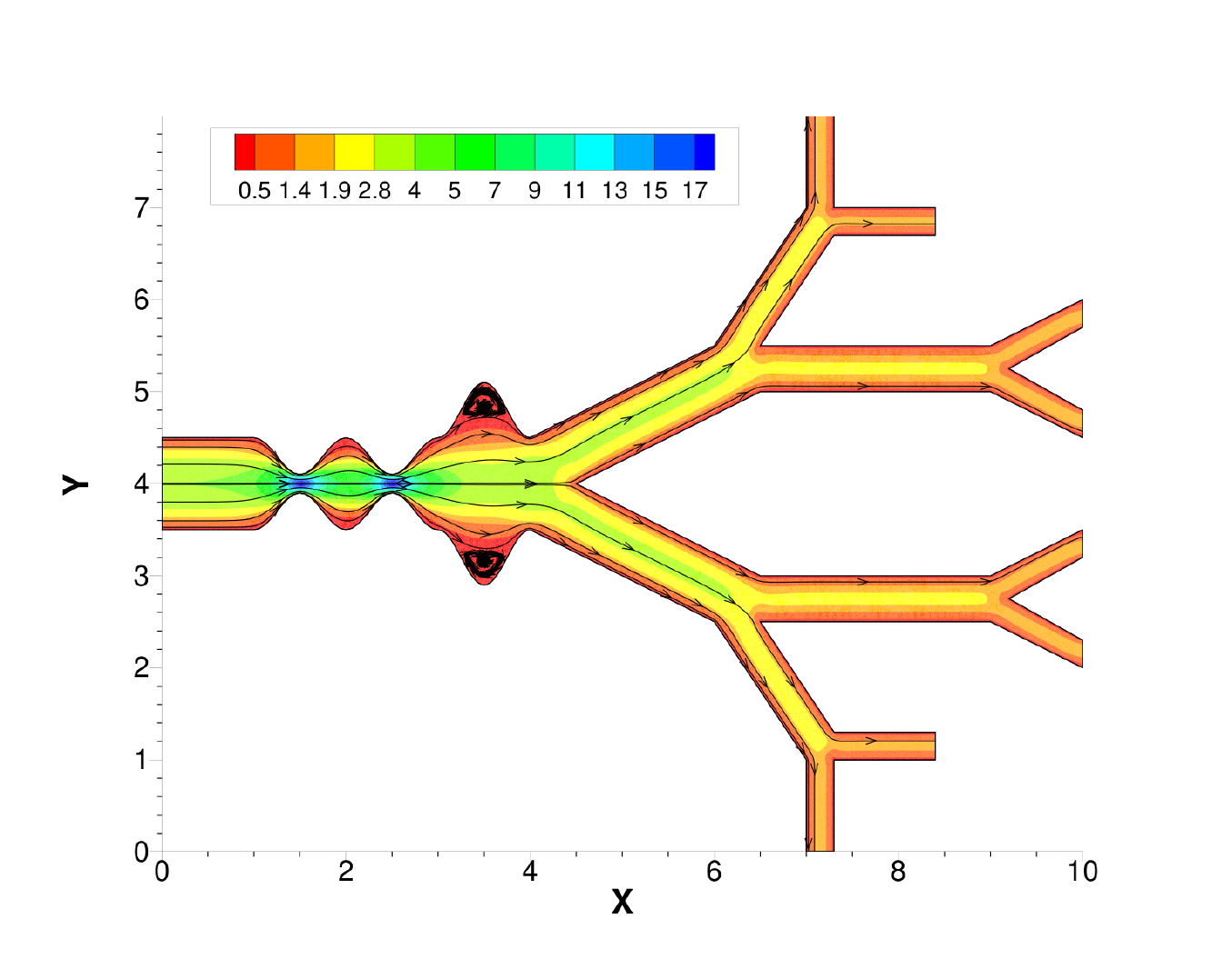}
\includegraphics[width=65mm,height=42mm]{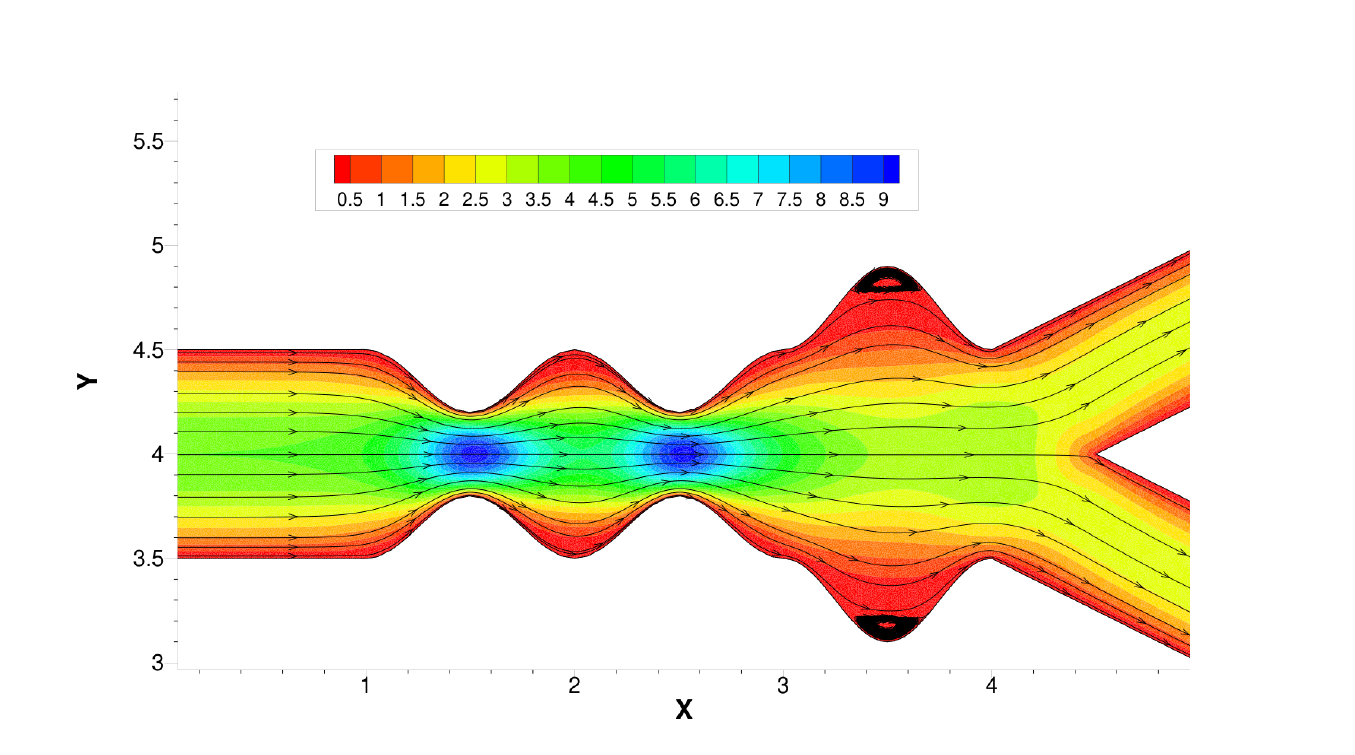}
\includegraphics[width=65mm,height=42mm]{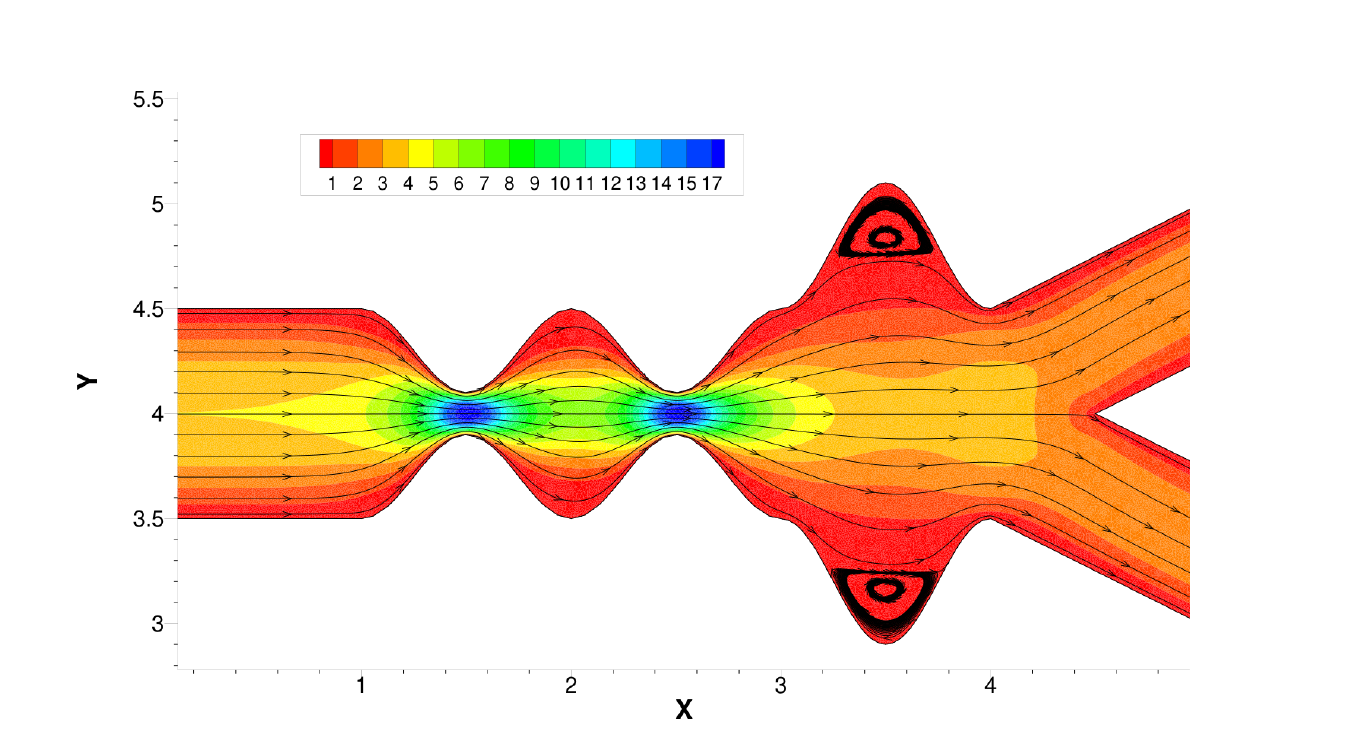}\vspace{-3ex}
\caption{Illustration of the velocity streamlines in the
	artery with two stenoses and one aneurysm on each of
	the upper and lower walls.
	Top left: Advanced stenosis and aneurysm.
	Top right: Severe stenosis and aneurysm.}
\label{fig99}
\end{figure}

\begin{figure}[H]
\centering
\includegraphics[width=65mm,height=42mm]{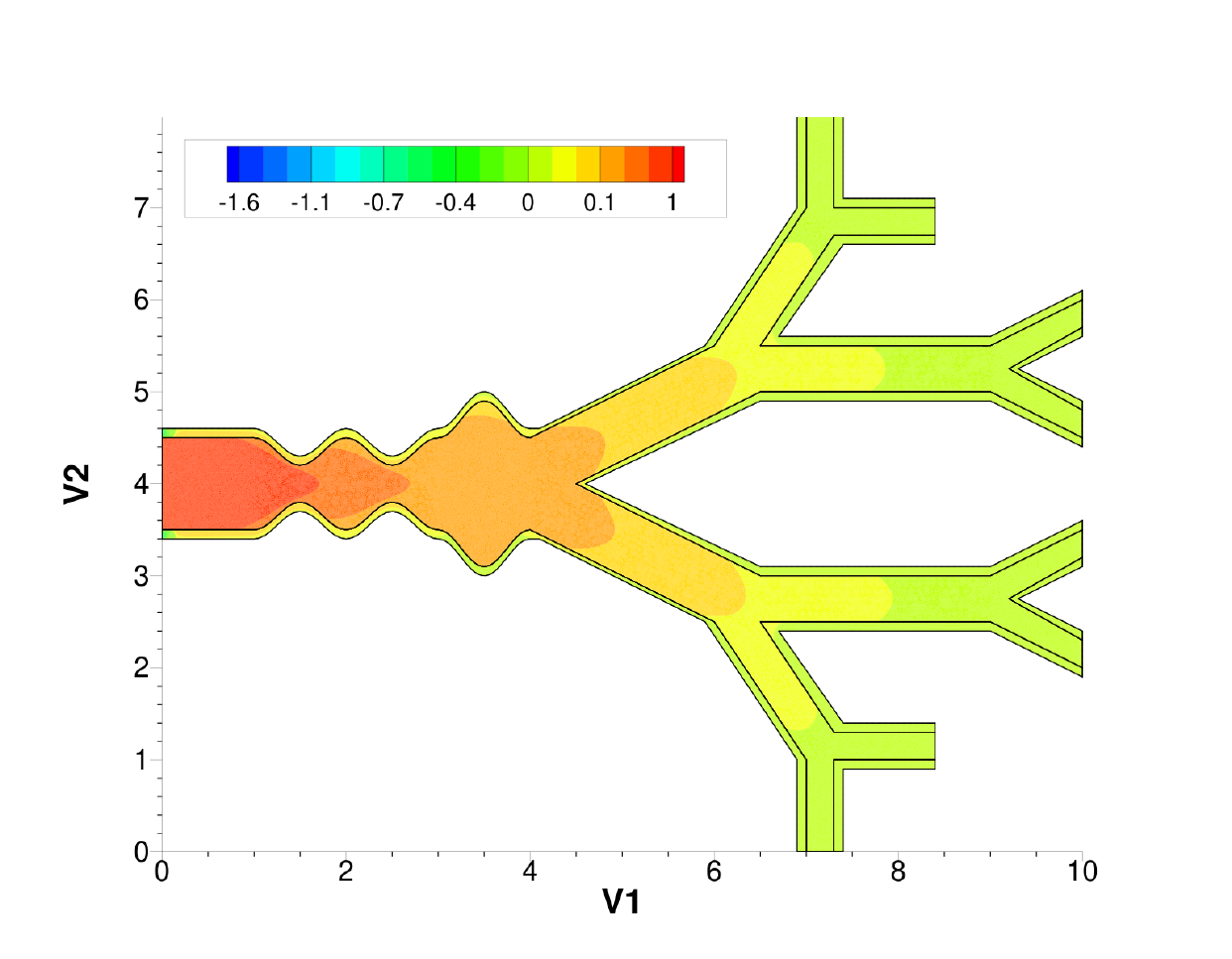}
\includegraphics[width=65mm,height=42mm]{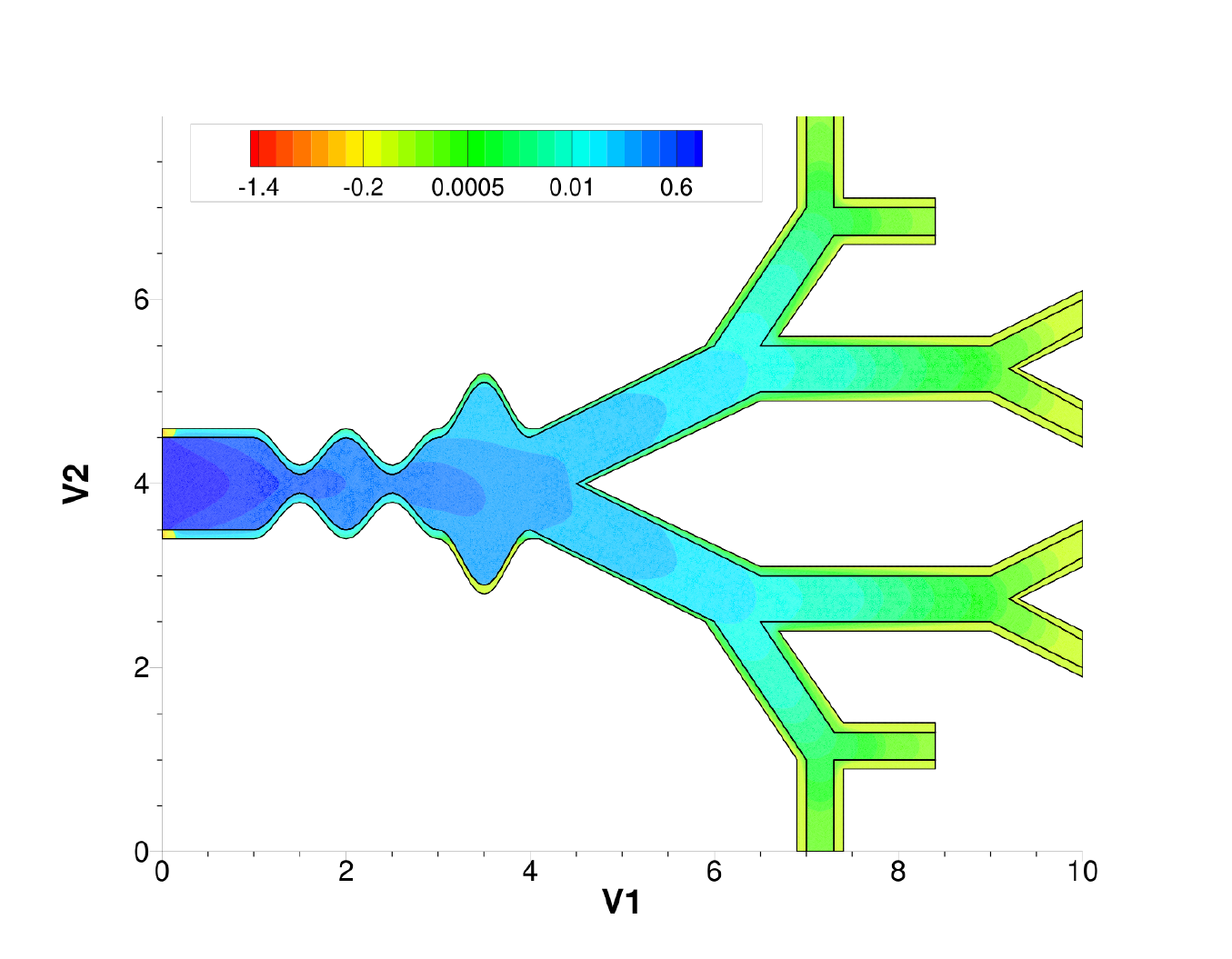}
\includegraphics[width=65mm,height=42mm]{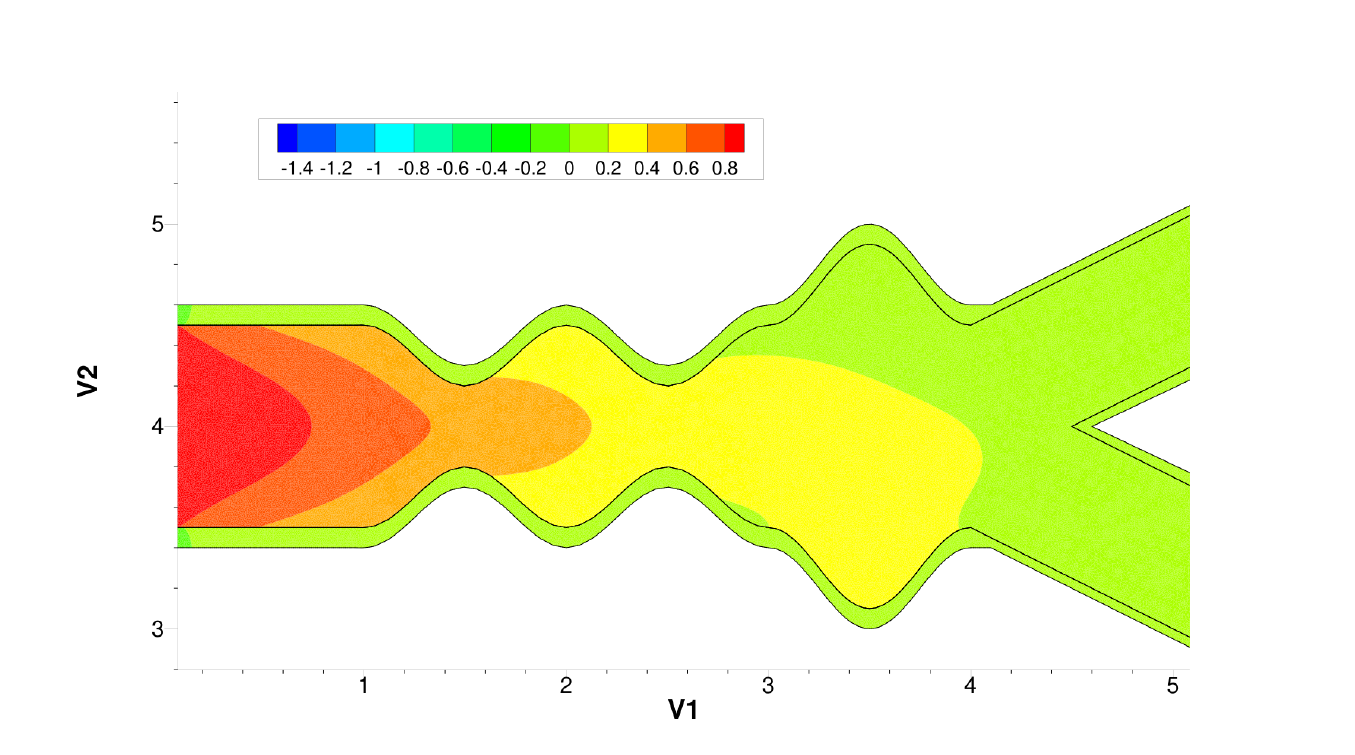}
\includegraphics[width=65mm,height=42mm]{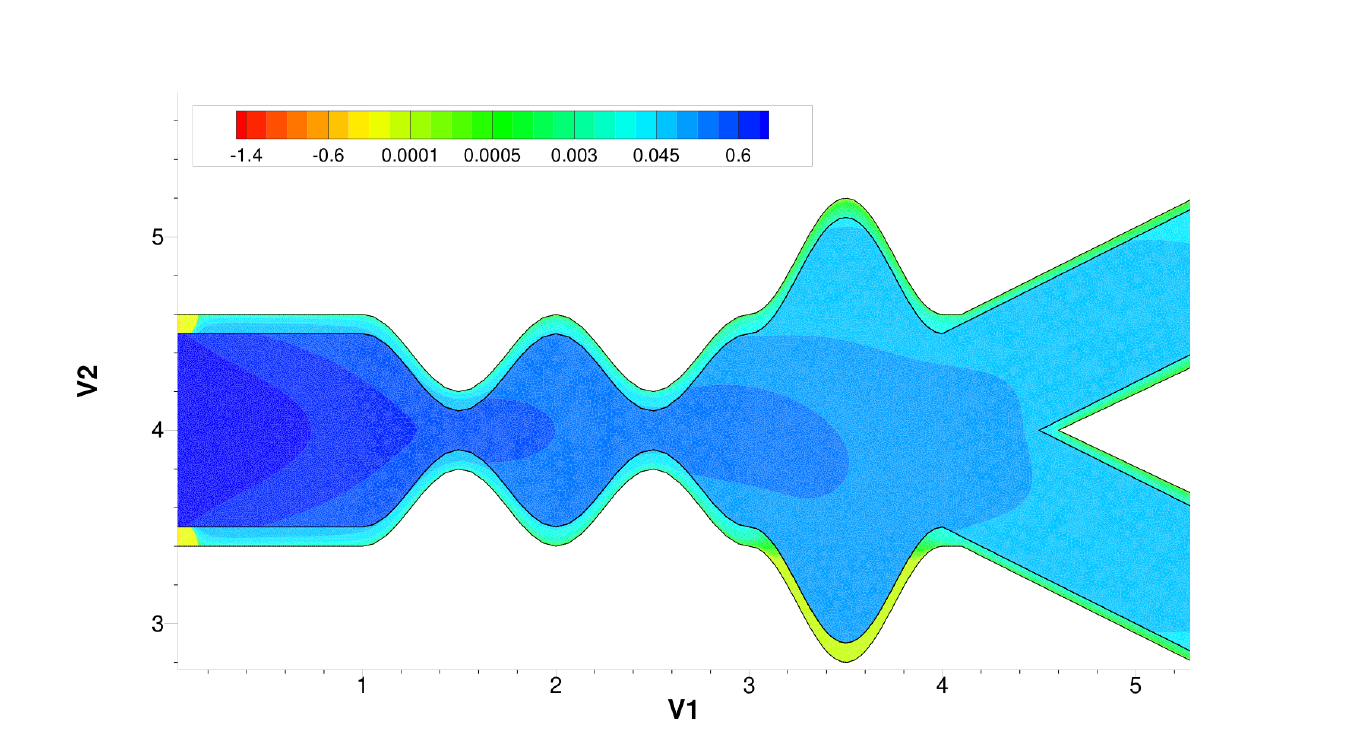}\vspace{-3ex}
\caption{The impact of solute concentration on the artery
	with two stenoses and one aneurysm on each of the upper
	and lower walls.
	Top left: Advanced stenosis and aneurysm.
	Top right: Severe stenosis and aneurysm.}
\label{fig100}
\end{figure}

\begin{figure}[H]
\centering
\includegraphics[width=65mm,height=42mm]{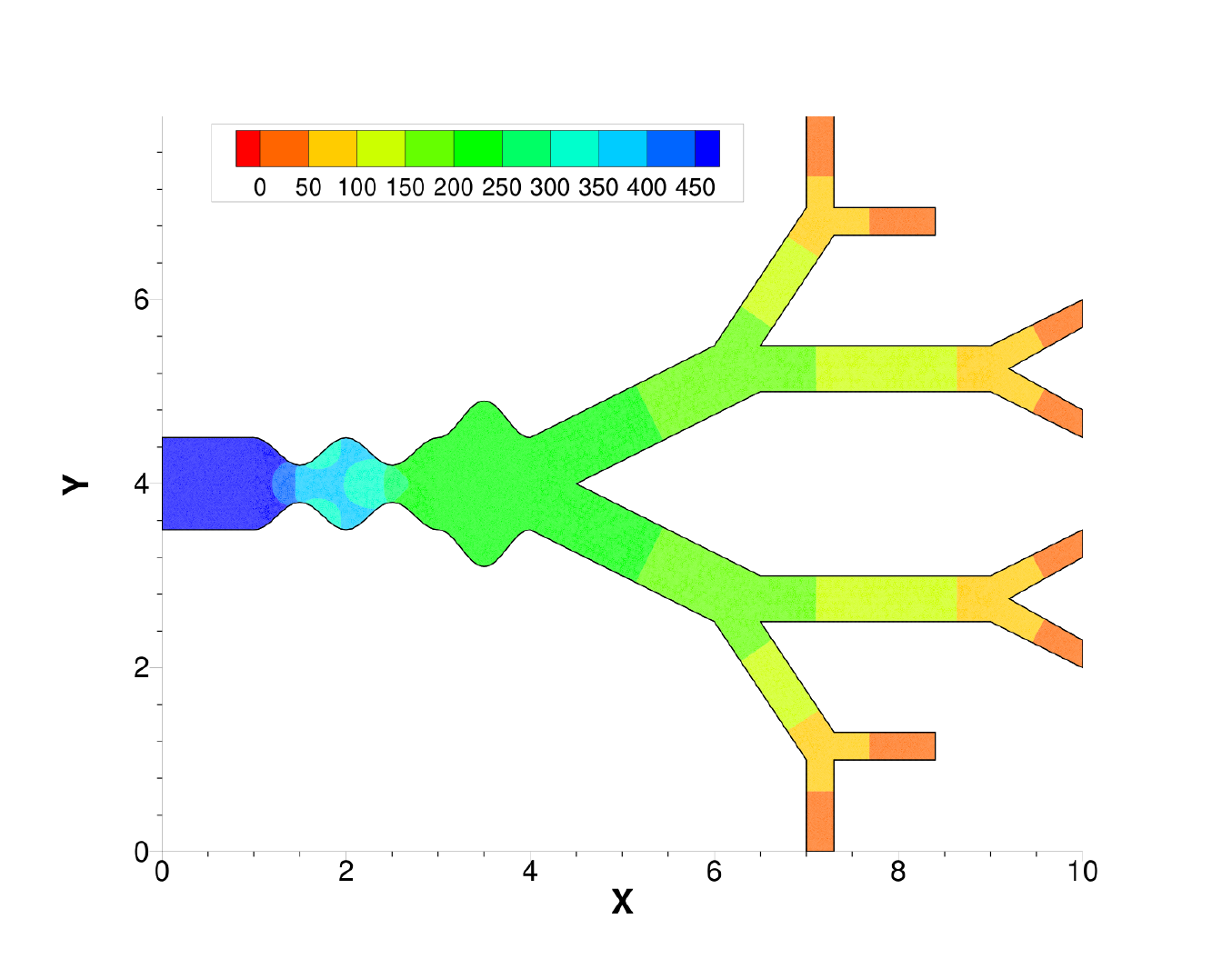}
\includegraphics[width=65mm,height=42mm]{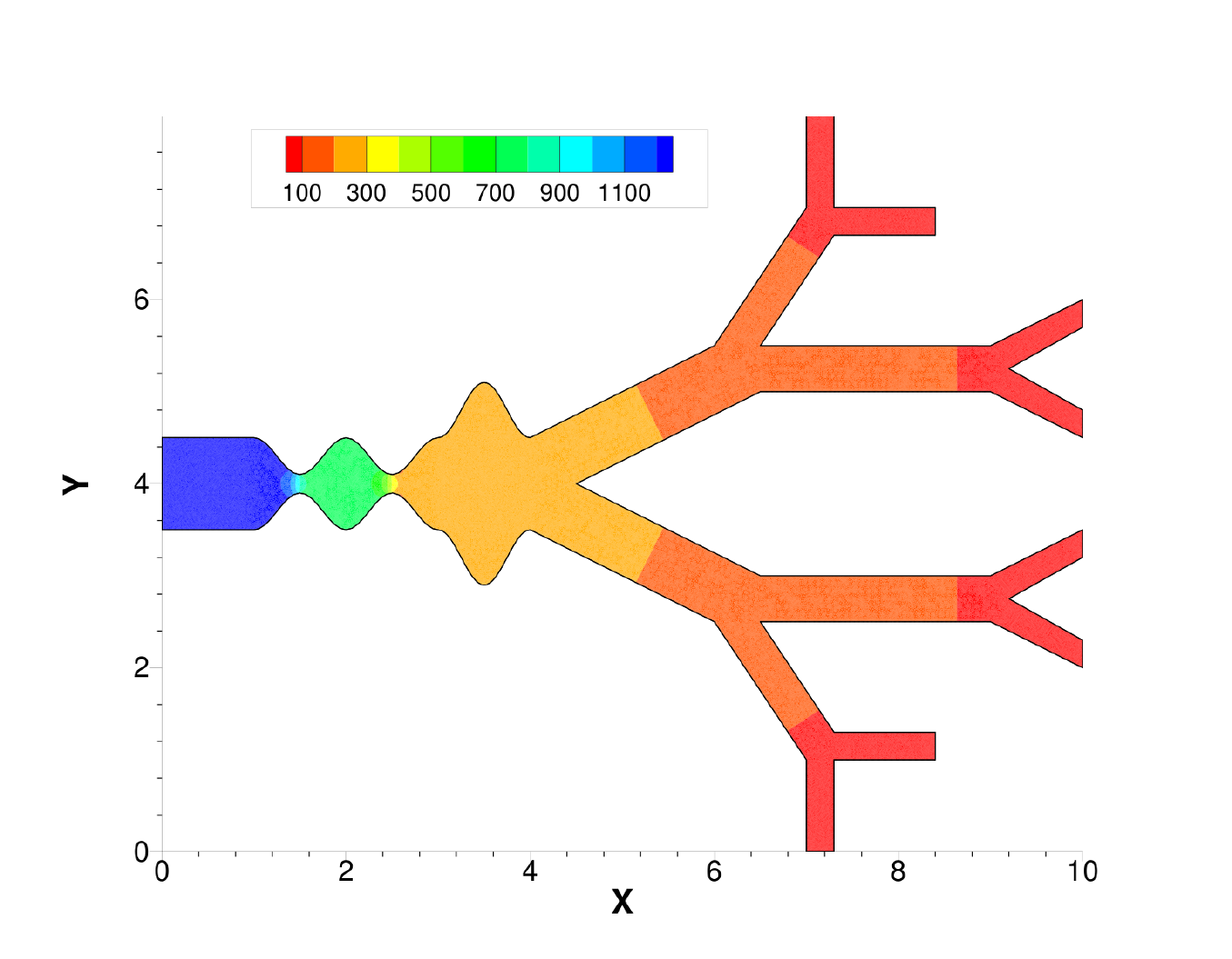}
\includegraphics[width=65mm,height=42mm]{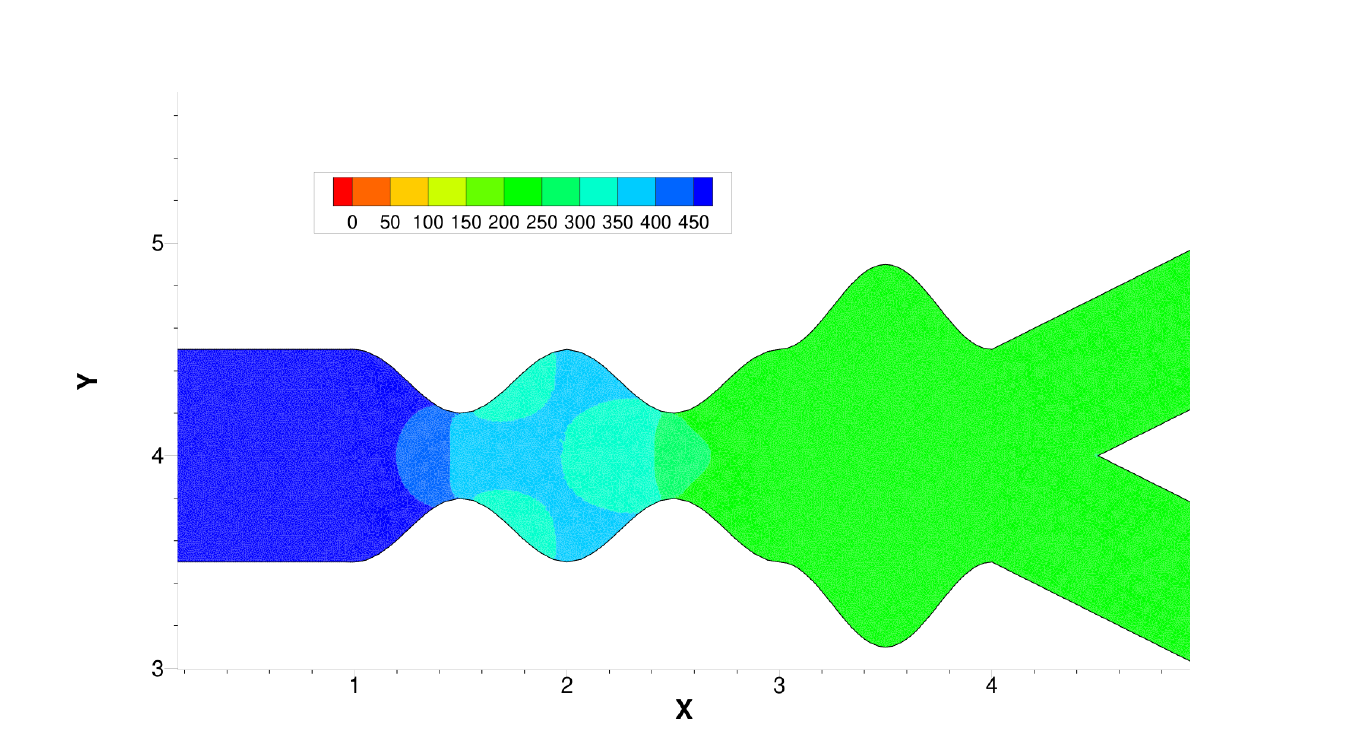}
\includegraphics[width=65mm,height=42mm]{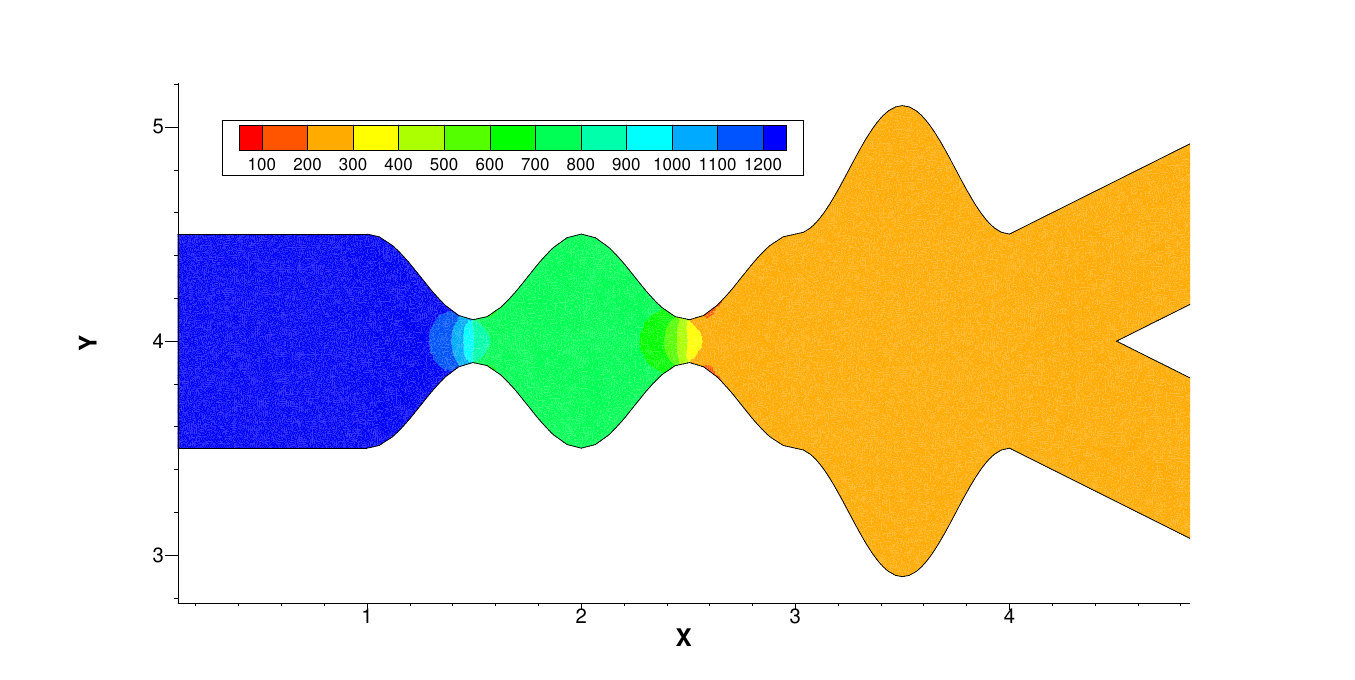}\vspace{-3ex}
\caption{The effect of the pressure contour on the artery
	with two stenoses and one aneurysm on each of the upper
	and lower walls.
	Top left: Advanced stenosis and aneurysm.
	Top right: Severe stenosis and aneurysm.}
\label{fig101}
\end{figure}

Figures~\ref{fig99}, \ref{fig100}, and \ref{fig101}
demonstrate the influence of dramatic increases in
the sizes of the two stenoses and one aneurysm on
each of the upper and lower walls of the large artery
on the flow speed, solute concentration, and pressure
contour, respectively. The growing stenoses and
aneurysms have significantly affected the streamlines
and flow speed. It is clear that the flow pattern is
irregular and that the increasing inflow rate produces
giant vortices in the upper and lower aneurysms because
of severe and advanced arteriosclerosis. Hence, the
larger the stenoses and aneurysms, the greater the
obstruction to blood flow in the bifurcated artery.
The absorption of solute concentration demonstrates
an irregular pattern for a larger fatty plug. However,
the pressure distribution increases significantly
because of the more extensive stenoses and aneurysms.
Consequently, the distributions of solute absorption
and pressure exhibit irregular contours at a higher
inflow rate.

\subsection{Biomedical simulation cases: Effects of
	concentration, permeability, shear stress, and pressure}

In this section, we apply the concepts of our presented
models to a physiologically relevant test case. This
numerical study aims to determine what the fluid--wall
models indicate in terms of the oxygenation of the wall.
We consider a large artery with a stenosed section,
i.e., a vessel with a narrowed segment due to an arterial
wall disease such as atherosclerosis. The solute that
we take into consideration is oxygen ($O_{2}$).

We examine our suggested models under fundamental flow
conditions, including stationary blood flow. For the
fluid--wall models, we therefore simulate the solute
concentration, permeability, and shear stress.

As the inflow boundary condition for blood flow in the
lumen subdomain, we consider a parabolic profile
$u_{x}=15(y-3.5)(4.5-y)$ and $u_{y}=0$. However, a
constant inflow boundary condition is applied to the
concentrations, with $\theta_{f}=1.0~\mathrm{g\,cm^{-3}}$
on $\Gamma_{f}^{in}$ in the lumen region and
$\theta_{w}=0.5~\mathrm{g\,cm^{-3}}$ on
$\Gamma_{w}^{in}$ in the arterial wall.

The parameter values are chosen as follows. The blood
viscosity is set to a constant value of
$\nu=0.033~\mathrm{cm^{2}\,s^{-1}}$ in the simulation,
and the diffusivities in the lumen and wall are set to
$\mu_{f}=\mu_{w}=5\times10^{-5}~\mathrm{cm^{2}\,s^{-1}}$.
The wall permeability $\zeta$ depends on the shear
stress $\sigma(\vec{u})$ and is expressed as
$\zeta=K_{1}+K_{2}|\sigma(\vec{u})|$, where
$K_{1}=3.11\times10^{-3}~\mathrm{cm^{-1}\,s^{-1}}$
and
$K_{2}=1.57\times10^{-4}~\mathrm{cm^{3}\,dyn^{-1}\,s^{-1}}$
\cite{GRapKPUL,GRappKNum}. The final times, time-step
size, and mesh size are specified as
$t=5$, $10$, $15$, $30$, and $50$ s,
$\Delta t=0.1$ s, and $h=0.01$ cm, respectively.

\begin{figure}[H]
\centering
\includegraphics[width=65mm,height=42mm]{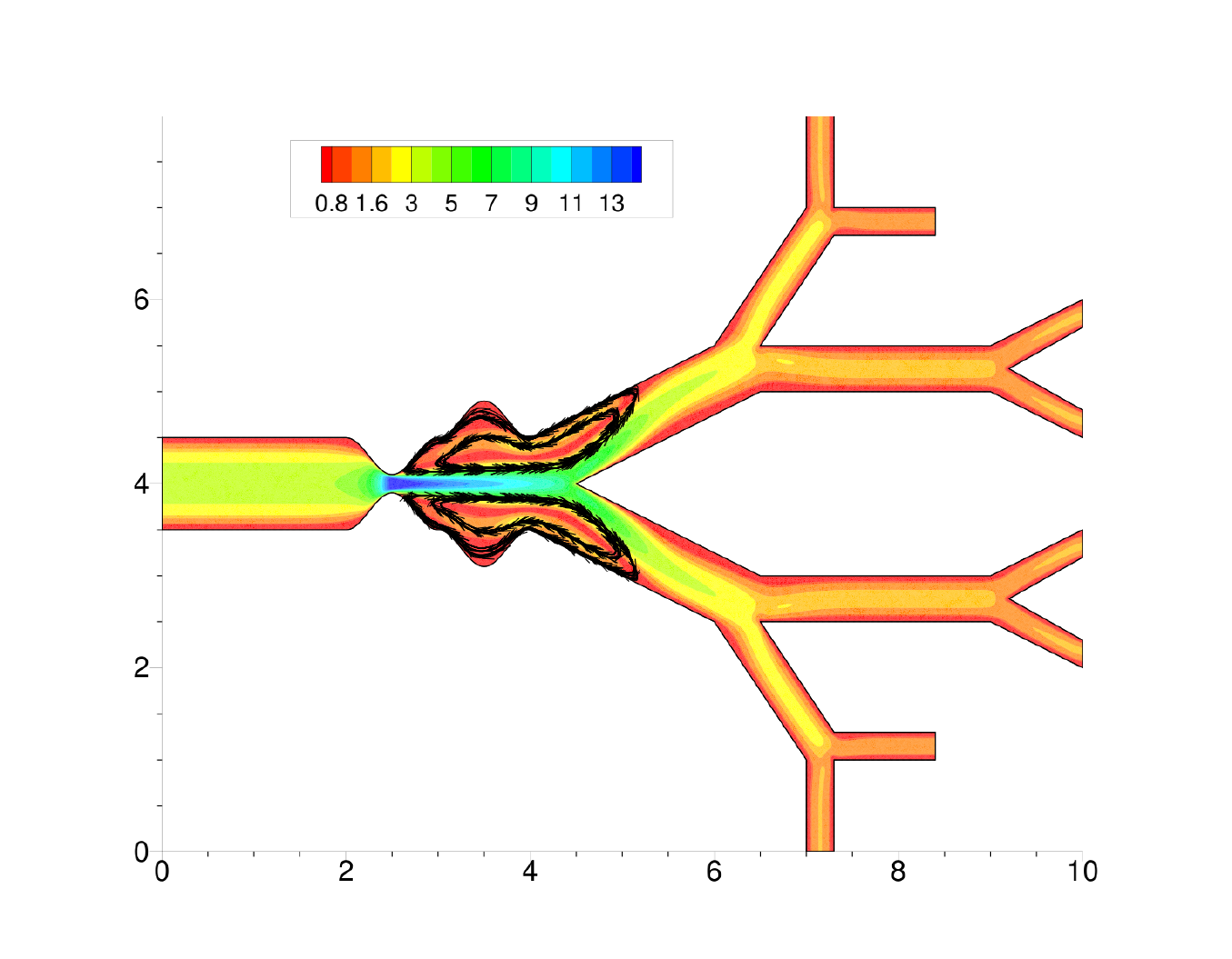}
\includegraphics[width=65mm,height=42mm]{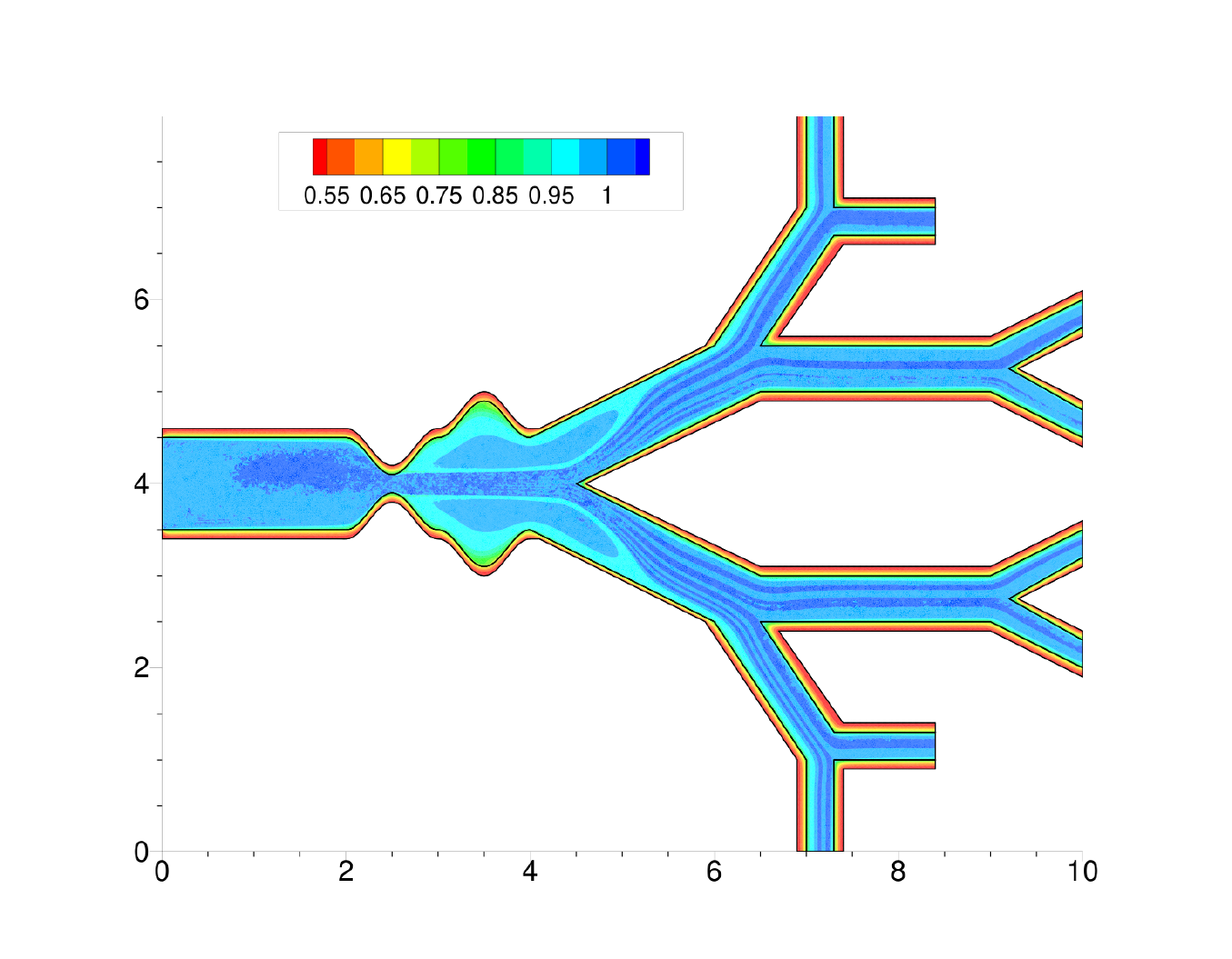}\vspace{-3ex}
\caption{Illustration of the velocity profile and solute
	concentration in the lumen and on the wall boundary
	at time $t=30$ s (right).}
\label{fig732}
\end{figure}

Figure~\ref{fig732} shows the velocity profile and solute
concentration at $t=30$ s, where the velocity has been
significantly affected by the single stenosis and aneurysm
on each of the upper and lower walls, producing giant
vortices and leading to an increase in the absolute shear
stress and permeability. A mass of oxygen will enter the
wall due to the rise in permeability. Hence, at the
narrowest part of the artery, the highest concentration
on $\Gamma$ is observed, and the concentration curve
reaches its peak.

\begin{figure}[H]
\centering
\includegraphics[width=65mm,height=42mm]{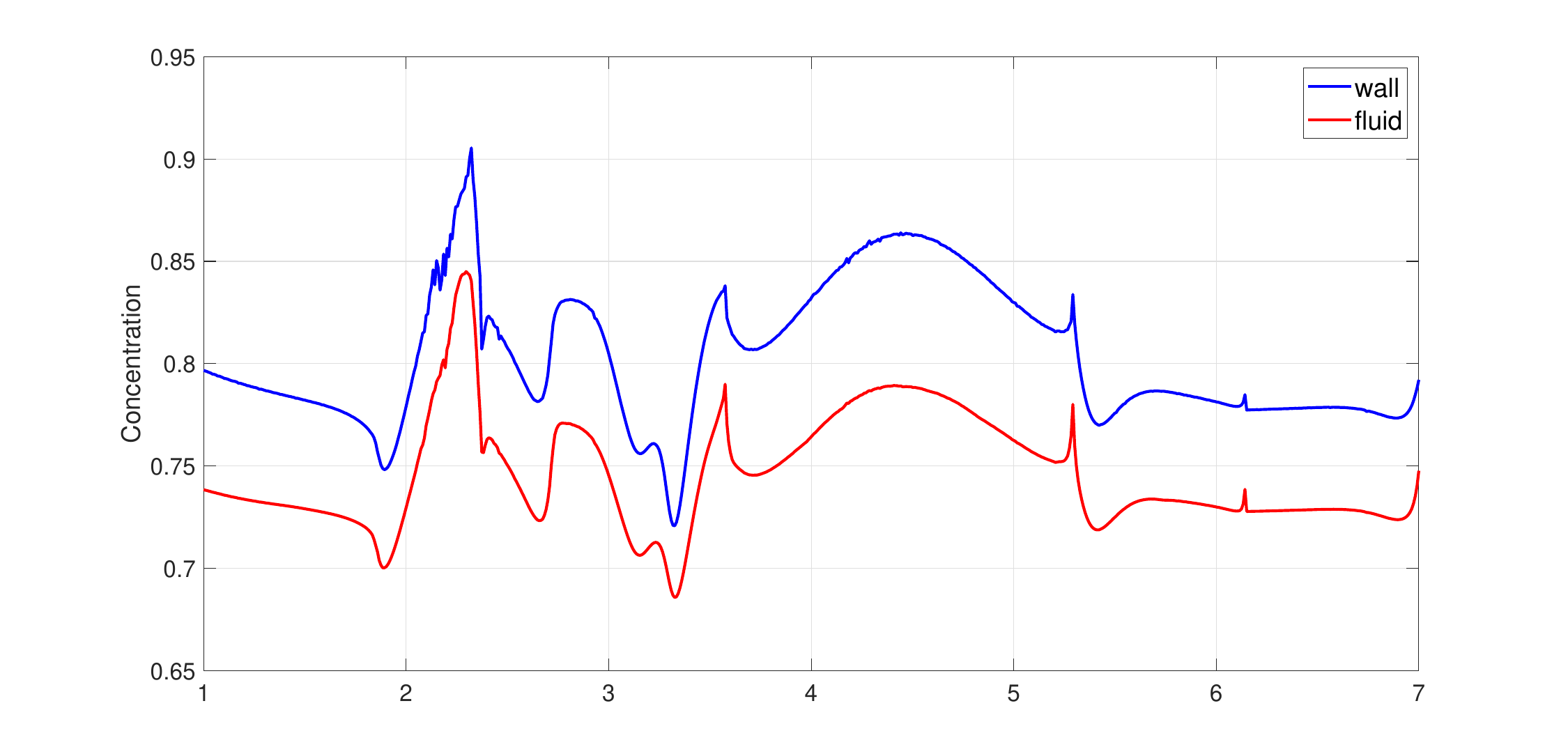}
\includegraphics[width=65mm,height=42mm]{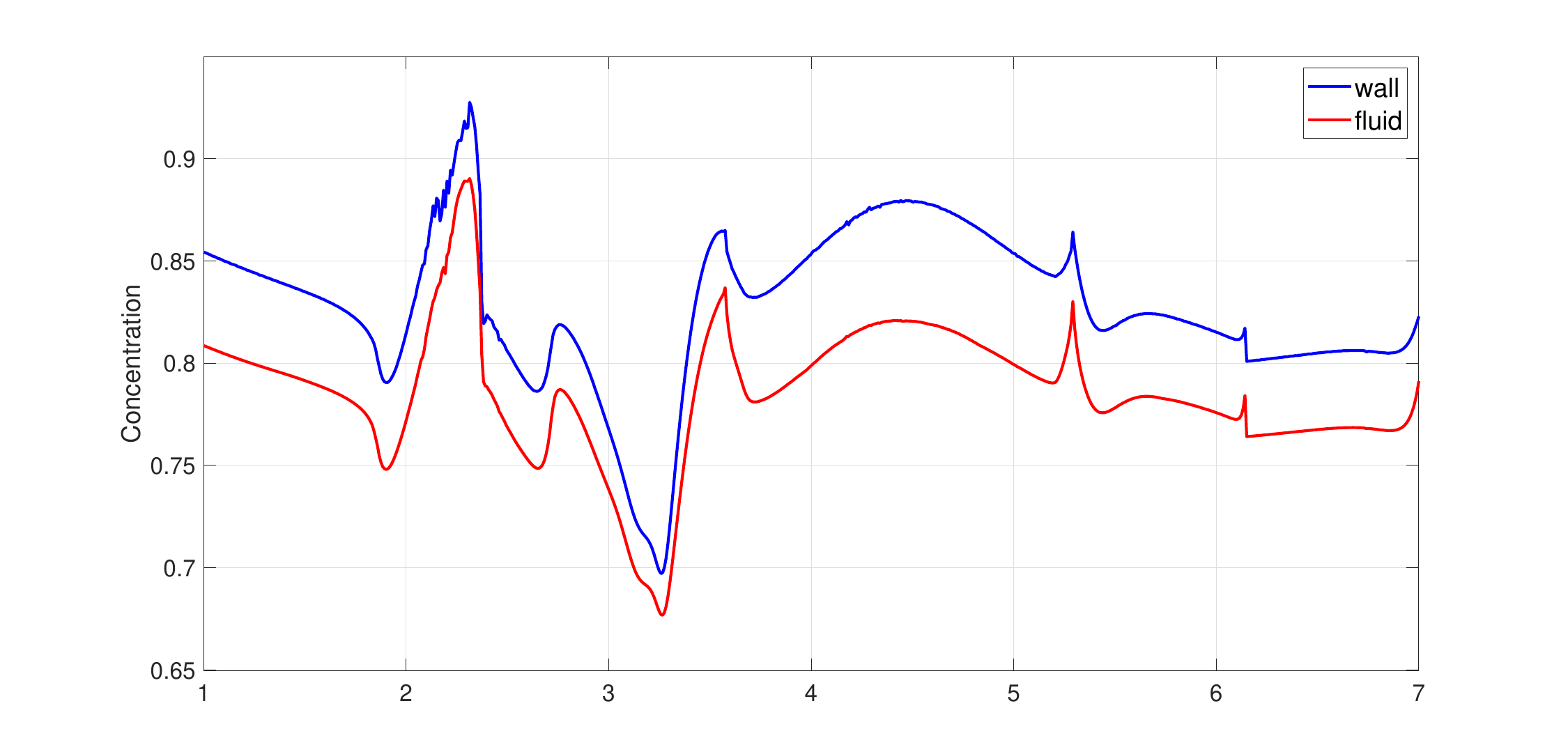}\vspace{-3ex}
\caption{Solute concentration on the wall boundary of the
	artery with a single stenosis and a single aneurysm of
	size 0.2 on each of the upper and lower walls at
	$t=10$ s (left) and $t=30$ s (right).}
\label{fig733}
\end{figure}

\begin{figure}[H]
\centering
\includegraphics[width=65mm,height=42mm]{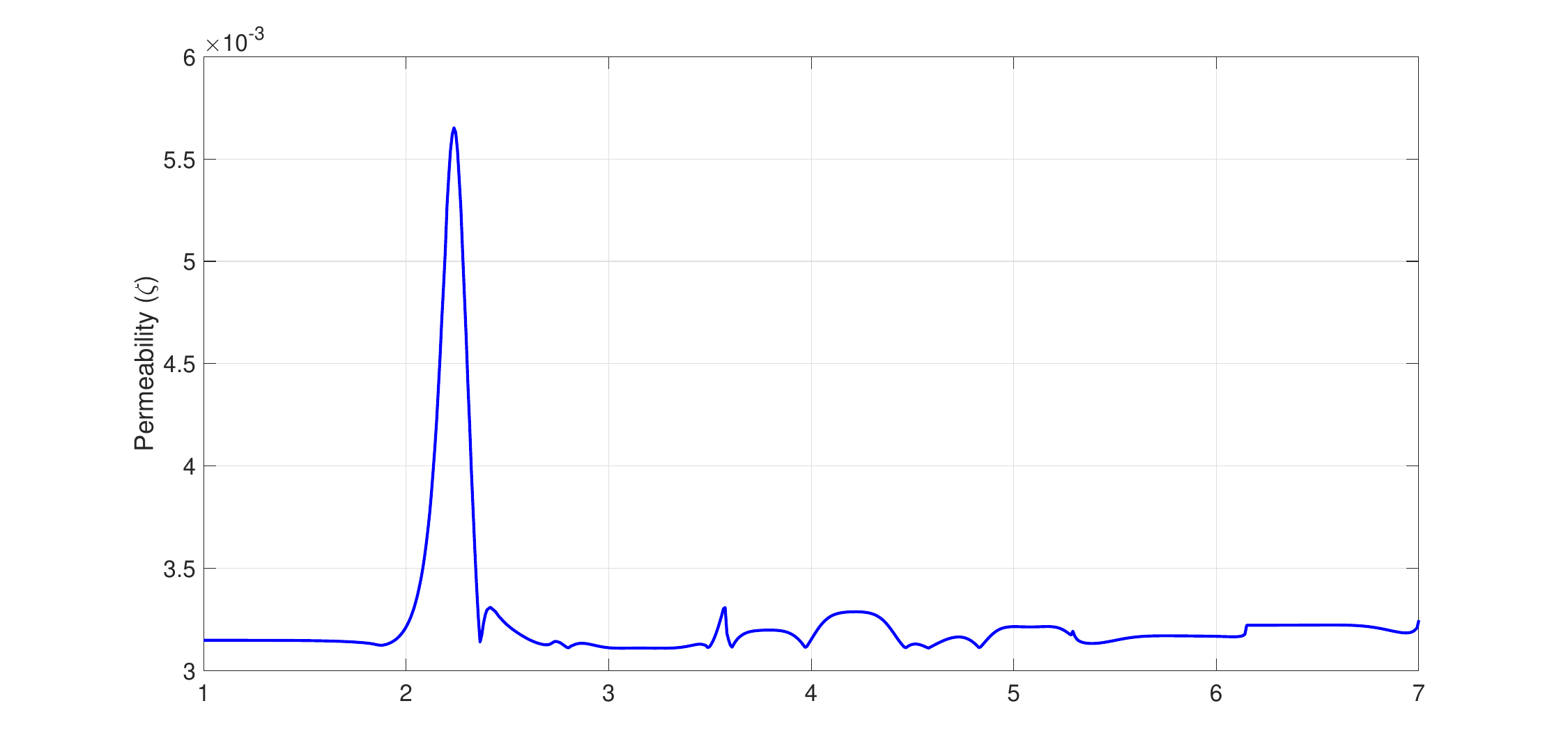}
\includegraphics[width=65mm,height=42mm]{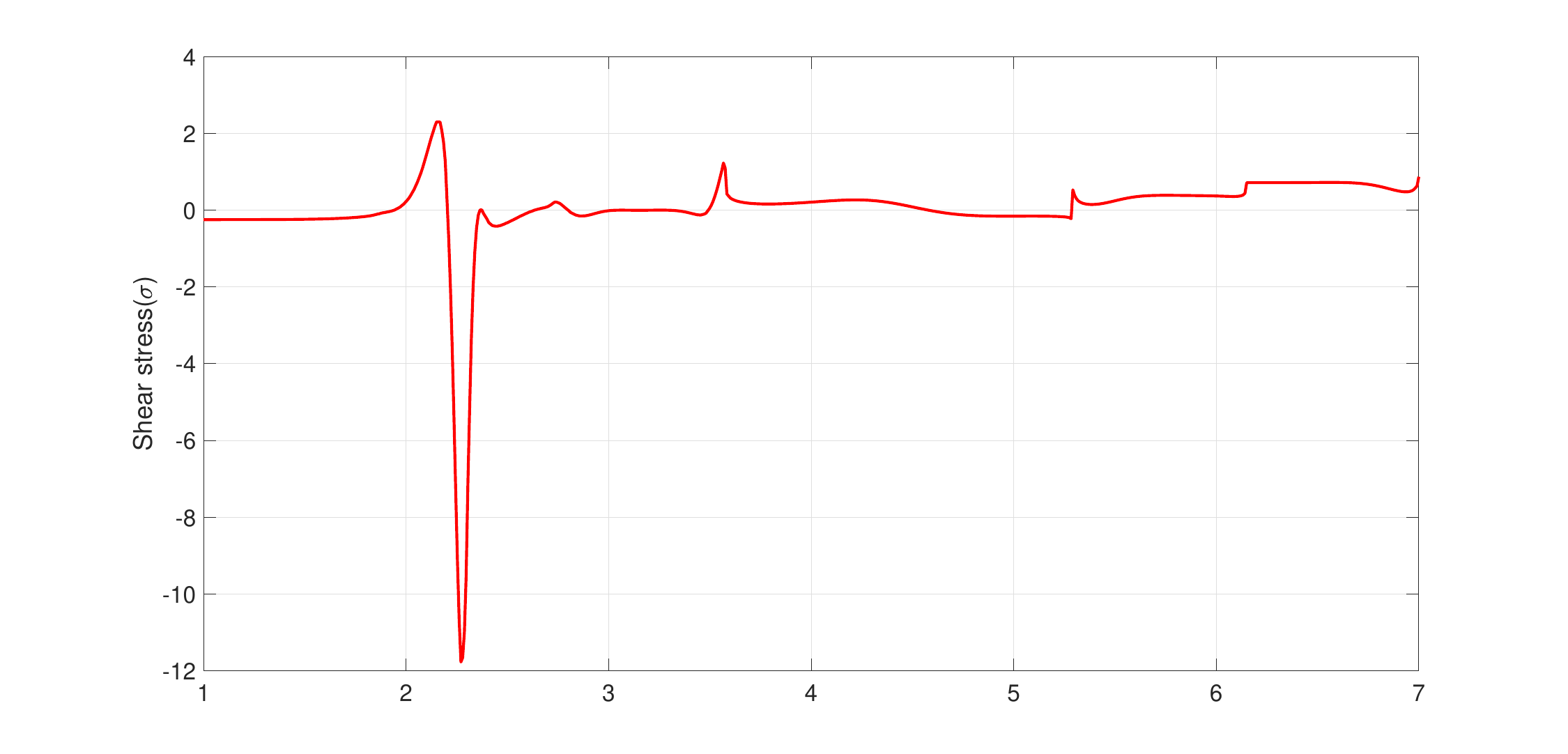}\vspace{-3ex}
\caption{Permeability (left) and shear stress (right)
	at $t=30$ s.}
\label{fig734}
\end{figure}

\begin{figure}[H]
\centering
\includegraphics[width=65mm,height=42mm]{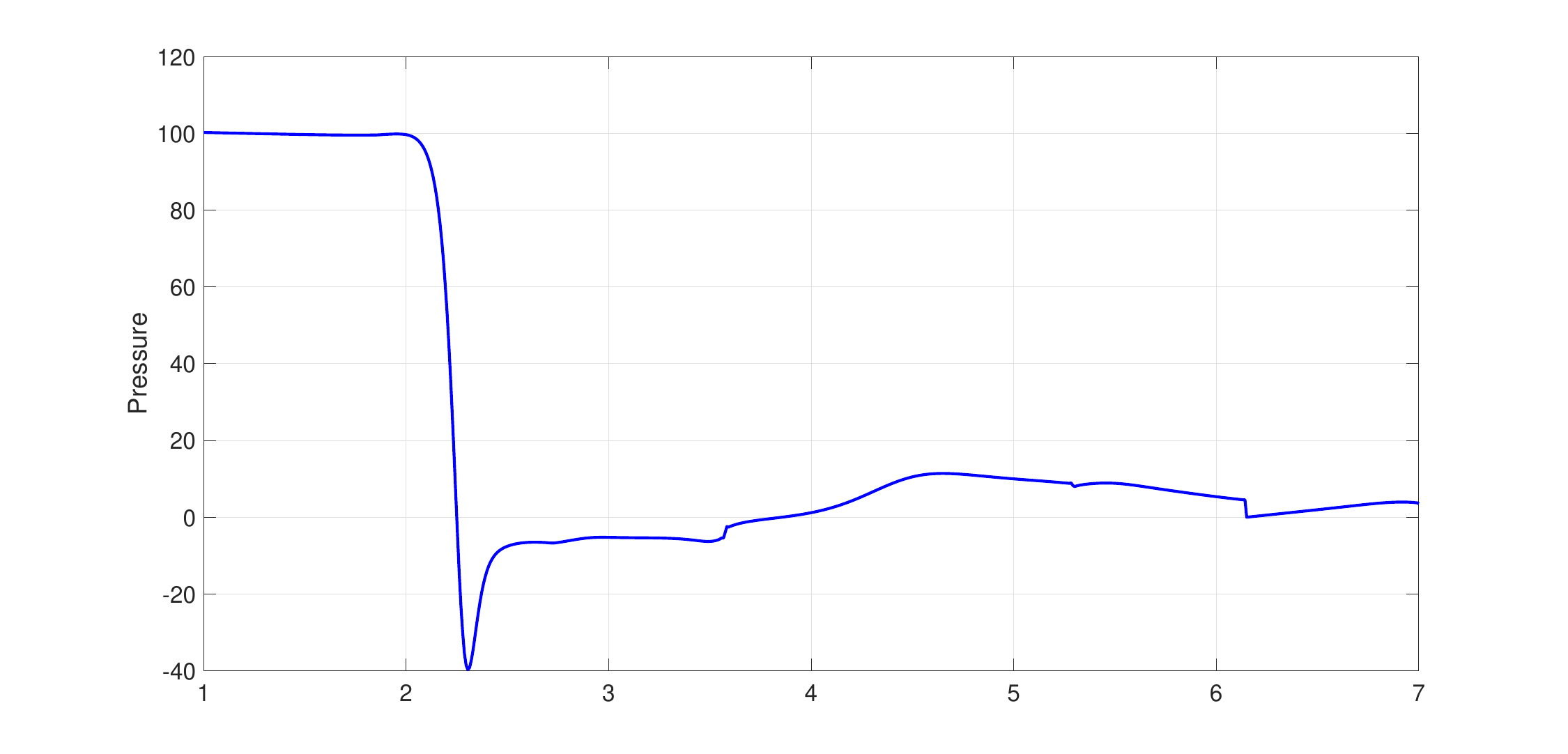}
\includegraphics[width=65mm,height=42mm]{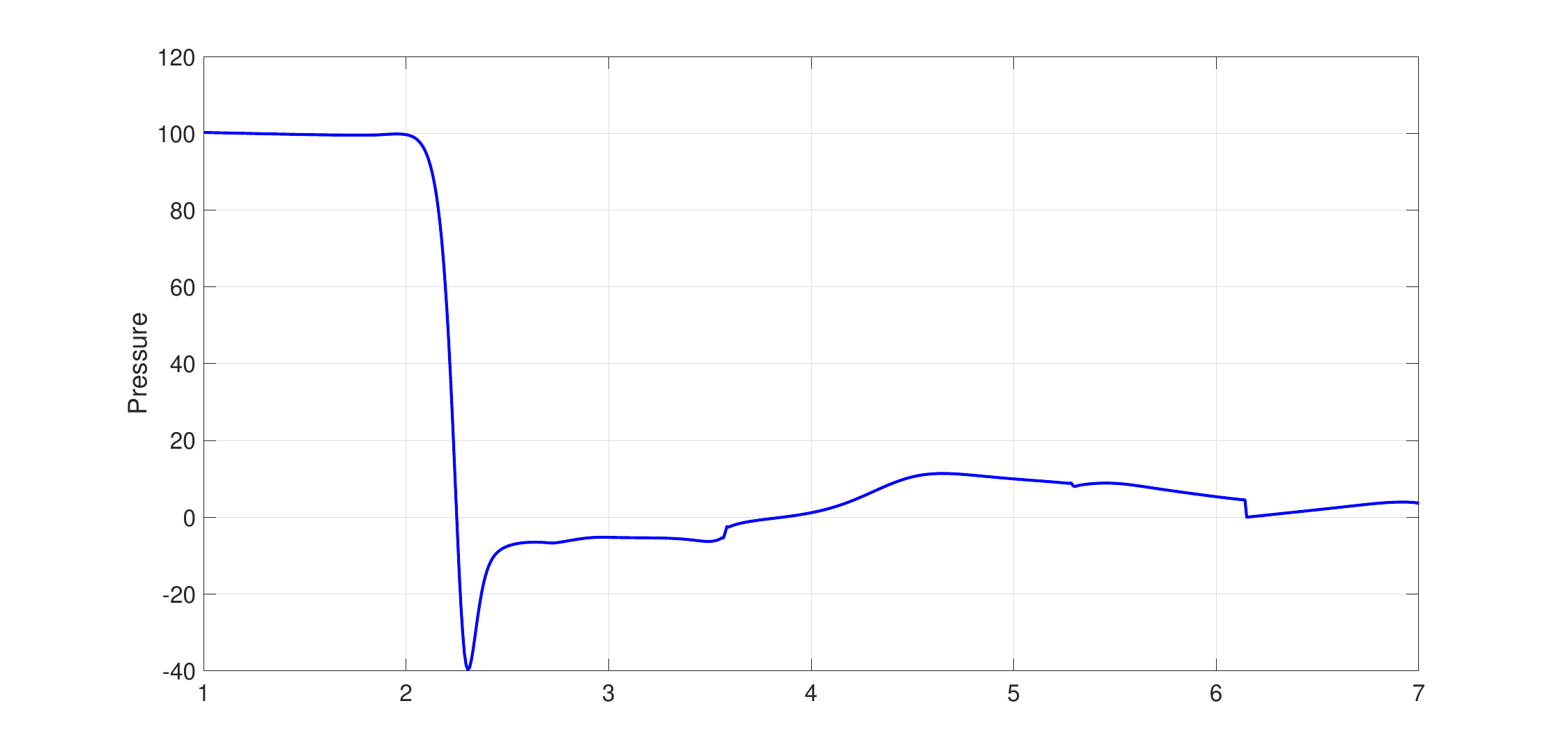}\vspace{-3ex}
\caption{Pressure at $t=10$ s (left) and $t=30$ s (right).}
\label{fig735}
\end{figure}

Figure~\ref{fig733} shows a line graph of the lumen and
arterial wall concentration fields at different times,
$t=10$ s and $t=30$ s. Due to the upper and lower
stenoses and aneurysms, we can observe that both the
lumen and arterial wall concentrations experienced
fluctuations and showed almost similar trends.
Figure~\ref{fig734} shows the trends of permeability
and absolute shear stress on the boundary wall at
$t=30$ s, which confirm the graphical depictions in
Figures~\ref{fig732} and~\ref{fig733}. In
Figure~\ref{fig735}, we present the line graph of
pressure in the fluid at $t=10$ s and $t=30$ s.

\begin{figure}[H]
\centering
\includegraphics[width=65mm,height=42mm]{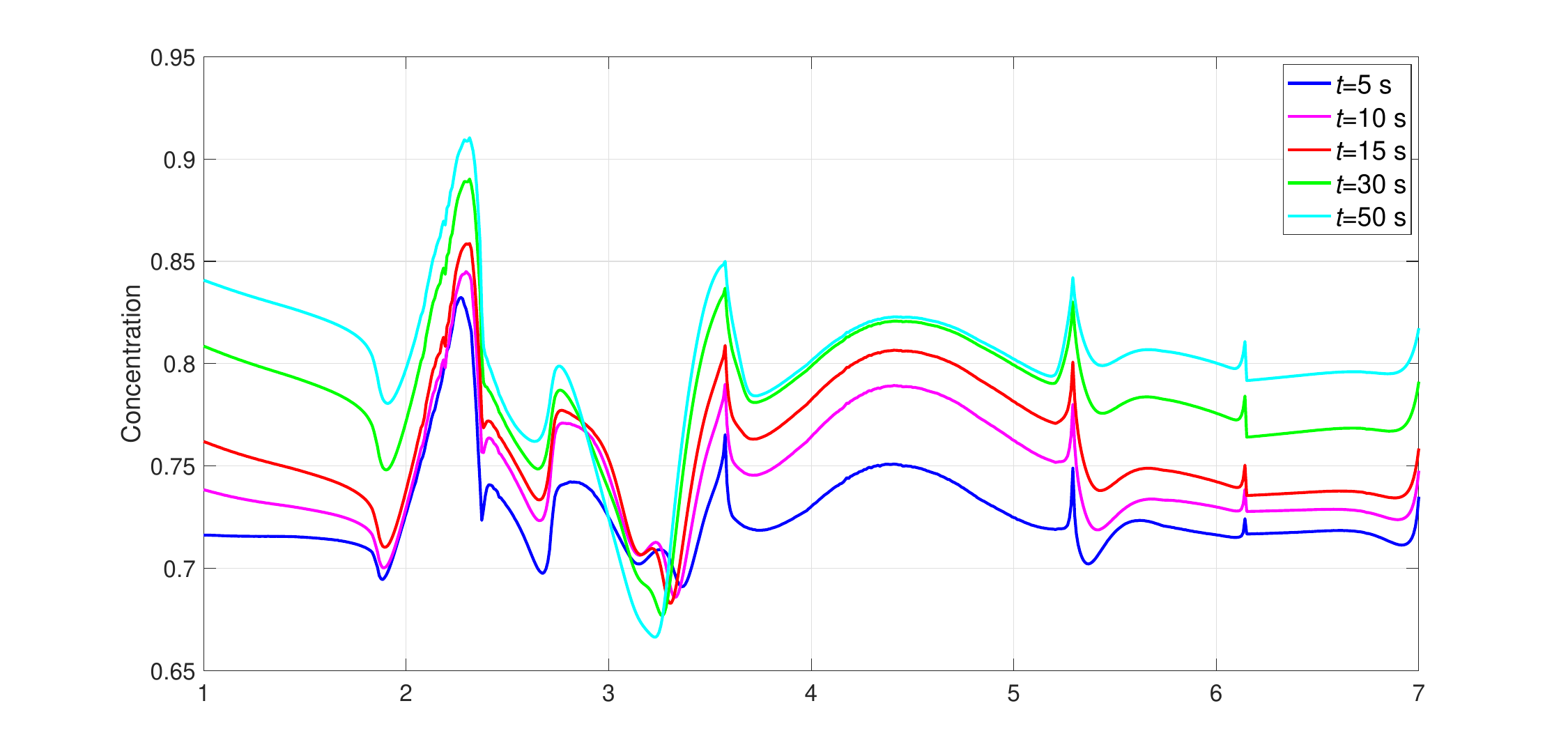}\vspace{-3ex}
\caption{Comparison of solute concentrations on the wall
	boundary of the arterial lumen at different times
	$t=5$, $10$, $15$, $30$, and $50$ s.}
\label{fig736}
\end{figure}

\begin{figure}[H]
\centering
\includegraphics[width=65mm,height=42mm]{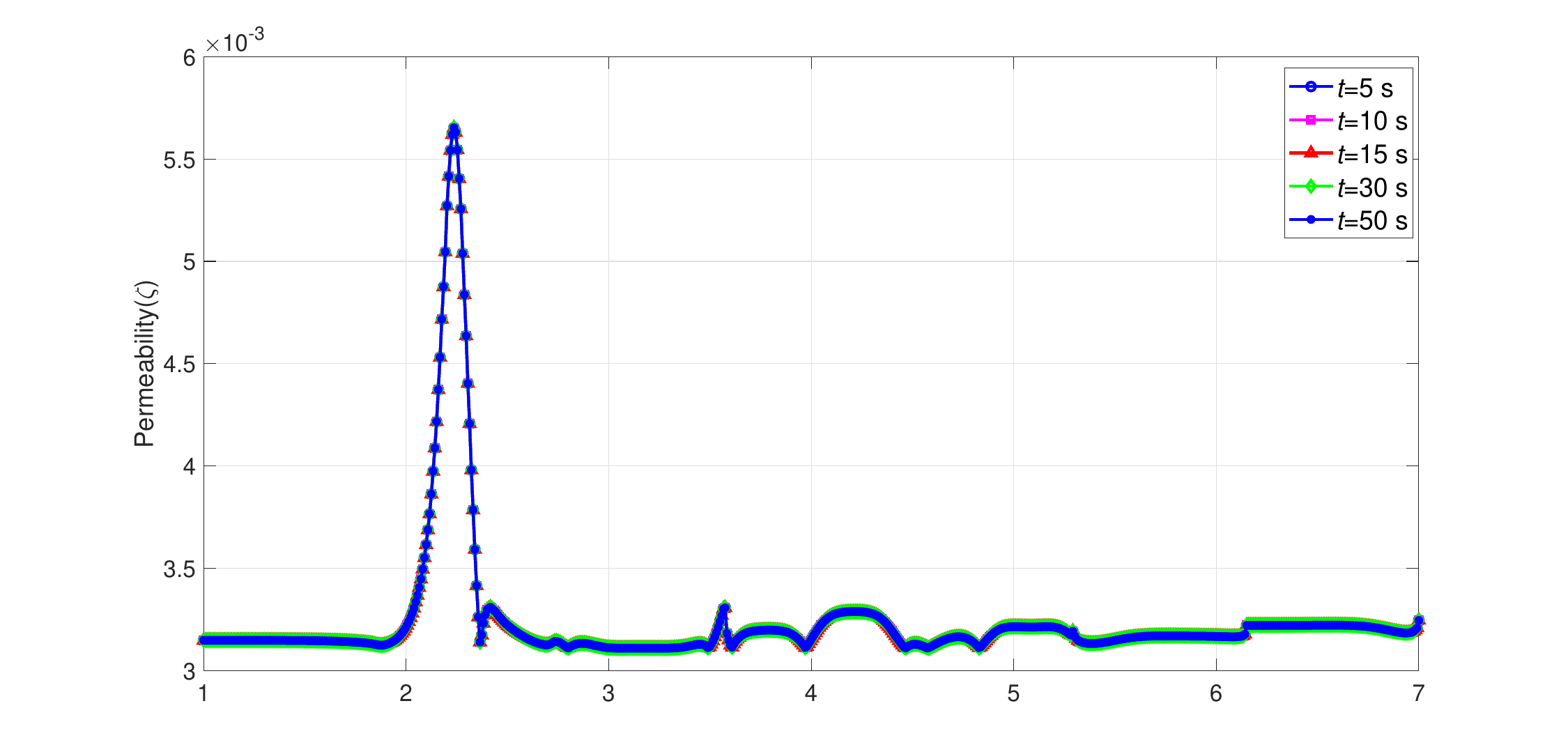}
\includegraphics[width=65mm,height=42mm]{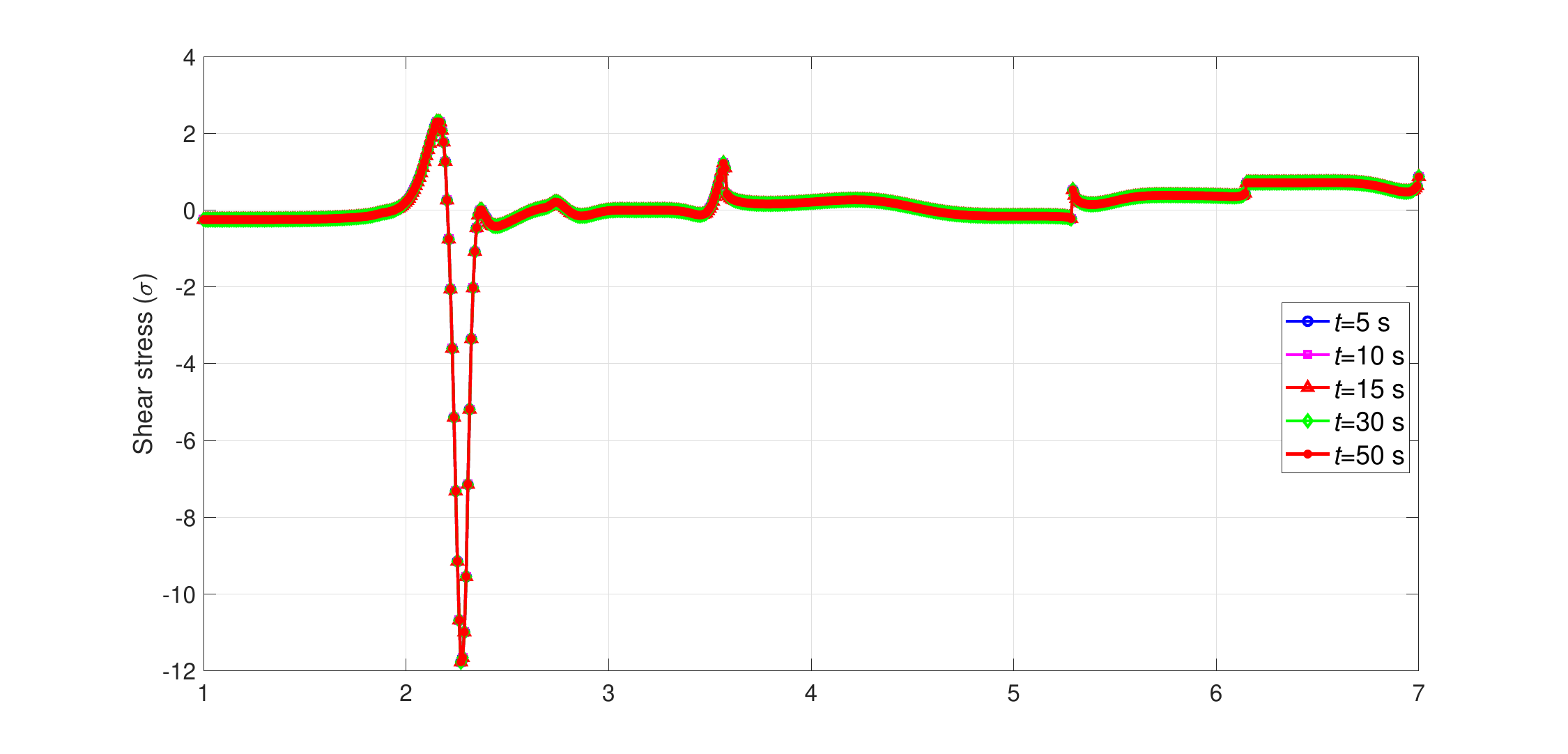}\vspace{-3ex}
\caption{Permeability (left) and shear stress (right)
	at $t=5$, $10$, $15$, $30$, and $50$ s. Our study
	shows nearly identical trends for both permeability
	and shear stress, resulting in overlapping curves.}
\label{fig737}
\end{figure}

\begin{figure}[H]
\centering
\includegraphics[width=65mm,height=42mm]{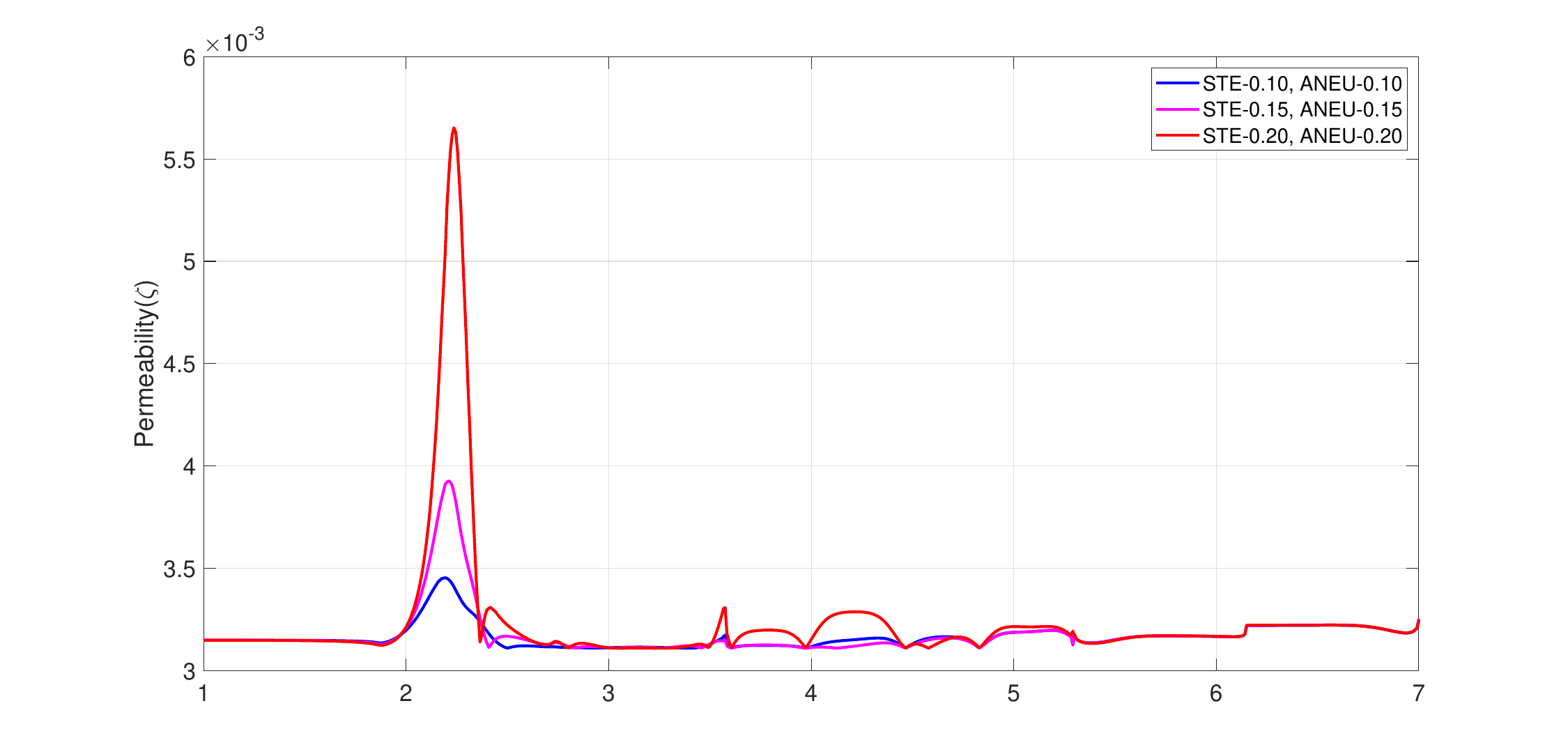}
\includegraphics[width=65mm,height=42mm]{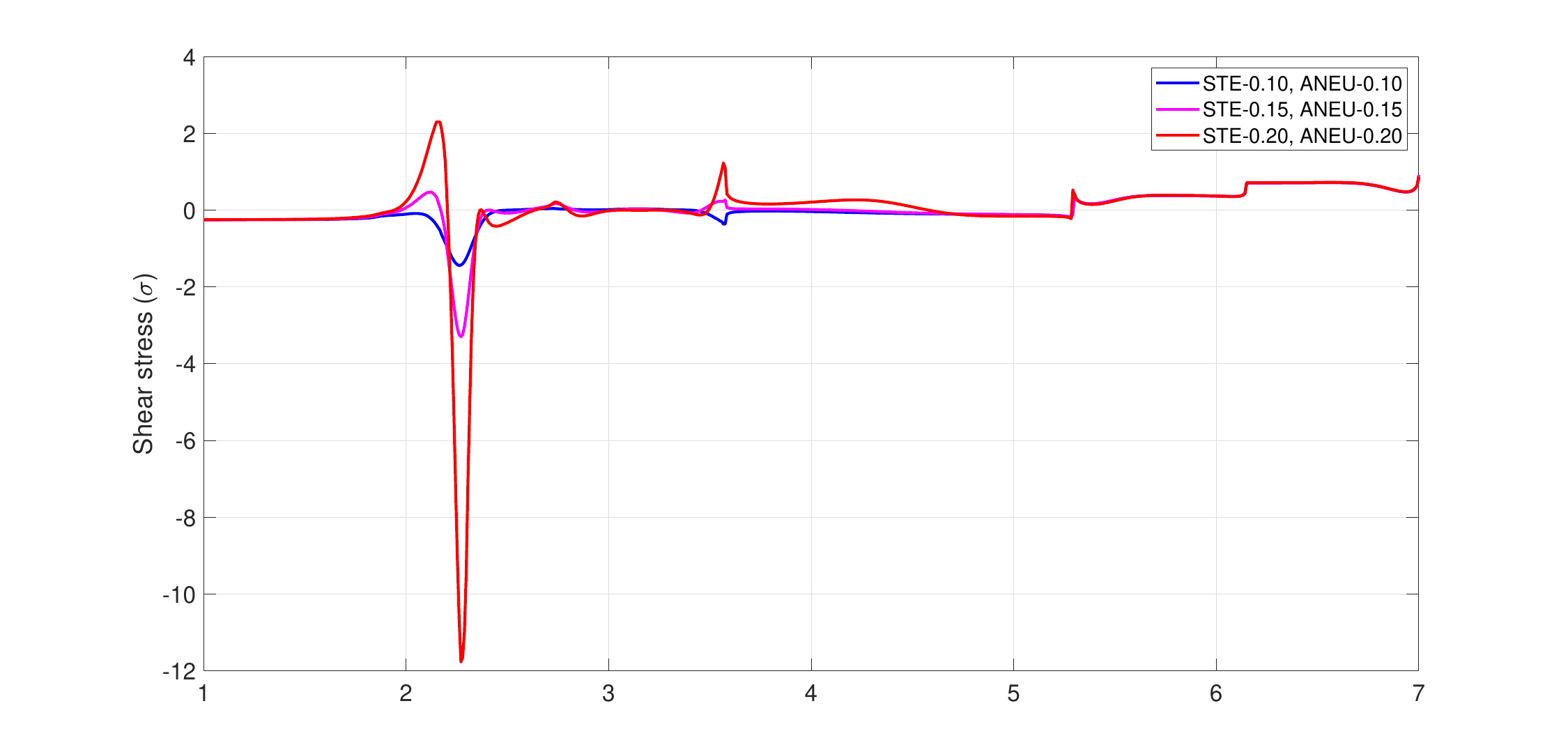}\vspace{-3ex}
\caption{Comparison of permeability (left) and shear stress
	(right) for different stenosis and aneurysm diameters
	at $t=10$ s.}
\label{fig738}
\end{figure}

Figure~\ref{fig736} demonstrates that the solute
concentration escalates as the velocity declines near
the stenosis and aneurysm regions at different times.
Consequently, it is evident that as time increases,
the solute concentration also grows gradually.
Figure~\ref{fig737} shows that permeability and shear
stress individually exhibited nearly identical trends
at different times, resulting in overlapping curves.
Figure~\ref{fig738} illustrates that as the sizes of
the stenosis and aneurysm increased, permeability
showed an upward trend, whereas shear stress decreased.

\subsection{Test cases of physiological interest}

In this section, we utilize a more realistic artery with
upper and lower double stenoses and a single aneurysm
for a test case of physiological interest. This numerical
investigation assesses how fluid--wall models predict
oxygen transport and oxygenation within the arterial wall.

We study a portion of the large artery in the presence
of stationary blood flow and other basic flow conditions.
For the fluid--wall models, we therefore simulate the
solute concentration, permeability, and shear stress.

We describe the luminal and wall regions of the artery
in the following way:

$\Gamma_{f}^{in}=\lbrace(x,y):  x=0, 1\le y\le 0\rbrace$,
$\Gamma_{w}^{in}=\lbrace(x,y): x= 0, 0\le y \le-0.1\rbrace$, 

$\Gamma_{w}^{out}=\lbrace(x,y): x= 12, -0.1\le y \le 0\rbrace$, $\Gamma_{f}^{out}=\lbrace(x,y): x= 12, 0 \le y \le 1\rbrace$,

$\Gamma_{1}=\lbrace(x,y): 0\le x\le 4.5, y=-0.1\rbrace \cup \lbrace(x,y): 4.5\le x \le 5.5 , y=aa\times(1+cos(2\pi t-10\pi))-0.1\rbrace \cup \lbrace(x,y): 5.5\le x \le 6.5,  y=aa\times(1+cos(2\pi t-10\pi))-0.1\rbrace \cup \lbrace(x,y): 6.5\le x \le 7 , y=-0.1\rbrace \cup \lbrace(x,y): 7 \le x \le 7.5 , y=-bb\times(1+cos(2\pi t-13\pi))-0.1\rbrace \cup \lbrace(x,y): 7.5\le x \le 8, y=-bb\times(1+cos(2\pi t-13\pi))-0.1\rbrace \cup \lbrace(x,y):  8 \le x \le 12, y=-0.1\rbrace $,

$\Gamma_{2}=\lbrace(x,y): 12\le x\le 8, y=1\rbrace \cup \lbrace(x,y): 8\le x \le 7 ,y=1+dd\times(1+cos(2\pi t-13\pi))\rbrace \cup \lbrace(x,y): 7 \le x \le 6.5,  y=1\rbrace \cup \lbrace(x,y): 6.5\le x \le 4.5 , y=1-cc\times(1+cos(2\pi t-10\pi))\rbrace \cup \lbrace(x,y): 4.5 \le x \le 0 , y=1\rbrace  $, and

$\Gamma=\lbrace(x,y): 12\le x\le 8, y=0\rbrace \cup \lbrace(x,y): 8\le x \le 7 ,y=-bb\times(1+cos(2\pi t-13\pi))\rbrace \cup \lbrace(x,y): 7 \le x \le 6.5,  y=0\rbrace \cup \lbrace(x,y): 6.5\le x \le 4.5 , y=aa\times(1+cos(2\pi t-10\pi))\rbrace \cup \lbrace(x,y): 4.5 \le x \le 0 , y=0\rbrace.$

We take into account a parabolic profile
$\vec{u}_{x}=15(y-3.5)(4.5-y)$ and $\vec{u}_{y}=0$
as the inflow boundary condition for blood flow in
the lumen subdomain. However, constant inflow boundary
conditions are applied to the concentrations, with
$\theta_{f}=1.0~\mathrm{g\,cm^{-3}}$ prescribed on
$\Gamma_{f}^{in}$ in the lumen region and
$\theta_{w}=0.5~\mathrm{g\,cm^{-3}}$ prescribed on
$\Gamma_{w}^{in}$ in the arterial wall region.

We assign the parameter values as follows: the blood
viscosity $\nu=0.033~\mathrm{cm^{2}\,s^{-1}}$ and the
wall diffusivity
$\mu_{f}=\mu_{w}=5\times10^{-5}~\mathrm{cm^{2}\,s^{-1}}$.
The wall permeability $\zeta$ depends on the shear
stress $\sigma(\vec{u})$ and is expressed as
$\zeta=K_{1}+K_{2}|\sigma(\vec{u})|$, where
$K_{1}=3.11\times10^{-3}~\mathrm{cm^{-1}\,s^{-1}}$
and
$K_{2}=1.57\times10^{-4}~\mathrm{cm^{3}\,dyn^{-1}\,s^{-1}}$
\cite{GRapKPUL,GRappKNum}. The final simulation times,
time-step size, and mesh size are specified as
$t=10$ and $30$ s, $\Delta t=0.1$ s, and
$h=0.01$ cm, respectively.

\begin{figure}[H]
\centering
\includegraphics[width=101mm,height=25mm]{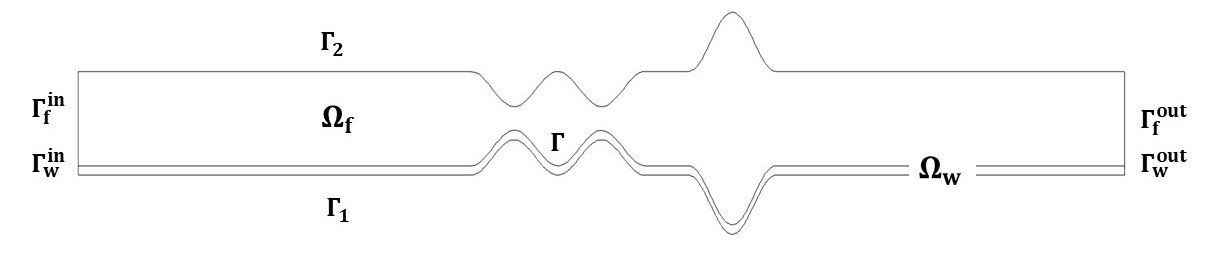}\vspace{-1ex}
\includegraphics[width=118mm,height=45mm]{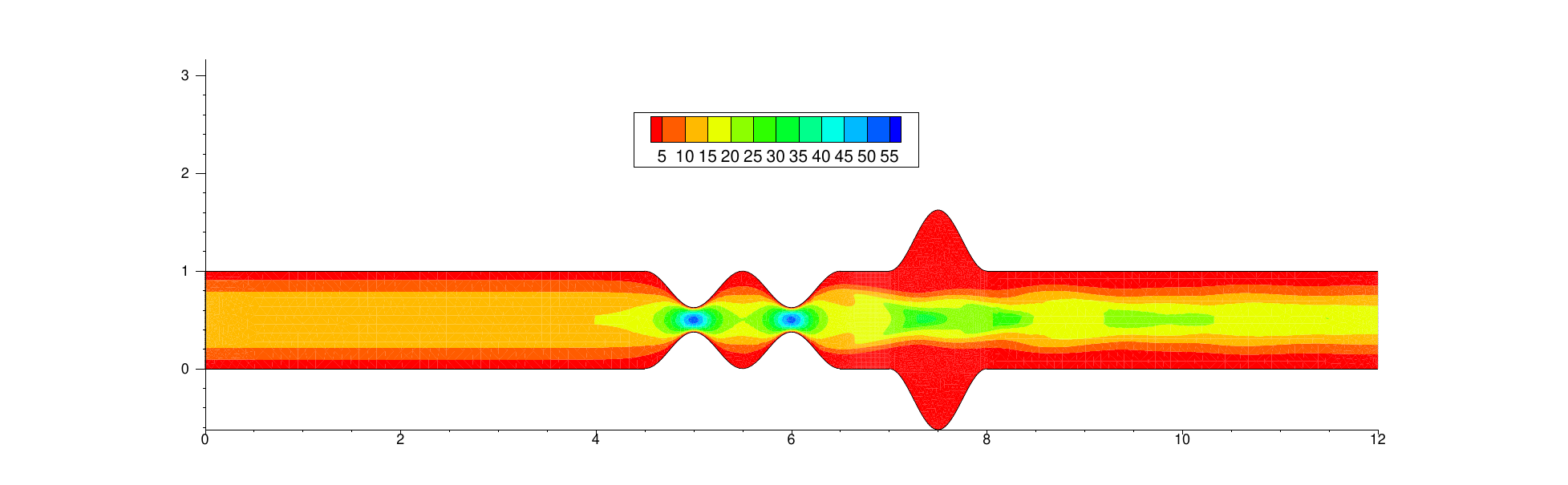}\vspace{-3ex}
\includegraphics[width=118mm,height=45mm]{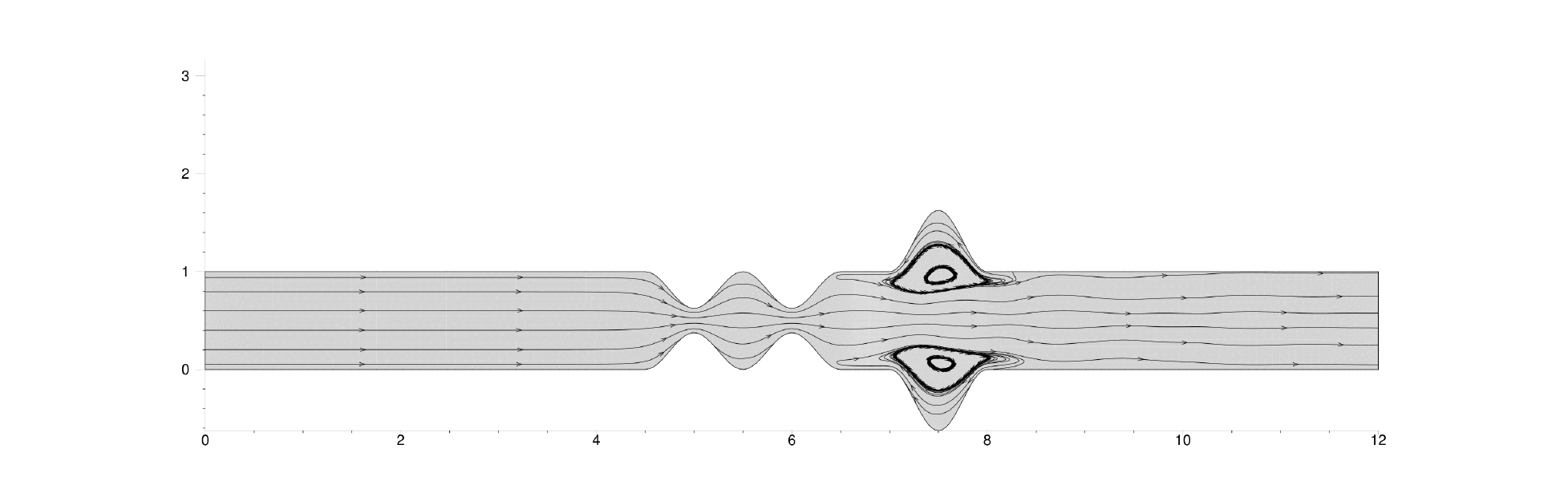}\vspace{-3ex}
\caption{Pictorial representation of the reference domain
	(top), velocity profile (middle), and streamlines (bottom)
	in the arterial lumen for a stenosis size of $aa=1.5$
	and an aneurysm size of $bb=2.5$ at $t=30$ s.}
\label{Mode}
\end{figure}

\begin{figure}[H]
\centering\vspace{-6ex}
\includegraphics[width=118mm,height=45mm]{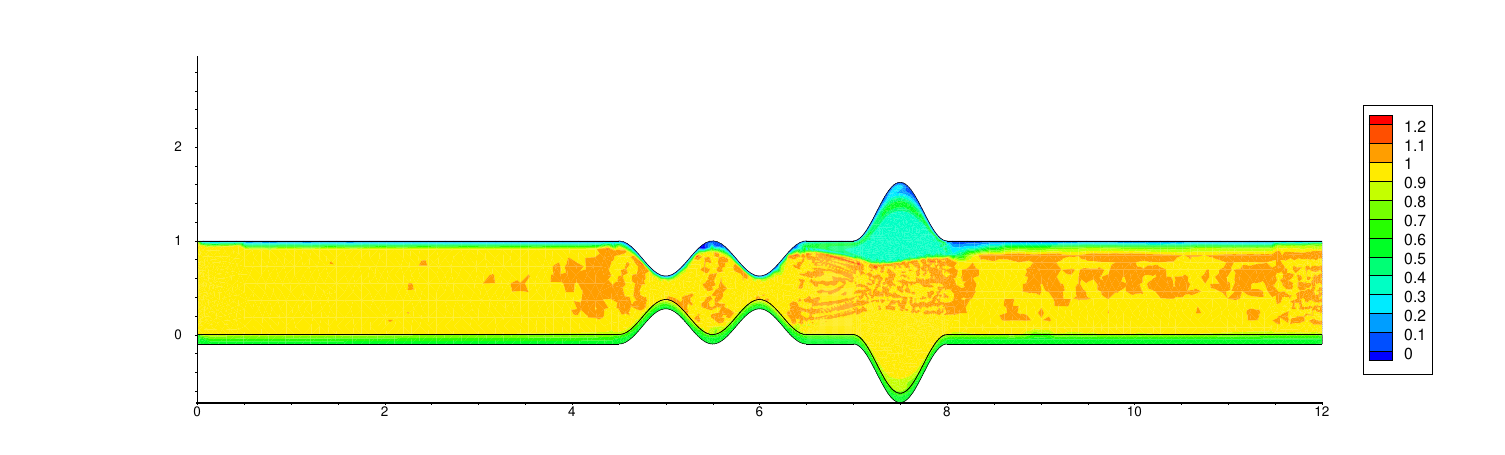}\vspace{-3ex}
\caption{Pictorial representation of solute concentration
	on the wall boundary for a stenosis size of $aa=1.5$
	and an aneurysm size of $bb=2.5$ at $t=30$ s.}
\label{fig739}
\end{figure}

\begin{figure}[H]
\centering
\includegraphics[width=65mm,height=42mm]{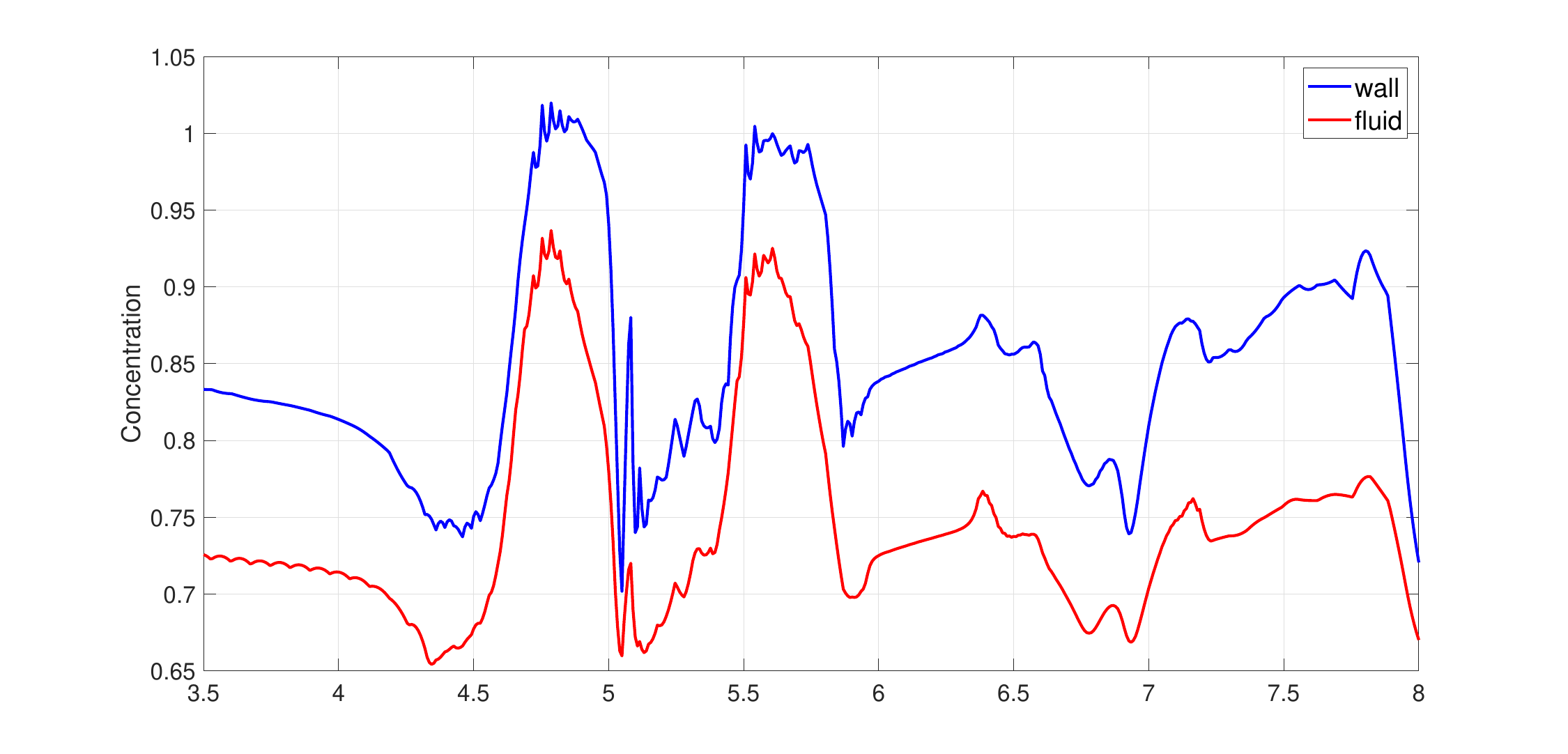}
\includegraphics[width=65mm,height=42mm]{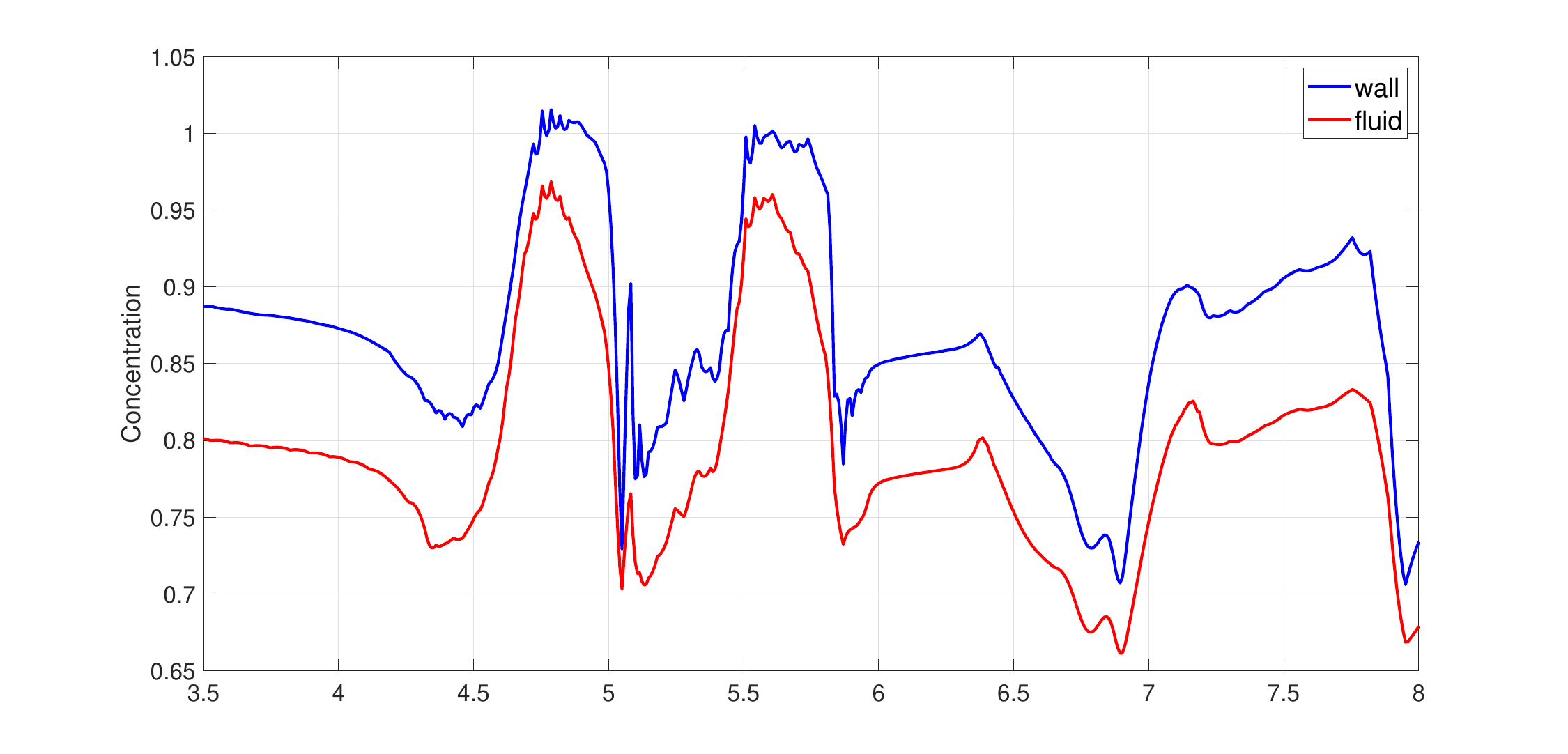}\vspace{-3ex}
\caption{A graphical representation of the solute
	concentration on the wall boundary, with blue and red
	lines indicating the concentration profiles at $t=10$ s
	(left) and $t=30$ s (right).}
\label{fig740}
\end{figure}

From Figure~\ref{Mode}, we can see that the velocity
profile (middle) exhibits irregular contours as several
stenoses and an aneurysm affect the flow in the large
artery. As the stenosis gradually increased in severity,
the magnitude of the velocity increased at the narrowed
part of the artery. As the stenosis grows in severity
and the aneurysm becomes larger, the formation of
recirculation is observed. However, increasing the size
of the dilation decreases the magnitude of the aneurysm.

Moreover, the concentration contours in
Figure~\ref{fig740} demonstrate higher values at the
point of greatest arterial constriction and rise as
the stenosis becomes larger.

\begin{figure}[H]
\centering
\includegraphics[width=65mm,height=42mm]{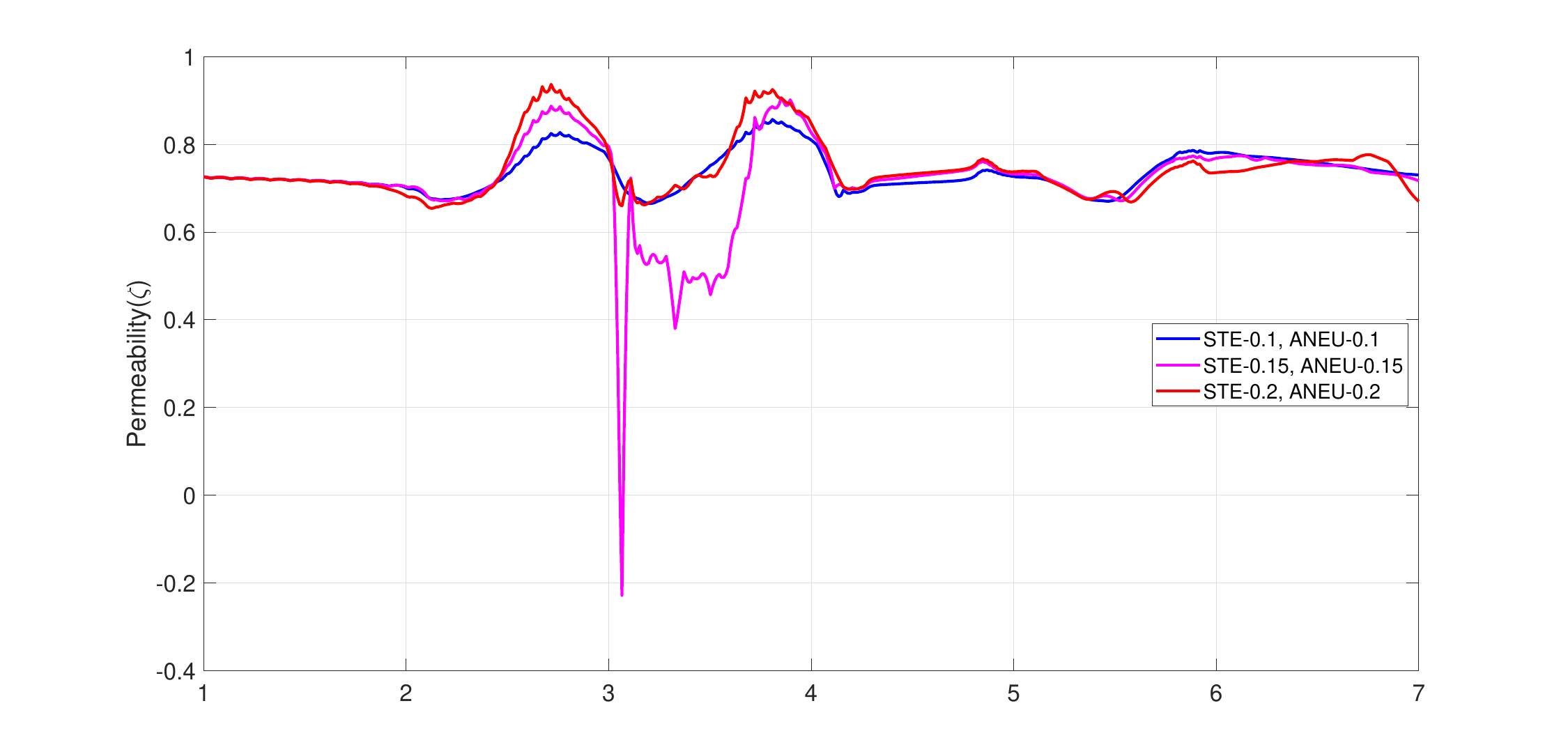}\vspace{-3ex}
\caption{Illustration of the solute concentration on the
	wall boundary for three different sizes of stenoses and
	aneurysms in the artery with two stenoses and one aneurysm
	on each of the upper and lower walls at $t=10$ s.}
\label{fig741}
\end{figure}

In Figure~\ref{fig741}, we compare three distinct sizes
of stenoses and aneurysms. The results indicate that
the flow speed on the upstream side of the stenosis is
higher than that on the downstream side, resulting in
an increase in absolute shear stress and permeability.

\begin{figure}[H]
\centering
\includegraphics[width=65mm,height=42mm]{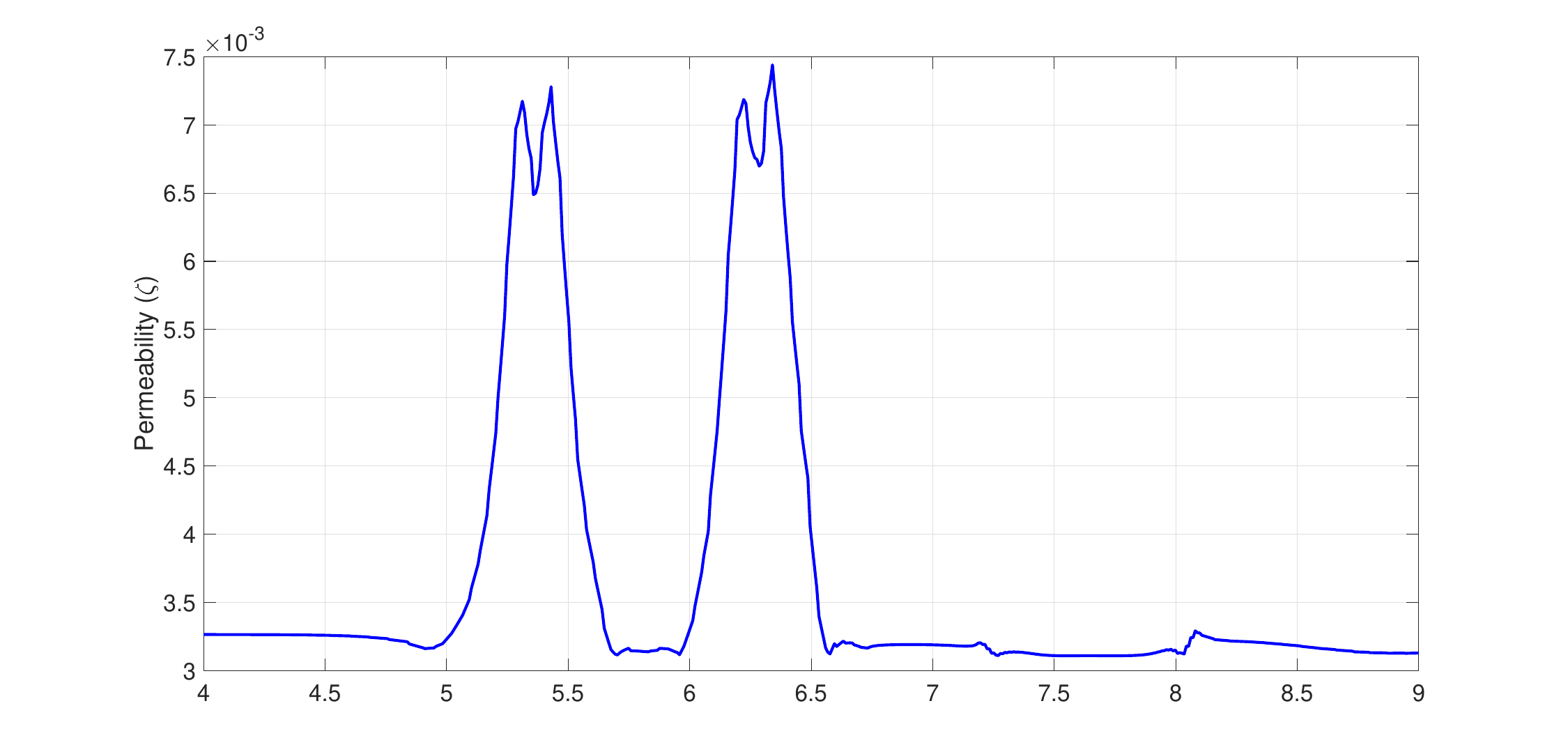}
\includegraphics[width=65mm,height=42mm]{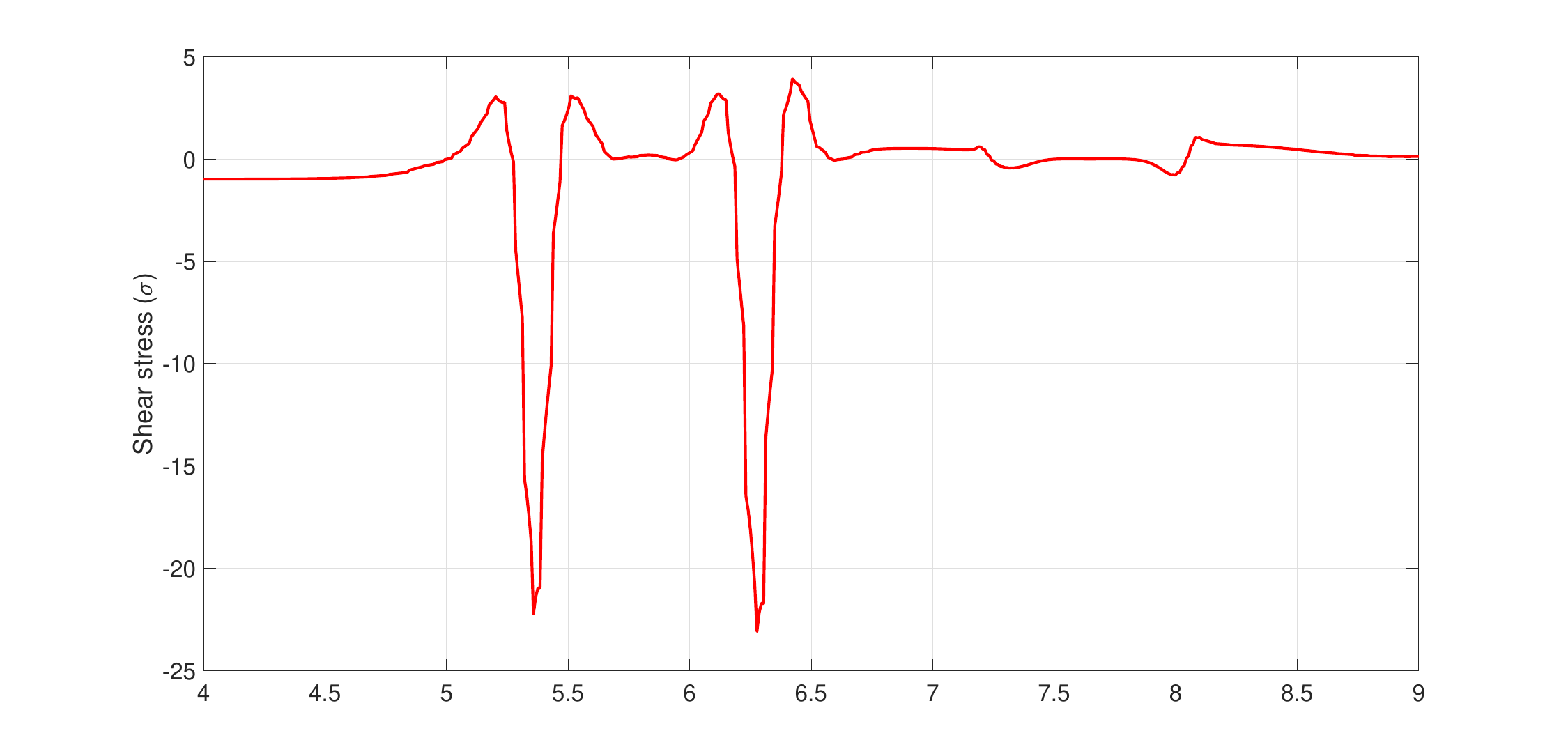}\vspace{-3ex}
\caption{Illustration of the arterial wall permeability
	and shear stress on $\Gamma$ at $t=30$ s obtained using
	the implicit-explicit scheme.}
\label{fig742}
\end{figure}

\begin{figure}[H]
\centering
\includegraphics[width=65mm,height=42mm]{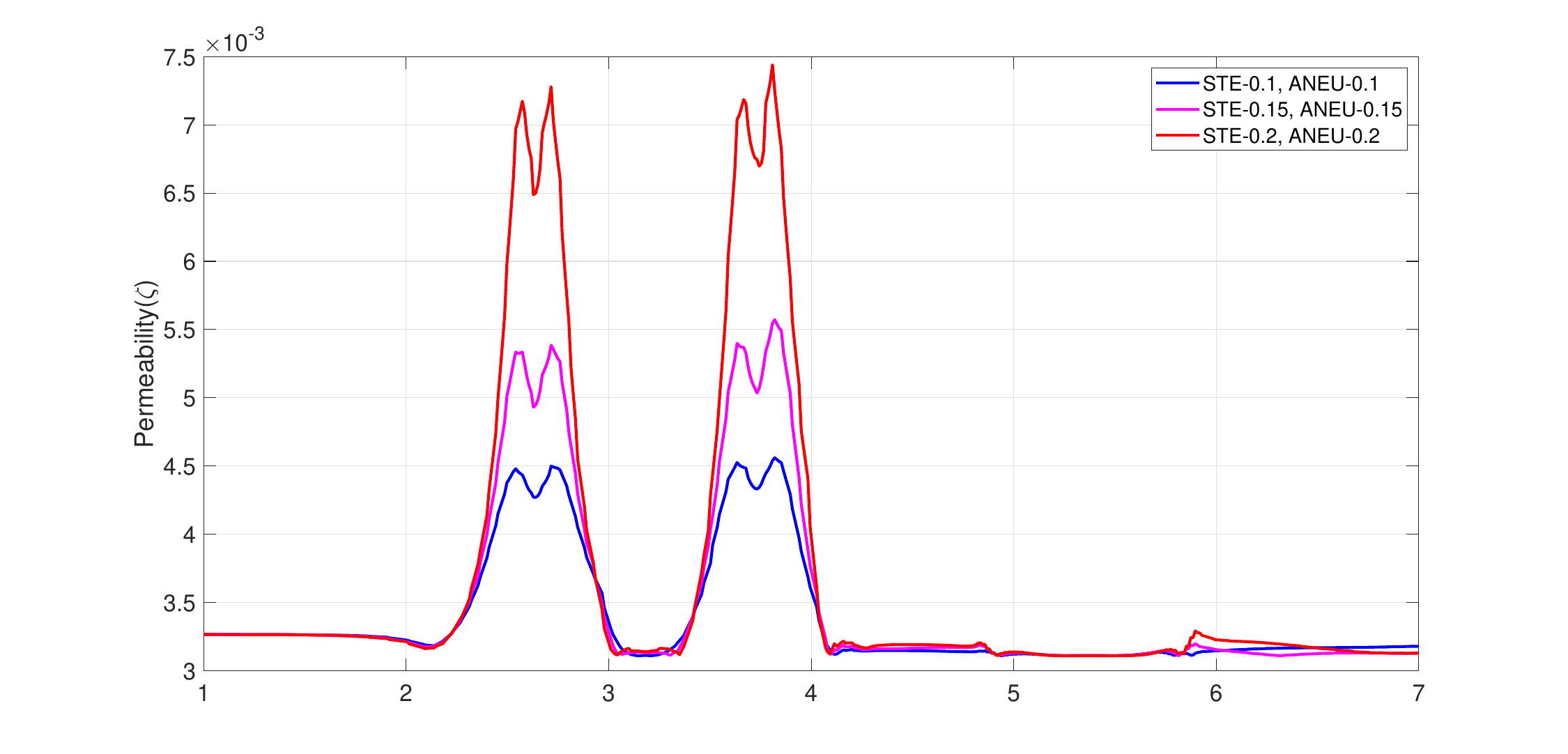}
\includegraphics[width=65mm,height=42mm]{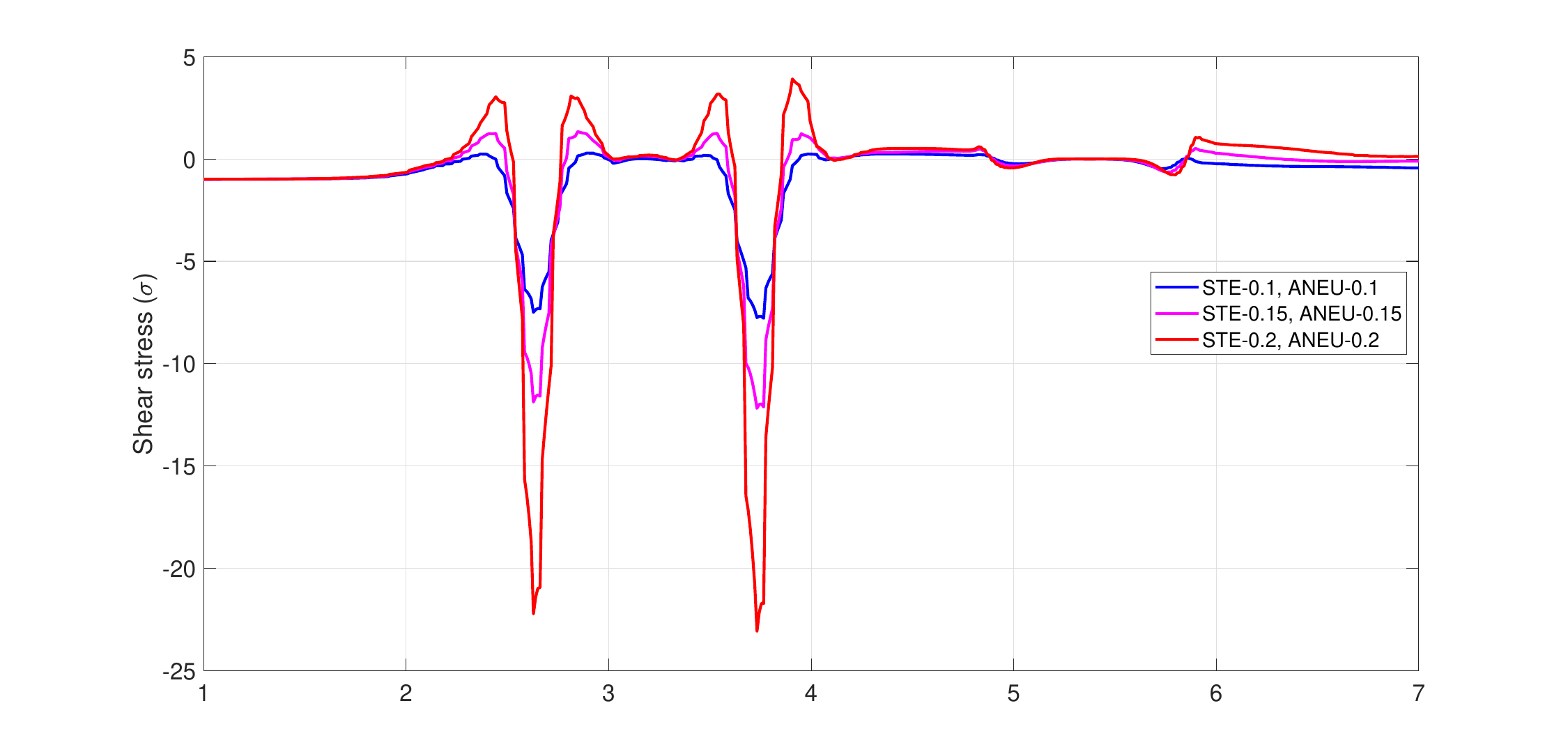}\vspace{-3ex}
\caption{Comparison of the arterial wall permeability and
	shear stress on $\Gamma$ for different sizes of stenoses
	and aneurysms in the artery with two stenoses and one
	aneurysm on each of the upper and lower walls at $t=30$ s
	using the implicit-explicit scheme.}
\label{fig743}
\end{figure}

The patterns of shear stress and permeability at the
interface are shown in Figure~\ref{fig742}. It can be
seen that the shear stress reaches its maximum value
at the narrowest part of the artery, resulting in an
increase in solute transport toward the wall. Finally,
Figure~\ref{fig743} shows that as the sizes of the
stenoses and aneurysms increase slightly, the absolute
permeability and shear stress increase moderately.

\section{Conclusion}
\label{con}

In this contribution, we propose and analyze efficient
finite element algorithms for a realistic and complex
blood solute dynamics model. The time-dependent NSEs
govern blood flow in the arterial lumen, while the
advection--diffusion equation describes luminal solute
transport. The pure diffusion equation models solute
transport in the arterial wall. The transmission of
solutes between the lumen and the arterial wall occurs
through a semipermeable membrane, which serves as the
interface. Two coupling conditions are imposed to
capture the interfacial effects.

We first propose a fully coupled scheme based on the
traditional variational formulation. To enhance
computational efficiency, we develop semi-decoupled
and fully decoupled implicit--explicit schemes.
The proposed FDIMEXS reduces the global nonlinear
problem to three independent linear subproblems at
each time step, which can be solved in parallel.
Under the stated assumptions, we rigorously establish
the unconditional stability and optimal convergence
of the FDIMEXS, with an error estimate of
$O(\Delta t+h^2)$ for the velocity and solute
concentrations.

Four numerical experiments on two-dimensional
computational domains are performed to verify the
proposed numerical methods and investigate the
features of the blood solute dynamics model.
In the first numerical experiment, we observe optimal
second-order spatial and first-order temporal
convergence rates for all three schemes. The numerical
results demonstrate that the FDIMEXS substantially
reduces the computational cost compared with the
FCS and SDIMEXS. In particular, for $h=1/64$ and
$\Delta t=0.0002$, the FDIMEXS achieves a speedup
of approximately $13.3$ and $1.7$ compared with
the FCS and SDIMEXS, respectively.

In the second numerical experiment, we investigate
the effects of varying stenosis and aneurysm sizes
and inflow rates on flow speed, streamlines, solute
concentration, and pressure distribution in bifurcated
arteries. The numerical results indicate that increasing
the severity of stenoses and aneurysms significantly
alters the flow patterns, promotes the formation of
recirculation regions, and affects the solute
concentration and pressure distribution. In the third
numerical experiment, we investigate solute
concentration, permeability, and shear stress for
various sizes of stenoses and aneurysms. We also
compare these quantities and the fluid pressure at
different times. Finally, in the fourth numerical
experiment, we consider a more realistic arterial
geometry of physiological interest, with two stenoses
and one aneurysm on each of the upper and lower walls.
The results indicate that the magnitude of the wall
shear stress reaches its maximum near the narrowest
part of the artery, leading to increased permeability
and enhanced solute transport into the arterial wall.

Our long-term goal is to develop a multilayered model
of more realistic arterial structures to investigate
the effects of stenoses and aneurysms in greater depth.
The transport of macromolecules through the arterial
wall and their subsequent accumulation within the wall
play an important role in the progression of
atherosclerosis, a slowly progressive disease of large
and medium-sized arteries. Furthermore, we plan to
perform three-dimensional simulations on curved
computational domains using high-performance computing
to gain a more comprehensive understanding of blood
component dynamics and the effects of arteriosclerosis
and aneurysms.

From a numerical perspective, we plan to extend the
FDIMEXS to a second-order-in-time penalty-projection
scheme by further decoupling the velocity and pressure
computations. Following the recent work in
\cite{Islam2026efficient}, we also aim to develop an
efficient ensemble-based uncertainty quantification
framework in which all realizations share a common
coefficient matrix for each subproblem at each time
step, thereby substantially reducing computational
costs. Finally, future research
will focus on subject-specific investigations to
assess the feasibility of using the model's predictions
to improve disease diagnosis and management.

\medskip
\noindent
\textbf{Declaration of Generative AI Use.}
During the preparation of this manuscript, the authors
used AI-assisted tools to identify typographical errors.

\section{Appendix} \label{Appendix-A}$ \Gamma_{f}^{in}=\lbrace(x,y): x=0, 4.5\leq y\leq 3.5\rbrace$ and $\Gamma_{f}^{out}=\lbrace(x,y): 7\le x\le 7.3, y=0\rbrace \cup \lbrace(x,y): x = 8.4, 1\le y\le 1.3\rbrace \cup \lbrace(x,y): x = 10, 2\le y\le 2.3\rbrace \cup \lbrace(x,y): x = 10, 3.2\le y\le 3.5\rbrace \cup \lbrace(x,y): x = 10, 4.5\le y\le 4.8\rbrace \cup \lbrace(x,y): x = 10, 5.7\le y\le 6\rbrace \cup \lbrace(x,y): x = 8.4, 6.7\le y\le 7\rbrace \cup \lbrace(x,y): 7.3\le x\le 7, y=8\rbrace$,

$\Gamma_{fw}=\lbrace(x,y):4\leq x\leq 0,  y=3.5\rbrace \cup \lbrace(x,y):6\leq x\leq 4, y = p1 \times t+5.5\rbrace
\cup  \lbrace(x,y):7\leq x\leq 6, y = p2 \times t + 11.5\rbrace \cup  \lbrace(x,y):x = 7, 0\leq y\leq 1\rbrace  \cup \lbrace(x,y):x = 7.3, 1\leq y\leq 0\rbrace \cup \lbrace(x,y):8.4\leq x\leq 7.3, y = 1\rbrace \cup \lbrace(x,y):7.3\leq x\leq 8.4,  y = 1.3\rbrace 
\cup \lbrace(x,y):6.5\leq x\leq 7.3,  y = p2 \times t + 12.25\rbrace \cup \lbrace(x,y):9\leq x\leq 6.5,   y = 2.5\rbrace \cup \lbrace(x,y):10\leq x\leq 9,  y = p1 \times t + 7\rbrace
\cup \lbrace(x,y):9.2\leq x\leq 10,   y = p1 \times t + 7.925\rbrace \cup \lbrace(x,y):10\leq x\leq 9.2,   y = -p3 \times t-2.425 \rbrace \cup \lbrace(x,y):10\leq x\leq 9,    y = p1\times t + 9.5\rbrace
\cup \lbrace(x,y):9\leq x\leq 6.5,     y = 5 \rbrace\cup \lbrace(x,y):6.5\leq x\leq 4.5,    y = -p1\times t + 1.75 \rbrace \cup \lbrace(x,y):4.5\leq x\leq 6.5,     y = p1 \times t + 6.25 \rbrace
\cup \lbrace(x,y):6.5\leq x\leq 9,     y = 3 \rbrace \cup \lbrace(x,y):9\leq x\leq 10,     y = -p1\times t -1.5 \rbrace \cup \lbrace(x,y):9.2\leq x\leq 10,   y = p3 \times t + 10.425 \rbrace \cup \lbrace(x,y):10\leq x\leq 9.2,   y = -p3 \times t + 0.075\rbrace
\cup \lbrace(x,y):9\leq x\leq 10,    y = -p1\times t + 1 \rbrace \cup \lbrace(x,y):6.5\leq x\leq 9,     y = 5.5 \rbrace \cup \lbrace(x,y):7.3\leq x\leq 6.5,     y = -p2 \times t -4.25 \rbrace
\cup \lbrace(x,y):8.4\leq x\leq 7.3,   y = 6.7 \rbrace \cup \lbrace(x,y):7.3\leq x\leq 8.4,    y = 7\rbrace \cup \lbrace(x,y): x = 7.3,  8\leq y\leq 7 \rbrace
\cup \lbrace(x,y):  x = 7,  7\leq y\leq 8 \rbrace \cup \lbrace(x,y):   6\leq x\leq 7,  y = -p2 \times t -3.5 \rbrace \cup \lbrace(x,y):   4\leq x\leq 6,  y = -p1 \times t + 2.5\rbrace \cup \lbrace(x,y):   4\leq x\leq 0,  y = 4.5\rbrace$,

$\Gamma_{w}^{in}=\lbrace(x,y): x = 0,3.5\leq y\leq 3.4\rbrace \cup  \lbrace(x,y):x = 0, 4.6\leq y\leq 4.5\rbrace$,

$\Gamma_{w}^{out}=\lbrace(x,y): 6.9\leq x\leq 7, y = 0\rbrace \cup  \lbrace(x,y):7.3\leq x\leq 7.4, y = 0\rbrace \cup  \lbrace(x,y): x = 8.4, 0.9\leq y\leq 1\rbrace  \cup  \lbrace(x,y):  x = 8.4, 1.3\leq y\leq 1.4\rbrace \cup  \lbrace(x,y):  x = 10, 1.9\leq y\leq 2\rbrace \cup  \lbrace(x,y):   x = 10, 2.3\leq y\leq 2.4\rbrace \cup  \lbrace(x,y):    x = 10, 3.1\leq y\leq 3.2\rbrace
\cup  \lbrace(x,y):    x = 10, 3.5\leq y\leq 3.6\rbrace \cup  \lbrace(x,y):    x = 10, 4.4\leq y\leq 4.5\rbrace \cup  \lbrace(x,y):    x = 10, 4.8\leq y\leq 4.9\rbrace
\cup  \lbrace(x,y):    x = 10, 5.6\leq y\leq 5.7\rbrace
\cup  \lbrace(x,y):    x = 10, 6\leq y\leq 6.1\rbrace \cup  \lbrace(x,y):    x = 8.4, 6.6\leq y\leq 6.7\rbrace \cup  \lbrace(x,y):    x = 8.4, 7\leq y\leq 7.1\rbrace 
\cup  \lbrace(x,y): 7.4\leq x\leq 7.3, y = 8\rbrace \cup  \lbrace(x,y): 7\leq x\leq 6.9, y = 8\rbrace$ and

$\Gamma_{w}=\lbrace(x,y): 0\le x\le 4.1, y=3.4\rbrace \cup \lbrace(x,y): 4.1\le x \le 5.9 , y = p1 \times (x-4.1) + 3.4\rbrace \cup \lbrace(x,y): 5.9\le x \le 6.9,  y = -p4 \times (x-5.9) + 2.5\rbrace \cup \lbrace(x,y): x = 6.9, 1\le y\le 0\rbrace \cup \lbrace(x,y):  x = 7.4, 0\le y\le 0.9\rbrace \cup \lbrace(x,y): 7.4\le x \le 8.4,  y = 0.9\rbrace \cup \lbrace(x,y):  8.4 \le x \le 7.4, y = 1.4\rbrace \cup \lbrace(x,y): 7.4\le x\le 6.7, y = -p5 \times (x-7.4) + 1.4\rbrace \cup \lbrace(x,y):  6.7\le x \le 9,  y = 2.4\rbrace \cup \lbrace(x,y):  9 \le x \le 10, y = p1 \times (x-9) + 2.4\rbrace \cup \lbrace(x,y): 10\le x \le 9.3, y = p1 \times (x-10.1) + 2.35\rbrace \cup \lbrace(x,y):  9.3 \le x \le 10,  y = -p1 \times (x-9.3) + 2.75\rbrace \cup \lbrace(x,y): 10\le x\le 9,  y = -p1 \times (x-10.1) + 3.65\rbrace \cup\lbrace(x,y): 9\le x \le 6.5,  y = 3.1\rbrace \cup \lbrace(x,y):  6.5 \le x \le 4.6,   y = -p6 \times (x-6.5) + 3.1\rbrace \cup \lbrace(x,y): 4.6\le x\le 6.5,   y = p6 \times (x-4.6) + 4\rbrace \cup \lbrace(x,y): 6.5\le x \le 9, y = 4.9\rbrace \cup \lbrace(x,y):  9 \le x \le 10,  y = p1 \times (x-9) + 4.9\rbrace \cup \lbrace(x,y): 10\le x\le 9.3,   y = p1 \times (x-10.1) + 4.85\rbrace \cup\lbrace(x,y): 9.3\le x \le 10,  y = -p1 \times (x-9.3) + 5.25\rbrace \cup \lbrace(x,y):  10 \le x \le 9,    y = -p1 \times (x-10.1) + 6.15\rbrace \cup \lbrace(x,y): 9\le x\le 6.7,    y = 5.6\rbrace \cup \lbrace(x,y): 6.7\le x \le 7.4,  y = p5 \times (x-6.7) + 5.6\rbrace \cup \lbrace(x,y): 7.4 \le x \le 8.4,   y = 6.6\rbrace \cup \lbrace(x,y): 8.4 \le x \le 7.4,  y = 7.1 \rbrace \cup \lbrace(x,y):  x = 7.4,  7.1\le y \le 8 \rbrace \cup \lbrace(x,y):   x = 6.9,    8\le y \le 7\rbrace \cup \lbrace(x,y): 6.9\le x\le 5.9,  y = p4 \times (x-6.9) + 7\rbrace \cup \lbrace(x,y):  5.9 \le x \le 4.1,   y = -p1 \times (x-5.9) + 5.5 \rbrace \cup \lbrace(x,y):   4.1 \le x \le 0, y = 4.6\rbrace$ . 

\begin{thebibliography}{99}



\bibitem{LBack} {L. Back, J. Radbill, D. Crawford}, {Analysis of oxygen transport from pulsatile, viscous blood flow to diseased coronary artery of man}, {J. Biomech.}, {10} {(1977)}, 763--774.


 \bibitem{SCani} {S. \v{C}ani\'{c}, Y. Wang, M. Buka\v{c}}, {A next-generation mathematical model for drug-eluting stents}, {SIAM J. Appl. Math.}, {81} {(2021)},
1503--1529.


\bibitem{GKarner} {G. Karner, K. Perktold}, {Numerical modeling of mass transport in the arterial wall}, {in: V.K. Goal, R.L. Spilker, G.A. Ateshian, L.J.
Solawsky (Eds.)}, {Proceedings of the 1999 Bioengineering Conference}, {BED}, {vol. 42}, {ASME}, {New York}, 1999, 739--740.



\bibitem{SWada} {S. Wada, T. Karino}, {Theoretical prediction of low-density lipoproteins concentration at the luminal surface of an artery with a multiple
bend}, {Ann. Biomed. Eng.}, {30} {(2002)} 778--791.



\bibitem{NYang} {N. Yang, K. Vafai}, {Modeling of low-density lipoprotein (LDL) transport in the artery-effects of hypertension}, {Int. J. Heat Mass Transfer},
{49} {(2006)}, 850--867.




\bibitem{YWMAAM} {Y. Wang, Z. Peng, M. A. A. Mahbub}, {Partitioned schemes for the blood solute dynamics model by the variational multiscale method}, {Appl. Numer. Math.,}
{198} {(2024)}, 318--345.




\bibitem{DMC} {M. Davey, C. Puelz, S. Rossi, M. A. Smith, D. R. Wells, G. M. Sturgeon, W. P. Segars, J. P. Vavalle, C. S. Peskin, and B. E. Griffith}, {Simulating cardiac fluid dynamics in the human heart}, {PNAS nexus 3 (10)}, {(2024)}, {pgae392}.



%

\bibitem{LBNielson} {L. B. Nielsen}, {Transfer of low-density lipoprotein into the arterial wall and risk of atherosclerosis},
{Atherosclerosis}, {123} {(1996)}, 1--15.

\bibitem{DPGiddens} {D. P. Giddens, C. K. Zarins and S. Glagov}, {The role of fluid mechanics in the localization and detection
of atherosclerosis}, {J. Biomech. Eng.}, {115} {(1993)}, 588--594.

\bibitem{JWBaish} {J. W. Baish, P. A. Netti and R. K. Jain}, {Transmural coupling of fluid flow in microcirculatory network
and interstitium in tumors}, {Microvasc. Res.}, {53} {(1997)}, 128--141.


\bibitem{XXLei} {X. X. Lei, W. Y. Wu, G. B. Wen and J. G. Chen}, {Mass transport in solid tumors (I)-fluid dynamics},
{Comput. Math. Methods Mech. Engrg.}, {19} {(1998)}, 1025--1032.



\bibitem{TKGolds} {T. K. Goldstick and P. B. Dobrin}, {Arterial wall oxygen transport and its relationship to atherogenesis,
in Handbook of Bioengineering}, {R. Skalak and S. Chen, eds.}, {McGraw-Hill, New York}, {1987}, {Chap.22.}

\bibitem{MProsi} {M. Prosi, P. Zunino, K. Perktold and A. Quarteroni}, {Mathematical and numerical models for transfer
of low-density lipoproteins through the arterial walls: a new methodology for the model set up with
applications to the study of disturbed luminal flow}, {J. Biomech.}, {38} {(2005)}, 903--917.



\bibitem{GKarnel} {G. Karner, K. Perktold, H. P. Zehentner and M. Prosi}, {Mass transport in large arteries and through
the arterial wall, Intra and Extracorporeal Cardiovascular Fluid Dynamics} , {Vol. 2}, {Fluid-Structure
Interaction}, {Adv. Fluid Mech. 23}, {P. Verdonck and K. Perktold}, {eds.}, {WIT Press-Computational
Mechanics}, {Southampton}, {Bellerica}, {MA}, {(2000)}, 209--247.

\bibitem{JTar} {J. Tarbell, M. Lever and C. Caro}, {The effect of varying albumin concentration and hydrostatic pressure
on hydraulic conductivity of the rabbit common carotid artery}, {Microvasc. Res.}, {35} {(1988)}, 204--220.






\bibitem{JLiF} {J. Li, F. Jing, Z.-X. Chen, X.-L. Lin}, {A priori and a posteriori estimates of stabilized mixed finite volume methods for the incompressible
flow arising in arteriosclerosis}, {J. Comput. Appl. Math.}, {363} {(2020)}, 35--52.



\bibitem{JLiH} {J. Li, H. Zheng, Q. Zou}, {A priori and a posteriori estimates of the stabilized finite element methods for the incompressible flow with
slip boundary conditions arising in arteriosclerosis}, {Adv. Difference Equ.}, {374} {(2019).}



\bibitem{DNKu}{D. N. Ku, D. P. Giddens, C. K. Zarins and S. Glagov}, {Pulsatile flow and atherosclerosis in the human carotid bifurcation-positive correlation between plaque location and low and oscillating
shear stress}, {Arteriosclerosis}, 5 (1985), {293--302.}





 \bibitem{UOlgac} {U. Olgac, V. Kurtcuoglu and D. Poulikakos}, {Computational modeling of coupled blood-wall mass
transport of LDL: effects of local wall shear stress}, {Am. J. Physiol. Heart Circ. Physiol.}, {294} {(2008)},
H909--H919.



\bibitem{CGCaroJM} {C. G. Caro, J. M. Fitzgerald, and R. C. Schroter}, {Atheroma and wall shear: Observation, correlation
and proposal of a shear dependent mass transfer mechanism of atherogenesis}, {Proc. Roy. Soc. Lond.
B}, {177} {(1971)}, 109--159.




\bibitem{CMScotti} {C. M. Scotti, J. Jimenez, S. C. Muluk and E. A. Finol}, {Wall stress and flow dynamics in abdominal
aortic aneurysms: finite element analysis vs. fluid-structure interaction}, {Comput. Methods Biomech. Biomed. Eng.}, {11} {(2008)}, 301--322.

\bibitem{AElhana} {A. Elhanafy, A. Guaily and A. Elsaid}, {Numerical simulation of Oldroyd-B fluid with application to
hemodynamics}, {Adv. Mech. Eng.}, {11} {(2019)}, 1--7.

\bibitem{ARHaghi} {A. R. Haghighi, N. Pirhadi}, {A numerical study of heat transfer and flow characteristics of pulsatile blood flow in a tapered artery with
a combination of stenosis and aneurysm}, {Int. J. Heat Technol.}, {37} {(2019)}, 11--21.



\bibitem{AQAMATH} {A. Quarteroni, A. Veneziani and P. Zunino}, {Mathematical and numerical modeling of solute dynamics
in blood flow and arterial walls}, {SIAM J. Numer. Anal.}, {39} {(2001)}, 1488--1511.

\bibitem{GRapKPUL} {G. Rappitsch and K. Perktold}, {Pulsatile albumin transport in large arteries: A numerical simulation
study}, {J. Biomech. Eng.}, {118} {(1996)}, 511--519.


\bibitem{GRappKNum} {G. Rappitsch, K. Perktold and E. Pernkopf}, {Numerical modeling of shear-dependent mass transfer in
large arteries}, {Int. J. Numer. Methods Fluids}, {25} {(1997)}, 847--857.

\bibitem{HJO} {H. Jo, R. O. Dull, T. M. Hollis and J. M. Tarbell}, {Endothelial albumin permeability is shear dependent,
time dependent and reversible}, {Am. J. Physiol.}, 260 (1991), {1992--1996}.






\bibitem{CJOxy} {C. R. Ethier and J. A. Moore}, {Oxygen mass transfer calculations in large arteries}, {J. Biomech. Eng.}, {119} {(1997)}, 469--475.


%






\bibitem{AQADom} {A. Quarteroni and A. Valli}, {A domain decomposition methods for partial differential equations}, {Oxford
University Press, Oxford}, 1999.




\bibitem{MKhaCri} {M. Khakpour and K. Vafai}, {Critical assessment of arterial transport models}, {Int. J. Heat Mass
Transf.}, {51} {(2008)}, 807--822.


\bibitem{YWangAHigh} {Y. Wang, A. Quaini, S. \v{C}ani\'{c}}, {A higher-order discontinuous Galerkin/arbitrary Lagrangian
Eulerian partitioned approach to solving fluid-structure interaction problems with incompressible viscous fluids and elastic structures}, {J. Sci. Comput.}, {76} {(2018)}, 481--520.

\bibitem{MBSNonli} {M. Buka\v{c}, S. \v{C}ani\'{c}, and B. Muha}, {A nonlinear fluid-structure interaction problem in compliant
arteries treated with vascular stents}, {Appl. Math. Optim.}, {73} {(2016)}, 433--473.




\bibitem{MAenisModel} {M. Aenis, A. P. Stancampiano, A. K. Wakhloo, and B. B. Lieber}, {Modeling of flow in a straight
stented and nonstented side wall aneurysm model}, {J. Biomech. Eng.}, {119} {(1997)}, 206--212.


\bibitem{JSInflu} {J. S. Stroud, S. A. Berger, and D. Saloner}, {Influence of stenosis morphology on flow through
severely stenotic vessels: implications for plaque rupture, J. Biomech.}, {33} {(2000)}, 443--455.


\bibitem{CTFinite} {C. A. Taylor, T. J. R. Hughes, and C. K. Zarins}, {Finite element modeling of three-dimensional
pulsatile flow in the abdominal aorta: Relevance to atherosclerosis}, {Ann. Biomed. Eng.}, {26}
{(1998)}, 975--987.


\bibitem{FFNumer} {F. Inzoli, F. Migliavacca, and G. Pennati}, {Numerical analysis of steady flow in aorto-coronary
bypass 3-D model}, {J. Biomech. Eng.}, {118} {(1996)}, 172--179.



\bibitem{IYoutov} {T. Li, S. Caucao, I. Yotov}, {An augmented fully mixed formulation for the quasistatic Navier–Stokes–Biot model}, {IMA J. Numer. Anal.}, {44 (2)} {(2024)}, {1153--1210}.









\bibitem{WJSciCoupl} {W. J. Layton, F. Schieweck and I. Yotov}, {Coupling fluid flow with porous media flow}, {SIAM J.
Numer. Anal.}, {40 (6)} {(2003)}, 2195--2218.
 

\bibitem{MDAMath} {M. Discacciati, E. Miglio and A. Quarteroni}, {Mathematical and numerical models for coupling
surface and groundwater flows}, {Appl. Numer. Math.}, {43} {(2002)}, 57--74.


 \bibitem{YCaoFinite} {Y. Cao, M. Gunzburger, X. Hu, F. Hua, X. Wang and W. Zhao}, {Finite element approximations
for Stokes-Darcy flow with Beavers-Joseph interface conditions}, {SIAM J. Numer. Anal.}, {47}
{(2010)}, 4239--4256.





 \bibitem{SAMAAM} {S. Atrout, M. A. A. Mahbub, and H. Zheng}, {Decoupled modified characteristics variational multiscale method for solving the blood solute dynamics model}, {Math. Comput. Simulation}, {211}
{(2023)}, 23--56.


\bibitem{MAAMXHE} {M. A. A. Mahbub, X. He, N. J. Nasu,  C. Qiu and H. Zheng}, {Coupled and decoupled stabilized
mixed finite element methods for non-stationary dual-porosity-Stokes fluid flow model}, {Int. J. Numer. Methods Eng.}, {120}
{(2019)}, 803--830.



\bibitem{MAAMFSHI} {M. A. A. Mahbub, F. Shi, N. J. Nasu, Y. Wang and H. Zheng}, {Mixed stabilized finite element method
for the stationary Stokes-dual-permeability 
fluid flow model}, {Comput. Methods Appl. Mech. Engrg.}, {358}
{(2020)}, 112616.






 \bibitem{MMuXDecouple} {M. Mu and X. Zhu}, {Decoupled schemes for a non-stationary mixed Stokes-Darcy model}, {Math.
Comput.}, {79} {(270)} {(2010)}, 707--731.



\bibitem{LYError} {L. Shan and Y. Zhang}, {Error estimates of the partitioned time stepping method for the evolutionary Stokes-Darcy flows}, {Comput. Math. Appl.}, {73 (4)} {(2017)}, 713--726.



\bibitem{LHParti} {L. Shan and H. Zheng}, {Partitioned time stepping method for fully evolutionary Stokes-Darcy
flow with Beavers-Joseph interface conditions}, {SIAM J. Numer. Anal.}, {51} {(2013)}, 813--839.


\bibitem{LHDecoupling} {L. Shan, H. Zheng and W. J. Layton}, {A decoupling method with different subdomain time steps
for the nonstationary Stokes-Darcy model}, {Numer. Methods Partial Differential Equations}, {29 (2)}
{(2013)}, 549--583.


 \bibitem{JJDecoupled} {J. Connors, J. S. Howell and W. Layton}, {Decoupled time stepping methods for fluid-fluid interaction}, {SIAM J. Numer. Anal.}, {50 (3)} {(2012)}, 1297--1319.



\bibitem{JJPartitioned} {J. Connors, J. S. Howell, and W. Layton}, {Partitioned time stepping methods for a parabolic
two-domain problem}, {SIAM J. Numer. Anal.}, {47 (5)} {(2009)}, 3526--3549.




\bibitem{DJH}{D. A. Baker, J. E. Holte, and S. V. Patankar},{ Computationally two-dimensional finite-difference
model for hollow-fibre blood-gas exchange devices}, {Med. Biol. Eng. Comput.}, {29 (5)} {(1991)}, 482--488.


\bibitem{NKSOLU}{N. H. Wang and K. H. Keller}, {Solute transport induced by erythrocyte motions in shear flow},
{Trans. Am. Soc. Artif. Intern. Organs.}, {25 (1)} {(1979)}, 14--18.



\bibitem{NKAUG}{N. H. Wang and K. H. Keller}, {Augmented transport of extracellular solutes in concentrated
erythrocyte suspensions in couette flow}, {J. Colloid Interface Sci.}, {103 (1)} {(1985)}, 210--225.







\bibitem{Adams} { R. A. Adams and J. J. F. Fournier}, { Sobolev spaces}. {World Book Inc.}, (2009).




\bibitem{Akbas} { M. Akbas, S. Kaya, and L. G. Rebholz,} {On the stability at all times of linearly extrapolated BDF2
timestepping for multiphysics incompressible flow problems}, {Numer. Methods Partial Differential Equations}, {33}
(2017), 999--1017.


\bibitem{Gao} { Q. Gao, Y. Qin, and J. Li,} {Research on doubly adaptive artificial compression algorithm for coupling model of incompressible flow and porous media flow}, {J. Math. Anal. Appl.}, {555} (2026), 130147.

\bibitem{HR90}{J. G. Heywood and R. Rannacher}, {Finite-{E}lement {A}pproximation of the {N}onstationary {N}avier-{S}tokes {P}roblem. {P}art {IV}: {E}rror {A}nalysis for {S}econd-order {T}ime {D}iscretization}, {SIAM J. Numer. Anal.}, {27}, {(1990)}, 353--384.

\bibitem{Heister2017decoupled}
T. Heister, M. Mohebujjaman, and L. G. Rebholz,
Decoupled, unconditionally stable, higher order
discretizations for MHD flow simulation, \textit{J. Sci. Comput.} 71(1) (2017), 21--43.

\bibitem{Mohebujjaman2024efficient}
M. Mohebujjaman, J. Miranda, M. A. A. Mahbub, and M. Xiao,
An efficient and accurate penalty-projection eddy viscosity
algorithm for stochastic magnetohydrodynamic flow problems,
\textit{J. Sci. Comput.}, 101 (2) (2024).

\bibitem{Ern2021finite}
A. Ern and J.-L. Guermond,
\textit{Finite Elements I: Approximation and Interpolation},
Texts in Applied Mathematics, Vol. 72,
Springer, Cham, 2021.

\bibitem{Raveendran2026efficient}
N. S. Raveendran, M. A. Aziz, S. S. Ravindran,
and M. Mohebujjaman,
Efficient, accurate, and robust penalty-projection
algorithm for parameterized stochastic
Navier--Stokes flow problems,
Appl. Numer. Math., 223 (2026), 235--254.













\bibitem{Hetch}{F. Hecht},{ New development in FreeFEM++}, {J. Numer. Math.}, 20 (2012), {251--265.}





\bibitem{MLeiC}{M. Lei, C. Kleinstreuer and G. A. Truskey}, {A focal stress-dependent mass transfer mechanism for atherogenesis in branching arteries}, {Med. Eng. Phys.}, 18 (1996), {326--332.}

\bibitem{Islam2026efficient}
M.~M. Islam, M. Mohebujjaman, and J. Alam,
An efficient second-order-in-time penalty-projection
ensemble eddy viscosity method for parameterized
Navier--Stokes flows,
arXiv preprint arXiv:2608.18487 (2026).
\url{https://doi.org/10.48550/arXiv.2608.18487}.

\end{thebibliography}
\end{document}